\pdfoutput=1
\documentclass[10pt]{aart}

\usepackage{arxiv-setting}
\usepackage{booktabs,longtable,needspace,etoolbox}
\usepackage[section]{placeins}
\graphicspath{{figures/main/}}
\numberwithin{table}{section}
\usetikzlibrary{positioning,shapes.geometric,fit,backgrounds,decorations.pathreplacing}
\hypersetup{
 pdftitle={When Features Need Supervision: Optimal Community Recovery via Adaptive Data Fusion under Unknown Sub-Gaussian Noise},
 pdfauthor={Hai-Xiao Wang},
 pdfsubject={Community detection, adaptive data fusion, and sub-Gaussian thresholds in sparse DC-CSBMs},
 pdfkeywords={community detection, degree-corrected contextual stochastic block model, adaptive data fusion, sub-Gaussian noise, unknown covariances, exact recovery, minimax optimality, graph supervision}
}

\providecommand{\citep}{\cite}
\providecommand{\citet}{\textcite}
\newcommand{\mGamma}{\bm{\Gamma}}
\newcommand{\err}{\mathrm{Err}}
\newcommand{\csbmappendixpart}[1]{\clearpage\phantomsection\noindent{\Large\bfseries #1}\par\medskip\addcontentsline{toc}{part}{#1}}

\title{When Features Need Supervision:\\
Optimal Community Recovery via Adaptive Data Fusion\\
under Unknown Sub-Gaussian Noise}

\author{
Hai-Xiao Wang\orcidlink{0000-0003-2730-1439}%
\thanks{Department of Applied Mathematics, University of Washington. \href{mailto:haixwang@uw.edu}{\nolinkurl{haixwang@uw.edu}}}
}

\date{\today}
\begin{document}

\maketitle

\begin{abstract}
In modern data analysis, a single source of noisy observations is often insufficient, making data fusion essential. In clustering, for instance, multimodal sub-Gaussian noise can split each community into sub-clusters whose grouping is unidentifiable from features alone, requiring a second source such as labels or an interaction network. Yet fusing features with a network raises a core challenge: when the noise tails are unknown, the relative reliability of the two sources cannot be calibrated in advance. We address both challenges for community detection in the Degree-Corrected Contextual Stochastic Block Model with feature dimension sublinear in sample size, where community-specific centers, covariances, and noise tails are unknown. First, we establish a supervision barrier: whereas well-separated communities under Gaussian noise allow unsupervised recovery, labels or graph edges are necessary under sub-Gaussian noise at any separation. Second, we design an efficient adaptive fusion algorithm that resolves feature ambiguity via the network or labels and calibrates the feature-to-network weight without knowing the tails or model parameters. Above a sharp threshold in a combined graph-feature signal, our algorithm achieves exact recovery without labels even when neither source alone can, and below it attains an error rate decaying exponentially in this signal with sufficient labels. We further show that when tails can be heavier than a variance-matched Gaussian, this threshold and error exponent are minimax optimal even against an oracle knowing the noise law and model parameters. In the worst case, such tails weaken the feature signal and erase the covariance-difference gains of Gaussian models, yet adapting to unknown tails with our algorithm is asymptotically costless. Our theoretical findings are validated by extensive numerical experiments.
\end{abstract}


\newpage
{\footnotesize\linespread{1.0}\selectfont\tableofcontents}
\newpage

\input{generated/sublinear_numbers}

\section{Introduction}\label{sec:intro}

\begin{figure}[!ht]
    \centering
    \includegraphics[width=\linewidth]{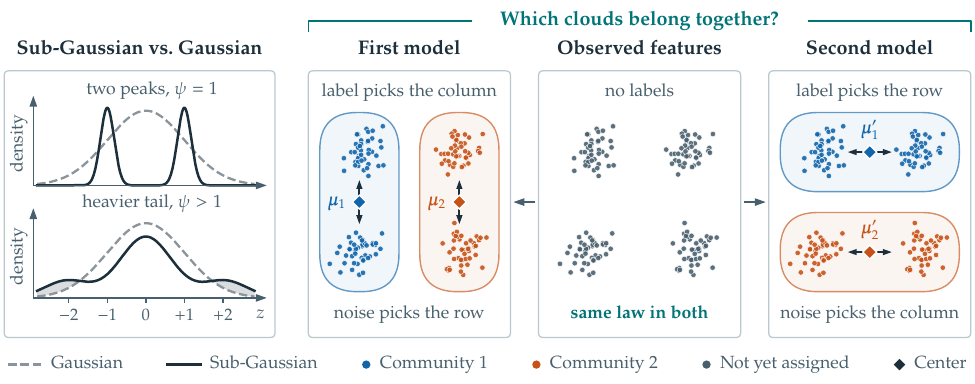}
    \caption{Bimodal noise can make communities unidentifiable even at $\psi=1$.
    Each community center (diamond) gives rise to two equally likely clouds
    (arrows). Rows and columns yield the same unlabeled distribution (gray).
    The density curves on the left are schematic.}
    \label{fig:bimodal-noise}
\end{figure}

Modern datasets often carry latent community structure obscured by complex noise, making the reliable recovery of hidden groups a central challenge in statistics and machine learning \citep{Abbe2018CommunityDA}. A
canonical probabilistic framework for studying this task is the
signal-plus-noise model, in which each observation $i\in[N]$ from
community $k\in[K]$ is generated as a community center corrupted by
additive noise:
\begin{equation}
 \rvx_i = \rvmu_k + \mGamma_k^{1/2}\rvz_i \in \R^d,
 \qquad \E\rvz_i=\bzero, \quad \Cov(\rvz_i)=\id_d, \label{eq:signal-plus-noise}
\end{equation}
where $\rvmu_k\in\R^d$ and $\mGamma_k\succ0$ are the community center
and covariance matrix (both typically unknown), and $\rvz_i$ is
zero-mean, unit-covariance noise. Most classical analyses take $\rvz_i$
to be standard Gaussian, reducing~\eqref{eq:signal-plus-noise} to a
Gaussian mixture model \citep{YakowitzSpragins1968,Ndaoud2022Sharp}. In
practice, however, Gaussianity is often too restrictive:
empirical features and measurements frequently exhibit multimodal
structure or heavier tails. A natural non-parametric relaxation is to
assume that $\rvz_i$ is sub-Gaussian with variance-proxy parameter
$\psi\ge1$,
\begin{equation}
 \log\E e^{\rvu^\sT\rvz_i}\le \psi^2\|\rvu\|^2/2, \quad \forall\,\rvu\in\R^d, \label{eq:sub-Gaussian}
\end{equation}
where $\psi$\footnote{Here $\psi$ is equivalent up to a universal constant to the Orlicz $\psi_2$-norm \citep{Vershynin2018HighDP}.} 
controls how much heavier the tails can be relative to a Gaussian of the same variance (with a standard Gaussian at $\psi=1$). Yet moving from Gaussian to sub-Gaussian noise introduces two
fundamental difficulties, illustrated in Figure~\ref{fig:bimodal-noise}.

First, sub-Gaussian noise allows \emph{multimodal distributions}
(Figure~\ref{fig:bimodal-noise}, left, top). Once bimodal noises are added, each community is split into multiple dense sub-clusters (Figure~\ref{fig:bimodal-noise}, first and second model), leading to the same unlabeled data $\mX$ once labels are hidden (Figure~\ref{fig:bimodal-noise}, observed features), even though the underlying community structures are completely different. Therefore, features alone cannot identify the communities \citep[see also][Example~5]{AragamDanXingRavikumar2020}, making an auxiliary source of information necessary. Existing analyses either prevent this ambiguity through parametric or shape assumptions on the features, or rely on clean side information or already-accurate initializations (Section~\ref{sec:related_work}). This gap motivates our first question:
\begin{quote}
\textbf{(Q1: Community identifiability via fusion.)} \emph{How much
auxiliary information is needed to identify the communities, and how can
a noisy secondary source be combined with non-Gaussian features
reliably?}
\end{quote}

Second, when $\psi>1$, sub-Gaussian noise can look nearly Gaussian near
the center while producing heavier \emph{tails} at the same variance
(Figure~\ref{fig:bimodal-noise}, left, bottom). Since heavier tails
generate more extreme observations that may cross into neighboring
communities, treating these features as Gaussian may overstate how much
they can be trusted when combined with auxiliary data. Furthermore, $\psi$ is rarely known in practice and is difficult to estimate from infrequent tail events. Existing multi-source analyses avoid this weighting difficulty by assuming a known parametric feature law, which fixes the relative likelihood weight in advance (Section~\ref{sec:related_work}). This raises our second question:
\begin{quote}
\textbf{(Q2: $\psi$-agnostic fusion.)} \emph{Once communities are
identifiable, how much feature signal is retained under sub-Gaussian noise relative
to Gaussian noise, and can an algorithm agnostic to $\psi$ properly
weight and combine the two sources to recover the communities?}
\end{quote}

To address both questions, we study community detection in the Degree-Corrected \emph{Contextual Stochastic Block Model} (DC-CSBM) \citep{Deshpande2018ContextualSB,Karrer2011StochasticBM} on $N$ vertices with any fixed number $K$ of communities and sublinear feature dimension $d=o(N)$. In this model, we observe a sparse network with unobserved vertex activities that scale expected degrees, continuous node features, and $m\ge0$ revealed vertex labels, with the goal of recovering the labels of the remaining $n=N-m$ unlabeled vertices. The community centers, community-specific covariances, and noise tails are all unknown. Pairing a sparse graph with continuous non-Gaussian features captures the core challenge of multi-view fusion: the two modalities have fundamentally different noise structures and must be combined coherently to identify and recover communities.

\subsection{Main contributions}\label{sec:intro_results}

We answer (Q1) and (Q2) by showing that sub-Gaussian feature ambiguity can be resolved with minimal auxiliary supervision, and that an adaptive procedure can fuse the graph and features optimally without knowing the tail parameter $\psi$. Specifically, our contributions are threefold.

\paragraph{A fundamental supervision barrier.}
We establish a fundamental gap between Gaussian and general sub-Gaussian noise. Whereas features with Gaussian noise and a common covariance allow unsupervised recovery whenever the community separation diverges (Proposition~\ref{thm:gaussian_identifiability}), features with general sub-Gaussian noise fail at any separation, even at $\psi=1$, unless supplied with at least $\Omega(\log_K(d))$ auxiliary labels or graph edges in total (Theorem~\ref{thm:teacher_dichotomy}). When no informative graph is available, $O(d)$ revealed labels suffice once separation diverges (Proposition~\ref{prop:labels_suffice}).

\begin{figure}[!ht]
    \centering
    \includegraphics[width=\linewidth]{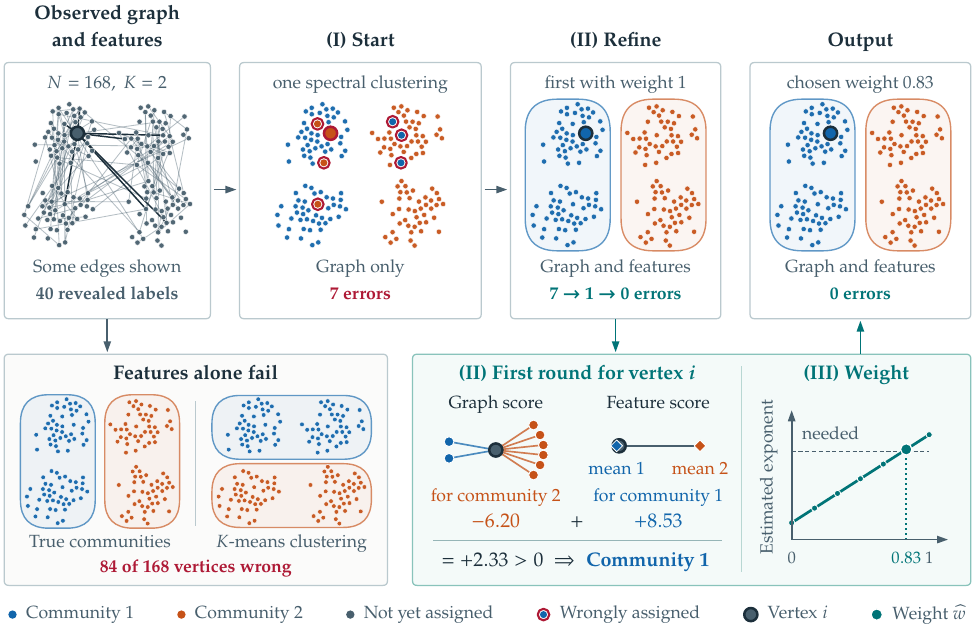}
    \caption{Illustration of the graph run on the bimodal features of Figure~\ref{fig:bimodal-noise} (columns are communities; edges occur with probability $\slnum{ov-in}$ within columns and $\slnum{ov-out}$ across columns).
    \emph{Bottom left:} $K$-means on features alone recovers the rows ($50\%$ error).
    \emph{Top:} graph start, first refinement, and final partition at the selected weight (exact recovery).
    \emph{Bottom right, (II):} first refinement for a misclassified vertex~$i$; although $\slnum{ov-near-2}$ of its $\slnum{ov-near}$ neighbors lie in group~$2$, the pooled-covariance feature score outweighs the graph score and corrects it.
    \emph{Bottom right, (III):} estimated exponent across candidate weights; the algorithm selects the smallest weight reaching the recovery threshold (and compares weights on the $\slnum{ov-labels}$ revealed labels).}
    \label{fig:pipeline-schematic}
\end{figure}

\paragraph{Adaptive $\psi$-agnostic fusion.}
We design a polynomial-time adaptive fusion algorithm (Algorithm~\ref{alg:weighted_recovery_pipeline}, illustrated in Figure~\ref{fig:pipeline-schematic}) that operates in three stages without knowing $\psi$ or any other model parameters: (I)~it breaks feature ambiguity with a rough initial partition from a bounded-degree graph or revealed labels, (II)~it refines vertex labels jointly using graph and linear feature scores across candidate feature weights, and (III)~it selects the final weight from the data by matching the estimated recovery threshold or comparing candidate weights on held-out revealed labels. Above the sharp threshold $\D(\psi^{-2})>\log(n)$, where $\D(\psi^{-2})$ combines the graph divergence with $\psi^{-2}$ times the linear feature divergence (Section~\ref{sec:divergences}), the algorithm achieves exact recovery on all $n$ unlabeled vertices without any revealed labels, even when neither modality alone succeeds. Below the threshold, it attains the exponential mismatch rate $\exp\{-(1-o(1))\D(\psi^{-2})\}$ once enough labels are revealed (Theorem~\ref{thm:pipeline_recovery}).

\paragraph{Minimax optimality and costless adaptation.}
Furthermore, we prove that for every fixed $\psi>1$, neither the exact-recovery threshold $\D(\psi^{-2})=\log(n)$ nor the error exponent $\D(\psi^{-2})$ can be improved in the worst case over the sub-Gaussian class $\mathcal H_\psi$ satisfying~\eqref{eq:sub-Gaussian}, even by an oracle that knows the exact noise law, all model parameters, and every vertex's activity (Theorem~\ref{thm:headline_psi} and Corollary~\ref{cor:minimax}). In the worst case, heavier tails attenuate the feature signal by $\psi^{-2}$ and erase gains from covariance differences, yet adapting to unknown tails with Algorithm~\ref{alg:weighted_recovery_pipeline} is asymptotically costless.

\subsection{Related work}\label{sec:related_work}

\paragraph{Feature clustering under non-Gaussian noise.}
Optimal clustering error exponents are known for Gaussian mixtures with spherical \citep{loffler2021optimality} and unknown anisotropic covariances \citep{ChenZhang2024Anisotropic}, for a common unknown covariance under strongly log-concave noise \citep{davis2025clustering}, and for community-specific covariances under Gaussian or locally dependent noise \citep{HuangGu2026CovarianceProjection}. Moving beyond fixed parametric families, \citet{JanaFanKulkarni2024} cluster without knowing the tail decay, while \citet{lu2016statistical} analyze Lloyd's algorithm for isotropic sub-Gaussian noise under large separation, obtaining a $\psi^{-2}$-attenuated Gaussian exponent. Our results sharpen this picture in two directions. First, without parametric or shape restrictions, general sub-Gaussian mixtures are unidentifiable from features alone regardless of separation (Theorem~\ref{thm:teacher_dichotomy}). Second, whereas the matching lower bound in \citet{lu2016statistical} achieves the $\psi^{-2}$ factor by inflating a Gaussian covariance to $\psi^2\id_d$, Theorem~\ref{thm:headline_psi} shows that the same $\psi^{-2}$ penalty persists with every covariance $\mGamma_k$ held fixed, and that worst-case sub-Gaussian tails completely erase gains from unequal covariances.

\paragraph{Supervision and multi-view side information.}
When component distributions are known or identifiable from unlabeled data, revealed labels are needed only to align recovered clusters with class names \citep{CastelliCover1995,CastelliCover1996}, requiring $O(K\log(K))$ labels once the mixture is estimated \citep{DanEtAl2018SSL}. Classical co-training likewise relies on two conditionally independent views that each provide a weak classifier on their own \citep{BlumMitchell1998CoTraining}. By contrast, under general sub-Gaussian noise with unknown centers and covariance, unlabeled features reveal neither the clusters nor even the informative direction in $\R^d$; auxiliary labels or graph edges must therefore supply at least $\Omega(\log_K(d))$ total supervision just to make recovery possible (Theorem~\ref{thm:teacher_dichotomy}).

\paragraph{Contextual and degree-corrected block models.}
Exact-recovery thresholds are characterized by the Chernoff--Hellinger divergence for the standard SBM \citep{Abbe2016ExactRI,Mossel2016ConsistencyTF,Abbe2015CommunityDI,Zhang2016MinimaxRO} and have been extended to contextual SBMs \citep{Deshpande2018ContextualSB} with spherical Gaussian features \citep{Abbe2022LPT,wang2024optimalexact}, general known edge and attribute laws \citep{Dreveton2023Bregman}, and discrete attributes \citep{Asadi2026DataBlock}, alongside heuristic combinations such as covariate-assisted spectral clustering \citep{fusionBinkiewicz2017}. Crucially, every existing sharp threshold assumes a known parametric feature law, which fixes the relative modality weight in advance. Here the noise law, covariances, and tail parameter $\psi$ are all unknown, yet our adaptive algorithm attains the minimax-optimal threshold of $\mathcal H_\psi$ without manual tuning. On the network side, prior minimax rates and sharp thresholds for degree-corrected SBMs \citep{Karrer2011StochasticBM,Gao2018CommunityDI,Arts2026Threshold} treat graph-only recovery, while row-normalized spectral methods remove degree heterogeneity for initialization \citep{QinRohe2013Regularized,Lei2015ConsistencyOS}. We fuse DC-SBMs with unknown sub-Gaussian features and calibrate the activity-dependent graph divergence directly from observed degrees, without estimating individual vertex activities.

\paragraph{Iterative refinement with unknown covariances.}
Refining an initial partition achieves minimax rates in the SBM \citep{Gao2017AchievingOM}, the spherical-Gaussian CSBM \citep{Braun2022IterativeCSBM}, and general discrete-structure problems \citep{GaoZhang2022Iterative}. When covariances are known or spherical, a constant-error initialization suffices \citep{lu2016statistical,Braun2022IterativeCSBM}. By contrast, existing guarantees that refit unknown covariances at every round require a vanishing-error start \citep{ChenZhang2024Anisotropic,HuangGu2026CovarianceProjection}, which a bounded-degree graph cannot provide. By refining first with a pooled covariance and separating community covariances only once the partition is accurate, our analysis succeeds from a constant-error start under sub-Gaussian noise without sample splitting.

Additional background on side-information SBMs, weak recovery in contextual and multi-layer graphs, and high-dimensional discriminant analysis is collected in Appendix~\ref{sec:literature}.

\paragraph{Organization.}
The remainder of the paper is organized as follows. Section~\ref{sec:csbm} formalizes the model, divergences, and minimax risk; Section~\ref{sec:main_results} presents our main theoretical results; Section~\ref{sec:stages} details the fusion algorithm and its stage-wise guarantees; Section~\ref{sec:proof_overview} outlines the proofs; Section~\ref{sec:numerical} validates our findings through numerical experiments; and Section~\ref{sec:discussion} concludes the paper. Appendix~\ref{app:conventions} maps every result to its proof.


\section{Preliminaries}\label{sec:csbm}

\subsection{Degree-corrected contextual stochastic block model}

Let $[N]$ be the set of vertices and $K$ the number of
communities. Let $\rvy=(\evy_i)_{i\in[N]}$ denote the label vector,
where each vertex carries an i.i.d.\ community label $\evy_i\in[K]$ with
prior distribution $\P(\evy_i=k)=\alpha_k$, and write
$\gV_k\coloneqq\{i\in[N]:\evy_i=k\}$.

\begin{assumption}[Comparable communities]\label{ass:communities}
Fix $K\ge2$. There exists a constant $c_0>0$ (independent of $N$) such that $\min_{k\in[K]}\alpha_k\ge c_0$.
\end{assumption}

\paragraph{Graph.}
Each vertex also has an \emph{activity} $\theta_i>0$ that scales its expected degree, and the graph is generated from the labels and activities.

\begin{definition}[Degree-corrected stochastic block model (DC-SBM)]\label{def:sbm_graph}
Let $Q_{jk}\coloneqq P_{jk}q_N/(N-1)$ for $j,k\in[K]$, where $\mP\in\R_{+}^{K\times K}$ is a symmetric
connectivity matrix and $q_N>0$ is the \emph{degree scale}.
Conditional on the community labels $\rvy$, the activities
$\theta_1,\ldots,\theta_N$ are independent, and $\theta_i$ has law $\Pi_k$
when $\evy_i=k$. Let $\mTheta\coloneqq\diag(\theta_1,\ldots,\theta_N)$.
Conditional on $(\rvy,\mTheta)$, let $\mA\in\{0,1\}^{N\times N}$ denote the
adjacency matrix of the undirected simple graph, whose entries
$A_{ij}=A_{ji}$, $i<j$, are independent with law
$\Ber(\theta_i\theta_jQ_{\evy_i\evy_j})$.
\end{definition}
This is the model of \citet{Karrer2011StochasticBM} with random activities.
The activities are not observed. Let $\rD_v\coloneqq\sum_{u\ne v}A_{vu}$ denote the degree of vertex $v$ and $\overline{\rD}\coloneqq\frac1N\sum_{v=1}^N\rD_v$ the average degree.

\begin{assumption}[Sparsity and bounded activities]\label{ass:graph_regime}
The matrix $\mP$ and the laws $\Pi_1,\ldots,\Pi_K$ do not depend on $N$, and
$0<P_{\min}\le P_{jk}\le P_{\max}<\infty$ for all $j,k\in[K]$. The activities
lie in $[\theta_{\min},\theta_{\max}]$ with
$0<\theta_{\min}\le\theta_{\max}<\infty$, where $\theta_{\min}\coloneqq\sup\{t:\P(\theta_i\ge t)=1\}$ is the global essential infimum across communities. The degree scale satisfies
$q_N=O(\log(N))$.
\end{assumption}

\paragraph{Normalization.}
The edge probabilities do not change if the activities of a community are rescaled and $\mP$
is divided accordingly. We fix the scaling so that a vertex has expected degree
$\E[\sum_{j\ne i}A_{ij}\mid\evy_i,\theta_i]=\theta_iq_N$ in every community and $\theta_i$ has mean
one. With $\overline\theta_k\coloneqq\E[\theta_i\mid\evy_i=k]$, the mean activity
of community $k$, this means
\begin{equation}\label{eqn:dc_normalization}
 \sum_{k=1}^K\alpha_k\overline\theta_k=1,
 \qquad
 \sum_{k=1}^K\alpha_k\overline\theta_kP_{jk}=1\quad\text{for every }j\in[K].
\end{equation}
Every graph of Definition~\ref{def:sbm_graph} can be written in this way.\footnote{If the graph is given by some $\theta_i^\circ$,
$\mP^\circ$ and $q_N^\circ$, put
$b_j\coloneqq\sum_k\alpha_k\E[\theta_i^\circ\mid\evy_i=k]P^\circ_{jk}$ and
$b\coloneqq\sum_jb_j\alpha_j\E[\theta_i^\circ\mid\evy_i=j]$. Then
$\theta_i=b_{\evy_i}\theta_i^\circ/b$,
$P_{jk}=bP_{jk}^\circ/(b_jb_k)$ and $q_N=bq_N^\circ$ give the same edge
probabilities and satisfy~\eqref{eqn:dc_normalization}.} So $q_N$ is the expected average degree, $\theta_i$ is
the expected degree of vertex $i$ relative to it, and the row $\mP_{j,:}$
describes how the edges of a vertex of community $j$ are shared among the
communities.

\paragraph{Special cases.}
For $\theta_i\equiv1$ the model is the stochastic block model (SBM) in which
all communities have the same expected degree. An SBM with unequal expected
degrees has activities that are constant within each community. The graph is
independent of $\rvy$ if the rows of $\mP$ are identical and
$\Pi_1=\cdots=\Pi_K$; we then call the graph \emph{uninformative}.
By~\eqref{eqn:dc_normalization} and symmetry, $\mP$ has all entries equal to
one in this case.

\paragraph{Features.}
Alongside the graph, each vertex carries a continuous feature vector in $\R^d$.

\begin{definition}[Sub-Gaussian feature class $\mathcal H_\psi$]\label{def:feature_class}
Let $\mX\in\R^{N\times d}$ be the matrix with the rows $\rvx_i^\sT$. Conditional on the labels $\rvy$, the vertex features
$\rvx_1,\ldots,\rvx_N\in\R^d$ are independent of each other and of
$(\mTheta,\mA)$, and each vertex $i$ with
$\evy_i=k$
follows~\eqref{eq:signal-plus-noise} with community center
$\rvmu_k\in\R^d$, covariance matrix $\mGamma_k\succ0$, and sub-Gaussian
noise $\rvz_i$ obeying~\eqref{eq:sub-Gaussian} with parameter
$\psi\ge1$. We write $\mathcal H_\psi=\mathcal H_\psi\bigl((\rvmu_k,\mGamma_k)_{k=1}^K\bigr)$ for the class of all such feature
distributions with parameters $(\rvmu_k,\mGamma_k)_{k=1}^K$; the
\emph{Gaussian specialization} sets
$\rvz_i\mid\evy_i=k\sim\Normal(\bzero,\id_d)$ and $\psi=1$.
\end{definition}

\begin{assumption}[Bounded relative covariances]\label{ass:cov_ratios}
There exists a fixed constant $\kappa_\Gamma\ge1$, independent of $N$
and $d$, such that $\kappa_\Gamma^{-1}\mGamma_j\preceq\mGamma_\ell\preceq\kappa_\Gamma\mGamma_j$ for all $j,\ell\in[K]$.
The covariance is \emph{common} if $\mGamma_1=\cdots=\mGamma_K=\mGamma$.
\end{assumption}

Our recovery guarantees assume the sublinear-dimension regime, where unknown community covariances can be consistently estimated in operator norm.

\begin{assumption}[Sublinear dimension]\label{ass:sublinear_dim}
The feature dimension satisfies $d=o(N)$.
\end{assumption}

\paragraph{Revealed labels and loss.}
For any $\gS\subseteq[N]$ write $\rvy_{\gS}\coloneqq(\evy_i)_{i\in\gS}$. In addition to $(\mA,\mX)$, a uniform
subset $\gV_{\rm L}\subseteq[N]$ of size $m\ge0$, chosen independently
of $(\rvy,\mTheta,\mA,\mX)$, may reveal $\gV_{\rm L}$ and its true labels
$\rvy_{\rm L}\coloneqq\rvy_{\gV_{\rm L}}$. Given $(\mA,\mX,\rvy_{\rm L})$, our goal is
to recover the remaining labels
$\rvy_{\rm U}\coloneqq\rvy_{\gV_{\rm U}}$ on
$\gV_{\rm U}\coloneqq[N]\setminus\gV_{\rm L}$, of size
$n\coloneqq N-m$. For any nonempty $\gS\subseteq[N]$ and any labeling $\widehat{\rvy}$ defined on $\gS$, define its \emph{mismatch fraction} on $\gS$ relative to the true labels $\rvy$, and evaluate an estimator $\widehat{\rvy}_{\rm U}\in[K]^{\gV_{\rm U}}$ by its permutation-invariant mismatch on $\gV_{\rm U}$,
\begin{equation}\label{eqn:unlabeled_mismatch}
 \eta(\widehat{\rvy};\gS)
 \coloneqq\frac{1}{|\gS|}\sum_{i\in\gS}\indi{\widehat{\evy}_i\ne\evy_i},
 \qquad
 \eta_n(\widehat{\rvy}_{\rm U})
 \coloneqq\min_{\pi\in\mathfrak S_K}\eta(\pi\circ\widehat{\rvy}_{\rm U};\gV_{\rm U}),
\end{equation}
where $\mathfrak S_K$ is the set of permutations of $[K]$ and $(\pi\circ\widehat{\rvy})_i\coloneqq\pi(\widehat{\evy}_i)$. We abbreviate $\eta(\widehat{\rvy};[N])$ to $\eta(\widehat{\rvy})$ when $\gS=[N]$, and $\eta_n(\widehat{\rvy}_{\rm U})$ to $\eta_n$ when the estimator is clear from context. Taking the minimum over $\mathfrak S_K$ uniformly for all $m\ge0$ is necessary when $m=0$ or when $\gV_{\rm L}$ misses a community, and only strengthens lower bounds when $m>0$.

\subsection{Divergences and minimax risk}\label{sec:divergences}

To quantify how informative the graph and features are for
distinguishing any pair of communities $j\neq\ell$, we use the
\emph{Chernoff exponent} $-\log\int p^{s}(p')^{1-s}$ at a shared tilt
parameter $s\in[0,1]$, whose maximum over $s$ governs the optimal error
exponent of binary hypothesis testing between $p$ and $p'$.

\paragraph{Graph divergence.}
Consider testing $\evy_i=j$ against $\evy_i=\ell$ for a single vertex $i$
of activity $\theta_i=\theta$ from its edges and the labels and activities of
the other vertices, $\{(A_{iu},\evy_u,\theta_u)\}_{u\neq i}$. These triples are
i.i.d.\ given $\evy_i$ and $\theta_i$. For $s\in[0,1]$ put
\begin{equation}\label{eqn:graph_affinity}
 h_{j\ell}(s)\coloneqq\sum_{k=1}^K\alpha_k\overline\theta_kP_{jk}^{s}P_{\ell k}^{1-s}.
\end{equation}
By the weighted inequality between arithmetic and geometric means
and~\eqref{eqn:dc_normalization}, $P_{\min}\le h_{j\ell}(s)\le1$. The Chernoff
exponent of this test at tilt $s$ is $\theta q_N\{1-h_{j\ell}(s)\}+O(q_N^2/N)$
(Appendix~\ref{app:exponents}). It is smallest at the lowest
activity, and we define the \emph{graph divergence}
\begin{equation}\label{eqn:local_affinities}
 G_{j\ell}(s)\coloneqq\theta_{\min}q_N\bigl\{1-h_{j\ell}(s)\bigr\}
 =\theta_{\min}q_N\sum_{k=1}^K\alpha_k\overline\theta_k
 \Bigl[sP_{jk}+(1-s)P_{\ell k}-P_{jk}^{s}P_{\ell k}^{1-s}\Bigr].
\end{equation}
For $\theta_i\equiv1$ this is the Chernoff--Hellinger divergence of the SBM
\citep{Abbe2015CommunityDI,Zhang2016MinimaxRO}. Vertices of low activity
decide the exponent, because at logarithmic degrees a positive fraction of the
vertices has activity close to $\theta_{\min}$.

\paragraph{Feature divergence.}
For the feature view of Definition~\ref{def:feature_class}, let
$\overline{\mGamma}\coloneqq\sum_{k=1}^K\alpha_k\mGamma_k$ denote the
average covariance and $\vdelta_{j\ell}\coloneqq\rvmu_j-\rvmu_\ell$ the
mean difference. Put $\Delta_{j\ell}^2\coloneqq\vdelta_{j\ell}^\sT\overline{\mGamma}^{-1}\vdelta_{j\ell}$,
$\Delta^2\coloneqq\min_{j<\ell}\Delta_{j\ell}^2$, and $\Delta_{\max}^2\coloneqq\max_{j<\ell}\Delta_{j\ell}^2$.
At tilt $s\in[0,1]$, define the interpolated covariance
$\mGamma_{j\ell}(s)\coloneqq(1-s)\mGamma_j+s\mGamma_\ell$, the
discriminant vector $\rvv_{j\ell}(s)\coloneqq\mGamma_{j\ell}(s)^{-1}\vdelta_{j\ell}$, and the
\emph{linear feature divergence}
\begin{equation}\label{eqn:sg_divergence}
 F_{j\ell}(s)\coloneqq\frac{1}{2}s(1-s)\vdelta_{j\ell}^\sT\rvv_{j\ell}(s)
 =\frac{1}{2}s(1-s)\vdelta_{j\ell}^\sT\mGamma_{j\ell}(s)^{-1}\vdelta_{j\ell}.
\end{equation}
For Gaussian laws $\Normal(\rvmu_j,\mGamma_j)$ and $\Normal(\rvmu_\ell,\mGamma_\ell)$, $F_{j\ell}(s)$ is the linear mean-separation part of the Chernoff exponent, exact when $\mGamma_j=\mGamma_\ell$, where $F_{j\ell}(s)=\frac12s(1-s)\Delta_{j\ell}^2$, and omitting the log-determinant term from covariance differences. Under general sub-Gaussian noise in $\mathcal H_\psi$, linear separation along $\rvv_{j\ell}(s)$ achieves exponent $\psi^{-2}F_{j\ell}(s)$.

\begin{definition}[Weighted divergence]\label{def:exponent}
For a feature weight $w\in[0,1]$ put
\begin{equation}\label{eqn:weight_divergence}
 \D_{j\ell}(w)\coloneqq\max_{0\le s\le1}\bigl\{G_{j\ell}(s)+w\,F_{j\ell}(s)\bigr\},
 \qquad \D(w)\coloneqq\min_{j<\ell}\D_{j\ell}(w).
\end{equation}
\end{definition}

Thus $\D(0)$ is the graph-only divergence, and $\D(1)$ is the joint divergence for homoscedastic Gaussians. We will show in Section~\ref{sec:main_results} that $\D(\psi^{-2})$ governs worst-case recovery over $\mathcal H_\psi$, with both views sharing a single tilt $s$.

\paragraph{Estimators and minimax risk.}
We consider all randomized estimators $\widehat{\rvy}_{\rm U}$ based on $(\mA,\mX,\rvy_{\rm L})$. An estimator is \emph{affine invariant} if replacing $\mX$ by $\mX\mL^\sT+\ones\rvt^\sT$ leaves its output unchanged for every invertible $\mL\in\R^{d\times d}$ and shift $\rvt\in\R^d$. Writing $\P_H$ and $\E_H$ for the model with feature law $H$, the minimax mismatch risk over a feature class $\mathcal H$ is
\[
 \mathfrak R_n(\mathcal H)
 \coloneqq\inf_{\widehat{\rvy}_{\rm U}}\sup_{H\in\mathcal H}\E_H\eta_n .
\]
Here the infimum allows knowledge of all parameters fixed across $\mathcal H$, but not of the unobserved activities $\mTheta$ or the specific noise law $H$.

\paragraph{Notation.}
All asymptotics are as $N\to\infty$ (with $n=N-m\to\infty$), logarithms
are natural, and $[N]\coloneqq\{1,\ldots,N\}$. Vectors are columns,
$\mW_{i,:}$ and $\mW_{:,k}$ are the rows and columns of a matrix $\mW$, $\ones$ is the vector of ones, $\|\cdot\|$, $\|\cdot\|_{\op}$, and
$\|\cdot\|_{\frob}$ denote the Euclidean, operator, and Frobenius norms,
and $\indi{\mathcal E}$ is the indicator of an event $\mathcal E$. The \emph{graph model constants} are $K$, $c_0$, $\mP$, the activity laws $(\Pi_k)_{k=1}^K$, and the constant in $q_N=O(\log(N))$ of Assumption~\ref{ass:graph_regime}; the \emph{model constants} add $\kappa_\Gamma$, the constants of Assumption~\ref{ass:recovery}(i), the margin constant $c_\tau$ of Section~\ref{sec:result_adaptation}, and the constant in $n\ge cN$ where assumed. Constants $c,C>0$ do not depend on $N$ or $d$ and may vary from line to line, and ``for all large $N$'' means $N$ exceeds a threshold depending on the stated constants (and the sequence $d=o(N)$ when Assumption~\ref{ass:sublinear_dim} holds); Appendix~\ref{app:conventions} collects all dependencies.


\section{Main results}\label{sec:main_results}

We now answer the two questions of Section~\ref{sec:intro} in turn: Section~\ref{sec:need_supervision} establishes when features alone fail and quantifies the supervision required; Section~\ref{sec:algorithm} introduces our $\psi$-agnostic fusion algorithm and derives its recovery guarantees; and Section~\ref{sec:results} proves matching information-theoretic lower bounds and minimax optimality. Assumptions~\ref{ass:communities}, \ref{ass:graph_regime} and~\ref{ass:cov_ratios} hold throughout the remainder of the paper.

\subsection{Necessity of supervision under sub-Gaussian noise}\label{sec:need_supervision}

We first ask whether node features alone can identify the communities when both the centers and a common covariance $\mGamma$ are unknown. Under Gaussian noise, diverging separation suffices (Proposition~\ref{thm:gaussian_identifiability}).

\begin{proposition}[Gaussian features suffice]\label{thm:gaussian_identifiability}
Suppose Assumption~\ref{ass:sublinear_dim} holds, the features are Gaussian with unknown centers and a common unknown covariance $\mGamma$, and $\Delta^2\to\infty$. Then there exists an affine-invariant estimator using $\mX$ alone that satisfies $\E\eta_n=o(1)$.
\end{proposition}

This estimator minimizes the determinant of the pooled sample covariance over all partitions, the classical affine-invariant Gaussian classification MLE \citep{FriedmanRubin1967,ScottSymons1971}. The proof is deferred to Appendix~\ref{sec:proofs_gaussian}.

However, under general sub-Gaussian noise, no estimator can recover the communities from $\mX$ alone, even at $\psi=1$ and when the centers are equally spaced along a line. To formalize this unknown-parameter setting, we withhold both the centers and the common covariance $\mGamma$ from the estimator by forming the union class
\begin{equation}\label{eqn:unknown_param_class}
 \mathcal H_\psi^{\cup}
 \coloneqq \bigcup\Bigl\{\mathcal H_\psi\bigl((\rvmu_k,\mGamma)_{k=1}^K\bigr) :
 (\rvmu_k)_{k=1}^K\subset\R^d,\ \mGamma\succ0,\
 \vdelta_{j\ell}^\sT\mGamma^{-1}\vdelta_{j\ell}=(j-\ell)^2\Delta^2\ \text{for all }j\ne\ell\Bigr\},
\end{equation}
where $\mathcal H_\psi((\rvmu_k,\mGamma)_{k=1}^K)$ is the class of
Definition~\ref{def:feature_class} with common covariance $\mGamma$. Theorem~\ref{thm:teacher_dichotomy} quantifies the minimum supervision required for recovery over $\mathcal H_\psi^{\cup}$.

\begin{theorem}[Supervision is necessary]\label{thm:teacher_dichotomy}
Let $\alpha_k=1/K$ for all $k$, let $\psi\ge1$ and $\Delta^2>0$ be arbitrary, and let $d\to\infty$ with
$\log(d)=o(n)$.
\begin{enumerate}[label=\textup{(\alph*)},leftmargin=1.8em,itemsep=2pt,topsep=2pt]
\item \emph{Failure with too few labels.} If the graph is uninformative and $m$ labels are revealed with $\log_K(d)-m\to\infty$, then
\[
 \mathfrak R_n(\mathcal H_\psi^{\cup})\ge 1-\frac{1}{K}-o(1).
\]
\item \emph{Minimum total supervision.} For every $\mP$ and all $\Pi_1,\ldots,\Pi_K$, vanishing minimax risk ($\mathfrak R_n(\mathcal H_\psi^{\cup})\to0$) requires
\begin{equation}\label{eqn:supervision_count}
 m+\frac{K}{K-1}\,\theta_{\max}^2P_{\max}Nq_N\ge(1-o(1))\log_K(d).
\end{equation}
\end{enumerate}
\end{theorem}

The hard laws extend the example of Figure~\ref{fig:bimodal-noise}: the coordinates of $\rvx_i$ are
independent draws from one $K$-component Gaussian mixture, and the community label is the component in a single
hidden coordinate. The marginal law of $\mX$ does not reveal which coordinate carries the communities, even at $\psi=1$. Each revealed label eliminates all but a $1/K$ fraction of candidate coordinates on average, and each graph edge, of which there are $\frac12 Nq_N$ in expectation, reveals at most the labels of its two endpoints.

Conversely, when no informative graph is available, Proposition~\ref{prop:labels_suffice} shows that $O(d)$ revealed labels suffice for recovery.

\begin{proposition}[Order $d$ labels suffice]\label{prop:labels_suffice}
Fix $\psi\ge1$. There are constants $C_{\rm L},C,c>0$, depending only on $K$, $c_0$, and $\psi$, such that whenever $m\ge C_{\rm L}d$, a polynomial-time, affine-invariant estimator using only $\mX$ and $\rvy_{\rm L}$ satisfies
\[
 \sup_{H\in\mathcal H_\psi^{\cup}}\E_H\eta_n\le C\bigl(e^{-cm}+e^{-c\Delta^2}\bigr).
\]
In particular, $\sup_{H\in\mathcal H_\psi^{\cup}}\E_H\eta_n=o(1)$ whenever $m\to\infty$ and $\Delta^2\to\infty$.
\end{proposition}

The estimator assigns each unlabeled vertex to the nearest labeled mean in the metric of the pooled sample covariance of the labeled vertices, and it extends directly to arbitrary centers and unequal covariances (Appendix~\ref{app:label_upper}). The gap between the $\log_K(d)$ lower bound of Theorem~\ref{thm:teacher_dichotomy} and the $\Theta(d)$ upper bound of Proposition~\ref{prop:labels_suffice} reflects the difference between merely identifying one hidden direction and estimating an unknown $d\times d$ covariance matrix from labels alone. A sparse graph can take the place of those labels: when $d=o(N)$, even a bounded-degree graph supplies $\Theta(N)\gg\log_K(d)$ edges. We next show how to exploit this graph supervision to fuse both modalities without knowing $\psi$.

\subsection{Adaptive fusion algorithm and recovery guarantees}\label{sec:algorithm}

Our goal is to recover the hidden communities by combining a sparse graph $\mA$, node features $\mX$ with sub-Gaussian noise, and any revealed labels $\rvy_{\rm L}$, without knowing the community centers, covariances, vertex activities, or the tail parameter $\psi$. The main intuition is straightforward: because features alone are unidentifiable (Theorem~\ref{thm:teacher_dichotomy}), we first obtain a rough partition from the graph or from revealed labels, refine it jointly with both modalities, and then select a feature weight $w$ from the data---either by matching the recovery threshold when no labels are available, or by comparing candidate weights on held-out labels.

We propose Algorithm~\ref{alg:weighted_recovery_pipeline} to carry out this three-stage fusion procedure over the candidate weight grid $\mathcal G_N\coloneqq\{0,\frac1{\lceil\log(N)\rceil},\frac2{\lceil\log(N)\rceil},\ldots,1\}$, illustrated in Figure~\ref{fig:pipeline-schematic}; the five subroutines it calls are detailed in Section~\ref{sec:stages}.

\begin{algorithm}[!htbp]
\caption{Fusion of a graph and features}
\label{alg:weighted_recovery_pipeline}
\begin{algorithmic}[1]
\Require Graph $\mA$, features $\mX$, number of communities $K$, and the revealed labels $\rvy_{\rm L}$ (if $m\ge1$).
\Ensure Estimated labels $\widehat{\rvy}_{\rm U}$ on $\gV_{\rm U}$.
\Statex \textbf{(I) Start}
\State \emph{From the graph:} $\widehat{\rvy}^{(0)}\gets$ \Call{SpectralStart}{$\mA$, $K$}, $\gV_{\rm F}\gets\emptyset$, $\gV_{\rm S}\gets\gV_{\rm L}$. \Comment{Algorithm~\ref{alg:start}}
\State \emph{From the labels:} split $\gV_{\rm L}$ uniformly at random into $\gV_{\rm F}$ and $\gV_{\rm S}$ with $|\gV_{\rm F}|=\lfloor m/2\rfloor$.
\State \hspace{\algorithmicindent}$\widehat{\rvy}^{(0)}\gets$ \Call{LabelStart}{$\mA$, $\gV_{\rm F}$}, if every community has a label on $\gV_{\rm F}$. \Comment{Algorithm~\ref{alg:label_start}}
\Statex \textbf{(II) Refinement}, separately for each start with its own $\widehat{\rvy}^{(0)}$, $\gV_{\rm F}$ and $\gV_{\rm S}$
\State $\widehat{\rvy}^{(1)}\gets$ \Call{FirstRefinement}{$\mA$, $\mX$, $\widehat{\rvy}^{(0)}$, $\gV_{\rm F}$}. \Comment{Algorithm~\ref{alg:first_refinement}}
\State $(\widehat w,\widehat{\rvs})\gets$ \Call{EstimateWeight}{$\mA$, $\mX$, $\widehat{\rvy}^{(1)}$}. \Comment{Algorithm~\ref{alg:weight}}
\For{each weight $w\in\mathcal G_N$}
  \State $\widehat{\rvy}^{(2)}(w)\gets$ \Call{SecondRefinement}{$\mA$, $\mX$, $\widehat{\rvy}^{(1)}$, $\gV_{\rm F}$, $w$, $\widehat{\rvs}(w)$}. \Comment{Algorithm~\ref{alg:second_refinement}}
  \State $\widehat\eta(w)\gets$ mismatch of $\widehat{\rvy}^{(2)}(w)$ on $\gV_{\rm S}$. \Comment{\eqref{eqn:unlabeled_mismatch}}
\EndFor
\Statex \textbf{(III) Weight and output}
\State For each start, $\widetilde w\gets\widehat w$ if $\widehat w$ exists and $\widehat\eta(\widehat w)=\min_{w\in\mathcal G_N}\widehat\eta(w)$. Otherwise $\widetilde w\gets$ the largest $w\in\mathcal G_N$ with the smallest $\widehat\eta(w)$.
\State \Return $\widehat{\rvy}_{\rm U}\gets\widehat{\rvy}^{(2)}(\widetilde w)$ on $\gV_{\rm U}$, for the start with the smaller $\widehat\eta(\widetilde w)$. In a tie, or if there is only one start, this is the start from the graph.
\end{algorithmic}
\end{algorithm}

In Step~(I), Algorithm~\ref{alg:weighted_recovery_pipeline} runs a label-free \emph{graph run} with $\gV_{\rm F}=\emptyset$ and $\gV_{\rm S}=\gV_{\rm L}$ and, when revealed labels are available, a parallel \emph{label run} that splits $\gV_{\rm L}$ into a fixed training set $\gV_{\rm F}$ and a held-out selection set $\gV_{\rm S}$. In Step~(II), $\widehat w$ is the data-driven threshold weight, $\widehat{\rvs}=(\widehat{\rvs}(w))_{w\in\mathcal G_N}$ collects the estimated pairwise tilts (Section~\ref{sec:result_adaptation}), and the held-out mismatch is
\[
 \widehat\eta(w)\coloneqq
 \begin{cases}
  \min_{\pi\in\mathfrak S_K}\eta\bigl(\pi\circ\widehat{\rvy}^{(2)}(w);\,\gV_{\rm S}\bigr), & \text{graph run } (m\ge1),\\
  \eta\bigl(\widehat{\rvy}^{(2)}(w);\,\gV_{\rm S}\bigr), & \text{label run},\\
  0, & m=0.
 \end{cases}
\]
The label run inherits true community names from $\gV_{\rm F}$, whereas the graph run aligns its output by the minimizing permutation $\pi$; when $m=0$, Step~(III) sets $\widetilde w=\widehat w$ if $\widehat w$ exists and $\widetilde w=1$ otherwise.

To establish the recovery guarantee of Algorithm~\ref{alg:weighted_recovery_pipeline}, we assume that the total signal lies on the logarithmic scale where exact recovery and polynomial error rates occur, and that the graph alone is informative enough to supply a rough initial partition, asking only for distinct rows of $\mP$ and a sufficiently large \emph{constant} average degree, rather than $\Omega(\log(N))$.

\begin{assumption}[Logarithmic signal and graph separation]\label{ass:recovery}
The following hold:
\begin{enumerate}[label=\textup{(\roman*)},leftmargin=1.8em,itemsep=2pt,topsep=2pt]
\item \emph{Logarithmic signal scale.} There are constants $c,C>0$ such that $\Delta_{\max}^2\le C\log(N)$ and $\D(1)\ge c\log(N)$.
\item \emph{Graph separation.} The rows of $\mP$ are distinct, and $q_N\ge C_0$ for a sufficiently large constant $C_0$, which may depend on $\psi$.
\end{enumerate}
\end{assumption}

Since $G_{j\ell}\ge0$ and $\D(w)\ge w\,\D(1)$ for $w\in[0,1]$, Assumptions~\ref{ass:graph_regime}, \ref{ass:cov_ratios} and~\ref{ass:recovery}(i) imply $c\log(N)\le\D(\psi^{-2})\le C\log(N)$ for every fixed $\psi\ge1$. The theoretical guarantee of Algorithm~\ref{alg:weighted_recovery_pipeline} is provided in Theorem~\ref{thm:pipeline_recovery}.

\begin{theorem}[Above and below the threshold]\label{thm:pipeline_recovery}
Fix $\psi\ge1$, and suppose that Assumptions~\ref{ass:sublinear_dim} and~\ref{ass:recovery} hold with $n\ge cN$ for a constant $c>0$. Uniformly over all feature laws $H\in\mathcal H_\psi$, Algorithm~\ref{alg:weighted_recovery_pipeline} satisfies:
\begin{enumerate}[label=\textup{(\alph*)},leftmargin=1.8em,itemsep=2pt,topsep=2pt]
\item \emph{Exact recovery.} Even without revealed labels ($m\ge0$), if
\[
 \liminf_{n\to\infty}{\D(\psi^{-2})}/{\log(n)} > 1,
\]
then it achieves exact recovery ($\eta_n=0$) with probability $1-O\bigl(\exp\{-c'(\log(n))^{3/4}\}\bigr)$ for a constant $c'>0$.
\item \emph{Error rate below the threshold.} If $m\ge1$ and $\D(\psi^{-2})\le\log(n)$, then
\[
 \E_H\eta_n\le\exp\bigl\{-(1-o(1))\D(\psi^{-2})\bigr\}+{C\log(n)}/m .
\]
\end{enumerate}
\end{theorem}

In~(a), exact recovery succeeds with no revealed labels even at bounded degree ($q_N=O(1)$), where the graph alone fails, because the graph and feature evidence combine additively in $\D(\psi^{-2})$. In~(b), the term $(C\log(n))/m$ is the price of selecting $w\in\mathcal G_N$ from $m$ labels and is absorbed into the exponent $\exp\{-(1-o(1))\D(\psi^{-2})\}$ whenever $\D(\psi^{-2})\le\log(m)$. Finally, no extra assumption is needed on the label run: tie-breaking in~(a) and held-out comparison on $\gV_{\rm S}$ in~(b) ensure it never degrades the graph-run guarantee. Proposition~\ref{prop:ls_start} analyzes the label start separately, and Appendix~\ref{app:syn_sensitivity} illustrates its gains in sparse unequal-activity regimes.

\subsection{Information-theoretic lower bounds and minimax optimality}\label{sec:results}

Theorem~\ref{thm:pipeline_recovery} achieves the exponent $\D(\psi^{-2})$ without knowing $\psi$, the activities, or the feature law. Are the $\psi^{-2}$ attenuation of feature signal, the dependence on the lowest activity $\theta_{\min}$, and the exact-recovery threshold $\D(\psi^{-2})=\log(n)$ artifacts of our algorithm, or fundamental information-theoretic limits? To answer this, our converse requires only that the activity laws of a minimizing community pair overlap near $\theta_{\min}$.

\begin{assumption}[Overlapping activities, for a pair $(j,\ell)$]\label{ass:activity_overlap}
For every $\varepsilon>0$, the restrictions of $\Pi_j$ and $\Pi_\ell$ to
$[\theta_{\min},(1+\varepsilon)\theta_{\min}]$ are not mutually singular.
\end{assumption}

Assumption~\ref{ass:activity_overlap} holds for all pairs whenever activities share the same distribution across communities or merely overlap near $\theta_{\min}$. Without it, a vertex's raw degree alone already carries community signal---as in an SBM with unequal community degrees---which can raise the optimal exponent above $\D(\psi^{-2})$. Under this condition, Theorem~\ref{thm:headline_psi} establishes matching information-theoretic lower bounds for both exact recovery and the error rate.

\begin{theorem}[Information-theoretic lower bound]\label{thm:headline_psi}
Fix $\psi>1$, and let a pair that minimizes $\D(\psi^{-2})$ satisfy
Assumption~\ref{ass:activity_overlap}. There exists a sequence of feature laws $H_N\in\mathcal H_\psi$ with positive $C^\infty$
densities such that, even for estimators that know $H_N$, all parameters and the activities:
\begin{enumerate}[label=\textup{(\alph*)},leftmargin=1.8em,itemsep=2pt,topsep=2pt]
\item \emph{Impossibility of exact recovery.} If
\[
 \limsup_{n\to\infty}{\D(\psi^{-2})}/{\log(n)} < 1,
\]
then $\sup_{\widehat{\rvy}_{\rm U}}\P_{H_N}(\eta_n=0)=o(1)$.
\item \emph{Lower bound on the error rate.} If $\D(\psi^{-2})\to\infty$, then
\[
 \inf_{\widehat{\rvy}_{\rm U}}\E_{H_N}\eta_n \ge \exp\bigl\{-(1+o(1))\D(\psi^{-2})\bigr\}.
\]
\end{enumerate}
For $\psi=1$ and a common covariance the same holds with Gaussian features.
\end{theorem}

Theorem~\ref{thm:headline_psi} shows that $\D(\psi^{-2})$ is an intrinsic statistical barrier rather than an artifact of estimation or unknown $\psi$: the lower bound holds even for an oracle that knows the exact noise density $H_N$, all parameters, and every vertex's activity. Unlike lower bounds that obtain a $\psi^{-2}$ penalty by inflating a Gaussian covariance to $\psi^2\mGamma$, here every covariance $\mGamma_k$ is \emph{fixed} and $\psi>1$ relaxes only the tail bound~\eqref{eq:sub-Gaussian}, allowing a narrow shared component at the optimal tilt point to align with the graph likelihood of low-activity vertices (Section~\ref{sec:overview_overlap}). Combining Theorems~\ref{thm:pipeline_recovery} and~\ref{thm:headline_psi} yields minimax optimality in Corollary~\ref{cor:minimax}.

\begin{corollary}[Optimality]\label{cor:minimax}
Under the assumptions of both Theorems~\ref{thm:pipeline_recovery} and~\ref{thm:headline_psi}, Algorithm~\ref{alg:weighted_recovery_pipeline} is minimax optimal over $\mathcal H_\psi$ without knowing $\psi$:
\begin{enumerate}[label=\textup{(\alph*)},leftmargin=1.8em,itemsep=2pt,topsep=2pt]
\item \emph{Sharp exact-recovery threshold.} The threshold is $\D(\psi^{-2})=\log(n)$: Algorithm~\ref{alg:weighted_recovery_pipeline} succeeds with probability $1-o(1)$ whenever $\liminf_{n\to\infty}\D(\psi^{-2})/\log(n)>1$, whereas in the worst case over $\mathcal H_\psi$ every estimator succeeds with probability $o(1)$ whenever $\limsup_{n\to\infty}\D(\psi^{-2})/\log(n)<1$.
\item \emph{Minimax error rate.} If $\D(\psi^{-2})\le\min\{\log(m),\log(n)\}$, then the minimax risk satisfies
\[
 \mathfrak R_n(\mathcal H_\psi) = \exp\bigl\{-(1+o(1))\D(\psi^{-2})\bigr\},
\]
and Algorithm~\ref{alg:weighted_recovery_pipeline} attains this rate.
\end{enumerate}
\end{corollary}

\paragraph{Costless adaptation and shared-tilt fusion.}
Corollary~\ref{cor:minimax} shows that adapting to unknown $\psi$, as well as unknown centers, covariances, and activities, incurs no loss in the exact-recovery threshold---even with $m=0$ revealed labels---and no loss in the error exponent once $\D(\psi^{-2})\le\min\{\log(m),\log(n)\}$. Moreover, because $\D(\psi^{-2})=\min_{j<\ell}\max_{s\in[0,1]}\{G_{j\ell}(s)+\psi^{-2}F_{j\ell}(s)\}$ couples both modalities through a \emph{single} tilt $s$, the optimal exponent is strictly smaller than $\max_s G_{j\ell}(s)+\psi^{-2}\max_s F_{j\ell}(s)$ whenever the graph and features prefer different tilts; optimal fusion must therefore calibrate both scores jointly at the shared tilt $s$ rather than combining standalone graph and feature classifiers.

\paragraph{Gaussian versus sub-Gaussian covariance signal.}
A sharp discontinuity separates $\psi=1$ from any $\psi>1$ when community covariances differ. For Gaussian features ($\psi=1$), covariance differences contribute additional information: the Gaussian feature divergence
\[
 F_{j\ell}^{\rm G}(s)\coloneqq F_{j\ell}(s)+\frac12\log\biggl(\frac{\det\mGamma_{j\ell}(s)}{(\det\mGamma_j)^{1-s}(\det\mGamma_\ell)^s}\biggr)
\]
adds a log-determinant term to $F_{j\ell}(s)$, which is nonnegative by concavity of $\log\det$ and strictly positive whenever $\mGamma_j\ne\mGamma_\ell$. Theorem~\ref{thm:headline_psi} therefore assumes a common covariance at $\psi=1$. For any $\psi>1$, however, worst-case sub-Gaussian tails erase this covariance-difference gain completely: because the shared component in the least-favorable law $H_N$ is identical across both communities, observing a feature from it reveals nothing about the covariance shapes, leaving only the linear mean-separation exponent $\psi^{-2}F_{j\ell}(s)$.


\section{The fusion algorithm}\label{sec:stages}

This section presents details of the five subroutines in Algorithm~\ref{alg:weighted_recovery_pipeline} and states the theoretical guarantee of each as a proposition, with proofs in Appendices~\ref{app:algorithm_details}--\ref{app:second}. Algorithms~\ref{alg:start}--\ref{alg:second_refinement} share the names, inputs, and outputs of the calls in Algorithm~\ref{alg:weighted_recovery_pipeline}, and all subroutines know $K$, $N$, and $n$.

Throughout this section, we set $\delta_N\coloneqq\sqrt{(d+\log(N))/N}$. Unless stated otherwise, errors on $[N]$ are measured by $\eta(\widehat{\rvy})$ in the true community names, permuting a label-free start if needed, and each refinement guarantee holds whether $\gV_{\rm F}=\emptyset$ or the true labels on $\gV_{\rm F}$ stay fixed. Rules for ties and degenerate cases, such as an empty group, are recorded in Appendix~\ref{app:rounds}.

\subsection{Initialization from the graph or revealed labels}\label{sec:alg_init}

Refinement requires an initial partition with a small constant share of errors. Because node features alone cannot supply one in general (Theorem~\ref{thm:teacher_dichotomy}), we initialize from a supervisor: either the graph alone or revealed labels propagated along its edges.

\begin{figure}[tbp]
\centering
\includegraphics[width=\linewidth]{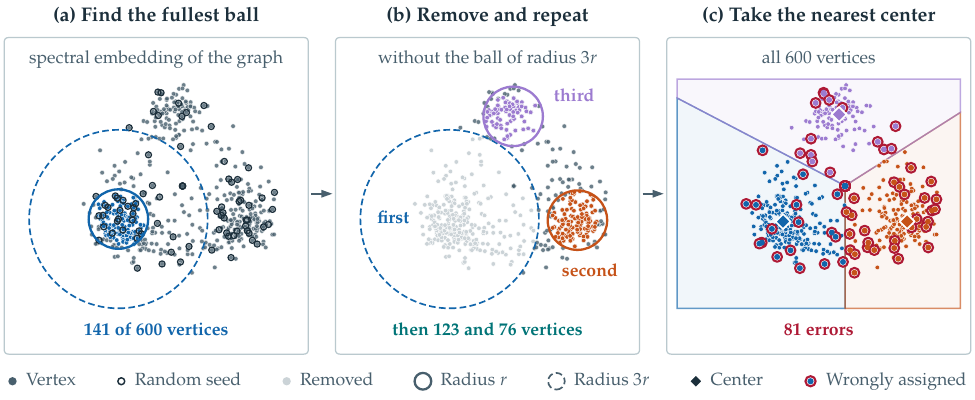}
\caption{The start from the graph: heaviest-ball clustering on
simulated data with unequal activities, $N=\slnum{st-N}$, average degree $\slnum{st-degree}$ and three
communities of $\slnum{st-size1}$, $\slnum{st-size2}$ and $\slnum{st-size3}$ vertices. The spectral embedding of the graph is projected onto the plane
through the three centers. Distances are those of the full embedding, and $r$ is the chosen radius.
\textbf{(a)}~Among the balls of radius $r$ around the random seeds, the fullest one is chosen.
\textbf{(b)}~The vertices within $3r$ of its seed no longer count, and the search repeats.
\textbf{(c)}~Every vertex joins the nearest of the three centers, which are
the averages over the vertices still left in the balls. There are $\slnum{st-teacher}$ errors.}
\label{fig:stage1}
\end{figure}

\paragraph{Start from the graph.}
A graph whose average degree is a large enough constant gives such a partition without any label. Algorithm~\ref{alg:start} has three steps.
\begin{enumerate}[label=(\arabic*),leftmargin=1.8em,itemsep=1pt,topsep=2pt]
\item \emph{Trim and embed.} Let $\sI\subseteq[N]$ be the set of vertices kept after removing the $\lfloor Ne^{-\overline{\rD}}\rfloor$ highest-degree vertices \citep{Dumitriu2023OptimalHSBM}, and let $\mA_{\sI}$ be the $N\times N$ trimmed adjacency matrix with entries $(\mA_{\sI})_{uv}\coloneqq A_{uv}\indi{u,v\in\sI}$. Let $\widehat{\mU}_{\rm A}\in\R^{N\times K}$ hold its top
$K$ orthonormal eigenvectors by eigenvalue magnitude and $\widehat{\mLambda}_{\rm A}$ the diagonal matrix of their eigenvalues, so $\widehat{\mU}_{\rm A}\widehat{\mLambda}_{\rm A}$ is the spectral embedding.
\item \emph{Scale the rows.} The row of vertex $v$ is approximately $\theta_v$ times a vector that depends only on its community. So all nonzero rows get the same length, as in \citet{QinRohe2013Regularized,Lei2015ConsistencyOS},
\begin{equation}\label{eqn:scaled_rows}
 (\widehat{\mF}_{\rm A})_{v,:}\coloneqq
 \Bigl(\frac{\overline{\rD}}N\Bigr)^{1/2}
 \frac{(\widehat{\mU}_{\rm A}\widehat{\mLambda}_{\rm A})_{v,:}}{\|(\widehat{\mU}_{\rm A}\widehat{\mLambda}_{\rm A})_{v,:}\|}.
\end{equation}
\item \emph{Cluster.} Let $B(u,r)$ be the set of the vertices whose rows in $\widehat{\mF}_{\rm A}$ are at most $r$ away from the row of $u$. Greedy heaviest-ball clustering \citep{Dumitriu2023OptimalHSBM} finds the clusters one at a time, as the fullest remaining balls around randomly drawn vertices (Figure~\ref{fig:stage1}).
We choose the radius from the list
\begin{equation}\label{eqn:ball_radius_graph}
 \mathcal R\coloneqq\Bigl\{2^{i/2}r_{\rm A}:\ i=-4,-3,-2,\ldots,\ 2^{i/2}r_{\rm A}\le\Bigl(\frac{\overline{\rD}}N\Bigr)^{1/2}\Bigr\},
 \qquad r_{\rm A}\coloneqq\overline{\rD}^{1/4}N^{-1/2},
\end{equation}
whose largest radius is at most the length of the rows.
\end{enumerate}

\begin{algorithm}[htbp]
\caption{\textsc{SpectralStart}($\mA$, $K$): start from the graph}
\label{alg:start}
\begin{algorithmic}[1]
\Require Graph $\mA$ and number of communities $K$.
\Ensure Partition $\widehat{\rvy}^{(0)}$ of $[N]$.
\Statex \textbf{(1) Trim and embed}
\State $\sI\gets [N]$ without the $\lfloor Ne^{-\overline{\rD}}\rfloor$ vertices of largest degree; $(\mA_{\sI})_{uv}\gets A_{uv}\indi{u,v\in\sI}$ for $u,v\in[N]$.
\State $(\widehat{\mU}_{\rm A},\widehat{\mLambda}_{\rm A})\gets$ top $K$ orthonormal eigenvectors and diagonal eigenvalue matrix of $\mA_{\sI}$ by magnitude of the eigenvalue.
\Statex \textbf{(2) Scale the rows}
\State $\widehat{\mF}_{\rm A}\gets\widehat{\mU}_{\rm A}\widehat{\mLambda}_{\rm A}$, with all nonzero rows scaled to the length $(\overline{\rD}/N)^{1/2}$. \Comment{\eqref{eqn:scaled_rows}}
\Statex \textbf{(3) Cluster}
\State $\gV_{\rm seed}\gets$ uniformly random set of $\lceil2\log^2(N)\rceil$ vertices.
\For{each radius $r\in\mathcal R$} \Comment{\eqref{eqn:ball_radius_graph}}
  \For{$k=1,\ldots,K$}
    \State $u_k\gets\argmax_{u\in\gV_{\rm seed}}\bigl|B(u,r)\setminus\bigcup_{j<k}B(u_j,3r)\bigr|$. \Comment{seed of the fullest remaining ball}
    \State $B_k(r)\gets B(u_k,r)\setminus\bigcup_{j<k}B(u_j,3r)$.
  \EndFor
\EndFor
\State $\widehat r\gets\argmax_{r\in\mathcal R}\min_{k\le K}|B_k(r)|$. \Comment{the smallest ball is as full as possible}
\State $\widehat{\rvc}_k\gets$ mean of the rows $(\widehat{\mF}_{\rm A})_{v,:}$ over $v\in B_k(\widehat r)$, for $k=1,\ldots,K$.
\State \Return $\widehat{\rvy}^{(0)}$ with $\widehat{\evy}^{(0)}_v\gets\argmin_{k\in[K]}\|(\widehat{\mF}_{\rm A})_{v,:}-\widehat{\rvc}_k\|$ for all $v\in[N]$.
\end{algorithmic}
\end{algorithm}

The recovery guarantee of Algorithm~\ref{alg:start} relies only on the graph model and is provided in Proposition~\ref{prop:teacher}.

\begin{proposition}[Spectral start]\label{prop:teacher}
Suppose Assumptions~\ref{ass:communities} and~\ref{ass:graph_regime} hold with distinct rows of $\mP$, and fix $\nu>0$. There are constants $C_\nu,C_0>0$, depending only on the graph model constants and $\nu$, such that if $q_N\ge C_0$, then with probability at least $1-C_\nu N^{-\nu}$ the partition $\widehat{\rvy}^{(0)}$ returned by Algorithm~\ref{alg:start} satisfies
\[
 \min_{\pi\in\mathfrak S_K}\eta\bigl(\pi\circ\widehat{\rvy}^{(0)}\bigr)\le\frac{C_\nu}{q_N}.
\]
\end{proposition}

\paragraph{Start from the labels.}
The labels on $\gV_{\rm F}$ are spread along the edges, as in \citet{Zhou2004LocalGlobal}. So this start uses the graph too, but it needs no clustering, and its groups have the names of the communities.
Put $\rD_v^+\coloneqq\max\{\rD_v,1\}$, $\mD\coloneqq\diag(\rD_1^+,\ldots,\rD_N^+)$, and $\mS\coloneqq\mD^{-1/2}\mA\mD^{-1/2}$. The matrix $\mH^{(0)}\in\R^{N\times K}$ holds the labels,
\begin{equation}\label{eqn:ls_weights}
 \mH^{(0)}_{vk}\coloneqq\frac{(\rD_v^+)^{1/2}}{\rD^{\rm F}_k}\,\indi{v\in\gV_{\rm F},\,\evy_v=k},\qquad
 \rD^{\rm F}_k\coloneqq\sum_{u\in\gV_{\rm F}:\,\evy_u=k}\rD_u^+ .
\end{equation}
From $\mH^{(0)}$ we compute
\begin{equation}\label{eqn:ls_start}
 \mH^{(t+1)}\coloneqq \beta\,\mS\mH^{(t)}+(1-\beta)\mH^{(0)},\qquad t=0,\ldots,T-1,
\end{equation}
with $\beta=0.9$ and $T=30$. Unlike \citet{Zhou2004LocalGlobal}---which takes the $T\to\infty$ limit with unweighted labels and lets labeled vertices change---we use the degree-root weights \eqref{eqn:ls_weights} to cancel the activities of labeled vertices to leading order, run a fixed $T=30$ steps, and keep $\gV_{\rm F}$ fixed.

\begin{algorithm}[htbp]
\caption{\textsc{LabelStart}($\mA$, $\gV_{\rm F}$): start from the labels}
\label{alg:label_start}
\begin{algorithmic}[1]
\Require Graph $\mA$ and the labels $\evy_v$ of the vertices $v\in\gV_{\rm F}$.
\Ensure Partition $\widehat{\rvy}^{(0)}$ of $[N]$ with the true labels on $\gV_{\rm F}$.
\State $\mH^{(0)}\gets$ weighted labels on $\gV_{\rm F}$. \Comment{\eqref{eqn:ls_weights}}
\For{$t=0,\ldots,T-1$}
  \State $\mH^{(t+1)}\gets \beta\,\mS\mH^{(t)}+(1-\beta)\mH^{(0)}$. \Comment{\eqref{eqn:ls_start}}
\EndFor
\State \Return $\widehat{\rvy}^{(0)}$ with $\widehat{\evy}^{(0)}_v\gets\evy_v$ for $v\in\gV_{\rm F}$ and $\widehat{\evy}^{(0)}_v\gets\argmax_{k\in[K]}\mH^{(T)}_{vk}$ for $v\notin\gV_{\rm F}$.
\end{algorithmic}
\end{algorithm}

To present its guarantee, let $a_k\coloneqq\alpha_k\overline\theta_k$ and $\rva\coloneqq(a_k)_{k=1}^K$, hence \eqref{eqn:dc_normalization} reads $\sum_{k=1}^K a_k=1$ and $\mP\rva=\ones$. Thus $\mB\coloneqq\mP\diag(\rva)$ is a stochastic matrix whose entry $B_{jk}=P_{jk}a_k$ is the expected fraction of the edges of a community-$j$ vertex going to community $k$. For any fixed $\beta\in(0,1)$ and integer $T\ge1$, define
\[
\begin{gathered}
 \gamma_t\coloneqq(1-\beta)\beta^t\quad(1\le t<T),\qquad
 \gamma_T\coloneqq\beta^T,\\
 \mR\coloneqq\sum_{t=1}^T\gamma_t\mB^{t-1}\mP,\qquad
 g_{\rm LS}\coloneqq\min_{j\ne k}\,(R_{jj}-R_{jk}).
\end{gathered}
\]
Here $a_kR_{jk}$ is the $\gamma_t$-weighted sum of $t$-step walk probabilities from community $j$ to community $k$ under $\mB$, hence $g_{\rm LS}>0$ means a walk is more likely, per unit activity mass $a_k$, to end in its starting community than in any other. For instance, whenever $K=2$ and $P_{12}<1$, or whenever every community keeps enough of its edges internally (Appendix~\ref{app:ls_proof}). Proposition~\ref{prop:ls_start} bounds the initial error of Algorithm~\ref{alg:label_start}.

\begin{proposition}[Start from the labels]\label{prop:ls_start}
Suppose Assumptions~\ref{ass:communities} and~\ref{ass:graph_regime} hold, fix $\beta\in(0,1)$ and an integer $T\ge1$ with $g_{\rm LS}>0$, and let $\gV_{\rm F}\subseteq[N]$ be a uniform random subset of size $1\le|\gV_{\rm F}|\le N$, independent of $(\rvy,\mTheta,\mA,\mX)$. There are constants $C_{\rm LS},N_{\rm LS}>0$, depending only on the graph model constants and not on $\beta$ or $T$, such that for all $N\ge N_{\rm LS}$, with probability at least $1-C_{\rm LS}q_N/N$, the partition $\widehat{\rvy}^{(0)}$ returned by Algorithm~\ref{alg:label_start} satisfies
\begin{equation}\label{eqn:ls_errors}
 \eta(\widehat{\rvy}^{(0)})
 \le\frac{C_{\rm LS}}{(1-\beta)^2g_{\rm LS}^2}\cdot\frac{N}{q_N|\gV_{\rm F}|}.
\end{equation}
\end{proposition}

Up to constants, $N/(q_N|\gV_{\rm F}|)$ is the inverse of the expected number of labeled neighbors of a vertex. Proposition~\ref{prop:ls_start} therefore achieves a small constant error share whenever $|\gV_{\rm F}|$ is a large multiple of $N/q_N$, namely a constant fraction at bounded degree or $o(N)$ when $q_N\to\infty$, extending prior label-spreading analyses for diverging-degree SBMs \citep{AvrachenkovDreveton2019LabelSpreading} and two-community DC-SBMs \citep{AvrachenkovDreveton2025Noisy} to arbitrary fixed $K$, degree-root weights, and finite $T$.

\subsection{First refinement with a pooled covariance}\label{sec:alg_refine}

\begin{figure}[tbp]
\centering
\includegraphics[width=\linewidth]{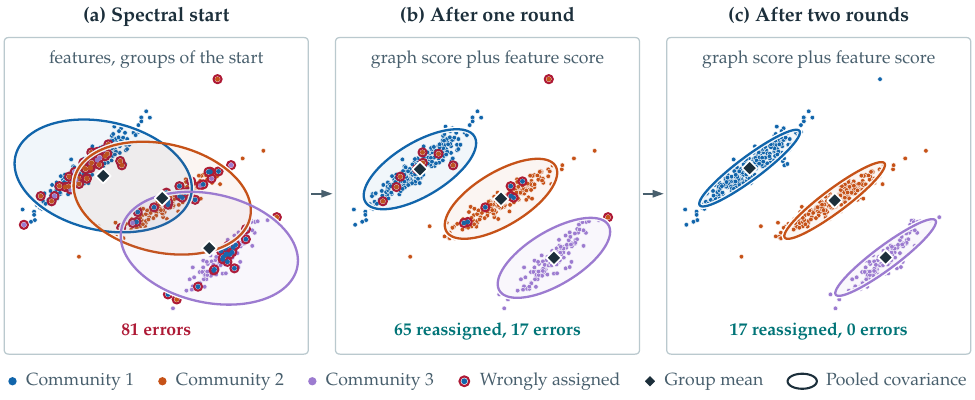}
\caption{The first refinement on the data of Figure~\ref{fig:stage1}. The ellipses show two standard deviations of the
pooled covariance around the group means.
\textbf{(a)}~The errors of the start inflate the pooled covariance.
\textbf{(b)},~\textbf{(c)}~The partition after one round and after two.}
\label{fig:stage2}
\end{figure}

The first refinement turns an initial partition with a small constant error share into one with a vanishing error share by iteratively reassigning vertices using both the graph and the features (Algorithm~\ref{alg:first_refinement}, Figure~\ref{fig:stage2}).

Given any nonempty vertex set $\gS\subseteq[N]$ and any partition $(\widehat{\gV}_k)_{k=1}^K$ of $\gS$, the graph on $\gS$ is summarized by the block edge counts
$\widehat{E}_{jk}\coloneqq\sum_{u\in\widehat{\gV}_j}\sum_{v\in\widehat{\gV}_k}A_{uv}$, with group totals
$\widehat{E}_j\coloneqq\sum_{k=1}^K\widehat{E}_{jk}$ and overall total $\widehat{E}_{\rm tot}\coloneqq\sum_{j=1}^K\widehat{E}_j$, which give the estimates
\begin{equation}\label{eqn:raw_block_estimates}
 \widehat P_{jk}\coloneqq\frac{\widehat{E}_{\rm tot}\,\widehat{E}_{jk}}{\widehat{E}_j\widehat{E}_k}
\end{equation}
of $\mP$. The counts are divided by the total degrees of the groups and not by their sizes, because
$\widehat{E}_k/\widehat{E}_{\rm tot}$ estimates $\alpha_k\overline\theta_k$. The features on $\gS$ are summarized by the group means, the sample covariance of each group, and the pooled covariance,
\begin{equation}\label{eqn:refine_scatter}
 \widehat\rvmu_k\coloneqq\frac{1}{|\widehat{\gV}_k|}\sum_{u\in\widehat{\gV}_k}\rvx_u,
 \quad
 \widehat{\mGamma}_k\coloneqq\frac{1}{|\widehat{\gV}_k|-1}\sum_{u\in\widehat{\gV}_k}
 (\rvx_u-\widehat\rvmu_k)(\rvx_u-\widehat\rvmu_k)^\sT,
 \quad
 \widehat{\mGamma}\coloneqq\sum_{k=1}^K\frac{|\widehat{\gV}_k|-1}{|\gS|-K}\,\widehat{\mGamma}_k .
\end{equation}
For a vertex $v$ with $\widehat{\rD}_{v,k}$ edges to group $k$, the \emph{graph score} and the \emph{feature score} of community $k$ are
\begin{equation}\label{eqn:raw_graph_score}
 L_v^{\rm A}(k)\coloneqq-\log\bigl(|\widehat{\gV}_k|/|\gS|\bigr)-\sum_{\ell=1}^K\widehat{\rD}_{v,\ell}\log(\widehat P_{k\ell}),
 \qquad
 L_v^{\rm X}(k)\coloneqq\frac12\bigl(\rvx_v-\widehat\rvmu_k\bigr)^\sT\widehat{\mGamma}^{-1}\bigl(\rvx_v-\widehat\rvmu_k\bigr).
\end{equation}
Here and in the second refinement, for each vertex $v$ the group sizes, $\widehat{\mP}$, and $(\widehat\rvmu_k)_{k=1}^K$ are computed on $\gS=[N]\setminus\{v\}$ with $v$ left out, whereas the covariances are computed on $\gS=[N]$. Up to $k$-independent constants, $L_v^{\rm A}(k)$ is the sparse graph negative log-likelihood; non-edges drop out because \eqref{eqn:dc_normalization} makes a vertex's expected degree independent of its community.

Errors in the start can only inflate the pooled covariance, weakening the feature score without biasing it toward any community. By contrast, separate group covariances would inflate unequally and skew pairwise decision boundaries; we therefore pool while the partition is rough and separate covariances only once it is accurate (Section~\ref{sec:result_adaptation}). In our experiments, using separate covariances from the first round degrades recovery when the start is noisy and community sizes differ (Appendix~\ref{app:syn_more}).

\begin{algorithm}[htbp]
\caption{\textsc{FirstRefinement}($\mA$, $\mX$, $\widehat{\rvy}^{(0)}$, $\gV_{\rm F}$): rounds with one pooled covariance}
\label{alg:first_refinement}
\begin{algorithmic}[1]
\Require Graph $\mA$, features $\mX$, partition $\widehat{\rvy}^{(0)}$, and set $\gV_{\rm F}$ of vertices with fixed labels.
\Ensure Partition $\widehat{\rvy}^{(1)}$ of $[N]$.
\State $\widehat{\rvy}\gets\widehat{\rvy}^{(0)}$. \Comment{current partition}
\Repeat
  \State $\bigl(\widehat{\mP},(\widehat\rvmu_k)_{k=1}^K,\widehat{\mGamma}\bigr)\gets$ estimates from the groups of $\widehat{\rvy}$. \Comment{\eqref{eqn:raw_block_estimates}, \eqref{eqn:refine_scatter}}
  \State $L_v^{\rm A}(k)\gets$ graph score with $v$ left out, for all $v\notin\gV_{\rm F}$ and $k\in[K]$. \Comment{\eqref{eqn:raw_graph_score}}
  \State $L_v^{\rm X}(k)\gets$ feature score with $v$ left out, for all $v\notin\gV_{\rm F}$ and $k\in[K]$. \Comment{\eqref{eqn:raw_graph_score}}
  \State $\widehat{\evy}_v\gets\argmin_{k\in[K]}\{L_v^{\rm A}(k)+L_v^{\rm X}(k)\}$, for all $v\notin\gV_{\rm F}$ at once.
\Until{$\widehat{\rvy}$ did not change in this round, or $\lceil\log(N)\rceil$ rounds are done}
\State \Return $\widehat{\rvy}^{(1)}\gets\widehat{\rvy}$.
\end{algorithmic}
\end{algorithm}

The error contraction achieved by Algorithm~\ref{alg:first_refinement} is guaranteed by Proposition~\ref{prop:oa_first}.

\begin{proposition}[First refinement]\label{prop:oa_first}
Fix $\psi\ge1$ and $\nu\ge1$, and suppose Assumptions~\ref{ass:sublinear_dim} and~\ref{ass:recovery}(i) hold with distinct rows of $\mP$. There are constants $C_0,\rho_\ast,C_1,C>0$ and $c_1\in(0,1)$, depending only on the model constants, $\psi$, and $\nu$, such that if $q_N\ge C_0$, then for all large $N$ and uniformly over $H\in\mathcal H_\psi$, with probability at least $1-CN^{-\nu}$, every initial partition $\widehat{\rvy}^{(0)}$ of $[N]$ that agrees with $\rvy$ on $\gV_{\rm F}$ and has $\eta(\widehat{\rvy}^{(0)})\le\rho_\ast$ yields an output $\widehat{\rvy}^{(1)}$ of Algorithm~\ref{alg:first_refinement} satisfying
\begin{equation}\label{eqn:oa_levels}
 \eta(\widehat{\rvy}^{(1)})\le\rho_1\coloneqq C_1\Bigl(N^{-c_1}+\frac{\delta_N^2}{\log(N)}\Bigr).
\end{equation}
\end{proposition}

\subsection{Weight selection and second refinement}\label{sec:result_adaptation}

The first refinement leaves so few errors that the covariance of every group can be estimated accurately. So the second refinement uses one covariance for each group, and it gives the features a weight $w$.

\paragraph{The idea.}
A weight $w\le\psi^{-2}$ is safe for every law in $\mathcal H_\psi$: the exponent is at least $\min\{\D(w),\log(N)\}$ up to lower-order terms. Exact recovery needs the exponent $\log(n)$. Above the
threshold, $\D(\psi^{-2})>\log(n)$, so the smallest weight with $\D(w)\ge\log(n)$ is at most $\psi^{-2}$, hence safe. Under the assumptions of Theorem~\ref{thm:pipeline_recovery}(a), the estimate $\widehat w$ of this weight is at most $\psi^{-2}$ with high probability, and the second refinement with $\widehat w$ makes no error
(Propositions~\ref{prop:oa_certificate} and~\ref{prop:oa_second}). Below the threshold, no safe weight reaches $\log(n)$, so the held-out labels on $\gV_{\rm S}$ select the best weight.

\paragraph{Estimated exponents and tilts.}
The exponent $G_{j\ell}$ contains the unknown $\theta_{\min}$. The degree $\rD_v$ of a vertex is nearly
Poisson with mean $\theta_vq_N$, and a Poisson variable $\rD$ of mean $\lambda$ satisfies
$\E h^{\rD}=e^{-\lambda(1-h)}$. So the average of $h_{j\ell}(s)^{\rD_v}$ over the vertices is close to the
average of $\exp\{-\theta_vq_N(1-h_{j\ell}(s))\}$. Low activities dominate this average. With $\theta$ drawn from the unconditional activity law $\sum_{k=1}^K\alpha_k\Pi_k$, define the \emph{averaged graph exponent}
\[
 \overline G_{j\ell}(s)\coloneqq-\log\E\exp\bigl\{-\theta q_N\bigl(1-h_{j\ell}(s)\bigr)\bigr\}
 \qquad(j\ne\ell,\ 0\le s\le1).
\]
Since $\theta\ge\theta_{\min}$ and $\P(\theta\le(1+\varepsilon)\theta_{\min})>0$ is a constant for every $\varepsilon>0$, the averaged exponent matches $G_{j\ell}(s)$ to first order:
\begin{equation}\label{eqn:averaged_divergence_bounds}
 G_{j\ell}(s)\le\overline G_{j\ell}(s)\le(1+\varepsilon)G_{j\ell}(s)+C_\varepsilon
 \qquad(0\le s\le1,\ \varepsilon>0).
\end{equation}
For any weight $w\in[0,1]$ and tilts $\rvs=(s_{j\ell})_{j\ne\ell}$ in $[0,1]$, put $\overline{\D}(w,\rvs)\coloneqq\min_{j<\ell}\{\overline G_{j\ell}(s_{j\ell})+w\,F_{j\ell}(s_{j\ell})\}$.
Given the estimates \eqref{eqn:raw_block_estimates}--\eqref{eqn:refine_scatter} from a partition of $\gS\subseteq[N]$, we form the empirical graph affinity $\widehat h_{j\ell}(s)\coloneqq\sum_{k=1}^K(\widehat{E}_k/\widehat{E}_{\rm tot})\widehat P_{jk}^{s}\widehat P_{\ell k}^{1-s}$ by plugging $\widehat{E}_k/\widehat{E}_{\rm tot}$ and $\widehat{\mP}$ into \eqref{eqn:graph_affinity}. Likewise, plugging $(\widehat\rvmu_k,\widehat{\mGamma}_k)$ into Section~\ref{sec:divergences} yields $\widehat{\vdelta}_{j\ell}\coloneqq\widehat\rvmu_j-\widehat\rvmu_\ell$, $\widehat{\mGamma}_{j\ell}(s)\coloneqq(1-s)\widehat{\mGamma}_j+s\widehat{\mGamma}_\ell$, $\widehat{\rvv}_{j\ell}(s)\coloneqq\widehat{\mGamma}_{j\ell}(s)^{-1}\widehat{\vdelta}_{j\ell}$, and the empirical feature divergence $\widehat F_{j\ell}(s)\coloneqq\frac12 s(1-s)\widehat{\vdelta}_{j\ell}^\sT\widehat{\rvv}_{j\ell}(s)$ of \eqref{eqn:sg_divergence}. Evaluated on $\widehat{\rvy}^{(1)}$, $\widehat h_{j\ell}(s)$ defines the empirical graph divergence
\begin{equation}\label{eqn:estimated_graph_divergence}
 \widehat G_{j\ell}(s)\coloneqq-\log\Bigl\{\frac1N\sum_{v=1}^N\widehat h_{j\ell}(s)^{\rD_v}\Bigr\}
 \qquad(0\le s\le1),
\end{equation}
which together with $\widehat F_{j\ell}(s)$ gives the tilts and the weight
\begin{equation}\label{eqn:critical_weight_def}
\begin{gathered}
 \widehat s_{j\ell}(w)\coloneqq\argmax\limits_{s\in\mathcal G_N}\bigl\{\widehat G_{j\ell}(s)+w\,\widehat F_{j\ell}(s)\bigr\}\quad(j<\ell),\\
 \widehat{\D}(w)\coloneqq\min_{j<\ell}\max_{s\in\mathcal G_N}\bigl\{\widehat G_{j\ell}(s)+w\,\widehat F_{j\ell}(s)\bigr\},
 \quad
 \widehat w\coloneqq\min\bigl\{w\in\mathcal G_N:\widehat{\D}(w)\ge\log(n)+\tau_N\bigr\}.
\end{gathered}
\end{equation}
For any fixed constant $c_\tau>0$, the margin $\tau_N\coloneqq c_\tau\{(\log(N))^{3/4}+\delta_N^{1/2}\log(N)\}$ absorbs estimation error in $\widehat{\D}(w)$ while remaining $o(\log(N))$, leaving the threshold unchanged. If no weight reaches this level, $\widehat w$ does not exist. We put $\widehat s_{\ell j}(w)\coloneqq1-\widehat s_{j\ell}(w)$.

\begin{algorithm}[htbp]
\caption{\textsc{EstimateWeight}($\mA$, $\mX$, $\widehat{\rvy}^{(1)}$): estimated weight and tilts}
\label{alg:weight}
\begin{algorithmic}[1]
\Require Graph $\mA$, features $\mX$, and partition $\widehat{\rvy}^{(1)}$.
\Ensure Weight $\widehat w$, if it exists, and tilts $\widehat{\rvs}=(\widehat{\rvs}(w))_{w\in\mathcal G_N}$ with $\widehat{\rvs}(w)=(\widehat s_{j\ell}(w))_{j\ne\ell}$.
\State $\bigl(\widehat{\mP},(\widehat\rvmu_k,\widehat{\mGamma}_k)_{k=1}^K\bigr)\gets$ estimates from the groups of $\widehat{\rvy}^{(1)}$. \Comment{\eqref{eqn:raw_block_estimates}, \eqref{eqn:refine_scatter}}
\State $\bigl(\widehat G_{j\ell}(s),\widehat F_{j\ell}(s)\bigr)\gets$ estimated exponents, for all $j<\ell$ and $s\in\mathcal G_N$. \Comment{\eqref{eqn:graph_affinity}, \eqref{eqn:sg_divergence}, \eqref{eqn:estimated_graph_divergence}}
\For{each weight $w\in\mathcal G_N$}
  \State $\widehat s_{j\ell}(w)\gets\argmax_{s\in\mathcal G_N}\{\widehat G_{j\ell}(s)+w\,\widehat F_{j\ell}(s)\}$ and $\widehat s_{\ell j}(w)\gets1-\widehat s_{j\ell}(w)$, for all $j<\ell$.
  \State $\widehat{\D}(w)\gets\min_{j<\ell}\max_{s\in\mathcal G_N}\{\widehat G_{j\ell}(s)+w\,\widehat F_{j\ell}(s)\}$.
\EndFor
\State $\widehat w\gets\min\{w\in\mathcal G_N:\widehat{\D}(w)\ge\log(n)+\tau_N\}$, if there is such a weight. \Comment{\eqref{eqn:critical_weight_def}}
\State \Return $(\widehat w,\widehat{\rvs})$.
\end{algorithmic}
\end{algorithm}

\begin{figure}[tbp]
\centering
\includegraphics[width=\linewidth]{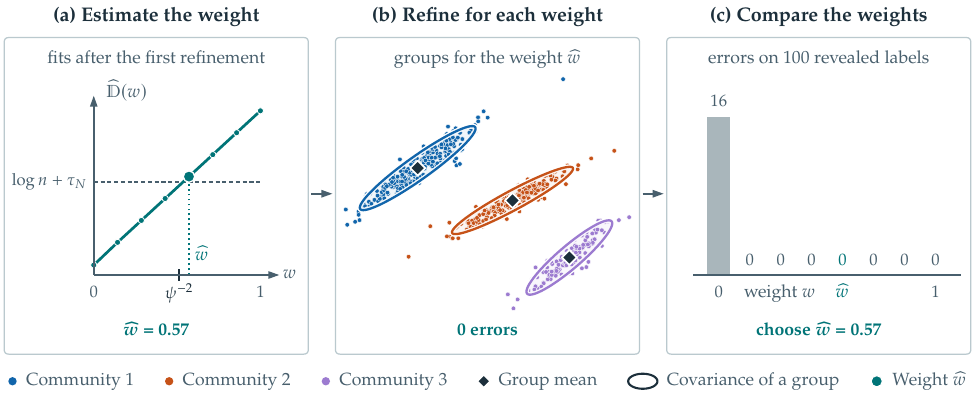}
\caption{Weight and second refinement in the graph run, on the data of Figure~\ref{fig:stage2}.
\textbf{(a)}~The estimated exponent for each weight of the grid. The smallest weight that reaches $\log(n)+\tau_N$ is $\widehat w=\slnum{on-what}$. At this small $N$ the margin $\tau_N$ makes it larger than $\psi^{-2}=\slnum{on-psi}$.
\textbf{(b)}~The partition for $\widehat w$, with one covariance for each group.
\textbf{(c)}~The errors of the partitions on $\slnum{on-labels}$ revealed labels. All positive weights are equally good, so $\widehat w$ is chosen.}
\label{fig:stage3}
\end{figure}

The accuracy of the estimated exponents, threshold weight, and tilts returned by Algorithm~\ref{alg:weight} is established in Proposition~\ref{prop:oa_certificate}.

\begin{proposition}[Estimated weight and tilts]\label{prop:oa_certificate}
Under the assumptions of Proposition~\ref{prop:oa_first} with $q_N\ge C_0$ and $\rho_1$ from \eqref{eqn:oa_levels}, there are constants $C,c>0$, depending only on the model constants, $\psi$, and $\nu$, such that for all large $N$ and uniformly over $H\in\mathcal H_\psi$, the estimates $\widehat{\D}(w)$ and $\widehat{\rvs}(w)=(\widehat s_{j\ell}(w))_{j\ne\ell}$ computed by Algorithm~\ref{alg:weight} satisfy:
\begin{enumerate}[label=\textup{(\roman*)},leftmargin=1.8em,itemsep=2pt,topsep=2pt]
\item \emph{Threshold certification.} With probability at least $1-Ce^{-c\tau_N}-CN^{-\nu}$, for every partition $\widehat{\rvy}^{(1)}$ of $[N]$ with $\eta(\widehat{\rvy}^{(1)})\le\rho_1$ and every $w\in\mathcal G_N$, we have $\widehat{\D}(w)\ge\D(w)-\frac18\tau_N$, and whenever $\widehat{\D}(w)\ge\log(n)+\tau_N$,
\[
 \overline{\D}\bigl(w,\widehat{\rvs}(w)\bigr)\ge\log(n)+\tfrac34\tau_N .
\]
\item \emph{Uniform exponent lower bound.} With probability at least $1-CN^{-\nu}$, for every partition $\widehat{\rvy}^{(1)}$ of $[N]$ with $\eta(\widehat{\rvy}^{(1)})\le\rho_1$ and every $w\in\mathcal G_N$,
\[
 \overline{\D}\bigl(w,\widehat{\rvs}(w)\bigr)\ge\min\{\D(w),\log(N)\}-\tfrac12\tau_N .
\]
\end{enumerate}
\end{proposition}

\paragraph{Rounds with one covariance for each group.}
For each weight $w\in\mathcal G_N$, a second set of rounds starts from $\widehat{\rvy}^{(1)}$ while keeping the tilts fixed. Both modalities are now written as pairwise contrasts comparing communities $j$ and $\ell$: the graph contrast $T^{\rm A}_v(j,\ell)\coloneqq L^{\rm A}_v(\ell)-L^{\rm A}_v(j)$ and, for any tilt $s\in[0,1]$, the empirical \emph{feature contrast}
\begin{equation}\label{eqn:sg_score}
 T_v^{\rm X}(j,\ell; s)
 \coloneqq \widehat{\rvv}_{j\ell}(s)^\sT\Bigl(\rvx_v-\frac{\widehat\rvmu_j+\widehat\rvmu_\ell}{2}\Bigr)
 +\frac{s(1-s)}{2}\,\widehat{\rvv}_{j\ell}(s)^\sT\bigl(\widehat{\mGamma}_j-\widehat{\mGamma}_\ell\bigr)\widehat{\rvv}_{j\ell}(s),
\end{equation}
computed with $v$ left out of the group means $(\widehat\rvmu_k)_{k=1}^K$ and of $\widehat{\rvv}_{j\ell}(s)$. Replacing $(\widehat\rvmu_k,\widehat{\mGamma}_k,\widehat{\rvv}_{j\ell}(s))$ in \eqref{eqn:sg_score} by the true parameters $(\rvmu_k,\mGamma_k,\rvv_{j\ell}(s))$ gives the ideal contrast $T_v^{{\rm X}\star}(j,\ell; s)$, whose constant term balances the two pairwise errors so that a vertex from either community has the wrong sign with probability at most $\exp\{-\psi^{-2}F_{j\ell}(s)\}$ (Appendix~\ref{app:proof_oa_second}).

Since $T_v^{\rm X}(\ell,j; 1-s)=-T_v^{\rm X}(j,\ell; s)$ and $\widehat s_{\ell j}(w)=1-\widehat s_{j\ell}(w)$, the contrast $T_v^{\rm X}(j,\ell; \widehat s_{j\ell}(w))$ is antisymmetric in $(j,\ell)$; if all groups shared a common covariance $\widehat{\mGamma}$, then \eqref{eqn:sg_score} would reduce to $L^{\rm X}_v(\ell)-L^{\rm X}_v(j)$ for every $s$. Each round of Algorithm~\ref{alg:second_refinement} assigns $v$ to the community that wins all pairwise comparisons.

\begin{algorithm}[htbp]
\caption{\textsc{SecondRefinement}($\mA$, $\mX$, $\widehat{\rvy}^{(1)}$, $\gV_{\rm F}$, $w$, $\widehat{\rvs}(w)$): rounds with one covariance for each group}
\label{alg:second_refinement}
\begin{algorithmic}[1]
\Require Graph $\mA$, features $\mX$, partition $\widehat{\rvy}^{(1)}$, set $\gV_{\rm F}$ of vertices with fixed labels, weight $w$, and tilts $\widehat{\rvs}(w)$.
\Ensure Partition $\widehat{\rvy}^{(2)}(w)$ of $[N]$.
\State $\widehat{\rvy}\gets\widehat{\rvy}^{(1)}$. \Comment{current partition}
\Repeat
  \State $\bigl(\widehat{\mP},(\widehat\rvmu_k,\widehat{\mGamma}_k)_{k=1}^K\bigr)\gets$ estimates from the groups of $\widehat{\rvy}$. \Comment{\eqref{eqn:raw_block_estimates}, \eqref{eqn:refine_scatter}}
  \State $T_v^{\rm A}(j,\ell)\gets L^{\rm A}_v(\ell)-L^{\rm A}_v(j)$ with $v$ left out, for all $v\notin\gV_{\rm F}$ and $j\ne\ell$. \Comment{\eqref{eqn:raw_graph_score}}
  \State $T_v^{\rm X}(j,\ell; \widehat s_{j\ell}(w))\gets$ feature contrast with $v$ left out, for all $v\notin\gV_{\rm F}$ and $j\ne\ell$. \Comment{\eqref{eqn:sg_score}}
  \State $\widehat{\evy}_v\gets\min\{j\in[K]:T^{\rm A}_v(j,\ell)+w\,T_v^{\rm X}(j,\ell; \widehat s_{j\ell}(w))\ge0\ \text{for all }\ell\ne j\}$, for all $v\notin\gV_{\rm F}$ at once.
\Until{$\widehat{\rvy}$ did not change in this round, or $\lceil\log(N)\rceil$ rounds are done}
\State \Return $\widehat{\rvy}^{(2)}(w)\gets\widehat{\rvy}$.
\end{algorithmic}
\end{algorithm}

Theoretical guarantees on exact recovery and error rate of the second refinement in Algorithm~\ref{alg:second_refinement} are stated in Proposition~\ref{prop:oa_second}.

\begin{proposition}[Second refinement]\label{prop:oa_second}
Under the assumptions of Proposition~\ref{prop:oa_first} with $q_N\ge C_0$, $\rho_1$ from \eqref{eqn:oa_levels}, and $n\ge cN$ for a constant $c>0$, let $\widehat{\rvy}^{(1)}$ be any partition of $[N]$ agreeing with $\rvy$ on $\gV_{\rm F}$ and let $\widehat{\rvs}(w)=(\widehat s_{j\ell}(w))_{j\ne\ell}$ be any tilts in $\mathcal G_N$ with $\widehat s_{\ell j}(w)=1-\widehat s_{j\ell}(w)$. Letting $\widehat{\rvy}^{(2)}(w)$ be the output of Algorithm~\ref{alg:second_refinement}, there is a constant $C>0$, depending only on the model constants, $\psi$, and $\nu$, such that for all large $N$ and uniformly over $H\in\mathcal H_\psi$:
\begin{enumerate}[label=\textup{(\roman*)},leftmargin=1.8em,itemsep=2pt,topsep=2pt]
\item \emph{Exact recovery.} For any random weight $W\in\mathcal G_N\cap[0,\psi^{-2}]$, on the event $\mathcal E_{\rm th}(W)\coloneqq\{\eta(\widehat{\rvy}^{(1)})\le\rho_1,\ \overline{\D}(W,\widehat{\rvs}(W))\ge\log(n)+\tfrac34\tau_N\}$,
\[
 \P_H\Bigl(\mathcal E_{\rm th}(W)\ \text{and}\ \eta\bigl(\widehat{\rvy}^{(2)}(W)\bigr)>0\Bigr)
 \le e^{-\tau_N/3}+CN^{-\nu}.
\]
\item \emph{Error rate.} For every deterministic $w\in\mathcal G_N\cap[0,\psi^{-2}]$ and $a\in\R$, on the event $\mathcal E_{w,a}\coloneqq\{\eta(\widehat{\rvy}^{(1)})\le\rho_1,\ \overline{\D}(w,\widehat{\rvs}(w))\ge a\}$,
\[
 \E_H\Bigl[\eta\bigl(\widehat{\rvy}^{(2)}(w)\bigr)\,\indi{\mathcal E_{w,a}}\Bigr]
 \le \exp\bigl(-a+\tfrac12\tau_N\bigr)+CN^{-\nu}.
\]
\end{enumerate}
\end{proposition}


\section{Proof outline}\label{sec:proof_overview}

This section outlines the proofs of our two main theorems. Section~\ref{sec:overview_teacher} explains how uniform control over low-error partitions overcomes data dependence in iterative refinement and combines Propositions~\ref{prop:teacher} and~\ref{prop:oa_first}--\ref{prop:oa_second} into the upper bound of Theorem~\ref{thm:pipeline_recovery} (Appendices~\ref{app:pipeline_proof} and~\ref{app:algorithm_details}--\ref{app:second}). Section~\ref{sec:overview_overlap} constructs the least-favorable sub-Gaussian laws whose tails align with the tilted graph likelihood to prove the matching lower bound of Theorem~\ref{thm:headline_psi} (Appendix~\ref{app:lower_proof}). The supervision results of Section~\ref{sec:need_supervision} are proved in Appendix~\ref{app:supervision}.

\subsection{Upper bound: uniform refinement and adaptive weighting}\label{sec:overview_teacher}

The central obstacle in proving Theorem~\ref{thm:pipeline_recovery} is that iterative refinement fits parameters from a partition depending on all edges and features, so no vertex is independent of the fit. We overcome this coupling by controlling the empirical scores uniformly over \emph{all} low-error partitions on a single high-probability event, and then chaining Propositions~\ref{prop:teacher} and~\ref{prop:oa_first}--\ref{prop:oa_second} in three stages.

\paragraph{Coarse contraction to vanishing error.}
Under Assumption~\ref{ass:recovery}(ii), the spectral start produces an initial partition with mismatch at most $C_\nu/q_N\le\rho_\ast$ (Proposition~\ref{prop:teacher}). To control Algorithm~\ref{alg:first_refinement} uniformly over all rough partitions with $\eta(\widehat{\rvy})\le\rho_\ast$, we split the pooled covariance $\widehat{\mGamma}$ into its within-cell and between-cell scatter: the between-cell term dominates the displacement of each group mean from the true community mean in the $\widehat{\mGamma}^{-1}$ metric, capping the resulting feature-score bias by $O(\eta)$ independently of the center separation $\Delta_{\max}$, while keeping the effective squared separation at least $\Omega(\Delta_{j\ell}^2/(1+\Delta_{\max}^2\eta))$ (Appendix~\ref{app:fit}). Combined with pathwise graph-contrast bounds, each round contracts the mismatch by a constant factor, driving $\eta(\widehat{\rvy}^{(1)})$ below $\rho_1$ (Proposition~\ref{prop:oa_first}).

\paragraph{Fine contraction to the bad set.}
Once $\eta(\widehat{\rvy}^{(1)})\le\rho_1$, fix a weight $w$ and tilts $\rvs$, and define the \emph{bad set} $\gB_{w,\rvs}$ of vertices that are misclassified, or within margin $\tfrac18\tau_N$ of misclassification, under the ideal population scores. For any low-error partition with error set $\gM$, a vertex outside $\gB_{w,\rvs}$ can err in the next round of Algorithm~\ref{alg:second_refinement} only if it has unusually many neighbors in $\gM$ or if the perturbation $\rvd$ of the fitted discriminant aligns strongly with its feature noise $\rvx_v-\rvmu_{\evy_v}$. Graph-degree bounds cap the first group at $\frac18|\gM|$. For the second, the feature noise operator norm bounds $\sum_v\{\rvd^\sT(\rvx_v-\rvmu_{\evy_v})\}^2\le CN\|\rvd\|^2$ uniformly over all directions $\rvd\in\R^d$; because $d=o(N)$ keeps $\|\rvd\|^2/\tau_N^2=o(|\gM|/N)$, this caps the second group at $\frac18|\gM|$ as well. Hence the error set $\gM'$ after one round satisfies
\[
 |\gM'|\le|\gB_{w,\rvs}|+\tfrac14|\gM|.
\]
Iterating for $\lceil\log(N)\rceil$ rounds yields a final mismatch of at most $O((\log(N))^4|\gB_{w,\rvs}|/N)$, and when $\gB_{w,\rvs}=\emptyset$ the bound shrinks below $4^{-\lceil\log(N)\rceil}N<1$, forcing exact recovery since $|\gM'|$ is an integer.

\paragraph{Bad-set size and weight adaptation.}
Because $\gB_{w,\rvs}$ depends only on population parameters, Chernoff's bound controls $\E_H|\gB_{w,\rvs}|$ for every safe weight $w\le\psi^{-2}$ and fixed $\rvs$, and a union bound over the polynomial-size tilt grid $\mathcal G_N$ extends the bound to data-driven tilts $\widehat{\rvs}(w)$ (Proposition~\ref{prop:oa_second}). Let $w^\star\coloneqq\max\{w\in\mathcal G_N:w\le\psi^{-2}\}$ be the largest safe grid weight. Above the threshold, $\D(w^\star)$ exceeds $\log(n)+\tfrac98\tau_N$, so Proposition~\ref{prop:oa_certificate}(i) gives $\widehat{\D}(w^\star)\ge\log(n)+\tau_N$; by minimality of $\widehat w$, the threshold weight exists and automatically satisfies $\widehat w\le w^\star\le\psi^{-2}$, and Proposition~\ref{prop:oa_certificate}(i) then certifies $\overline{\D}(\widehat w,\widehat{\rvs}(\widehat w))\ge\log(n)+\tfrac34\tau_N$, making $\gB_{\widehat w,\widehat{\rvs}(\widehat w)}$ empty with high probability even when $m=0$. Below the threshold, Proposition~\ref{prop:oa_certificate}(ii) certifies the tilts $\widehat{\rvs}(w^\star)$, Proposition~\ref{prop:oa_second}(ii) yields the exponent $\D(\psi^{-2})$ at $w^\star$, and concentration of the held-out mismatch on $\gV_{\rm S}$ ensures that Step~(III) of Algorithm~\ref{alg:weighted_recovery_pipeline} matches this rate up to the selection cost $(C\log(n))/m$.

\subsection{Lower bound: least-favorable sub-Gaussian laws}\label{sec:overview_overlap}

To prove Theorem~\ref{thm:headline_psi}, we construct feature laws in $\mathcal H_\psi$ that maximize the overlap between two communities $j$ and $\ell$ even after accounting for the graph. Let $(j,\ell)$ be a minimizing pair for $\D(\psi^{-2})$ and let $s$ maximize $G_{j\ell}+\psi^{-2}F_{j\ell}$; when $\D(\psi^{-2})>0$, since both terms vanish at $0$ and $1$, we have $s\in(0,1)$. Recall $\rvv_{j\ell}(s)=\mGamma_{j\ell}(s)^{-1}\vdelta_{j\ell}$, and define
\begin{equation}\label{eq:shared_point}
 \rvx^\star\coloneqq\rvmu_j-(1-s)\mGamma_j\rvv_{j\ell}(s)=\rvmu_\ell+s\mGamma_\ell\rvv_{j\ell}(s).
\end{equation}
Defining the quadratic cost $\chi_k(\rvx)\coloneqq\|\mGamma_k^{-1/2}(\rvx-\rvmu_k)\|^2/(2\psi^2)$ for community $k$, the point $\rvx^\star$ minimizes $s\chi_j(\rvx)+(1-s)\chi_\ell(\rvx)$ with minimum value $\psi^{-2}F_{j\ell}(s)$, and optimality of $s$ gives the stationarity identity
\[
 \chi_j(\rvx^\star)-\chi_\ell(\rvx^\star)=\psi^{-2}F'_{j\ell}(s)=-G'_{j\ell}(s).
\]

\begin{figure}[h]
  \centering
  \includegraphics[width=\linewidth]{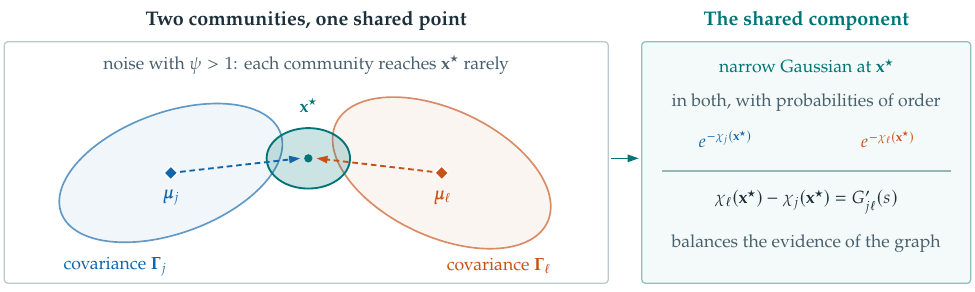}
  \caption{The least-favorable laws $H_N$ of Theorem~\ref{thm:headline_psi} for $\psi>1$. Communities $j$ and $\ell$ share a narrow Gaussian around $\rvx^\star$ \eqref{eq:shared_point} with mixture weights of order $e^{-\chi_j(\rvx^\star)}$ and $e^{-\chi_\ell(\rvx^\star)}$, whose log-ratio $G'_{j\ell}(s)$ balances the $s$-tilted graph likelihood.}
  \label{fig:proof-mechanisms}
\end{figure}

\paragraph{Shared sub-Gaussian component.}
In our construction (Appendix~\ref{app:lower_proof}), a vertex from community $k\in\{j,\ell\}$ draws its feature with probability of order $e^{-\chi_k(\rvx^\star)}$ from a narrow Gaussian centered at $\rvx^\star$ that is identical for both communities (Figure~\ref{fig:proof-mechanisms}). The slack $\psi>1$ is what makes this feasible under fixed covariances: placing probability $1-\psi^{-2}$ at zero along the orthogonal directions frees variance proxy $\psi^2$ to put an atom of mass $\asymp e^{-\chi_k(\rvx^\star)}$ at $\rvx^\star$, which is then smoothed by a narrow Gaussian and symmetrized so that every community shares the same standardized noise law with exact covariance $\mGamma_k$ inside $\mathcal H_\psi$.

\paragraph{Balancing the graph likelihood.}
On the shared component, the feature log-likelihood ratio of community $j$ over $\ell$ equals $\chi_\ell(\rvx^\star)-\chi_j(\rvx^\star)=G'_{j\ell}(s)$. For a vertex of activity $\theta_{\min}$, the graph log-likelihood ratio has mean $-G'_{j\ell}(s)$ under the $s$-tilted edge distribution, so the two modalities cancel and leave both communities comparably likely at total probability $\exp\{-(1+o(1))\D(\psi^{-2})\}$. Assumption~\ref{ass:activity_overlap} ensures that a constant fraction of vertices in both communities has activity close to $\theta_{\min}$.

\paragraph{From single-vertex overlap to global lower bounds.}
Because this single-vertex overlap persists for every typical realization of the remaining labels and activities, revealing all other labels reduces each vertex to a binary test whose Bayes risk yields the expected-mismatch lower bound of Theorem~\ref{thm:headline_psi}(b). To rule out exact recovery in Theorem~\ref{thm:headline_psi}(a), we reveal all labels outside a sparse test subset $\gV_{\rm T}\subset\gV_{\rm U}$ of size $\lfloor n/(\log(n))^3\rfloor$. When $\limsup_{n\to\infty}\D(\psi^{-2})/\log(n)<1$, a diverging number of vertices in $\gV_{\rm T}$ have posterior favoring the opposite community at least as much as the truth; because $|\gV_{\rm T}|q_N/N=o(1)$, almost all of them have no edges to one another inside $\gV_{\rm T}$, so flipping any one of these isolated vertices produces a distinct labeling with posterior mass comparable to the truth, forcing the exact-recovery probability of every estimator to vanish.


\section{Numerical experiments}\label{sec:numerical}

Sections~\ref{sec:num_supervision}--\ref{sec:num_threshold} validate the three parts of our theory: the necessity of supervision (Section~\ref{sec:need_supervision}), degree correction and adaptive weighting (Section~\ref{sec:stages}), and the sharp threshold and error rate (Sections~\ref{sec:algorithm}--\ref{sec:results}). Section~\ref{sec:num_others} compares our procedure against existing baselines.

\paragraph{Base design.}
Unless stated otherwise, we consider $K=3$ equal-sized communities with $N=\slnum{base-N}$ vertices, $d=\slnum{base-d}$ features sharing a common covariance, and $m=0$ revealed labels. The graph follows Definition~\ref{def:sbm_graph} with $P_{kk}=7/3$, $P_{j\ell}=1/3$, and $q_N=1.5\log(N)$, giving average degree $\slnum{base-deg}$, with equiprobable activities $\theta_i\in\{\frac12,\frac32\}$ and thus $\theta_{\min}=\frac12$. The community centers have equal pairwise Mahalanobis distances $\Delta$, calibrated so that the normalized signal ratio $R\coloneqq\D(\psi^{-2})/\log(n)$ attains each target value.

\paragraph{Feature laws.}
Alongside Gaussian features ($\psi=1$), we test two non-Gaussian laws in $\mathcal H_\psi$. Under $\mathsf S_\psi$, roughly a $\psi^{-2}$ fraction of vertices has Gaussian noise with standard deviation $\psi$ times the baseline while the remaining vertices have low noise. Under $\mathsf W_\psi$, a fraction of vertices concentrates near the midpoint between two centers, mimicking the least-favorable construction of Section~\ref{sec:overview_overlap}.

\paragraph{Methods and reporting.}
``Our method'' is Algorithm~\ref{alg:weighted_recovery_pipeline} with margin constant $c_\tau=0.35$ in \eqref{eqn:critical_weight_def}. We benchmark against two single-vertex oracles that know all parameters, all activities, and all other labels: the \emph{best possible test}, which also knows the exact feature law, and the \emph{ideal rule}, which does not know the feature law and combines the graph score with the Gaussian feature score using the best weight on the grid $\mathcal G_N$. Error bars show $95\%$ confidence intervals, using Wilson intervals for exact recovery and bootstrap intervals for mean mismatch. Full generative recipes, baseline details, and sensitivity studies appear in Appendix~\ref{app:numerics}.

\subsection{Necessity of supervision}\label{sec:num_supervision}

\begin{figure}[!t]
\centering
\includegraphics[width=\textwidth]{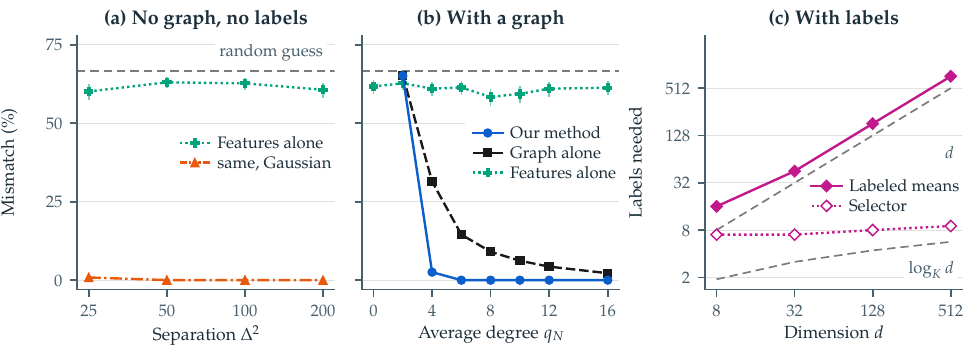}
\caption{Supervision is necessary, and a sparse graph or revealed labels supply it.
\textbf{(a)}~Feature-only clustering by projection pursuit on the hidden-coordinate model $H_3^{(\iota)}$ and on a Gaussian mixture with identical means and covariance.
\textbf{(b)}~$H_3^{(\iota)}$ paired with a graph of average degree $q_N$; ``Graph alone'' is Algorithm~\ref{alg:start}.
\textbf{(c)}~$H_3^{(\iota)}$ with revealed labels and no graph: labels required for at most $10\%$ mean mismatch by nearest-labeled-mean classification (Proposition~\ref{prop:labels_suffice}) and by a model-specific coordinate selector.}
\label{fig:sublinear_information}
\end{figure}

\paragraph{Features alone fail.}
Under the hidden-coordinate model $H_3^{(\iota)}$ of Theorem~\ref{thm:teacher_dichotomy}, feature-only clustering misclassifies $\slnum{e1-hidden-min}\%$ to $\slnum{e1-hidden-max}\%$ of vertices across all separations, near the $1-1/K$ rate of random guessing (Figure~\ref{fig:sublinear_information}(a)). On the matched Gaussian mixture, it misclassifies at most $\slnum{e1-gauss-max}\%$, confirming the gap between Proposition~\ref{thm:gaussian_identifiability} and Theorem~\ref{thm:teacher_dichotomy}.

\paragraph{Graph supervision.}
Adding a bounded-degree graph supplies the missing supervision (Figure~\ref{fig:sublinear_information}(b)). Our method achieves exact recovery in $\slnum{e2-q4-exact}\%$ of datasets at $q_N=4$ and in all datasets from $q_N=6$ onward, even though the spectral start alone still misclassifies $\slnum{e2-q6-graph}\%$ of vertices at $q_N=6$, in agreement with Theorem~\ref{thm:pipeline_recovery}(a).

\paragraph{Label complexity.}
Without a graph, revealed labels take its place (Figure~\ref{fig:sublinear_information}(c)). Nearest-labeled-mean classification requires $\slnum{e3-ratio-min}$ to $\slnum{e3-ratio-max}$ times $d$ labels to reach $10\%$ mismatch, whereas the tailored coordinate selector requires only $\slnum{e3-d8-sel10}$ to $\slnum{e3-d512-sel10}$ labels, growing roughly as $\log_K(d)$ and visualizing the supervision gap between Theorem~\ref{thm:teacher_dichotomy} and Proposition~\ref{prop:labels_suffice}.

\subsection{Degree correction and adaptive feature weighting}\label{sec:num_weight}

\begin{figure}[!t]
\centering
\includegraphics[width=\textwidth]{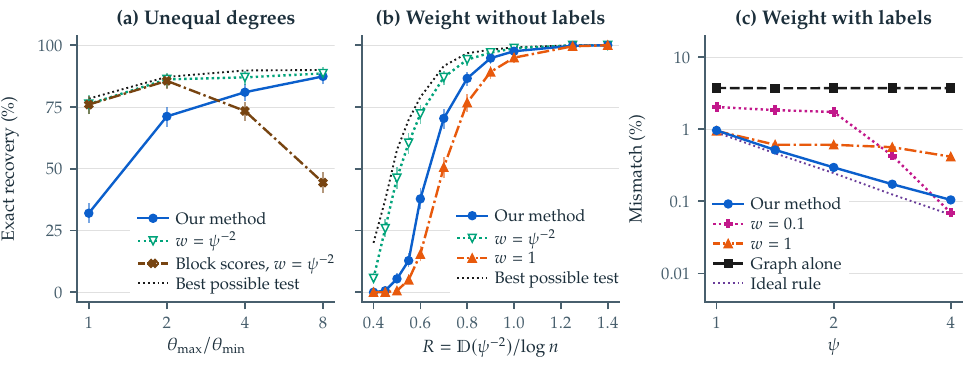}
\caption{Degree correction and feature weighting under $\mathsf S_\psi$.
\textbf{(a)}~Communities with unequal mean activities, drawn from two activity levels with community-dependent probabilities ($R=0.8$, $\psi=2$): our method, and degree-corrected scores versus uncorrected SBM scores at weight $\psi^{-2}$.
\textbf{(b)}~Unlabeled weight selection at $\psi=3.5$: our method with $\widehat w$ versus fixed weights $\psi^{-2}$ and $1$.
\textbf{(c)}~Labeled weight selection with $m=2000$, $R=0.25$, $N=16000$, and $q_N=10$: our method versus fixed weights in the graph run (``Graph alone'' is $w=0$) and the ideal rule.}
\label{fig:sublinear_algorithm}
\end{figure}

\paragraph{Unequal degrees.}
In Figure~\ref{fig:sublinear_algorithm}(a), at fixed weight $\psi^{-2}$ and activity ratio $8$, our degree-corrected scores achieve $\slnum{e5-8-alg-known}\%$ exact recovery versus $\slnum{e5-8-block-known}\%$ for uncorrected SBM scores. At equal mean activities, estimating $\widehat w$ costs $\slnum{e5-1-loss}$ percentage points relative to the oracle weight $\psi^{-2}$ at $R=0.8$; under mild heterogeneity of ratio $2$ with estimated weights, uncorrected SBM scores can edge ahead ($\slnum{e5-2-block}\%$ versus $\slnum{e5-2-alg}\%$) because their divergence estimate avoids the finite-sample variance of degree correction.

\paragraph{Weight selection without labels.}
Near and above the threshold ($R\ge0.8$), our data-driven weight $\widehat w$ stays within $\slnum{e6-loss-max}$ percentage points of the oracle weight $\psi^{-2}$ in the base design, while clearly outperforming naive Gaussian weighting at $w=1$ when $\psi=3.5$ (Figure~\ref{fig:sublinear_algorithm}(b)). Below the threshold, requiring $\widehat{\D}(\widehat w)\ge\log(n)+\tau_N$ in \eqref{eqn:critical_weight_def} pushes $\widehat w$ upward, costing up to $\slnum{e6-loss-all}$ percentage points at $\psi=3.5$ and $R=0.55$.

\paragraph{Weight selection with labels.}
Below the threshold, held-out labels replace knowledge of $\psi$ (Figure~\ref{fig:sublinear_algorithm}(c)). Across all five values of $\psi$, our method's mismatch is at most $\slnum{e8b-off-alg}$ times that of the $\psi$-specific oracle weight. No single $\psi$-independent weight matches this behavior: fixed $w=1$ incurs up to $\slnum{e8b-off-1}$ times the oracle mismatch, and even the best fixed weight incurs up to $\slnum{e8b-off-bestfixed}$ times. Appendix~\ref{app:syn_sensitivity} (Figure~\ref{fig:sublinear_starts}) varies $m$ further and shows that the parallel label run rescues sparse unequal-activity regimes where the spectral start struggles.

\subsection{Sharp threshold and error rate}\label{sec:num_threshold}

\begin{figure}[!t]
\centering
\includegraphics[width=\textwidth]{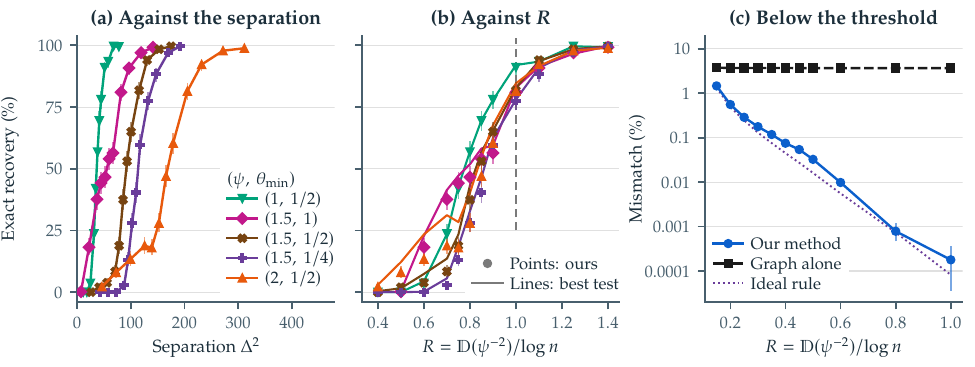}
\caption{Recovery at and below the threshold.
\textbf{(a)},~\textbf{(b)}~Exact recovery without labels under $\mathsf W_\psi$ (Gaussian at $\psi=1$) versus raw separation $\Delta^2$ and versus $R=\D(\psi^{-2})/\log(n)$ across five pairs $(\psi,\theta_{\min})$; the dashed line marks $R=1$.
\textbf{(c)}~Mean mismatch with $m=2000$ revealed labels under $\mathsf S_\psi$ at $\psi=2$, $N=16000$, $q_N=10$, and activities $\{0.4,0.8,1.2,1.6\}$, alongside ``Graph alone'' ($w=0$) and the ideal rule.}
\label{fig:sublinear_threshold}
\end{figure}

\paragraph{Exact-recovery threshold.}
Increasing $\psi$ or lowering $\theta_{\min}$ shifts the exact-recovery curve sharply rightward in raw separation (Figure~\ref{fig:sublinear_threshold}(a)), yet plotting against $R=\D(\psi^{-2})/\log(n)$ collapses all five $(\psi,\theta_{\min})$ settings onto a single transition near $R=1$ (Figure~\ref{fig:sublinear_threshold}(b)), confirming Corollary~\ref{cor:minimax}(a). Against the best possible test, which no estimator can beat, our method lies within $\slnum{e7-gap-max}$ percentage points for $R\ge0.9$, within $\slnum{e7-gap-low}$ points for smaller $R$, and within $\slnum{e7-gauss-gap}$ points for Gaussian features.

\paragraph{Error rate below the threshold.}
At $R=0.25$, our method misclassifies $\slnum{e8-R0.25-alg}\%$ of vertices, versus $\slnum{e8-R0.25-graph}\%$ for the graph alone and $\slnum{e8-R0.25-ideal}\%$ for the ideal rule (Figure~\ref{fig:sublinear_threshold}(c)). As predicted by the $\theta_{\min}$ dependence in \eqref{eqn:local_affinities} and Theorem~\ref{thm:headline_psi}, errors concentrate heavily on low-activity vertices, with $\slnum{e8-level0.4-alg}\%$ mismatch at $\theta=0.4$ versus $\slnum{e8-level1.6-alg}\%$ at $\theta=1.6$. Across $R\le0.8$, where errors are frequent enough to evaluate ratios reliably, our mismatch stays within $\slnum{e8-ratio-max}$ times that of the best fixed weight in the graph run. Appendix~\ref{app:syn_sensitivity} (Figure~\ref{fig:sublinear_refinement} and Table~\ref{tab:models}) confirms that these threshold and error-rate behaviors persist across $q_N$, $N$, margin $c_\tau$, continuous or heavy-tailed activities, and unbalanced community sizes.

\subsection{Comparison with existing methods}\label{sec:num_others}

\begin{figure}[!t]
\centering
\includegraphics[width=\textwidth]{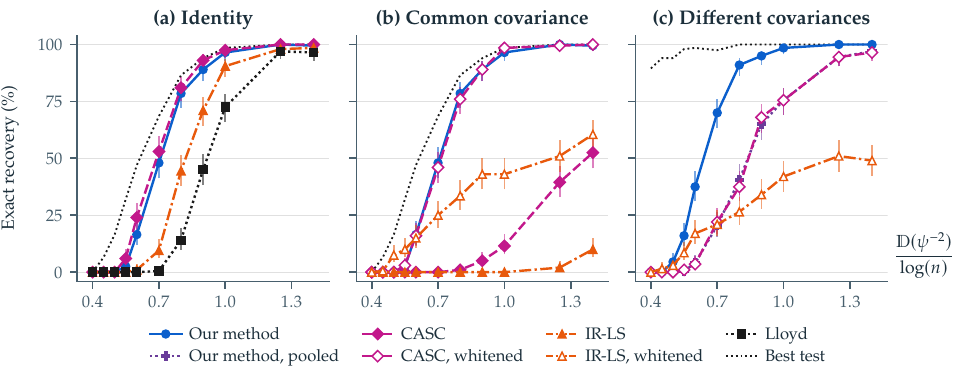}
\caption{Comparison against CASC, IR-LS, and Lloyd's algorithm without labels under $\mathsf S_\psi$ at $\psi=2$ and $d=15$.
\textbf{(a)}~Spherical covariance $\mGamma=\id_d$.
\textbf{(b)}~Anisotropic common covariance with eigenvalues spanning $\frac1{10}$ to $10$ (condition number $100$): CASC and IR-LS on raw (filled) and sample-whitened (open) features; Lloyd's algorithm is omitted.
\textbf{(c)}~Community-specific covariances with the same eigenvalues and independent random orientations ($\kappa_\Gamma=100$): CASC and IR-LS receive whitened features, and ``Our method, pooled'' replaces per-community covariances in Algorithm~\ref{alg:second_refinement} with a pooled covariance.}
\label{fig:sublinear_methods}
\end{figure}

We compare Algorithm~\ref{alg:weighted_recovery_pipeline} without revealed labels against covariate-assisted spectral clustering (CASC) \citep{fusionBinkiewicz2017}, iterative likelihood refinement for the CSBM (IR-LS) \citep{Braun2022IterativeCSBM}, and Lloyd's algorithm on features alone across three covariance geometries (Figure~\ref{fig:sublinear_methods}).

\paragraph{Spherical covariance.}
When $\mGamma=\id_d$ (Figure~\ref{fig:sublinear_methods}(a)), CASC avoids estimating a $d\times d$ covariance matrix and achieves the highest exact-recovery rate at every $R$, with its advantage over our method widening as $d$ grows from $15$ to $200$; Appendix~\ref{app:syn_more} reports exact gaps across $d$ and additional comparisons under $\mathsf W_\psi$.

\paragraph{Anisotropic common covariance.}
Under an anisotropic common covariance of condition number $100$ (Figure~\ref{fig:sublinear_methods}(b)), spherical methods degrade sharply on raw features: at $R=1$, our method achieves $\slnum{om-C-R1-alg}\%$ exact recovery, versus $\slnum{om-C-R1-casc}\%$ for raw CASC and $\slnum{om-C-R1-lloyd_features}\%$ for Lloyd's algorithm. Pre-whitening features by their overall sample covariance restores CASC to $\slnum{om-C-R1-whitened-casc}\%$, within $\slnum{om-C-white-gap}$ percentage points of our method across all $R$. In this geometry, our advantage over CASC is therefore affine invariance without manual preprocessing.

\paragraph{Community-specific covariances.}
When communities have differently oriented covariances (Figure~\ref{fig:sublinear_methods}(c)), no single global whitening aligns all communities. At $R=0.8$, our method reaches $\slnum{oc-R0.8-alg}\%$ exact recovery, compared with $\slnum{oc-R0.8-whitened-casc}\%$ for whitened CASC, the strongest baseline, and $\slnum{oc-R0.8-pooled}\%$ for the pooled second-refinement ablation ``Our method, pooled'', which nearly coincides with CASC. The gain thus comes directly from estimating community-specific covariances in Algorithm~\ref{alg:second_refinement}, while pooling during Algorithm~\ref{alg:first_refinement} costs nothing here: using separate covariances from round one yields $\slnum{fr-R-d-0.8-S}\%$ (Table~\ref{tab:first} in Appendix~\ref{app:syn_more}).


\section{Conclusion}\label{sec:discussion}

We studied community recovery in the Degree-Corrected Contextual Stochastic Block Model under unknown community centers, community-specific covariances, unobserved vertex activities, and general sub-Gaussian noise with unknown tail parameter $\psi\ge1$. Moving beyond Gaussianity fundamentally alters the statistical landscape: features alone cannot identify the communities at any separation, creating a supervision barrier of order $\log_K(d)$ revealed labels or graph edges in total (Theorem~\ref{thm:teacher_dichotomy}). Once a sparse graph or revealed labels resolve this ambiguity, Algorithm~\ref{alg:weighted_recovery_pipeline} refines the partition jointly across both views and calibrates the relative feature weight from the data without knowing $\psi$ or the vertex activities. Under the assumptions of Corollary~\ref{cor:minimax}, it attains exact recovery without labels above the sharp threshold $\D(\psi^{-2})=\log(n)$ and achieves the exponential mismatch rate $\exp\{-(1-o(1))\D(\psi^{-2})\}$ below it once enough labels are revealed (Theorem~\ref{thm:pipeline_recovery}).

Matching information-theoretic lower bounds show that neither this threshold nor this error exponent can be improved in the worst case over $\mathcal H_\psi$, even by an oracle that knows the exact noise law, all parameters, and every vertex's activity (Theorem~\ref{thm:headline_psi} and Corollary~\ref{cor:minimax}). In the worst case, heavier sub-Gaussian tails retain exactly a fraction $\psi^{-2}$ of the linear feature divergence and erase gains from covariance differences, yet adapting to unknown tails via Algorithm~\ref{alg:weighted_recovery_pipeline} is asymptotically costless. Together with our numerical experiments in Section~\ref{sec:numerical}, these results demonstrate that principled, data-driven fusion of networks and non-Gaussian features reliably succeeds even when neither source alone suffices.

\subsection*{Acknowledgments}
Part of the research was conducted during HXW's visit to UC Davis in October 2026, and during his visit to UCSD in December 2026. The authors acknowledge support from Xiucai Ding and Ioana Dumitriu.

\subsection*{Declaration of AI Usage}
During the preparation of this manuscript, the authors used Claude/ChatGPT/Gemini to assist in literature search, proofreading and revising, generating synthetic data, and preparing figures and tables. The authors took full responsibility for the content of the manuscript.

\printbibliography

@inproceedings{Abbe2015CommunityDI,
  title={Community Detection in General Stochastic Block Models: Fundamental Limits and Efficient Algorithms for Recovery},
  author={Abbe, Emmanuel and Sandon, Colin},
  booktitle={2015 IEEE 56th Annual Symposium on Foundations of Computer Science (FOCS)},
  pages={670--688},
  year={2015},
  publisher={IEEE}
}

@article{Abbe2016ExactRI,
  title={Exact recovery in the stochastic block model},
  author={Abbe, Emmanuel and Bandeira, Afonso S and Hall, Georgina},
  journal={IEEE Transactions on Information Theory},
  volume={62},
  number={1},
  pages={471--487},
  year={2016},
  publisher={IEEE}
}

@article{Abbe2018CommunityDA,
  author  = {Emmanuel Abbe},
  title   = {Community Detection and Stochastic Block Models: Recent Developments},
  journal = {Journal of Machine Learning Research},
  year    = {2018},
  volume  = {18},
  number  = {177},
  pages   = {1--86},
  url     = {http://jmlr.org/papers/v18/16-480.html}
}

@article{Abbe2022LPT,
    title={An {$\ell_p$} theory of {PCA} and spectral clustering},
    author={Abbe, Emmanuel and Fan, Jianqing and Wang, Kaizheng},
    journal={The Annals of Statistics},
    volume={50},
    number={4},
    pages={2359--2385},
    year={2022},
    publisher={Institute of Mathematical Statistics},
    doi={10.1214/22-AOS2196},
    url={https://doi.org/10.1214/22-AOS2196}
}

@inproceedings{Deshpande2018ContextualSB,
    title={Contextual stochastic block models},
    author={Deshpande, Yash and Sen, Subhabrata and Montanari, Andrea and Mossel, Elchanan},
    booktitle={Advances in Neural Information Processing Systems},
    volume={31},
    pages={8581--8593},
    year={2018}
}

@article{Dumitriu2023OptimalHSBM,
  title={Optimal and exact recovery on the general nonuniform {Hypergraph Stochastic Block Model}},
  author={Dumitriu, Ioana and Wang, Hai-Xiao},
  journal={The Annals of Statistics},
  volume={54},
  number={1},
  pages={48--73},
  year={2026},
  publisher={Institute of Mathematical Statistics},
  doi={10.1214/25-AOS2524},
  url={https://doi.org/10.1214/25-AOS2524}
}

@misc{Wang2026RegularizedSparse,
  title={Concentration of Regularized Sparse Random Matrices: Spectral Edge Bounds via Nonbacktracking Operators},
  author={Wang, Hai-Xiao},
  howpublished={arXiv preprint arXiv:2609.26615},
  year={2026},
  url={https://arxiv.org/abs/2609.26615}
}

@article{Feige2005SpectralTA,
  title={Spectral techniques applied to sparse random graphs},
  author={Feige, Uriel and Ofek, Eran},
  journal={Random Structures \& Algorithms},
  volume={27},
  number={2},
  pages={251--275},
  year={2005},
  publisher={Wiley Online Library}
}

@article{Gao2017AchievingOM,
  title={Achieving optimal misclassification proportion in stochastic block models},
  author={Gao, Chao and Ma, Zongming and Zhang, Anderson Y. and Zhou, Harrison H.},
  journal={Journal of Machine Learning Research},
  volume={18},
  number={60},
  pages={1--45},
  year={2017},
  publisher={JMLR.org}
}

@article{Gao2018CommunityDI,
    author = {Chao Gao and Zongming Ma and Anderson Y. Zhang and Harrison H. Zhou},
    title = {Community detection in degree-corrected block models},
    volume = {46},
    journal = {The Annals of Statistics},
    number = {5},
    publisher = {Institute of Mathematical Statistics},
    pages = {2153--2185},
    year = {2018},
    doi = {10.1214/17-AOS1615},
    URL = {https://doi.org/10.1214/17-AOS1615}
}

@article{Karrer2011StochasticBM,
  title={Stochastic blockmodels and community structure in networks},
  author={Karrer, Brian and Newman, Mark E. J.},
  journal={Physical Review E},
  volume={83},
  number={1},
  pages={016107},
  year={2011},
  publisher={APS}
}

@article{Le2017ConcentrationAR,
  title={Concentration and regularization of random graphs},
  author={Le, Can M and Levina, Elizaveta and Vershynin, Roman},
  journal={Random Structures \& Algorithms},
  volume={51},
  number={3},
  pages={538--561},
  year={2017},
  publisher={Wiley Online Library}
}

@article{Lei2015ConsistencyOS,
    author = {Jing Lei and Alessandro Rinaldo},
    title = {Consistency of spectral clustering in stochastic block models},
    volume = {43},
    journal = {The Annals of Statistics},
    number = {1},
    publisher = {Institute of Mathematical Statistics},
    pages = {215--237},
    year = {2015},
    doi = {10.1214/14-AOS1274},
    URL = {https://doi.org/10.1214/14-AOS1274}
}

@article{Lu2020ContextualSB,
  author={Lu, Chen and Sen, Subhabrata},
  title={Contextual Stochastic Block Model: Sharp Thresholds and Contiguity},
  journal={Journal of Machine Learning Research},
  volume={24},
  number={54},
  pages={1--34},
  year={2023},
  url={https://jmlr.org/papers/v24/20-1419.html}
}

@article{Ma2023CommunityDI,
  author={Ma, Zongming and Nandy, Sagnik},
  title={Community Detection With Contextual Multilayer Networks},
  journal={IEEE Transactions on Information Theory},
  volume={69},
  number={5},
  pages={3203--3239},
  year={2023},
  publisher={IEEE},
  doi={10.1109/TIT.2023.3238352},
  url={https://doi.org/10.1109/TIT.2023.3238352}
}

@misc{lu2016statistical,
  title={Statistical and computational guarantees of {Lloyd's} algorithm and its variants},
  author={Lu, Yu and Zhou, Harrison H.},
  howpublished={arXiv preprint arXiv:1612.02099},
  year={2016},
  url={https://arxiv.org/abs/1612.02099}
}

@article{davis2025clustering,
  title={Clustering a mixture of {Gaussians} with unknown covariance},
  author={Davis, Damek and Diaz, Mateo and Wang, Kaizheng},
  journal={Bernoulli},
  volume={31},
  number={3},
  pages={2105--2126},
  year={2025},
  publisher={Bernoulli Society for Mathematical Statistics and Probability}
}

@article{Mossel2016ConsistencyTF,
  title={Consistency thresholds for the planted bisection model},
  author={Mossel, Elchanan and Neeman, Joe and Sly, Allan},
  journal={Electronic Journal of Probability},
  volume={21},
  number={21},
  pages={1--24},
  year={2016}
}

@inproceedings{QinRohe2013Regularized,
  author = {Qin, Tai and Rohe, Karl},
  title = {Regularized spectral clustering under the degree-corrected stochastic blockmodel},
  booktitle = {Advances in Neural Information Processing Systems},
  volume = {26},
  pages = {3120--3128},
  year = {2013}
}

@misc{Arts2026Threshold,
  author = {Arts, Lucie},
  title = {A threshold constant for exact community recovery in the degree-corrected {Poisson} stochastic block model},
  howpublished = {arXiv preprint arXiv:2609.15793},
  year = {2026},
  url = {https://arxiv.org/abs/2609.15793}
}

@book{Vershynin2018HighDP,
    address={Cambridge},
    series={Cambridge Series in Statistical and Probabilistic Mathematics},
    title={High-Dimensional Probability: An Introduction with Applications in Data Science},
    publisher={Cambridge University Press},
    author={Vershynin, Roman},
    year={2018}
}

@inproceedings{Yun2016OptimalCR,
    title={Optimal cluster recovery in the labeled stochastic block model},
    author={Yun, Se-Young and Prouti{\`e}re, Alexandre},
    booktitle={Advances in Neural Information Processing Systems},
    volume={29},
    pages={965--973},
    year={2016}
}

@article{Zhang2016MinimaxRO,
  title={Minimax rates of community detection in stochastic block models},
  author={Zhang, Anderson Y and Zhou, Harrison H},
  journal={The Annals of Statistics},
  volume={44},
  number={5},
  pages={2252--2280},
  year={2016},
  publisher={Institute of Mathematical Statistics}
}

@article{loffler2021optimality,
  title={Optimality of spectral clustering in the {Gaussian} mixture model},
  author={L{\"o}ffler, Matthias and Zhang, Anderson Y. and Zhou, Harrison H.},
  journal={The Annals of Statistics},
  volume={49},
  number={5},
  pages={2506--2530},
  year={2021},
  publisher={Institute of Mathematical Statistics}
}

@inproceedings{wang2024optimalexact,
  author={Wang, Hai-Xiao and Wang, Zhichao},
  title={Optimal Exact Recovery in Semi-Supervised Learning: A Study of Spectral Methods and Graph Convolutional Networks},
  booktitle={Proceedings of the 41st International Conference on Machine Learning},
  series={Proceedings of Machine Learning Research},
  volume={235},
  pages={51614--51649},
  year={2024},
  publisher={PMLR},
  url={https://proceedings.mlr.press/v235/wang24bt.html}
}

@article{fusionBinkiewicz2017,
 author={Binkiewicz, Norbert and Vogelstein, Joshua T. and Rohe, Karl},
 title={Covariate-assisted spectral clustering}, journal={Biometrika},
 volume={104},number={2},pages={361--377},year={2017},doi={10.1093/biomet/asx008},
 url={https://doi.org/10.1093/biomet/asx008}}

@article{Ndaoud2022Sharp,
  author={Ndaoud, Mohamed},
  title={Sharp optimal recovery in the two component {Gaussian} mixture model},
  journal={The Annals of Statistics},
  year={2022},
  volume={50},
  number={4},
  pages={2096--2126},
  doi={10.1214/22-AOS2178},
  url={https://doi.org/10.1214/22-AOS2178}
}

@misc{HuangGu2026CovarianceProjection,
  author={Huang, Chengzhu and Gu, Yuqi},
  title={Covariance Projected Spectral Clustering for High-Dimensional Anisotropic Mixtures: Practical Algorithm and Optimal Rates},
  howpublished={arXiv preprint arXiv:2502.02580},
  year={2026},
  url={https://arxiv.org/abs/2502.02580}
}

@article{AragamDanXingRavikumar2020,
  author={Aragam, Bryon and Dan, Chen and Xing, Eric P. and Ravikumar, Pradeep},
  title={Identifiability of nonparametric mixture models and {B}ayes optimal clustering},
  journal={The Annals of Statistics},
  volume={48},
  number={4},
  pages={2277--2302},
  year={2020},
  doi={10.1214/19-AOS1887}
}

@article{CastelliCover1995,
  author={Castelli, Vittorio and Cover, Thomas M.},
  title={On the exponential value of labeled samples},
  journal={Pattern Recognition Letters},
  volume={16},
  number={1},
  pages={105--111},
  year={1995},
  doi={10.1016/0167-8655(94)00074-D}
}

@article{CastelliCover1996,
  author={Castelli, Vittorio and Cover, Thomas M.},
  title={The relative value of labeled and unlabeled samples in pattern recognition with an unknown mixing parameter},
  journal={IEEE Transactions on Information Theory},
  volume={42},
  number={6},
  pages={2102--2117},
  year={1996},
  doi={10.1109/18.556600}
}

@inproceedings{DanEtAl2018SSL,
  author={Dan, Chen and Leqi, Liu and Aragam, Bryon and Ravikumar, Pradeep and Xing, Eric P.},
  title={The Sample Complexity of Semi-Supervised Learning with Nonparametric Mixture Models},
  booktitle={Advances in Neural Information Processing Systems},
  volume={31},
  year={2018}
}

@misc{JanaFanKulkarni2024,
  author={Jana, Soham and Fan, Jianqing and Kulkarni, Sanjeev},
  title={A provable initialization and robust clustering method for general mixture models},
  howpublished={arXiv preprint arXiv:2401.05574},
  year={2024},
  url={https://arxiv.org/abs/2401.05574}
}

@inproceedings{Jin2025ContextualLSBM,
  author={Jin, Dian and Zhang, Yuqian and Zhang, Qiaosheng},
  title={Community Detection for {Contextual-LSBM}: Theoretical Limitations of Misclassification Rate and Efficient Algorithms},
  booktitle={2025 IEEE International Symposium on Information Theory (ISIT)},
  pages={1--6},
  year={2025},
  publisher={IEEE},
  doi={10.1109/ISIT63088.2025.11195306},
  url={https://doi.org/10.1109/ISIT63088.2025.11195306}
}

@inproceedings{Braun2022IterativeCSBM,
  author={Braun, Guillaume and Tyagi, Hemant and Biernacki, Christophe},
  title={An iterative clustering algorithm for the {Contextual Stochastic Block Model} with optimality guarantees},
  booktitle={Proceedings of the 39th International Conference on Machine Learning},
  series={Proceedings of Machine Learning Research},
  volume={162},
  pages={2257--2291},
  year={2022},
  publisher={PMLR},
  url={https://proceedings.mlr.press/v162/braun22a.html}
}

@inproceedings{Dreveton2023Bregman,
  author={Dreveton, Maximilien and Fernandes, Felipe Schreiber and Figueiredo, Daniel R.},
  title={Exact recovery and {Bregman} hard clustering of node-attributed {Stochastic Block Model}},
  booktitle={Advances in Neural Information Processing Systems},
  volume={36},
  pages={37827--37848},
  year={2023},
  doi={10.52202/075280-1647},
  url={https://proceedings.neurips.cc/paper_files/paper/2023/hash/770b3ecb70147a2d2f18d2964fafcdd5-Abstract.html}
}

@misc{Asadi2026DataBlock,
  author={Asadi, Amir R. and Davoodi, Akbar and Javadi, Ramin and Parvaresh, Farzad},
  title={Exact Recovery in the {Data Block Model}},
  howpublished={arXiv preprint arXiv:2602.05852},
  year={2026},
  url={https://arxiv.org/abs/2602.05852}
}

@article{SaadNosratinia2018SideInformation,
  author={Saad, Hussein and Nosratinia, Aria},
  title={Community Detection With Side Information: Exact Recovery Under the {Stochastic Block Model}},
  journal={IEEE Journal of Selected Topics in Signal Processing},
  volume={12},
  number={5},
  pages={944--958},
  year={2018},
  doi={10.1109/JSTSP.2018.2834874},
  url={https://doi.org/10.1109/JSTSP.2018.2834874}
}

@misc{Gong2026FundamentalLimits,
  author={Gong, Shuyang and Huang, Dong and Li, Zhangsong},
  title={Fundamental Limits of Community Detection in Contextual Multi-Layer {Stochastic Block Models}},
  howpublished={arXiv preprint arXiv:2602.08173},
  year={2026},
  url={https://arxiv.org/abs/2602.08173}
}

@inproceedings{ChenZhang2024Anisotropic,
  author={Chen, Xin and Zhang, Anderson Ye},
  title={Achieving Optimal Clustering in {Gaussian} Mixture Models with Anisotropic Covariance Structures},
  booktitle={Advances in Neural Information Processing Systems},
  volume={37}, year={2024},
  url={https://proceedings.neurips.cc/paper_files/paper/2024/hash/ce26d21662c979d515164b416d4571fe-Abstract-Conference.html}
}

@article{KanadeMosselSchramm2016Labeled,
  author={Kanade, Varun and Mossel, Elchanan and Schramm, Tselil},
  title={Global and Local Information in Clustering Labeled Block Models},
  journal={IEEE Transactions on Information Theory},
  volume={62}, number={10}, pages={5906--5917}, year={2016},
  doi={10.1109/TIT.2016.2516564},
  url={https://doi.org/10.1109/TIT.2016.2516564}
}

@inproceedings{MosselXu2016LocalSide,
  author={Mossel, Elchanan and Xu, Jiaming},
  title={Local Algorithms for Block Models with Side Information},
  booktitle={Proceedings of the 2016 ACM Conference on Innovations in Theoretical Computer Science},
  pages={71--80}, year={2016}, publisher={ACM},
  doi={10.1145/2840728.2840749},
  url={https://doi.org/10.1145/2840728.2840749}
}

@misc{CaiLiangRakhlin2016PartiallyLabeled,
  author={Cai, T. Tony and Liang, Tengyuan and Rakhlin, Alexander},
  title={Inference via Message Passing on Partially Labeled Stochastic Block Models},
  howpublished={arXiv preprint arXiv:1603.06923},
  year={2016},
  url={https://arxiv.org/abs/1603.06923}
}

@inproceedings{GaudioJoshi2025SideInformation,
  author={Gaudio, Julia and Joshi, Nirmit},
  title={Exact Community Recovery under Side Information: Optimality of Spectral Algorithms},
  booktitle={International Conference on Learning Representations},
  year={2025},
  url={https://proceedings.iclr.cc/paper_files/paper/2025/hash/4a90cfc130d4f37ecb99f90c3fba9d66-Abstract-Conference.html}
}

@article{ZhangLevinaZhu2016NodeFeatures,
  author={Zhang, Yuan and Levina, Elizaveta and Zhu, Ji},
  title={Community detection in networks with node features},
  journal={Electronic Journal of Statistics},
  volume={10}, number={2}, pages={3153--3178}, year={2016},
  doi={10.1214/16-EJS1206},
  url={https://doi.org/10.1214/16-EJS1206}
}

@article{GaoZhang2022Iterative,
  author={Gao, Chao and Zhang, Anderson Y.},
  title={Iterative algorithm for discrete structure recovery},
  journal={The Annals of Statistics},
  volume={50}, number={2}, pages={1066--1094}, year={2022},
  doi={10.1214/21-AOS2140},
  url={https://doi.org/10.1214/21-AOS2140}
}

@inproceedings{DrevetonEtAl2024UniversalLower,
  author={Dreveton, Maximilien and G{\"o}zeten, Alperen and Grossglauser, Matthias and Thiran, Patrick},
  title={Universal Lower Bounds and Optimal Rates: Achieving Minimax Clustering Error in Sub-Exponential Mixture Models},
  booktitle={Proceedings of Thirty Seventh Conference on Learning Theory},
  series={Proceedings of Machine Learning Research},
  volume={247}, pages={1451--1485}, year={2024}, publisher={PMLR},
  url={https://proceedings.mlr.press/v247/dreveton24a.html}
}

@article{BickelLevina2004Fisher,
  author={Bickel, Peter J. and Levina, Elizaveta},
  title={Some theory for {Fisher's} linear discriminant function, `naive {Bayes}', and some alternatives when there are many more variables than observations},
  journal={Bernoulli},
  volume={10}, number={6}, pages={989--1010}, year={2004},
  doi={10.3150/bj/1106314847},
  url={https://doi.org/10.3150/bj/1106314847}
}

@article{DobribanWager2018Ridge,
  author={Dobriban, Edgar and Wager, Stefan},
  title={High-dimensional asymptotics of prediction: Ridge regression and classification},
  journal={The Annals of Statistics},
  volume={46}, number={1}, pages={247--279}, year={2018},
  doi={10.1214/17-AOS1549},
  url={https://doi.org/10.1214/17-AOS1549}
}

@article{WangJiang2018RLDA,
  author={Wang, Cheng and Jiang, Binyan},
  title={On the dimension effect of regularized linear discriminant analysis},
  journal={Electronic Journal of Statistics},
  volume={12}, number={2}, pages={2709--2742}, year={2018},
  doi={10.1214/18-EJS1469},
  url={https://doi.org/10.1214/18-EJS1469}
}

@article{JuditskyNemirovski2016Affine,
  author = {Juditsky, Anatoli and Nemirovski, Arkadi},
  title = {Hypothesis Testing via Affine Detectors},
  journal = {Electronic Journal of Statistics},
  volume = {10},
  number = {2},
  pages = {2204--2242},
  year = {2016},
  doi = {10.1214/16-EJS1170},
  url = {https://doi.org/10.1214/16-EJS1170}
}

@inproceedings{BlumMitchell1998CoTraining,
  author={Blum, Avrim and Mitchell, Tom},
  title={Combining Labeled and Unlabeled Data with Co-Training},
  booktitle={Proceedings of the Eleventh Annual Conference on Computational Learning Theory (COLT)},
  pages={92--100},
  year={1998},
  publisher={ACM},
  doi={10.1145/279943.279962}
}

@article{YakowitzSpragins1968,
  author={Yakowitz, Sidney J. and Spragins, John D.},
  title={On the Identifiability of Finite Mixtures},
  journal={The Annals of Mathematical Statistics},
  volume={39},
  number={1},
  pages={209--214},
  year={1968}
}

@article{Hoeffding1963,
  author={Hoeffding, Wassily},
  title={Probability Inequalities for Sums of Bounded Random Variables},
  journal={Journal of the American Statistical Association},
  volume={58},
  number={301},
  pages={13--30},
  year={1963}
}

@inproceedings{Zhou2004LocalGlobal,
  author={Zhou, Dengyong and Bousquet, Olivier and Lal, Thomas N. and Weston, Jason and Sch{\"o}lkopf, Bernhard},
  title={Learning with Local and Global Consistency},
  booktitle={Advances in Neural Information Processing Systems},
  volume={16},
  pages={321--328},
  year={2004}
}

@inproceedings{AvrachenkovDreveton2019LabelSpreading,
  author={Avrachenkov, Konstantin and Dreveton, Maximilien},
  title={Almost Exact Recovery in Label Spreading},
  booktitle={Algorithms and Models for the Web Graph ({WAW} 2019)},
  series={Lecture Notes in Computer Science},
  publisher={Springer},
  pages={30--43},
  year={2019},
  doi={10.1007/978-3-030-25070-6_3}
}

@article{AvrachenkovDreveton2025Noisy,
  author={Avrachenkov, Konstantin and Dreveton, Maximilien},
  title={Almost exact recovery in noisy semi-supervised learning},
  journal={Probability in the Engineering and Informational Sciences},
  volume={39},
  number={1},
  pages={1--22},
  year={2025},
  doi={10.1017/S0269964824000135}
}

@article{FriedmanRubin1967,
  author={Friedman, Herman P. and Rubin, Jerrold},
  title={On Some Invariant Criteria for Grouping Data},
  journal={Journal of the American Statistical Association},
  volume={62},
  number={320},
  pages={1159--1178},
  year={1967},
  doi={10.1080/01621459.1967.10500923}
}

@article{ScottSymons1971,
  author={Scott, A. J. and Symons, M. J.},
  title={Clustering Methods Based on Likelihood Ratio Criteria},
  journal={Biometrics},
  volume={27},
  number={2},
  pages={387--397},
  year={1971},
  doi={10.2307/2529003}
}

\clearpage
\appendix
\providecommand{\qedhere}{}
\section{Additional related work}\label{sec:literature}

This appendix complements Section~\ref{sec:related_work} with adjacent literature on side-information SBMs, weak recovery and edge-labeled graphs, and high-dimensional discriminant analysis.

\paragraph{Side-information SBMs and parametric mixtures.}
For mixtures with sub-exponential tails, \citet{DrevetonEtAl2024UniversalLower} establish optimal recovery rates when the parametric noise family is known. For graphs without continuous features, the effect of revealed or noisy node labels has been analyzed by \citet{KanadeMosselSchramm2016Labeled,MosselXu2016LocalSide,SaadNosratinia2018SideInformation,CaiLiangRakhlin2016PartiallyLabeled}, and \citet{GaudioJoshi2025SideInformation} show that spectral methods are optimal for two communities under a general known side-information channel. Unlike those settings, our continuous features have an unknown non-Gaussian law and unknown covariances, so the relative modality weight cannot be computed from a known channel likelihood.

\paragraph{Weak recovery, edge-labeled, and multi-layer graphs.}
Joint criteria combining network edges and node covariates were proposed by \citet{ZhangLevinaZhu2016NodeFeatures}. Detection and weak-recovery thresholds have been studied for sparse CSBMs with Gaussian features \citep{Lu2020ContextualSB} and for multiple networks sharing community structure \citep{Ma2023CommunityDI,Gong2026FundamentalLimits}. Optimal error rates are also known for edge-labeled SBMs \citep{Yun2016OptimalCR} and edge-labeled SBMs augmented with Gaussian mixture features \citep{Jin2025ContextualLSBM}. Our focus here is exact recovery and minimax error exponents in the sparse logarithmic regime under unknown sub-Gaussian noise.

\paragraph{High-dimensional discriminant analysis.}
Conditioned on the true labels of all other vertices, classifying a single vertex from its features reduces to linear or quadratic discriminant analysis \citep{BickelLevina2004Fisher,JuditskyNemirovski2016Affine,DobribanWager2018Ridge,WangJiang2018RLDA}. In our fusion problem, however, the optimal linear discriminant vector $\rvv_{j\ell}(s)=\mGamma_{j\ell}(s)^{-1}\vdelta_{j\ell}$ is coupled to the graph through the shared tilt $s\in(0,1)$ rather than chosen solely from the feature view.

\section{Conventions, notation and standard bounds}\label{app:conventions}

\subsection{Conventions and constants}

\paragraph*{Partitions and events.}
Statements about \emph{every} partition with few errors include partitions that depend on all the data. The \emph{true names} of the groups are those for which errors are counted without a permutation. For a partition $\widehat{\rvy}$ of $[N]$, put
\[
 \gM(\widehat{\rvy})\coloneqq\{v\in[N]:\widehat{\evy}_v\ne\evy_v\},
 \qquad
 \eta(\widehat{\rvy})\coloneqq\eta(\widehat{\rvy};[N])=|\gM(\widehat{\rvy})|/N,
 \qquad
 \rD_{v,\gM}\coloneqq\sum_{u\in\gM}A_{vu}
\]
for the error set, error share, and number of neighbors of $v$ in any vertex set $\gM$. Many events below hold outside probability $CN^{-\nu}$; since $\nu>0$ is arbitrary, a union over at most $N^C$ events costs only a larger $\nu$. In Parts~II and~III, \emph{for all large $N$} means $N\ge N_\ast(\nu,\psi)$, $\mathscr S_N$ consists of $[N]$ and $[N]\setminus\{v\}$ ($v\in[N]$), and proofs work on two events of probability at least $1-CN^{-\nu}$ each: $\mathcal E_{\rm A}$ (Lemma~\ref{lem:model_noise_event}, controlling graph degrees, spectral noise, and community volumes) and $\mathcal E_{\rm X}$ (Appendix~\ref{app:noise_bounds}, controlling feature noise sums and scatter uniformly over sets).

\paragraph*{Graph.}
For a finite family
$U=((\evy_u,\theta_u))_u$ of labels and activities, write
$\vol_a(U)\coloneqq\sum_{u:\,\evy_u=a}\theta_u$ for the total activity of community
$a$, $\vol_a(\gS)\coloneqq\sum_{v\in\gS\cap\gV_a}\theta_v$ for a vertex set $\gS$, and
\begin{equation}\label{eqn:maximal_edge_probability}
 P_-\coloneqq\theta_{\min}^2P_{\min},\qquad P_+\coloneqq\theta_{\max}^2P_{\max},
 \qquad Q_+\coloneqq P_+\frac{q_N}{N-1}.
\end{equation}
All edge probabilities lie between $P_-q_N/(N-1)$ and $Q_+$. Let $\mM_{\rm A}\in\R^{N\times N}$ be the matrix with entries $(\mM_{\rm A})_{uv}\coloneqq\theta_u\theta_vQ_{\evy_u\evy_v}$ (including the diagonal), which has rank at most $K$.

\paragraph*{Constants.}
Recall $\delta_N=\sqrt{(d+\log N)/N}$. The
\emph{model constants} are $K$, $c_0$, $\mP$, the laws $\Pi_k$ (in particular
$\theta_{\min}$ and $\theta_{\max}$), $\kappa_\Gamma$, the
constants of Assumptions~\ref{ass:graph_regime} and~\ref{ass:recovery}(i), the constant $c_\tau$ of the margin $\tau_N$, and the constant in $n\ge cN$ where this is assumed.
The generic constants $c,C,c_\nu,C_\nu,C_\nu^\circ,C_\varepsilon$ may change from line to line (their subscripts and superscripts indicate their dependencies); all other named constants keep their values.
\begin{center}
\footnotesize
\begin{tabular}{@{}lll@{}}
\toprule
Constant & May depend on & Remark\\
\midrule
$c$, $C$; $c_\nu$, $C_\nu$ & model constants, $\psi$; also $\nu$ & generic\\
$C_\varepsilon$ & model constants, $\psi$, $\varepsilon$ & generic\\
$C_\nu^\circ$ & model constants, $\nu$ & generic\\
$N_\ast(\nu,\psi)$ & all of these, and the sequence $d$ & smallest $N$ in a statement\\
\midrule
$c_\rho$; $\rho_{\rm X}$ & model constants, $\nu$; also $\psi$ & \eqref{eqn:eta_zero}\\
$\rho_{\rm A}$, $C_{\rm A}$ & graph model constants & Lemmas~\ref{lem:partition_pathwise}, \ref{lem:fus_graph}\\
$c_P$, $\lambda_P$, $\varepsilon_0$ & $\mP$, $(\alpha_k)$, the laws $\Pi_k$ & graph-score constants, \eqref{eqn:fus_constants}\\
$C_0$ & model constants, $\nu$, $\psi$ & smallest $q_N$; without $\psi$ in Appendices~\ref{app:algorithm_details}, \ref{app:tools}\\
$\rho_\ast$, $C_1$, $c_1$ & model constants, $\nu$, $\psi$ & Proposition~\ref{prop:oa_first}\\
$C_{\rm Z}$ & model constants, $\nu$, $\psi$ & Lemma~\ref{lem:refine_count}\\
$C_{\rm X}$, $C_\Delta$, $c_\Delta$ & model constants, $\nu$ & Lemma~\ref{lem:feature_score}\\
$C$, $q_{\rm LS}$, $C_{\rm LS}$, $N_{\rm LS}$ & graph model constants & Proposition~\ref{prop:ls_start}, Appendix~\ref{app:ls_proof}\\
\bottomrule
\end{tabular}
\end{center}

\begin{lemma}[Affine invariance]\label{lem:affine}
Fix $\mA$, $\rvy_{\rm L}$ and the algorithmic randomness, and
replace every $\rvx_v$ by $\mL\rvx_v+\rvt$ with $\mL\in\R^{d\times d}$
invertible and $\rvt\in\R^d$. Then every partition, tilt and weight
computed by Algorithm~\ref{alg:weighted_recovery_pipeline}
and by the procedures of
Propositions~\ref{thm:gaussian_identifiability} and~\ref{prop:labels_suffice} is
unchanged.
\end{lemma}

\begin{proof}[Proof of Lemma~\ref{lem:affine}]
The steps that use the graph alone are unchanged. For a fixed partition, sample
means become $\mL\widehat\rvmu+\rvt$, and every sample or pooled
covariance $\widehat{\mGamma}$ becomes $\mL\widehat{\mGamma}\mL^\sT$.
This preserves singularity, the order of the determinants in
\eqref{eqn:feature_start}, and all products $\rva^\sT\widehat{\mGamma}^{-1}\rvb$
and $\rva^\sT\widehat{\mGamma}^{-1}\widehat{\mGamma}'\widehat{\mGamma}^{-1}\rvb$
in which $\rva,\rvb$ are differences of features and means. The feature scores \eqref{eqn:raw_graph_score} and the rule \eqref{eqn:label_start},
the estimates $\widehat F_{j\ell}$, and the feature contrasts
\eqref{eqn:sg_score} use the features only through such products. Induction over the steps
completes the proof.
\end{proof}

The class $\mathcal H_\psi$, Assumption~\ref{ass:cov_ratios}, and the divergences
of Section~\ref{sec:divergences} are preserved by these transformations as well.
We may therefore work in \emph{whitened coordinates}, in which
$\overline{\mGamma}=\id_d$. There
$\kappa_\Gamma^{-1}\id_d\preceq\mGamma_k\preceq\kappa_\Gamma\id_d$ for every
$k\in[K]$, and $\|\vdelta_{j\ell}\|=\Delta_{j\ell}\le\Delta_{\max}$. Part~II and Appendix~\ref{app:fit} use these coordinates, and there $\bm\zeta_v\coloneqq\rvx_v-\rvmu_{\evy_v}=\mGamma_{\evy_v}^{1/2}\rvz_v$.

\subsection{Standard inequalities}

\begin{lemma}[Hoeffding's inequality {\cite{Vershynin2018HighDP}}]\label{lem:hoeffding}
If $X_1,\ldots,X_L\in[0,1]$ are independent, then
$\P(|\sum_{v=1}^L(X_v-\E X_v)|\ge x)\le2\exp(-2x^2/L)$ for every $x>0$.
\end{lemma}

\begin{lemma}[Chernoff's inequalities, {\cite[Theorem~2.3.1 and Exercise~2.3.2]{Vershynin2018HighDP}}]\label{lem:chernoff_basic}
Let $S$ be a sum of independent Bernoulli variables, or the number of marked elements in a sample drawn uniformly
without replacement from a finite set, and let $\mu=\E S$. Then $\P(S\ge x)\le e^{-\mu}(e\mu/x)^x$ for $x>\mu$ and
$\P(S\le x)\le e^{-\mu}(e\mu/x)^x$ for $0<x<\mu$. In particular, if $\mu\le\mu'$, $x\ge0$ and
$k=\lceil\max\{e^2\mu',x\}\rceil\ge1$, then $\P(S\ge k)\le e^{-k}\le e^{-x}$.
\end{lemma}

\begin{proof}
For the sample without replacement, $\E e^{\lambda S}$ is at most the value for a sample with replacement for every real $\lambda$ \citep[Theorem~4]{Hoeffding1963}, and the proof for independent variables applies. The last claim follows from $(e\mu'/k)^{k}\le e^{-k}$.
\end{proof}

\subsection{Bounds on the exponent of the graph}\label{app:exponents}

\begin{lemma}[Exponent of the edges of one vertex]\label{lem:graph_exponents}
Under Assumptions~\ref{ass:communities} and~\ref{ass:graph_regime}, for every $j\ne\ell$ and $s\in[0,1]$, the affinity $h_{j\ell}$ satisfies $1-h_{j\ell}(s)+|h_{j\ell}'(s)|\le C\,\indi{\mP_{j,:}\ne\mP_{\ell,:}}$ and
\begin{equation}\label{eqn:graph_divergence_bounds}
 1-h_{j\ell}(\tfrac12)=\frac12\sum_{k=1}^K\alpha_k\overline\theta_k\bigl(\sqrt{P_{jk}}-\sqrt{P_{\ell k}}\bigr)^2 .
\end{equation}
Let $\theta\in[\theta_{\min},\theta_{\max}]$, and let $U=((\evy_u,\theta_u))_u$ be a
family of at most $N$ labels and activities with
$\max_a|\vol_a(U)-N\alpha_a\overline\theta_a|\le\delta N$, $\delta\in[0,1]$. The
Chernoff exponent of the edges from a vertex of activity $\theta$ to $U$,
\begin{equation}\label{eqn:bernoulli_affinity}
 G_{j\ell}^{(\theta,U)}(s)\coloneqq-\sum_u\log\Bigl\{p_{j,u}^sp_{\ell,u}^{1-s}
 +(1-p_{j,u})^s(1-p_{\ell,u})^{1-s}\Bigr\},
 \qquad p_{k,u}\coloneqq\theta\theta_uQ_{k\evy_u},
\end{equation}
satisfies, uniformly in $s\in(0,1)$,
\begin{equation}\label{eqn:graph_count_perturbation}
\begin{aligned}
 \bigl|G_{j\ell}^{(\theta,U)}(s)-\theta q_N\{1-h_{j\ell}(s)\}\bigr|
 +\bigl|(G_{j\ell}^{(\theta,U)})'(s)+\theta q_Nh_{j\ell}'(s)\bigr|
 &\le C\Bigl(\delta+\frac{1+q_N}{N}\Bigr)q_N,\\
 0\le-(G_{j\ell}^{(\theta,U)})''(s)&\le C q_N\,\indi{\mP_{j,:}\ne\mP_{\ell,:}}.
\end{aligned}
\end{equation}
\end{lemma}

\begin{proof}[Proof of Lemma~\ref{lem:graph_exponents}]
Recall from Section~\ref{sec:divergences} that $h_{j\ell}(s)\in[P_{\min},1]$ and $h_{j\ell}(0)=1$. Each summand $P_{jk}^sP_{\ell k}^{1-s}$ has derivative $\log(P_{jk}/P_{\ell k})P_{jk}^sP_{\ell k}^{1-s}$, which is bounded and vanishes when $P_{jk}=P_{\ell k}$; averaging with weights $\alpha_k\overline\theta_k$ gives the first bound, and setting $s=\frac12$ in~\eqref{eqn:local_affinities} gives~\eqref{eqn:graph_divergence_bounds}.

Fix $u$ and write $a=\evy_u$. Since $p_{k,u}=O(q_N/N)=o(1)$, expanding $(1-p_{j,u})^s(1-p_{\ell,u})^{1-s}=1-sp_{j,u}-(1-s)p_{\ell,u}+O(q_N^2/N^2)$ uniformly in $s$ and adding $p_{j,u}^sp_{\ell,u}^{1-s}=\theta\theta_u\frac{q_N}{N-1}P_{ja}^sP_{\ell a}^{1-s}$ yields
\[
 p_{j,u}^sp_{\ell,u}^{1-s}+(1-p_{j,u})^s(1-p_{\ell,u})^{1-s}
 =1-\theta\theta_u\frac{q_N}{N-1}\bigl[sP_{ja}+(1-s)P_{\ell a}-P_{ja}^sP_{\ell a}^{1-s}\bigr]+O(q_N^2/N^2),
\]
with the same $O(q_N^2/N^2)$ remainder after differentiating in $s$. Taking $-\log$ and summing over $u$ gives
\[
 G_{j\ell}^{(\theta,U)}(s)=\theta\frac{q_N}{N-1}\sum_{a=1}^K\vol_a(U)
 \bigl[sP_{ja}+(1-s)P_{\ell a}-P_{ja}^sP_{\ell a}^{1-s}\bigr]+O(q_N^2/N)
\]
and the analogous expression for $(G_{j\ell}^{(\theta,U)})'(s)$. Replacing $\vol_a(U)$ by $(N-1)\alpha_a\overline\theta_a$ costs at most $C(\delta+1/N)q_N$, yielding the first line of~\eqref{eqn:graph_count_perturbation} via~\eqref{eqn:local_affinities}. For the second line, the second derivative of each summand in~\eqref{eqn:bernoulli_affinity} is minus the variance of the edge log-likelihood ratio under the $s$-tilted Bernoulli law. This vanishes if $P_{ja}=P_{\ell a}$; otherwise the tilted edge probability is $O(q_N/N)$, while the log-likelihood ratio is $O(1)$ on an edge and $O(q_N/N)$ on a non-edge, so the variance is $O(q_N/N)$. Summing over $u$ completes the proof.
\end{proof}

\subsection{Degenerate cases and running time}\label{app:rounds}

The following rules complete Algorithms~\ref{alg:weighted_recovery_pipeline} and \ref{alg:start} to~\ref{alg:second_refinement}:
\begin{itemize}[leftmargin=1.5em,itemsep=2pt,topsep=2pt]
\item \emph{Tie-breaking and defaults.} Ties are broken by the smallest index, and in favor of the smallest radius. A vertex whose scores in Algorithm~\ref{alg:label_start} are all zero gets the most frequent label on $\gV_{\rm F}$; in Algorithm~\ref{alg:second_refinement}, $v$ gets community~$1$ if no community wins against all others. If $\overline{\rD}<1$, then $r_{\rm A}\coloneqq N^{-1/2}$ is the only radius in $\mathcal R$; the mean over an empty ball is zero; if $N<\lceil2\log^2N\rceil$, all vertices are seeds. The proofs hold for every tie-breaking and default rule.
\item \emph{Truncation and early stopping.} In \eqref{eqn:raw_block_estimates} and the empirical affinity $\widehat h_{j\ell}(s)$ (Section~\ref{sec:result_adaptation}), $\widehat P_{jk}$ is replaced by $\max\{N^{-3},\widehat P_{jk}\}$ and $\widehat h_{j\ell}(s)$ by $\min\{1,\widehat h_{j\ell}(s)\}$, with $0/0\coloneqq0$ and $0^0\coloneqq1$. Rounds stop at the current partition if any group has fewer than two vertices or if $\widehat{\mGamma}$ (first refinement) or $\widehat{\mGamma}_{j\ell}(s)$ (second refinement) is singular. If this happens at $\widehat{\rvy}^{(1)}$, we set $\widehat{\rvy}^{(2)}(w)\coloneqq\widehat{\rvy}^{(1)}$ for all $w$ and leave $\widehat w$ undefined. On the high-probability events of the proofs, neither truncation nor early stopping is triggered.
\item \emph{Running time.} Each round performs $O(K^2)$ matrix inversions, and each of the two runs executes at most $\lceil\log N\rceil(\lceil\log N\rceil+2)$ rounds, so Algorithm~\ref{alg:weighted_recovery_pipeline} runs in polynomial time.
\end{itemize}

\csbmappendixpart{Part I. Proofs of the results of Section~\ref{sec:main_results}}

\section{Proofs for Section~\ref{sec:need_supervision}: necessity of supervision}\label{app:supervision}

\subsection{Proof of Proposition~\ref{thm:gaussian_identifiability}: Gaussian features suffice}\label{sec:proofs_gaussian}

For a partition $(\widehat{\gV}_k)_{k=1}^K$ of $[N]$ into nonempty groups let $\widehat\rvmu_k$ and $\widehat{\mGamma}$ be the group means and the pooled covariance, as in \eqref{eqn:refine_scatter}. The estimator is the restriction to $\gV_{\rm U}$ of
\begin{equation}\label{eqn:feature_start}
 \widehat{\rvy}^{\rm X}\in\argmin\bigl\{\det\widehat{\mGamma}\ :\
 (\widehat{\gV}_k)_{k=1}^K\ \text{a partition of }[N]\text{ into nonempty groups}\bigr\},
\end{equation}
with ties broken lexicographically; a group with one vertex contributes zero to the pooled covariance. The estimator is affine invariant (Lemma~\ref{lem:affine}), so we may assume $\mGamma=\id_d$.

\begin{proof}[Proof of Proposition~\ref{thm:gaussian_identifiability}]
Write $\rvx_v=\rvmu_{\evy_v}+\rvz_v$. Given $\rvy$, the $\rvz_v$ are i.i.d.\ $\Normal(\bzero,\id_d)$, and $\|\vdelta_{j\ell}\|=\Delta_{j\ell}\ge\Delta$ for $j\ne\ell$. Let $\mZ$ be the $N\times d$ matrix with the rows $\rvz_v^\sT$. We show that for every fixed $\eta\in(0,c_0/4]$, with probability tending to one,
\begin{equation}\label{eqn:feature_start_claim}
 \det\widehat{\mGamma}>\det\widetilde{\mGamma}
 \quad\text{for all partitions that make more than $\eta N$ errors under every permutation of $[K]$,}
\end{equation}
where $\widetilde{\mGamma}$ belongs to the true partition. The proposition follows. Put $\widetilde\eta\coloneqq\min_{\pi\in\mathfrak S_K}\eta(\pi\circ\widehat{\rvy}^{\rm X})$ for the permutation-invariant mismatch of $\widehat{\rvy}^{\rm X}$ on $[N]$. By \eqref{eqn:feature_start_claim}, $\P(\widetilde\eta>\eta)\to0$ for every fixed $\eta$, so $\E\widetilde\eta\to0$. The set $\gV_{\rm U}$ is a uniform subset of $[N]$ and independent of $(\rvy,\mX)$, so the expected mismatch on $\gV_{\rm U}$ under the permutation optimal on $[N]$ is $\E\widetilde\eta$, giving $\E\eta_n\le\E\widetilde\eta$.

\textbf{Step 1. Within-cell scatter.}
For a partition let $\widehat{\gV}_{k,k'}\coloneqq\{v\in\widehat{\gV}_k:\evy_v=k'\}$ be its cells, $\widehat N_{k,k'}$ their sizes, and $\overline\rvx_{k,k'}$ and $\overline\rvz_{k,k'}$ the means of $\rvx_v$ and $\rvz_v$ over a nonempty cell. By the ANOVA decomposition~\eqref{eqn:refine_anova}, $(N-K)\widehat{\mGamma}=\mW^{\rm w}+\mW^{\rm b}$ with
\[
 \mW^{\rm w}\coloneqq\sum_{k,k'}\sum_{v\in\widehat{\gV}_{k,k'}}(\rvz_v-\overline\rvz_{k,k'})(\rvz_v-\overline\rvz_{k,k'})^\sT,
 \qquad
 \mW^{\rm b}\coloneqq\sum_{k,k'}\widehat N_{k,k'}(\overline\rvx_{k,k'}-\widehat\rvmu_k)(\overline\rvx_{k,k'}-\widehat\rvmu_k)^\sT .
\]
We claim that there is $c_K\in(0,1)$, which depends only on $K$, such that with probability tending to one
\begin{equation}\label{eqn:feature_start_event}
 \|\mZ\|_{\op}^2\le2N,\qquad
 \min_{k\in[K]}|\gV_k|\ge\tfrac12c_0N,\qquad
 \mW^{\rm w}\succeq c_KN\,\id_d\ \text{ for all partitions.}
\end{equation}
The first bound is \eqref{eqn:noise_scatter} with $\gS=[N]$, $\psi=1$ and $u=\log N$, because $d=o(N)$. The second is Lemma~\ref{lem:hoeffding}. For the third, condition on $\rvy$ and fix a partition. Then $\mW^{\rm w}=\mZ^\sT\mJ\mZ$, where $\mJ$ is the projection onto the vectors in $\R^N$ whose entries sum to zero over every cell. Its rank $r$ is at least $N-K^2$. For a unit vector $\rvu$, $\rvu^\sT\mW^{\rm w}\rvu$ has the $\chi^2_r$ law. By Markov's inequality for $e^{-\lambda\chi_r^2}$ with $\lambda=\frac12(t^{-1}-1)$, $\P(\chi^2_r\le tr)\le(et)^{r/2}$ for $t\in(0,1)$. Take $t\coloneqq e^{-3}K^{-4}$, so $(et)^{1/2}=e^{-1}K^{-2}$, and a $\rho$-net of the unit sphere with $\rho\coloneqq\sqrt t/4$ and at most $(1+2/\rho)^d$ elements. There are at most $K^N$ partitions. So for large $N$, outside probability
\[
 K^N(1+2/\rho)^d\bigl(e^{-1}K^{-2}\bigr)^{N-K^2}\le K^{2K^2}(1+2/\rho)^de^{-(N-K^2)}\to0,
\]
$\|\mJ\mZ\rvu\|^2\ge t(N-K^2)\ge\frac12tN$ for all partitions and all $\rvu$ in the net. If also $\|\mZ\|_{\op}^2\le2N$, then $\|\mJ\mZ\rvu\|\ge\sqrt{tN/2}-\rho\sqrt{2N}=\sqrt{tN/8}$ for every unit vector $\rvu$. This is the third bound with $c_K=t/8$. From now on we work on the event \eqref{eqn:feature_start_event}.

\textbf{Step 2. The noise alone gains only a constant factor.}
For the true partition, $\mW^{\rm b}=0$ and $\widetilde{\mW}\coloneqq(N-K)\widetilde{\mGamma}$ is the sum of $(\rvz_v-\overline\rvz_{k'})(\rvz_v-\overline\rvz_{k'})^\sT$ over $k'\in[K]$ and $v\in\gV_{k'}$, where $\overline\rvz_{k'}$ is the mean over $\gV_{k'}$. So $\widetilde{\mW}\preceq\mZ^\sT\mZ\preceq2N\id_d$. For any partition,
\[
 \widetilde{\mW}-\mW^{\rm w}=\sum_{k,k'}\widehat N_{k,k'}(\overline\rvz_{k,k'}-\overline\rvz_{k'})(\overline\rvz_{k,k'}-\overline\rvz_{k'})^\sT\succeq0
\]
has rank at most $K^2$, and $\mW^{\rm w}\succeq c_KN\,\id_d\succeq\frac12c_K\widetilde{\mW}$. So $\widetilde{\mW}^{-1/2}\mW^{\rm w}\widetilde{\mW}^{-1/2}$ has at most $K^2$ eigenvalues different from one, and they are at least $\frac12c_K$. Hence
\begin{equation}\label{eqn:feature_start_det}
 \det\mW^{\rm w}\ge(c_K/2)^{K^2}\det\widetilde{\mW} .
\end{equation}

\textbf{Step 3. A wrong partition mixes two communities.}
Suppose that the partition makes more than $\eta N$ errors under every permutation. Then some group contains two cells of size at least $\eta N/K^2$. Otherwise let $f(k)$ be the community with the largest cell in group $k$. The other cells have fewer than $K(K-1)\eta N/K^2<\eta N$ vertices in total. So $f$ is not a permutation, and some $k'\notin f([K])$ has $|\gV_{k'}|<K\eta N/K^2\le\frac14c_0N$, which contradicts \eqref{eqn:feature_start_event}.

\textbf{Step 4. Mixing increases the determinant.}
Let $\widehat{\gV}_{k,k'}$ and $\widehat{\gV}_{k,k''}$ be the two cells of Step~3. For positive $a,b$ and vectors $\rvp,\rvq,\rvc$, $a(\rvp-\rvc)(\rvp-\rvc)^\sT+b(\rvq-\rvc)(\rvq-\rvc)^\sT\succeq\frac{ab}{a+b}(\rvp-\rvq)(\rvp-\rvq)^\sT$, and $\frac{ab}{a+b}\ge\frac12\min\{a,b\}$. So
\[
 \mW^{\rm b}\succeq\frac{\eta N}{2K^2}\,\rvh\rvh^\sT,
 \qquad
 \rvh\coloneqq\overline\rvx_{k,k'}-\overline\rvx_{k,k''}=\vdelta_{k'k''}+\overline\rvz_{k,k'}-\overline\rvz_{k,k''}.
\]
Here $\|\overline\rvz_{k,k'}\|\le \widehat N_{k,k'}^{-1/2}\|\mZ\|_{\op}\le\sqrt{2K^2/\eta}$, and the same holds for $k''$, so $\|\rvh\|\ge\Delta-2\sqrt{2K^2/\eta}\ge\frac12\Delta$ once $\Delta^2\ge32K^2/\eta$. Since $\mW^{\rm w}\preceq\widetilde{\mW}\preceq2N\id_d$, we have $(\mW^{\rm w})^{-1}\succeq(2N)^{-1}\id_d$. By the rank-one determinant identity and \eqref{eqn:feature_start_det},
\begin{align*}
 \det\bigl(\mW^{\rm w}+\mW^{\rm b}\bigr)
 &\ge\det(\mW^{\rm w})\Bigl(1+\frac{\eta N}{2K^2}\,\rvh^\sT(\mW^{\rm w})^{-1}\rvh\Bigr)\\
 &\ge\det(\mW^{\rm w})\Bigl(1+\frac{\eta\|\rvh\|^2}{4K^2}\Bigr)
 \ge\Bigl(\frac{c_K}2\Bigr)^{K^2}\Bigl(1+\frac{\eta\Delta^2}{16K^2}\Bigr)\det\widetilde{\mW} .
\end{align*}
Since $\Delta^2\to\infty$, the right side is larger than $\det\widetilde{\mW}$ for large $N$, which is \eqref{eqn:feature_start_claim}.
\end{proof}

\subsection{Proof of Theorem~\ref{thm:teacher_dichotomy}: supervision is necessary}\label{sec:proofs_sec3}

\subsubsection{The hidden-coordinate family}

Set $r\coloneqq\sqrt{3/(K^2-1)}$, $a_k\coloneqq r(2k-K-1)$ for $k\in[K]$, and
$\sigma^2\coloneqq12/((K^2-1)\Delta^2)$. For $\iota\in[d]$ let
$H_K^{(\iota)}$ be the model in which the vertices carry independent latent vectors
$\bm\xi_v\in\R^d$ with i.i.d.\ coordinates uniform on $\{a_1,\ldots,a_K\}$,
$\rvx_v\mid\bm\xi_v\sim\Normal(\bm\xi_v,\sigma^2\id_d)$ independently, and
$\evy_v=k$ if $(\bm\xi_v)_\iota=a_k$. The activities and the graph are drawn from $\rvy$
as in Definition~\ref{def:sbm_graph}, independently of the rest given $\rvy$. With $\bm\xi\coloneqq(\bm\xi_v)_{v\in[N]}$, the joint law of $(\bm\xi,\mX)$ does not depend on $\iota$.

\begin{lemma}[The hidden-coordinate family lies in $\mathcal H_1^{\cup}$]\label{lem:hidden_family_membership}
For every $K\ge2$, $\Delta>0$, and $\iota\in[d]$, the law $H_K^{(\iota)}$
belongs to $\mathcal H_1^{\cup}\subseteq\mathcal H_\psi^{\cup}$, with
priors $\alpha_k=1/K$, centers
$\rvmu_k=a_k\rve_\iota$, and the common diagonal covariance with entry $\sigma^2$
in coordinate $\iota$ and $1+\sigma^2$ elsewhere.
\end{lemma}

\begin{proof}[Proof of Lemma~\ref{lem:hidden_family_membership}]
Let $\xi$ be uniform on $\{a_1,\ldots,a_K\}$. Then $\E\xi=0$ and
$\E\xi^2=r^2K^{-1}\sum_{k=1}^K(2k-K-1)^2=r^2(K^2-1)/3=1$. We show that $\log\E e^{u\xi}\le u^2/2$ for all $u\in\R$.
For $u\ne0$ put $x\coloneqq ur$. By the product formula
$\sinh z=z\prod_{i\ge1}(1+z^2/(i\pi)^2)$, with $b_i\coloneqq x^2/(i^2\pi^2)$,
\[
 \E e^{u\xi}
 =\frac1K\sum_{k=1}^K e^{x(2k-K-1)}
 =\frac{\sinh(Kx)}{K\sinh x}
 =\prod_{i\ge1}\frac{1+K^2b_i}{1+b_i}.
\]
Since $\log(1+K^2b)-\log(1+b)\le(K^2-1)b$ for $b\ge0$ and
$\sum_{i\ge1}b_i=x^2/6$, this gives
$\log\E e^{u\xi}\le(K^2-1)x^2/6=u^2/2$.

Given $\evy_v=k$, the coordinates of $\rvx_v$ are
independent. Coordinate $\iota$ is $\Normal(a_k,\sigma^2)$, and every other
coordinate is a copy of $\xi$ plus an independent $\Normal(0,\sigma^2)$ variable, whatever
$k$ is. This gives the priors, the centers and the covariance, and
$\Delta_{j\ell}^2=(a_j-a_\ell)^2/\sigma^2=4r^2(j-\ell)^2/\sigma^2=(j-\ell)^2\Delta^2$.
In the standardized noise, coordinate $\iota$ is $\Normal(0,1)$,
and every other coordinate has the logarithmic moment generating function
$u\mapsto\log\E e^{u\xi/\sqrt{1+\sigma^2}}+u^2\sigma^2/(2(1+\sigma^2))\le u^2/2$. Summing over the coordinates gives \eqref{eq:sub-Gaussian} with $\psi=1$.
\end{proof}

\subsubsection{From graph edges to revealed labels}

\begin{lemma}[Potential edges]\label{lem:edge_to_label_coupling}
On a larger probability space, and without a change of the joint law of $(\bm\xi,\mX,\gV_{\rm L},\mA)$ under $H_K^{(\iota)}$, the graph can be written as a function of $(\Omega_{\rm A},\rvy_{\gV_{\rm E}})$, where $\Omega_{\rm A}$ is a random variable independent of $(\bm\xi,\mX,\gV_{\rm L})$ whose law does not depend on $\iota$, and $\gV_{\rm E}\subseteq[N]$ is a random set of vertices that is a function of $\Omega_{\rm A}$. If the graph is uninformative, then $\gV_{\rm E}=\emptyset$. In general, for large $N$,
\begin{equation}\label{eqn:edge_endpoints}
 \E|\gV_{\rm E}|\le P_+Nq_N .
\end{equation}
\end{lemma}

\begin{proof}[Proof of Lemma~\ref{lem:edge_to_label_coupling}]
An uninformative graph is independent of $(\bm\xi,\mX,\gV_{\rm L})$, and we take $\Omega_{\rm A}=\mA$.
In general, let $Q_+$ be the bound~\eqref{eqn:maximal_edge_probability} on the edge probabilities,
which is below one for large $N$. Draw independent
$B_{uv}\sim\Ber(Q_+)$, $U_{uv}\sim\Unif[0,1]$ ($u<v$) and
$U_v\sim\Unif[0,1]$ ($v\in[N]$), independently of $(\bm\xi,\mX,\gV_{\rm L})$,
let $\theta_v$ be the quantile of $\Pi_{\evy_v}$ at level $U_v$, and put
$A_{uv}\coloneqq B_{uv}\indi{U_{uv}\le\theta_u\theta_vP_{\evy_u\evy_v}/P_+}$.
Given $(\rvy,\mTheta)$, the $A_{uv}$ are independent with the probabilities
$\theta_u\theta_vQ_{\evy_u\evy_v}$ of
Definition~\ref{def:sbm_graph}. Let $\Omega_{\rm A}$ consist of all $B_{uv}$, $U_{uv}$ and $U_v$, and let $\gV_{\rm E}$ be the set of the end points of the pairs with $B_{uv}=1$. Then
$\mA$ is a function of $(\Omega_{\rm A},\rvy_{\gV_{\rm E}})$, and
$\E|\gV_{\rm E}|\le2\binom N2Q_+=P_+Nq_N$.
\end{proof}

\subsubsection{Conclusion}

\begin{proof}[Proof of Theorem~\ref{thm:teacher_dichotomy}]
Put $\gV_{\rm R}\coloneqq\gV_{\rm L}\cup\gV_{\rm E}$. An estimator that observes $(\mX,\Omega_{\rm A},\gV_{\rm L},\rvy_{\gV_{\rm R}})$ can compute $\mA$, so it suffices to bound the risk of such estimators. We show in Steps~1 and~2 that for every $t\ge0$
\begin{equation}\label{eqn:dichotomy_fs}
 \max_{\iota\in[d]}\E_{H_K^{(\iota)}}\eta_n
 \ge1-\frac1K-\P(|\gV_{\rm E}|>t)-\frac{\E|\gV_{\rm E}|}n
 -\sqrt K\Bigl(\frac{K^{m+t+1}}d+\frac1{\sqrt n}\Bigr)^{1/2}.
\end{equation}
For $v\in[N]$ and $\iota'\in[d]$, let $\evy_v(\iota')\in[K]$ satisfy
$(\bm\xi_v)_{\iota'}=a_{\evy_v(\iota')}$, so $\evy_v=\evy_v(\iota)$ under
$H_K^{(\iota)}$.

\textbf{Step 1. One partition cannot agree with many coordinates.}
Place a uniform prior on $\iota\in[d]$ and condition on
$(\bm\xi,\mX,\Omega_{\rm A},\gV_{\rm L},\rvy_{\gV_{\rm R}})$ and the randomization of the estimator.
Then $\widehat\rvy_{\rm U}$ is fixed, and $\iota$ is uniform on the set
$\mathcal C\coloneqq\{\iota'\in[d]:\evy_v(\iota')=\evy_v\text{ for all }v\in\gV_{\rm R}\}$ of the coordinates that agree with the revealed labels. Put $\eta_n(\iota')\coloneqq\min_{\pi\in\mathfrak S_K}|\gV_{\rm U}|^{-1}\sum_{v\in\gV_{\rm U}}\indi{\pi(\widehat\evy_v)\ne\evy_v(\iota')}$ for the mismatch of $\widehat{\rvy}_{\rm U}$ with $(\evy_v(\iota'))_{v\in\gV_{\rm U}}$. The conditional
mean of $1-\eta_n$ is $|\mathcal C|^{-1}\sum_{\iota'\in\mathcal C}(1-\eta_n(\iota'))$.
Let $\gV_{\rm H}\coloneqq\gV_{\rm U}\setminus\gV_{\rm E}$ and assume $|\gV_{\rm H}|\ge1$, since otherwise \eqref{eqn:every_K_posterior} below is trivial. Then
\[
 1-\eta_n(\iota')\le\frac{|\gV_{\rm E}|}n
 +\frac{|\gV_{\rm H}|}n\max_{\pi\in\mathfrak S_K}\frac1{|\gV_{\rm H}|}\sum_{v\in\gV_{\rm H}}\indi{\evy_v(\iota')=\pi(\widehat\evy_v)}.
\]
For $a,b\in[K]$, define the vectors in $\R^{\gV_{\rm H}}$
\[
 \rvw_a\coloneqq\frac{(\indi{\widehat\evy_v=a})_{v\in\gV_{\rm H}}}{\sqrt{|\gV_{\rm H}|}},
 \qquad
 \rvu_b(\iota')\coloneqq\frac{(\indi{\evy_v(\iota')=b}-1/K)_{v\in\gV_{\rm H}}}{\sqrt{|\gV_{\rm H}|}},
 \qquad
 D_{ab}(\iota')\coloneqq\rvw_a^\sT\rvu_b(\iota').
\]
Then $\sum_{a=1}^K\|\rvw_a\|^2=1$, and for every $\pi\in\mathfrak S_K$,
Cauchy--Schwarz over $a$ gives
\[
 \frac1{|\gV_{\rm H}|}\sum_{v\in\gV_{\rm H}}\indi{\evy_v(\iota')=\pi(\widehat\evy_v)}
 =\sum_{a=1}^K\Bigl(\frac{\|\rvw_a\|^2}K+D_{a\pi(a)}(\iota')\Bigr)
 \le\frac1K+\sqrt K\Bigl(\sum_{a,b}D_{ab}(\iota')^2\Bigr)^{1/2}.
\]
For $b\in[K]$ let $\mG_b$ be the Gram matrix of the vectors
$\rvu_b(\iota')$, $\iota'\in\mathcal C$, and let $\gamma_b$ be
the Frobenius norm of its off-diagonal part. The diagonal
entries are at most one, so $\lambda_{\max}(\mG_b)\le1+\gamma_b$ and
$\sum_{\iota'\in\mathcal C}D_{ab}(\iota')^2\le\|\rvw_a\|^2(1+\gamma_b)$.
Sum over $a,b$ and apply Cauchy--Schwarz over $\iota'\in\mathcal C$. The conditional expectation of $1-\eta_n$ is at most
\begin{equation}\label{eqn:every_K_posterior}
 Y\coloneqq\frac{|\gV_{\rm E}|}n+\frac1K+\frac{|\gV_{\rm H}|}n\sqrt K\Bigl(\frac{K+\sum_{b=1}^K \gamma_b}{|\mathcal C|}\Bigr)^{1/2}.
\end{equation}

\textbf{Step 2. Averaging over the coordinates.}
The bound $Y$ is a function of $(\bm\xi,\iota,\gV_{\rm L},\gV_{\rm E})$. Condition on $(\iota,\gV_{\rm L},\gV_{\rm E},(\bm\xi_v)_{v\in\gV_{\rm R}})$. Then
$\mathcal C$ and $|\gV_{\rm H}|$ are fixed, and since $\gV_{\rm H}\cap\gV_{\rm R}=\emptyset$, the
labels $\evy_v(\iota')$ ($v\in\gV_{\rm H}$, $\iota'\in[d]$) are i.i.d.\ uniform on $[K]$.
For $\iota'\ne\iota''$ in $\mathcal C$, $\rvu_b(\iota')^\sT\rvu_b(\iota'')$
is $1/|\gV_{\rm H}|$ times a sum of $|\gV_{\rm H}|$ independent centered variables of variance
$(K^{-1}(1-K^{-1}))^2\le K^{-2}$, so $\E \gamma_b^2\le |\mathcal C|^2/(K^2|\gV_{\rm H}|)$ and
$\E\sum_{b=1}^K \gamma_b\le |\mathcal C|/\sqrt{|\gV_{\rm H}|}$. By Jensen's inequality and
$(|\gV_{\rm H}|/n)^2(y+|\gV_{\rm H}|^{-1/2})\le y+n^{-1/2}$ for $y\ge0$ and $1\le |\gV_{\rm H}|\le n$,
\[
 \E\bigl[Y\mid\iota,\gV_{\rm L},\gV_{\rm E},(\bm\xi_v)_{v\in\gV_{\rm R}}\bigr]
 \le\frac{|\gV_{\rm E}|}n+\frac1K+\sqrt K\Bigl(\frac K{|\mathcal C|}+\frac1{\sqrt n}\Bigr)^{1/2}.
\]
Given $(\iota,\gV_{\rm R})$, each $\iota'\ne\iota$ lies in $\mathcal C$ independently
with probability $K^{-|\gV_{\rm R}|}$. So $|\mathcal C|-1\sim\Bin(d-1,K^{-|\gV_{\rm R}|})$ and
\[
 \E\Bigl[\frac1{|\mathcal C|}\Bigm|\iota,\gV_{\rm R}\Bigr]=\frac{1-(1-K^{-|\gV_{\rm R}|})^d}{dK^{-|\gV_{\rm R}|}}
 \le\frac{K^{|\gV_{\rm R}|}}d\le\frac{K^{m+|\gV_{\rm E}|}}d.
\]
Bound $1-\eta_n$ by one if $|\gV_{\rm E}|>t$, and use the last two displays if $|\gV_{\rm E}|\le t$. Taking
expectations and applying Jensen's inequality once more
gives \eqref{eqn:dichotomy_fs}.

\textbf{Step 3. The two claims.}
For~(a), $\gV_{\rm E}=\emptyset$, and \eqref{eqn:dichotomy_fs} with $t=0$ tends to $1-1/K$ if $\log_K(d)-m\to\infty$.

For~(b), suppose that
$m+\frac{K}{K-1}P_+Nq_N\le(1-\varepsilon)\log_K(d)$ along a subsequence for some
$\varepsilon\in(0,1)$. Then
$\log_K(d)-m\ge\varepsilon\log_K(d)\to\infty$ and
$P_+Nq_N\le(1-\frac1K)(1-\varepsilon)(\log_K(d)-m)$. With
$t\coloneqq(1-\varepsilon/2)(\log_K(d)-m)-1$, which is positive for large $d$,
\begin{gather*}
 \frac{K^{m+t+1}}d=K^{-\varepsilon(\log_K(d)-m)/2}\to0,
 \qquad
 \frac{P_+Nq_N}{n}\le\frac{\log_K(d)}{n}\to0,\\
 \frac{P_+Nq_N}{t}\le\Bigl(1-\frac1K\Bigr)\frac{1-\varepsilon}{1-\varepsilon/2}+o(1)
 \le\Bigl(1-\frac1K\Bigr)\Bigl(1-\frac\varepsilon2\Bigr)+o(1).
\end{gather*}
By \eqref{eqn:edge_endpoints} and Markov's inequality, $\P(|\gV_{\rm E}|>t)\le P_+Nq_N/t$. So
\eqref{eqn:dichotomy_fs} gives
$\max_\iota\E_{H_K^{(\iota)}}\eta_n\ge(1-\frac1K)\frac\varepsilon2-o(1)$, and the risk does not tend to zero.
\end{proof}

\subsection{Proof of Proposition~\ref{prop:labels_suffice}: order \texorpdfstring{$d$}{d} labels suffice}\label{app:label_upper}

Let $\widehat\rvmu_k^{\rm L}$ and $\widehat{\mGamma}^{\rm L}$ be the group means and pooled covariance \eqref{eqn:refine_scatter} of the labeled partition $(\gV_{\rm L}\cap\gV_k)_{k=1}^K$ of $\gS=\gV_{\rm L}$ (so $\widehat{\mGamma}^{\rm L}$ has denominator $m-K$). The estimator assigns every unlabeled vertex to the nearest labeled mean,
\begin{equation}\label{eqn:label_start}
 \widehat{\evy}_v\coloneqq\min\argmin_{k\in[K]}
 \bigl(\rvx_v-\widehat\rvmu_k^{\rm L}\bigr)^\sT\bigl(\widehat{\mGamma}^{\rm L}\bigr)^{-1}\bigl(\rvx_v-\widehat\rvmu_k^{\rm L}\bigr),
 \qquad v\in\gV_{\rm U},
\end{equation}
and returns $\widehat{\evy}_v=1$ if $m\le K$, a community has no labeled vertex or $\widehat{\mGamma}^{\rm L}$ is singular. We allow arbitrary centers and different covariances. We show that there are constants $C_{\rm L},C,c>0$, which depend only on $K$, $c_0$, $\kappa_\Gamma$ and $\psi$, such that under Assumptions~\ref{ass:communities} and~\ref{ass:cov_ratios}
\begin{equation}\label{eqn:label_rate}
 \E_H\eta_n\le C\bigl(e^{-cm}+e^{-c\Delta^2}\bigr)
 \qquad\text{for all }m\ge C_{\rm L}d\text{ and all }H\in\mathcal H_\psi .
\end{equation}
For $H\in\mathcal H_\psi^{\cup}$ the covariance is common, so $\kappa_\Gamma=1$. So \eqref{eqn:label_rate} proves Proposition~\ref{prop:labels_suffice}.

\begin{proof}[Proof of~\eqref{eqn:label_rate}]
By Lemma~\ref{lem:affine} we may work in whitened coordinates, in which $\kappa_\Gamma^{-1}\id_d\preceq\mGamma_k\preceq\kappa_\Gamma\id_d$ and $\|\vdelta_{j\ell}\|=\Delta_{j\ell}\ge\Delta$. We may also assume that $m$ and $\Delta^2$ exceed a large constant, since otherwise the right side of \eqref{eqn:label_rate} is at least one for large $C$.

\textbf{Step 1. The fit of the labeled vertices.}
Let $\mathcal E$ be the event that $|\gV_{\rm L}\cap\gV_k|\ge\frac12c_0m$ and that \eqref{eqn:noise_partial_sum} and \eqref{eqn:noise_scatter} hold with $u=c'm$ on $\gV_{\rm L}\cap\gV_k$, for every $k$. The set $\gV_{\rm L}$ is independent of $(\rvy,\mX)$. So Lemma~\ref{lem:hoeffding} and, given $(\gV_{\rm L},\rvy)$, Lemma~\ref{lem:noise_rows} give $\P(\mathcal E^c)\le2Ke^{-c_0^2m/2}+4Ke^{-c'm}$. If $c'$ is small and $C_{\rm L}$ is large, then $d+u\le(C_{\rm L}^{-1}+c')m$ is a small multiple of $m$, and on $\mathcal E$, for all $k$,
\begin{equation}\label{eqn:label_fit}
 \bigl\|\widehat\rvmu_k^{\rm L}-\rvmu_k\bigr\|\le1,
 \qquad
 (2\kappa_\Gamma)^{-1}\id_d\preceq\widehat{\mGamma}^{\rm L}\preceq2\kappa_\Gamma\id_d .
\end{equation}
Indeed, $\|\widehat\rvmu_k^{\rm L}-\rvmu_k\|\le C\psi\{\kappa_\Gamma(d+u)/|\gV_{\rm L}\cap\gV_k|\}^{1/2}$. With the mean $\overline\rvz_k$ of $\rvz_v$ over $\gV_{\rm L}\cap\gV_k$,
\[
 (m-K)\widehat{\mGamma}^{\rm L}=\sum_{k=1}^K\mGamma_k^{1/2}\Bigl\{\sum_{v\in\gV_{\rm L}\cap\gV_k}\rvz_v\rvz_v^\sT-|\gV_{\rm L}\cap\gV_k|\,\overline\rvz_k\overline\rvz_k^\sT\Bigr\}\mGamma_k^{1/2},
\]
the brace differs from $|\gV_{\rm L}\cap\gV_k|\,\id_d$ by at most $C\psi^2\{\sqrt{m(d+u)}+d+u\}$ in norm, and $m^{-1}\sum_k|\gV_{\rm L}\cap\gV_k|\mGamma_k$ lies between $\kappa_\Gamma^{-1}\id_d$ and $\kappa_\Gamma\id_d$.

\textbf{Step 2. One unlabeled vertex.}
Fix $v\in\gV_{\rm U}$ and condition on $\gV_{\rm L}$, the labels and features of the labeled vertices, and $\evy_v=j$. The noise $\rvz_v$ is independent of the fit and satisfies \eqref{eq:sub-Gaussian}. For $\ell\ne j$ put $\widehat{\vdelta}\coloneqq\widehat\rvmu_j^{\rm L}-\widehat\rvmu_\ell^{\rm L}$, $\widehat{\rvv}\coloneqq(\widehat{\mGamma}^{\rm L})^{-1}\widehat{\vdelta}$ and $\widehat{\Delta}^2\coloneqq\widehat{\rvv}^\sT\widehat{\vdelta}$. If $\widehat{\evy}_v=\ell$, then
\[
 0\ge\widehat{\rvv}^\sT\Bigl(\rvx_v-\frac{\widehat\rvmu_j^{\rm L}+\widehat\rvmu_\ell^{\rm L}}2\Bigr)
 =\tfrac12\widehat{\Delta}^2+\widehat{\rvv}^\sT\bigl(\rvmu_j-\widehat\rvmu_j^{\rm L}\bigr)+\widehat{\rvv}^\sT\mGamma_j^{1/2}\rvz_v .
\]
On $\mathcal E$, \eqref{eqn:label_fit} gives $|\widehat{\rvv}^\sT(\rvmu_j-\widehat\rvmu_j^{\rm L})|\le\|\widehat{\rvv}\|\le\sqrt{2\kappa_\Gamma}\,\widehat{\Delta}$, $\|\mGamma_j^{1/2}\widehat{\rvv}\|^2\le2\kappa_\Gamma^2\widehat{\Delta}^2$ and $\widehat{\Delta}\ge(\Delta-2)/\sqrt{2\kappa_\Gamma}$. For large $\Delta$ we have $\sqrt{2\kappa_\Gamma}\le\frac14\widehat{\Delta}$ and $\widehat{\Delta}^2\ge\Delta^2/(8\kappa_\Gamma)$. So $\widehat{\evy}_v=\ell$ requires $\widehat{\rvv}^\sT\mGamma_j^{1/2}\rvz_v\le-\frac14\widehat{\Delta}^2$, which has conditional probability at most
\[
 \exp\Bigl\{-\frac{(\widehat{\Delta}^2/4)^2}{2\psi^2\cdot2\kappa_\Gamma^2\widehat{\Delta}^2}\Bigr\}
 =\exp\Bigl\{-\frac{\widehat{\Delta}^2}{64\kappa_\Gamma^2\psi^2}\Bigr\}
 \le\exp\Bigl\{-\frac{\Delta^2}{512\kappa_\Gamma^3\psi^2}\Bigr\}.
\]
Sum over $\ell\ne j$ and average over $v\in\gV_{\rm U}$. Since $\eta_n$ is at most the share of misclassified unlabeled vertices, $\E_H\eta_n\le\P(\mathcal E^c)+Ke^{-\Delta^2/(512\kappa_\Gamma^3\psi^2)}$.
\end{proof}

\section{Proof of Theorem~\ref{thm:pipeline_recovery}: adaptive fusion guarantees}\label{app:pipeline_proof}

The graph run and the label run of Algorithm~\ref{alg:weighted_recovery_pipeline} differ only in the start $\widehat{\rvy}^{(0)}$ and in the sets $\gV_{\rm F}$ and $\gV_{\rm S}$. We first study one run from any start with few errors, then compare the runs on held-out labels.

\subsection{One run}

Consider Step~(II) of Algorithm~\ref{alg:weighted_recovery_pipeline} with a start $\widehat{\rvy}^{(0)}$. If $\gV_{\rm F}=\emptyset$, errors are counted under the best permutation of the names. Otherwise the start is correct on $\gV_{\rm F}$, and errors are counted in the true names. Let $w^\star$ be the largest element of $\mathcal G_N$ that is at most $\psi^{-2}$.

\begin{theorem}[One run, from any start]\label{thm:one}
Suppose that Assumptions~\ref{ass:communities}, \ref{ass:graph_regime}, \ref{ass:cov_ratios}, \ref{ass:sublinear_dim}
and~\ref{ass:recovery}(i) hold, that the rows of $\mP$ are distinct and that $n\ge cN$ for a constant $c>0$, and fix $\psi\ge1$. There are constants $\rho_\ast,C_0>0$, which depend only on the model constants and $\psi$, such that the
following holds if $q_N\ge C_0$. Let the start, which may depend on all the data, make at most
$\rho_\ast N$ errors outside probability $p_N$, where $p_N\to0$ uniformly over $H\in\mathcal H_\psi$. Then, uniformly over $H\in\mathcal H_\psi$:
\begin{enumerate}[label=\textup{(\alph*)},leftmargin=1.8em,itemsep=2pt,topsep=2pt]
\item if $\D(\psi^{-2})\ge\log n+2\tau_N$ for all large $N$, in particular if $\liminf_{n\to\infty}\D(\psi^{-2})/\log n>1$, then outside probability $O\bigl(\exp\{-c'(\log N)^{3/4}\}\bigr)+p_N$ (for a constant $c'>0$) the weight $\widehat w$ exists and $\widehat{\rvy}^{(2)}(\widehat w)$ has no error;
\item if $\D(\psi^{-2})\le\log n$, then the expected share of errors of $\widehat{\rvy}^{(2)}(w^\star)$ on $[N]$ is at most
\[
 \exp\bigl\{-(1-o(1))\D(\psi^{-2})\bigr\}+p_N .
\]
\end{enumerate}
\end{theorem}

\begin{proof}[Proof of Theorem~\ref{thm:one}]
We apply Propositions~\ref{prop:oa_first}, \ref{prop:oa_certificate}, and~\ref{prop:oa_second} with $\nu=1$, permuting $\widehat{\rvy}^{(0)}$ to the true community names when $\gV_{\rm F}=\emptyset$ and letting $\rho_\ast,C_0>0$ and $\rho_1$ be the constants of Proposition~\ref{prop:oa_first}. All bounds below hold uniformly over $H\in\mathcal H_\psi$ and for all large $N$. Let $\mathcal E_0$ be the intersection of the event of Proposition~\ref{prop:oa_first} and the event that $\widehat{\rvy}^{(0)}$ has at most $\rho_\ast N$ errors, so $\P_H(\mathcal E_0^c)\le CN^{-1}+p_N$ and $\eta(\widehat{\rvy}^{(1)})\le\rho_1$ on $\mathcal E_0$. Since $w^\star\ge\psi^{-2}-(\log N)^{-1}$ and $G_{j\ell}+wF_{j\ell}\ge w\psi^2(G_{j\ell}+\psi^{-2}F_{j\ell})$ for $w\le\psi^{-2}$,
\begin{equation}\label{eqn:oa_grid}
 \D(w^\star)\ge\bigl(1-\psi^2(\log N)^{-1}\bigr)\,\D(\psi^{-2})\ge\D(\psi^{-2})-C .
\end{equation}

\textbf{Part (a).} If $\liminf\D(\psi^{-2})/\log n>1$, then $\D(\psi^{-2})\ge\log n+2\tau_N$ for large $N$, because $\log n\ge\log N-C$ and $\tau_N=o(\log N)$. By \eqref{eqn:oa_grid}, $\D(w^\star)\ge\log n+\frac98\tau_N$ for large $N$. Let $\mathcal E_{\rm a}$ be the intersection of $\mathcal E_0$ with the event of Proposition~\ref{prop:oa_certificate}(i), so $\P_H(\mathcal E_{\rm a}^c)\le Ce^{-c\tau_N}+CN^{-1}+p_N=o(1)$. On $\mathcal E_{\rm a}$, we have $\eta(\widehat{\rvy}^{(1)})\le\rho_1$ and $\widehat{\D}(w^\star)\ge\D(w^\star)-\frac18\tau_N\ge\log n+\tau_N$, so $\widehat w$ exists, $\widehat w\le w^\star\le\psi^{-2}$, and $\overline{\D}(\widehat w,\widehat{\rvs}(\widehat w))\ge\log n+\tfrac34\tau_N$. Defining the random weight $W\in\mathcal G_N\cap[0,\psi^{-2}]$ by $W\coloneqq\widehat w$ when $\widehat w$ exists with $\widehat w\le\psi^{-2}$ and $W\coloneqq0$ otherwise, we have $\mathcal E_{\rm a}\subseteq\mathcal E_{\rm th}(W)$ and $W=\widehat w$ on $\mathcal E_{\rm a}$. Proposition~\ref{prop:oa_second}(i) therefore yields
\begin{align*}
 \P_H\bigl(\text{$\widehat w$ does not exist or }\eta\bigl(\widehat{\rvy}^{(2)}(\widehat w)\bigr)>0\bigr)
 &\le\P_H(\mathcal E_{\rm a}^c)+\P_H\bigl(\mathcal E_{\rm th}(W)\text{ and }\eta\bigl(\widehat{\rvy}^{(2)}(W)\bigr)>0\bigr)\\
 &\le Ce^{-c\tau_N}+e^{-\tau_N/3}+CN^{-1}+p_N\\
 &\le C\exp\bigl\{-c'(\log N)^{3/4}\bigr\}+p_N
\end{align*}
for a constant $c'>0$, since $\tau_N\ge c_\tau(\log N)^{3/4}$ and $N^{-1}=e^{-\log N}$.

\textbf{Part (b).} Let $\mathcal E_{\rm b}$ be the intersection of $\mathcal E_0$ with the event of Proposition~\ref{prop:oa_certificate}(ii), so $\P_H(\mathcal E_{\rm b}^c)\le CN^{-1}+p_N$. On $\mathcal E_{\rm b}$, we have $\eta(\widehat{\rvy}^{(1)})\le\rho_1$ and $\overline{\D}(w^\star,\widehat{\rvs}(w^\star))\ge a\coloneqq\min\{\D(w^\star),\log N\}-\frac12\tau_N$, so $\mathcal E_{\rm b}\subseteq\mathcal E_{w^\star,a}$. Proposition~\ref{prop:oa_second}(ii) with $w=w^\star$ and this $a$ gives
\begin{align*}
 \E_H\eta\bigl(\widehat{\rvy}^{(2)}(w^\star)\bigr)
 &\le\E_H\bigl[\eta\bigl(\widehat{\rvy}^{(2)}(w^\star)\bigr)\,\indi{\mathcal E_{w^\star,a}}\bigr]+\P_H(\mathcal E_{\rm b}^c)\\
 &\le \exp\bigl\{-\min\{\D(w^\star),\log N\}+\tau_N\bigr\}+\frac CN+p_N .
\end{align*}
Since $\D(\psi^{-2})\le\log n\le\log N$, \eqref{eqn:oa_grid} gives $\min\{\D(w^\star),\log N\}\ge\D(\psi^{-2})-C$, and $N^{-1}\le e^{-\D(\psi^{-2})}$. Since $\D(\psi^{-2})\ge\psi^{-2}\D(1)\ge c\log N$ by Assumption~\ref{ass:recovery}(i) and $\tau_N=o(\log N)$, the first two terms are $\exp\{-(1-o(1))\D(\psi^{-2})\}$.
\end{proof}

\subsection{Comparison on held-out labels}

\begin{lemma}[Errors on held-out labels]\label{lem:fus_selection}
Let $\rvy,\rvy'\in[K]^{\gV_0}$ be fixed labelings on a finite set $\gV_0$, and let $\gS,\gU\subseteq\gV_0$ be uniform random subsets of sizes $a,b\ge1$. Writing $\eta_0\coloneqq\eta(\rvy';\gV_0)$, $\eta_{\gS}\coloneqq\eta(\rvy';\gS)$, and $\eta_{\gU}\coloneqq\eta(\rvy';\gU)$ for the mismatch fractions \eqref{eqn:unlabeled_mismatch} of $\rvy'$ relative to $\rvy$, for every $x\ge1$, outside probability $3e^{-x}$,
\begin{equation}\label{eqn:fus_select_b}
 \eta_{\gS}\le e^2\eta_0+\frac{2x}a,\qquad \eta_0\le2\eta_{\gS}+\frac{7x}a,\qquad \eta_{\gU}\le e^2\eta_0+\frac{2x}b .
\end{equation}
\end{lemma}

\begin{proof}[Proof of Lemma~\ref{lem:fus_selection}]
The numbers $a\eta_{\gS}$ and $b\eta_{\gU}$ count marked elements in samples drawn without replacement, with means $a\eta_0$ and $b\eta_0$. Let $X$ be such a count with mean $\mu$. By Lemma~\ref{lem:chernoff_basic}, $X\le e^2\mu+x+1\le e^2\mu+2x$ outside probability $e^{-x}$. Moreover $\P(X\le\mu/2)\le e^{-\mu}(2e)^{\mu/2}\le e^{-\mu/7}$, which is at most $e^{-x}$ when $\mu>7x$ (while $\mu\le2X+7x$ is trivial for $\mu\le7x$), so $\mu\le2X+7x$ outside probability $e^{-x}$.
\end{proof}

\subsection{Conclusion}

\begin{proof}[Proof of Theorem~\ref{thm:pipeline_recovery}]
The spectral start uses no labels. By Proposition~\ref{prop:teacher} it satisfies the condition of Theorem~\ref{thm:one} for $q_N\ge C_0$ with $p_N\le CN^{-1}$. So Theorem~\ref{thm:one} applies to the graph run. Of the label run we use only that its partitions are functions of $(\mA,\mX)$ and the labels on $\gV_{\rm F}$.

\textbf{Part (a).} Since $p_N\le CN^{-1}\le C\exp\{-c'(\log N)^{3/4}\}$ and $\log N\ge\log n$, Theorem~\ref{thm:one}(a) implies that outside probability $O\bigl(\exp\{-c'(\log n)^{3/4}\}\bigr)$, uniformly over $H\in\mathcal H_\psi$, $\widehat w$ exists in the graph run and $\widehat{\rvy}^{(2)}(\widehat w)$ has no error. Then $\widehat\eta(\widehat w)=0$ in the graph run, so $\widetilde w=\widehat w$. The share $\widehat\eta(\widetilde w)$ of the label run is not smaller, so the partition of the graph run is returned, and $\eta_n=0$.

\textbf{Part (b).} In both runs $|\gV_{\rm S}|\ge m/2$ (with $|\gV_{\rm S}|=m$ in the graph run and $|\gV_{\rm S}|=m-\lfloor m/2\rfloor$ in the label run). We apply Lemma~\ref{lem:fus_selection} with $\gU\coloneqq\gV_{\rm U}$ to the following maps. Let $w\in\mathcal G_N$.
\begin{enumerate}[label=\textup{(\roman*)},leftmargin=1.8em,itemsep=2pt,topsep=2pt]
\item \emph{Graph run:} the maps $\pi\circ\widehat{\rvy}^{(2)}(w)$, $\pi\in\mathfrak S_K$, with $\gV_0\coloneqq[N]$ and $\gS\coloneqq\gV_{\rm S}=\gV_{\rm L}$. We condition on $(\rvy,\mTheta,\mA,\mX)$ and the randomness of the start. The maps are then fixed, and $\gV_{\rm L}$ is a uniform subset of $[N]$ with complement $\gV_{\rm U}$.
\item \emph{Label run}, if there is one: the maps $\widehat{\rvy}^{(2)}(w)$ with $\gV_0\coloneqq[N]\setminus\gV_{\rm F}$ and $\gS\coloneqq\gV_{\rm S}$. We condition also on $\gV_{\rm F}$. The maps are then fixed, and $\gV_{\rm S}$ is a uniform subset of $\gV_0$ with complement $\gV_{\rm U}$.
\end{enumerate}
There are at most $2(\log N+2)K!$ maps. So with $x\coloneqq C\log N$ for a large constant $C$, \eqref{eqn:fus_select_b} holds for all of them at once outside probability $N^{-1}$. Let $\eta_{\gS}$, $\eta_0$ and $\eta_{\gU}$ be the shares for the map that is returned, and $\eta_{\gS}^\star$ and $\eta_0^\star$ those for $\widehat{\rvy}^{(2)}(w^\star)$ of the graph run, with the permutation that has the fewest errors on $[N]$. The algorithm returns a map with the smallest share of errors on the labels that judge it, because $\widetilde w$ minimizes $\widehat\eta$ in each run. So $\eta_{\gS}\le\eta_{\gS}^\star$, and since $a=|\gV_{\rm S}|\ge m/2$ in both cases,
\[
 \eta_0\le2\eta_{\gS}+\frac{7x}{|\gV_{\rm S}|}\le2\eta_{\gS}^\star+\frac{14x}{m}\le2e^2\eta_0^\star+\frac{22x}{m},\qquad
 \eta_n\le \eta_{\gU}\le e^2\eta_0+\frac{2x}n .
\]
Since $n\ge cN$, we have $\log N\le C\log n$ for large $N$, so this gives $\eta_n\le C\eta_0^\star+C(\log n)/m+C(\log N)/N$. Take expectations and use Theorem~\ref{thm:one}(b) for $\eta_0^\star$. The terms $(\log N)/N\le(\log N)e^{-\D(\psi^{-2})}$ and $p_N\le CN^{-1}$ are $\exp\{-(1-o(1))\D(\psi^{-2})\}$ because $\D(\psi^{-2})\ge c\log N$ by Assumption~\ref{ass:recovery}(i).
\end{proof}

So Theorem~\ref{thm:pipeline_recovery} also holds with other starts, if the start of the graph run does not use the labels and satisfies the condition of Theorem~\ref{thm:one} with $p_N\le CN^{-1}$, and the start of the label run uses only the labels on $\gV_{\rm F}$.

\section{Proofs for Section~\ref{sec:results}: lower bounds and minimax optimality}\label{sec:proofs_boundary}

\subsection{Proof of Theorem~\ref{thm:headline_psi}: the lower bound}\label{app:lower_proof}

We bound the overlap of the laws of one vertex under two communities from below, for every typical set of labels and activities of the other vertices (Lemma~\ref{lem:balanced_overlap}). A large
overlap gives errors in the mean (Lemma~\ref{lem:local_test_lower_bound}) and rules out exact recovery (Lemma~\ref{lem:isolated_flips}). Lemma~\ref{lem:sg_overlap} has the laws for which the overlap is large.

\subsubsection{The overlap of two communities}

Call a finite family $U=((\evy_u,\theta_u))_u$ of labels and activities \emph{typical} if it has at most $N$ elements and
\[
 \max_{a\in[K]}\bigl|\vol_a(U)-N\alpha_a\overline\theta_a\bigr|\le\frac{2\theta_{\max}N}{(\log N)^2}.
\]
For $\gW\subseteq[N]$ put $U(\gW)\coloneqq((\evy_u,\theta_u))_{u\in\gW}$. If $\gW$ is independent of the data and $|\gW|\ge N-N/(\log N)^3$, then $U(\gW)$ is typical with probability $1-o(1)$. Indeed, by Lemma~\ref{lem:hoeffding}, every $\vol_a(U(\gW))$ differs from
$|\gW|\alpha_a\overline\theta_a$ by at most $\theta_{\max}\sqrt N\log N$ outside probability $2e^{-2(\log N)^2}$. The same holds if the label of one vertex of $\gW$ is fixed.

\begin{lemma}[Overlap of two communities]\label{lem:balanced_overlap}
Assume Assumptions~\ref{ass:communities} and~\ref{ass:graph_regime}, and let the pair $(j,\ell)$ satisfy Assumption~\ref{ass:activity_overlap}. Let $\widetilde H_j,\widetilde H_\ell$ be measures of mass at most one on $\R^d$
that are not mutually singular, with densities $f_j,f_\ell$ relative to
a common measure. Put $\widetilde F(t)\coloneqq-\log\int f_j^tf_\ell^{1-t}$ for
$t\in(0,1)$, and suppose that $s\in(0,1)$ satisfies
$\widetilde F'(s)+G_{j\ell}'(s)=0$. Let $V\ge0$ satisfy $-\widetilde F''(s)\le V$ and
$q_N\indi{\mP_{j,:}\ne\mP_{\ell,:}}\le V$. For a family $U$ let
\[
 \operatorname{ov}(U)\coloneqq\int\min\Bigl\{\Pi_j(\de\theta)\,\widetilde H_j(\de\rvx)\bigotimes_u\Ber(\theta\theta_uQ_{j\evy_u}),\
 \Pi_\ell(\de\theta)\,\widetilde H_\ell(\de\rvx)\bigotimes_u\Ber(\theta\theta_uQ_{\ell\evy_u})\Bigr\}.
\]
Then for every $\varepsilon\in(0,1]$, all large $N$ and every typical $U$,
\[
 \operatorname{ov}(U)\ge\exp\bigl\{-\widetilde F(s)-G_{j\ell}(s)-C\bigl(\varepsilon V+\sqrt{V+1}\bigr)-C_\varepsilon\bigr\}.
\]
The constants $C$ and $C_\varepsilon$ depend only on the graph model constants, and $C_\varepsilon$ also on $\varepsilon$.
\end{lemma}

\begin{proof}[Proof of Lemma~\ref{lem:balanced_overlap}]
\textbf{Step 1. A fixed activity.}
Fix $\theta\in[\theta_{\min},(1+\varepsilon)\theta_{\min}]$ with $\theta\le\theta_{\max}$, and a typical $U$. Let $p,p'$ be the densities of $\widetilde H_j\otimes\bigotimes_u\Ber(\theta\theta_uQ_{j\evy_u})$ and $\widetilde H_\ell\otimes\bigotimes_u\Ber(\theta\theta_uQ_{\ell\evy_u})$ relative to
a common measure, and put
\[
 J(t)\coloneqq-\log\int p^tp'^{1-t}=\widetilde F(t)+G^{(\theta,U)}_{j\ell}(t)\qquad(0<t<1).
\]
Let $\mathds M$ be the probability law with density $e^{J(s)}p^sp'^{1-s}$, and put $Z\coloneqq\log(p/p')$, which is finite $\mathds M$-almost surely. By H\"older's inequality we may differentiate twice under the integral sign, which gives
$J'(s)=-\E_{\mathds M}Z$ and $J''(s)=-\Var_{\mathds M}(Z)$. On $\{pp'>0\}$, $p$ and $p'$ are the density of $\mathds M$ times $e^{-J(s)+(1-s)Z}$ and $e^{-J(s)-sZ}$, so
\begin{equation}\label{eqn:tilt_overlap}
 \int\min\{p,p'\}\ge e^{-J(s)-x}\,\mathds M(|Z|\le x)\qquad(x\ge0).
\end{equation}
By \eqref{eqn:graph_count_perturbation} with $\delta=2\theta_{\max}(\log N)^{-2}$ and $q_N=O(\log N)$,
\begin{align*}
 J(s)&=\widetilde F(s)+\frac{\theta}{\theta_{\min}}G_{j\ell}(s)+o(1)
 \le\widetilde F(s)+(1+\varepsilon)G_{j\ell}(s)+o(1),\\
 J'(s)&=\widetilde F'(s)+\frac{\theta}{\theta_{\min}}G_{j\ell}'(s)+o(1)
 =\Bigl(\frac{\theta}{\theta_{\min}}-1\Bigr)G_{j\ell}'(s)+o(1),
\end{align*}
where the last equality is the choice of $s$. By Lemma~\ref{lem:graph_exponents}, $G_{j\ell}(s)$, $|G_{j\ell}'(s)|$ and $-(G^{(\theta,U)}_{j\ell})''(s)$ are at most $Cq_N\indi{\mP_{j,:}\ne\mP_{\ell,:}}\le CV$. So under $\mathds M$ the mean of $Z$ is at most
$C\varepsilon V+o(1)$ in absolute value, and its variance is at most $CV$. Chebyshev's inequality gives
$\mathds M(|Z|\le x)\ge\frac12$ at $x=C(\varepsilon V+\sqrt{V+1})$, and by \eqref{eqn:tilt_overlap}
\[
 \int\min\{p,p'\}\ge\exp\bigl\{-\widetilde F(s)-G_{j\ell}(s)-C\bigl(\varepsilon V+\sqrt{V+1}\bigr)\bigr\}.
\]

\textbf{Step 2. All activities.}
By Assumption~\ref{ass:activity_overlap}, the measure $\min\{\Pi_j,\Pi_\ell\}$ gives $[\theta_{\min},(1+\varepsilon)\theta_{\min}]$ a mass $\rho_\varepsilon>0$, which does not depend on $N$. Since $\min\{xy,x'y'\}\ge\min\{x,x'\}\min\{y,y'\}$ for nonnegative
numbers, integrating the bound of Step~1 over these $\theta$ gives the claim with $C_\varepsilon=\log(1/\rho_\varepsilon)$.
\end{proof}

\subsubsection{From the overlap to the errors}

\begin{lemma}[Errors in the mean]\label{lem:local_test_lower_bound}
Under Assumption~\ref{ass:communities}, fix $j\ne\ell$, $n\ge2$ and
$a\ge0$. Suppose that for every $\gV_{\rm L}$ and all distinct $i,i'\in\gV_{\rm U}$, given $\gV_{\rm L}$, $\evy_{i'}=j$ and $\evy_i\in\{j,\ell\}$, the decision whether $\widehat{\evy}_i=\widehat{\evy}_{i'}$ is for every estimator
a randomized test of $\evy_i=j$ against $\evy_i=\ell$ between two laws $\mathcal Q_0,\mathcal Q_1$ with $\int\min\{\de\mathcal Q_0,\de\mathcal Q_1\}\ge a$. Then
$\inf_{\widehat{\rvy}_{\rm U}}\E[\eta_n\mid\gV_{\rm L}]\ge c_0^3\,a$.
\end{lemma}

\begin{proof}[Proof of Lemma~\ref{lem:local_test_lower_bound}]
Call an ordered pair $(i,i')$ of distinct unlabeled vertices wrong if exactly one of $\widehat{\evy}_i=\widehat{\evy}_{i'}$ and $\evy_i=\evy_{i'}$ holds. If $\pi$ attains the minimum in \eqref{eqn:unlabeled_mismatch}, then a wrong pair contains one of the $n\eta_n$ vertices that are misclassified
under $\pi$. So there are at most $2n(n-1)\eta_n$ wrong pairs. Now fix $(i,i')$. The event $\{\evy_{i'}=j,\,\evy_i\in\{j,\ell\}\}$ has probability $\alpha_j(\alpha_j+\alpha_\ell)\ge2c_0^2$. Given this event, both values of $\evy_i$ have probability at least $c_0$, and
the pair is wrong exactly if the test errs, so with probability at least $c_0a$. Summing over the $n(n-1)$ pairs gives the claim.
\end{proof}

For exact recovery we reveal the labels and activities outside a small set $\gV_{\rm T}\subset\gV_{\rm U}$, which depends only on $\gV_{\rm L}$, with
\begin{equation}\label{eqn:test_set_size}
 |\gV_{\rm T}|=\left\lfloor\frac{n}{(\log n)^3}\right\rfloor .
\end{equation}
Since $x/(\log x)^3$ increases for $x\ge e^3$, $|\gV_{\rm T}|\le N/(\log N)^3$ for large $n$. So $|\gV_{\rm T}|\,Q_+\to0$, and $\widetilde U\coloneqq U([N]\setminus\gV_{\rm T})$ is typical with probability $1-o(1)$. For $v\in\gV_{\rm T}$ and $k\in[K]$ let $\widetilde p_{v,k}$ be the density of the law of
$(\rvx_v,\theta_v,(A_{vu})_{u\notin\gV_{\rm T}})$ given $\evy_v=k$ and $\widetilde U$, relative to one common measure and evaluated at the observed point.

\begin{lemma}[Vertices with two likely labels]\label{lem:isolated_flips}
Assume Assumptions~\ref{ass:communities} and~\ref{ass:graph_regime}, and let $\gV_{\rm T}^\star$ be the set of all $v\in\gV_{\rm T}$ with $\widetilde p_{v,k}\ge\widetilde p_{v,\evy_v}$ for some $k\ne\evy_v$. If $|\gV_{\rm T}^\star|\to\infty$ in probability, then
$\sup_{\widehat{\rvy}_{\rm U}}\P(\eta_n=0)\to0$, even for estimators that observe $(\mA,\mX,\mTheta)$ and the labels outside $\gV_{\rm T}$.
\end{lemma}

\begin{proof}[Proof of Lemma~\ref{lem:isolated_flips}]
\textbf{Step 1. Changing one label.}
Put $\rvy_{\rm T}\coloneqq\rvy_{\gV_{\rm T}}$ and $p(\rvy')\coloneqq\P(\rvy_{\rm T}=\rvy'\mid\mA,\mX,\mTheta,\rvy_{[N]\setminus\gV_{\rm T}})$. Let $v\in\gV_{\rm T}^\star$ be \emph{isolated}, that is, without a neighbor in $\gV_{\rm T}$, let $k$ be a label as in the definition of $\gV_{\rm T}^\star$, and let $\rvy^{(v)}$ be
$\rvy_{\rm T}$ with $\evy_v$ changed to $k$. This change multiplies the posterior by the prior ratio $\alpha_k/\alpha_{\evy_v}\ge c_0$, by $\widetilde p_{v,k}/\widetilde p_{v,\evy_v}\ge1$ and by
\[
 \prod_{u\in\gV_{\rm T}\setminus\{v\}}\frac{1-\theta_u\theta_vQ_{k\evy_u}}{1-\theta_u\theta_vQ_{\evy_v\evy_u}}
 \ge(1-Q_+)^{|\gV_{\rm T}|}=1-o(1).
\]
So $p(\rvy^{(v)})\ge\frac12c_0\,p(\rvy_{\rm T})$ for large $N$.

\textbf{Step 2. Many isolated vertices.}
The set $\gV_{\rm T}^\star$ is a function of the labels, the activities, the features and the edges that do not lie inside $\gV_{\rm T}$. Given these, the edges inside $\gV_{\rm T}$ are independent with probabilities at most $Q_+$, so the expected number of vertices of $\gV_{\rm T}^\star$ that are not isolated is at
most $|\gV_{\rm T}|\,Q_+\,|\gV_{\rm T}^\star|=o(|\gV_{\rm T}^\star|)$. By Markov's inequality, the number of isolated vertices of $\gV_{\rm T}^\star$ tends to infinity in probability. The assignments $\rvy^{(v)}$ of distinct $v$ are distinct, so
$1=\sum_{\rvy'}p(\rvy')\ge p(\rvy_{\rm T})\bigl(1+\frac12c_0\,|\{v\in\gV_{\rm T}^\star:v\text{ isolated}\}|\bigr)$. Hence $p(\rvy_{\rm T})\to0$ in probability, and $\E p(\rvy_{\rm T})\to0$ by dominated convergence (as $p(\rvy_{\rm T})\le1$). Given $(\mA,\mX,\mTheta,\rvy_{[N]\setminus\gV_{\rm T}})$, the mean of $p(\rvy_{\rm T})$ is
$\sum_{\rvy'}p(\rvy')^2\ge\max_{\rvy'}p(\rvy')^2$. Since $\eta_n=0$ requires $\rvy_{\rm T}$ to match $\widehat{\rvy}_{\gV_{\rm T}}$ up to one of the $K!$ permutations, $\P(\eta_n=0\mid\mA,\mX,\mTheta,\rvy_{[N]\setminus\gV_{\rm T}})\le K!\max_{\rvy'}p(\rvy')$, and Cauchy--Schwarz gives
\[
 \sup_{\widehat{\rvy}_{\rm U}}\P(\eta_n=0)
 \le K!\,\E\max_{\rvy'}p(\rvy')
 \le K!\bigl(\E p(\rvy_{\rm T})\bigr)^{1/2}\longrightarrow 0.\qedhere
\]
\end{proof}

\subsubsection{Construction of the least favorable laws}

\begin{lemma}[Laws that share a component]\label{lem:sg_overlap}
Fix $\psi>1$, positive definite covariances $\mGamma_j,\mGamma_\ell$,
centers $\rvmu_j,\rvmu_\ell\in\R^d$, and a tilt $s\in(0,1)$. Let $\rvx^\star$ be the point
\eqref{eq:shared_point} and $\chi_k\coloneqq\chi_k(\rvx^\star)=\|\mGamma_k^{-1/2}(\rvx^\star-\rvmu_k)\|^2/(2\psi^2)$ as in
Section~\ref{sec:overview_overlap}. There exist feature laws in $\mathcal H_\psi$ with strictly positive $C^\infty$
densities and with a common law of the standardized noise
$\mGamma_k^{-1/2}(\rvx_i-\rvmu_k)$ given $\evy_i=k$, together with a
binary indicator $B_i$ drawn jointly with $\rvx_i$ (independently across
vertices and of $(\mTheta,\mA)$ given $\rvy$), such that
\begin{enumerate}[label=\textup{(\roman*)},leftmargin=1.8em,itemsep=1pt,topsep=2pt]
\item $\P(B_i=1\mid\evy_i=k)=c_Ne^{-\chi_k}$ for $k\in\{j,\ell\}$, where
$c_\psi\le c_N\le1$ for a constant $c_\psi>0$ that depends only on $\psi$;
\item given $B_i=1$ and $\evy_i=k$, the law of $\rvx_i$ is the same for $k=j$ and $k=\ell$.
\end{enumerate}
\end{lemma}

\begin{proof}[Proof of Lemma~\ref{lem:sg_overlap}]
Put $\rvh_k\coloneqq\mGamma_k^{-1/2}(\rvx^\star-\rvmu_k)$, so
$\|\rvh_k\|^2/(2\psi^2)=\chi_k$, and
$\mSigma_0\coloneqq(\mGamma_j^{-1}+\mGamma_\ell^{-1})^{-1}$. Then
$0\prec\mSigma_0\prec\mGamma_k$ for $k\in\{j,\ell\}$. We construct noise vectors $\rvw_j$ and
$\rvw_\ell$ with mean zero, covariance $\id_d$ and variance proxy at most $\psi^2$. With
probability of order $e^{-\chi_k}$, $\rvw_k$ is Gaussian with center $\rvh_k$ and a covariance
such that $\rvmu_k+\mGamma_k^{1/2}\rvw_k$ has the same law for $k=j$ and $k=\ell$. A uniform random index then picks one
of the two vectors, so that both communities share one noise law.

\textbf{Step 1. One dimension.}
For $a_0\ge0$ let $\xi_0$ have the absolute value $a_0$ with probability
$p_0\coloneqq e^{-a_0^2/2}/8$ and $b_0\coloneqq\sqrt{(1-p_0a_0^2)/(1-p_0)}$ otherwise, and an
independent fair sign. Then $\E\xi_0^2=1$ and
$0<b_0^2\le 8/7$ (since $a_0^2 e^{-a_0^2/2}\le 2/e$). For every integer
$t\ge 2$,
\[
 \E \xi_0^{2t}
 \le \frac18 a_0^{2t} e^{-a_0^2/2} + \left(\frac87\right)^t
 \le \frac18\left(\frac{2t}{e}\right)^t + \left(\frac87\right)^t
 \le (2t-1)!!,
\]
using $\max_{x\ge 0}x^{2t}e^{-x^2/2}=(2t/e)^t$,
$\sum_{a=1}^t\log(2a-1)\ge\int_0^t\log(2x)\,\de x=t\log(2t/e)$ (by concavity of $\log$ on $[a-1,a]$), and
monotonicity of $(8/7)^t/(2t-1)!!$ for $t\ge 2$. Comparing even power series
with $\Normal(0,1)$ gives $\E e^{u\xi_0}\le e^{u^2/2}$ for all $u\in\R$.
The first case with the positive sign has probability $e^{-a_0^2/2}/16$.

\textbf{Step 2. A vector with an atom.}
Put $\mC_k\coloneqq\mGamma_k^{-1/2}\mSigma_0\mGamma_k^{-1/2}$
($0\prec\mC_k\preceq\id_d$) and
\[
 \sigma_0^2\coloneqq\frac{1}{2(1+\|\rvh_j\|^2+\|\rvh_\ell\|^2)}\in(0,1/2],
 \qquad
 \mT_k\coloneqq(\id_d-\sigma_0^2\mC_k)^{1/2},
 \qquad
 \widetilde\rvh_k\coloneqq\mT_k^{-1}\rvh_k.
\]
Along the unit vector $\rvu_k\coloneqq\widetilde\rvh_k/\|\widetilde\rvh_k\|$ (arbitrary if
$\widetilde\rvh_k=\bzero$), let $\widetilde{\rvw}_k$ be $\xi_1\xi_0$, where $\xi_0$ is from Step~1 with
$a_0=\|\widetilde\rvh_k\|/\psi$ and $\xi_1$ is independent, equal to $\psi$
with probability $\psi^{-2}$ and to zero otherwise, so $\E\xi_1^2=1$.
Independently, on $\rvu_k^\perp$, let it be $\bzero$ on an event $\mathcal E'_k$ of probability $1-\psi^{-2}$ (also if $d=1$),
and otherwise have independent fair signs times $\psi$ as coordinates in an orthonormal
basis. Then $\E\widetilde{\rvw}_k=\bzero$, $\Cov(\widetilde{\rvw}_k)=\id_d$ and
$\log\E e^{\rvu^\sT\widetilde{\rvw}_k}\le\frac{\psi^2}{2}\|\rvu\|^2$. Let $\mathcal E_k$ be the intersection of
$\{\xi_1=\psi\}$, the first case of Step~1 with the positive sign, and $\mathcal E'_k$. On it
$\widetilde{\rvw}_k=\widetilde\rvh_k$, and
$\P(\mathcal E_k)=\psi^{-2}(1-\psi^{-2})e^{-\widetilde\chi_k}/16$ with
$\widetilde\chi_k\coloneqq\|\widetilde\rvh_k\|^2/(2\psi^2)$.

\textbf{Step 3. Smoothing and thinning.}
Since $\id_d\preceq\mT_k^{-2}\preceq(1+2\sigma_0^2)\id_d$, the difference
$\varepsilon_k\coloneqq\widetilde\chi_k-\chi_k$ satisfies
$0\le\varepsilon_k\le\sigma_0^2\|\rvh_k\|^2/\psi^2\le1/(2\psi^2)$.
Draw $\rvg_k\sim\Normal(\bzero,\sigma_0^2\mC_k)$ independently of
$(\widetilde{\rvw}_k,\mathcal E_k)$ and set $\rvw_k\coloneqq\mT_k\widetilde{\rvw}_k+\rvg_k$.
Then $\E\rvw_k=\bzero$, $\Cov(\rvw_k)=\mT_k^2+\sigma_0^2\mC_k=\id_d$,
$\rvw_k$ has a strictly positive $C^\infty$ density, and for every $\rvu\in\R^d$
\[
 \log\E e^{\rvu^\sT\rvw_k}
 \le\frac{\psi^2}{2}\rvu^\sT(\id_d-\sigma_0^2\mC_k)\rvu
 +\frac{\sigma_0^2}{2}\rvu^\sT\mC_k\rvu
 \le\frac{\psi^2}{2}\|\rvu\|^2.
\]
At each vertex draw $k'\sim\Unif\{j,\ell\}$ and use $\rvw_{k'}$ as the standardized noise in every
community. Put $\varepsilon^\star\coloneqq\max\{\varepsilon_j,\varepsilon_\ell\}\le1/(2\psi^2)$ and draw an independent
bit $B_0\sim\Ber(e^{-(\varepsilon^\star-\varepsilon_{k'})})$. In community
$k\in\{j,\ell\}$, set $B_i=1$ iff $k'=k$, $\mathcal E_k$ occurs, and
$B_0=1$. In the other communities set $B_i=0$. Then
\[
 \P(B_i=1\mid\evy_i=k)
 =\frac{\psi^{-2}(1-\psi^{-2})e^{-\widetilde\chi_k}e^{-(\varepsilon^\star-\varepsilon_k)}}{32}
 =c_N e^{-\chi_k},
 \qquad
 c_N=\frac{(1-\psi^{-2})e^{-\varepsilon^\star}}{32\psi^2},
\]
and given $(B_i=1,\evy_i=k)$ the feature $\rvx_i$ has the law $\Normal(\rvx^\star,\sigma_0^2\mSigma_0)$
for both $k$.
\end{proof}

\subsubsection{Conclusion}

\begin{proof}[Proof of Theorem~\ref{thm:headline_psi}]
Let $(j,\ell)$ be the given pair that minimizes $\D(\psi^{-2})$.

\textbf{Step 1. The laws.}
Let $s\in(0,1)$ be a maximizer
of $G_{j\ell}+\psi^{-2}F_{j\ell}$, which exists because this function is nonnegative and vanishes at $0$
and $1$ (take $s=1/2$ if it is zero). We choose $H_N$ and measures $\widetilde H_j$ and $\widetilde H_\ell$, which are at most the laws of $\rvx_i$ given $\evy_i=j$ and $\evy_i=\ell$, such that Lemma~\ref{lem:balanced_overlap} applies with
\begin{equation}\label{eqn:lower_choice}
 \widetilde F(s)\le\psi^{-2}F_{j\ell}(s)+C,\qquad V=C\D(\psi^{-2}) .
\end{equation}
By \eqref{eqn:graph_divergence_bounds}, $q_N\indi{\mP_{j,:}\ne\mP_{\ell,:}}\le CG_{j\ell}(\frac12)\le C\D(\psi^{-2})$, so this $V$ is allowed if $-\widetilde F''(s)\le C\D(\psi^{-2})$.

Let $\psi>1$, and take $\rvx^\star$ and $\chi_k$ as in Lemma~\ref{lem:sg_overlap}. Put $\rvv=\rvv_{j\ell}(s)$ and $\sigma_k^2=\rvv^\sT\mGamma_k\rvv$. By \eqref{eq:shared_point}, $2\psi^2\chi_j=(1-s)^2\sigma_j^2$ and $2\psi^2\chi_\ell=s^2\sigma_\ell^2$. Since $\rvv^\sT\vdelta_{j\ell}=\rvv^\sT\mGamma_{j\ell}(s)\rvv=(1-s)\sigma_j^2+s\sigma_\ell^2$,
\[
 s\chi_j+(1-s)\chi_\ell=\frac{s(1-s)}{2\psi^2}\,\rvv^\sT\vdelta_{j\ell}=\psi^{-2}F_{j\ell}(s) .
\]
The derivative of $s\mapsto\vdelta_{j\ell}^\sT\mGamma_{j\ell}(s)^{-1}\vdelta_{j\ell}$ is $\rvv^\sT(\mGamma_j-\mGamma_\ell)\rvv=\sigma_j^2-\sigma_\ell^2$, so
\[
 F_{j\ell}'(s)=\tfrac12(1-2s)\,\rvv^\sT\vdelta_{j\ell}+\tfrac12s(1-s)(\sigma_j^2-\sigma_\ell^2)
 =\tfrac12\bigl\{(1-s)^2\sigma_j^2-s^2\sigma_\ell^2\bigr\}=\psi^2(\chi_j-\chi_\ell) .
\]
Since $s$ is a maximizer, $\chi_j-\chi_\ell=\psi^{-2}F_{j\ell}'(s)=-G_{j\ell}'(s)$.
Let $H_N\in\mathcal H_\psi$ and $B_i$ be given by Lemma~\ref{lem:sg_overlap}, and let $\widetilde H_k$ be the law of
$\rvx_i$ given $\evy_i=k$ restricted to $\{B_i=1\}$. Then $\widetilde H_j=c_Ne^{-\chi_j}H^\star$ and
$\widetilde H_\ell=c_Ne^{-\chi_\ell}H^\star$ for one probability law $H^\star$. So $\widetilde F(t)=-\log c_N+t\chi_j+(1-t)\chi_\ell$, which gives $\widetilde F'(s)=-G_{j\ell}'(s)$, $\widetilde F''=0$ and \eqref{eqn:lower_choice}.

Let $\psi=1$ and let the covariance be common. Take the Gaussian laws $\Normal(\rvmu_k,\mGamma)$ for $H_N$, and set $\widetilde H_k=\Normal(\rvmu_k,\mGamma)$ for $k\in\{j,\ell\}$. Then $\widetilde F=F_{j\ell}$, so $\widetilde F'(s)=-G'_{j\ell}(s)$, and $-\widetilde F''=\Delta_{j\ell}^2=8F_{j\ell}(\frac12)\le8\D(\psi^{-2})$.

In both cases $\widetilde F(s)+G_{j\ell}(s)\le\D(\psi^{-2})+C$. Lemma~\ref{lem:balanced_overlap}, with a small multiple of $\varepsilon$ in place of $\varepsilon$, gives for every $\varepsilon\in(0,1]$, all large $N$ and every typical $U$
\begin{equation}\label{eqn:overlap_final}
 \operatorname{ov}(U)\ge a_N\coloneqq\exp\bigl\{-(1+\varepsilon)\D(\psi^{-2})-C\sqrt{\D(\psi^{-2})+1}-C_\varepsilon\bigr\}.
\end{equation}
This also bounds the overlap of the full laws of $(\theta_i,\rvx_i)$ and the edges from $i$ to $U$ under $\evy_i=j$ and $\evy_i=\ell$, which are at least the measures in $\operatorname{ov}(U)$.

\textbf{Step 2. Part (b).}
Fix $\gV_{\rm L}$ and distinct $i,i'\in\gV_{\rm U}$. We reveal all activities and all labels except $\evy_i$. Given $\theta_i$, $\rvx_i$, the edges of $i$ and the family $U=U([N]\setminus\{i\})$, the other features and edges have a law that does not depend on $\evy_i$. So given $\evy_{i'}=j$ and $\evy_i\in\{j,\ell\}$, every estimator
decides whether $\widehat{\evy}_i=\widehat{\evy}_{i'}$ by a randomized test between the laws of these variables under $\evy_i=j$ and $\evy_i=\ell$. The law of $U$ is the same under both, and $U$ is typical with probability $1-o(1)$, so the overlap of the two laws is at least $\frac12a_N$. By Lemma~\ref{lem:local_test_lower_bound},
$\E_{H_N}\eta_n\ge\frac12c_0^3a_N$ for every estimator. If $\D(\psi^{-2})\to\infty$, then $\log\inf_{\widehat{\rvy}_{\rm U}}\E_{H_N}\eta_n\ge-(1+\varepsilon+o(1))\D(\psi^{-2})$ for every $\varepsilon\in(0,1]$, which is~(b).

\textbf{Step 3. Part (a).}
Let $\limsup\D(\psi^{-2})/\log n<1$. For a small fixed $\varepsilon$ there is $c>0$ with $a_N\ge n^{-1+2c}$ for all large $N$. Use $\gV_{\rm T}$ and $\widetilde U$ from \eqref{eqn:test_set_size}. Given $\widetilde U$, the tuples $(\evy_v,\rvx_v,\theta_v,(A_{vu})_{u\notin\gV_{\rm T}})$, $v\in\gV_{\rm T}$, are independent, and
\[
 \P(v\in\gV_{\rm T}^\star\mid\widetilde U)\ge\int\bigl(\alpha_j\widetilde p_{v,j}\indi{\widetilde p_{v,\ell}\ge\widetilde p_{v,j}}+\alpha_\ell\widetilde p_{v,\ell}\indi{\widetilde p_{v,j}\ge\widetilde p_{v,\ell}}\bigr)\ge c_0\int\min\{\widetilde p_{v,j},\widetilde p_{v,\ell}\}\ge c_0a_N
\]
if $\widetilde U$ is typical, by \eqref{eqn:overlap_final}. Then the mean of $|\gV_{\rm T}^\star|$ given $\widetilde U$ is at least $c_0|\gV_{\rm T}|a_N\ge cn^{2c}/(\log n)^3\to\infty$, so $|\gV_{\rm T}^\star|\to\infty$ in probability by Lemma~\ref{lem:chernoff_basic}, and Lemma~\ref{lem:isolated_flips} gives~(a).
\end{proof}

\subsection{Proof of Corollary~\ref{cor:minimax}: optimality}\label{app:minimax_proof}

\begin{proof}[Proof of Corollary~\ref{cor:minimax}]
Part~(a) combines the parts~(a) of Theorems~\ref{thm:pipeline_recovery} and~\ref{thm:headline_psi}. In~(b), $1/m\le e^{-\D(\psi^{-2})}$ and
$\D(\psi^{-2})\ge c\log N$ by Assumption~\ref{ass:recovery}(i), so both terms in Theorem~\ref{thm:pipeline_recovery}(b) are at most $e^{-(1-o(1))\D(\psi^{-2})}$. The lower bound is Theorem~\ref{thm:headline_psi}(b).
\end{proof}

\csbmappendixpart{Part II. Proofs for Section~\ref{sec:stages}: the fusion algorithm}

In Part~II we work in whitened coordinates under the assumptions of the stated propositions, counting errors in the true names (permuting the start if needed, as label names enter only through ties and defaults). The constant $C_0$ is at least the constants $C_0$ of all cited lemmas; fix $\nu>0$ ($\nu\ge1$ in Appendices~\ref{app:first} and~\ref{app:second}), and let $C,c$ depend on it. Notation follows Appendices~\ref{app:conventions} and~\ref{app:rounds}.

\section{Proofs for Section~\ref{sec:alg_init}: initialization from the graph or labels}\label{app:algorithm_details}

\subsection{Proof of Proposition~\ref{prop:teacher}: the spectral start}\label{app:proof_teacher}

We first isolate a deterministic guarantee for step~(3) of Algorithm~\ref{alg:start} (so the radii may depend on the data), then control the row-scaled spectral embedding.

\paragraph*{Greedy heaviest-ball clustering.}

\begin{lemma}[The fullest smallest ball]\label{lem:low_rank_clustering_reduction}
Let $\rvf_1,\ldots,\rvf_N$ and $\rvc_1^\star,\ldots,\rvc_K^\star$ be vectors of length at most $L_0$, let $N_{\min}\coloneqq\min_k|\gV_k|$, and put
\[
 \delta_{\rm c}\coloneqq\min_{j\ne\ell}\|\rvc_j^\star-\rvc_\ell^\star\|>0,\qquad
 E\coloneqq\sum_{u=1}^N\|\rvf_u-\rvc^\star_{\evy_u}\|^2 .
\]
Apply step~(3) of Algorithm~\ref{alg:start} to the rows $\rvf_u$, with a given set $\gV_{\rm seed}$ and a finite set $\mathcal R$ of radii. Suppose that all radii in $\mathcal R$ are at least $r_->0$, that some $r_0\in\mathcal R$ has $r_0\le\delta_{\rm c}/8$, and that
\begin{equation}\label{eqn:deterministic_clustering_condition}
 \frac E{\rho^2}\le\frac{\delta_{\rm c}}{64\,L_0}\,N_{\min}
 \qquad\text{for}\qquad\rho\coloneqq\min\Bigl\{\frac{r_-}2,\frac{\delta_{\rm c}}{16}\Bigr\}.
\end{equation}
If $\gV_{\rm seed}$ contains a vertex of every core $\gV_k^{\rm core}\coloneqq\{u\in\gV_k:\|\rvf_u-\rvc_k^\star\|\le\rho\}$, then the returned partition makes at most $8E/\delta_{\rm c}^2$ errors under a permutation of the names.
\end{lemma}

\begin{proof}[Proof of Lemma~\ref{lem:low_rank_clustering_reduction}]
Let $b$ be the number of vertices outside all cores. Then $b\le E/\rho^2$, and since $\delta_{\rm c}\le2L_0$, \eqref{eqn:deterministic_clustering_condition} gives $b\le N_{\min}/32$. Every core has at least $N_{\min}-b$ vertices. Two vertices of the same core are at most $2\rho$ apart, and two vertices of different cores at least $\delta_{\rm c}-2\rho\ge\frac78\delta_{\rm c}$.

\textbf{Step 1. The chosen balls are full.}
We show that $|B_k(r_0)|\ge N_{\min}-b$ for all $k\le K$. The distance of two vertices in a ball of radius $3r_0$ is at most $6r_0\le\frac34\delta_{\rm c}$, so the ball meets at most one core. Let $u_1,u_2,\ldots$ be the seeds that are chosen for the radius $r_0$. The $k-1<K$ balls $B(u_j,3r_0)$, $j<k$, are removed before step $k$. So some core $\gV_\ell^{\rm core}$ meets none of them. It contains a vertex $u\in\gV_{\rm seed}$, and
$\gV_\ell^{\rm core}\subseteq B(u,r_0)$ because $2\rho\le r_-\le r_0$. Hence the fullest remaining ball has at least $|\gV_\ell^{\rm core}|\ge N_{\min}-b$ vertices. By the choice of $\widehat r$, also $|B_k(\widehat r)|\ge N_{\min}-b$ for all $k\le K$.

\textbf{Step 2. The chosen balls belong to different communities.}
Write $r=\widehat r$ and $B_k=B_k(\widehat r)$, and let $u_k$ be the seed that is chosen in step $k$ for this radius. Since $N_{\min}-b>b$, $B_k$ contains a vertex $v$ of some core $\gV_\ell^{\rm core}$. Every $u\in \gV_\ell^{\rm core}$ satisfies
\[
 \|\rvf_u-\rvf_{u_k}\|\le\|\rvf_u-\rvf_v\|+\|\rvf_v-\rvf_{u_k}\|\le2\rho+r\le2r .
\]
So the whole core $\gV_\ell^{\rm core}$ is removed in step $k$. Therefore no later ball $B_{k'}$ meets $\gV_\ell^{\rm core}$. The $K$ sets $B_k$ meet at least one core each, and no two of them meet the same core. So each $B_k$ meets exactly one core $\gV_{\pi(k)}^{\rm core}$, where $\pi\in\mathfrak S_K$ is a permutation of $[K]$.

\textbf{Step 3. The centers and the errors.}
The set $B_k$ consists of vertices of $\gV_{\pi(k)}^{\rm core}$ and of at most $b$ vertices outside all cores, whose rows are at most $2L_0$ away from $\rvc^\star_{\pi(k)}$. With $|B_k|\ge\frac12N_{\min}$ and \eqref{eqn:deterministic_clustering_condition},
\[
 \|\widehat{\rvc}_k-\rvc^\star_{\pi(k)}\|\le\rho+\frac b{|B_k|}\,2L_0\le\frac{\delta_{\rm c}}{16}+\frac{4L_0b}{N_{\min}}\le\frac{\delta_{\rm c}}8 .
\]
If $\|\rvf_u-\rvc^\star_{\evy_u}\|<\frac38\delta_{\rm c}$, then $\rvf_u$ is less than $\frac12\delta_{\rm c}$ away from the center $\widehat{\rvc}_k$ with $\pi(k)=\evy_u$, and more than $\delta_{\rm c}-\frac38\delta_{\rm c}-\frac18\delta_{\rm c}=\frac12\delta_{\rm c}$ away from all others. So $u$ is assigned to its community. The number of the other vertices is at most $E/(\frac38\delta_{\rm c})^2\le8E/\delta_{\rm c}^2$.
\end{proof}

\paragraph*{Row-scaled spectral embedding.}

The matrix $\widehat{\mU}_{\rm A}$ of top $K$ eigenvectors has orthonormal columns, so
the map $\rvx\mapsto\rvx\widehat{\mU}_{\rm A}^\sT$ is a linear isometry. The clustering therefore returns the same partition for the rows of $\widehat{\mF}_{\rm A}$ and of $\widehat{\mF}_{\rm A}\widehat{\mU}_{\rm A}^\sT$. We compare the second matrix with vectors that depend only on the community.

\begin{lemma}[Rows of equal length]\label{lem:scaled_rows}
Assume Assumptions~\ref{ass:communities} and~\ref{ass:graph_regime} with
$q_N\ge C_0$. Let
$\rvb_k\in\R^N$ be the unit vector in the direction of
$\rvm_k\coloneqq(\theta_vQ_{k\evy_v})_{v\in[N]}$, and let $\mF_{\rm A}\in\R^{N\times N}$ be the matrix
with the rows $(\overline{\rD}/N)^{1/2}\rvb_{\evy_u}^\sT$, $u\in[N]$ (the row-scaled version of the matrix $\mM_{\rm A}$ of Appendix~\ref{app:conventions}). On the event $\mathcal E_{\rm A}$ of Lemma~\ref{lem:model_noise_event}, for large $N$,
\begin{equation}\label{eqn:scaled_rows_accuracy}
 \bigl\|\widehat{\mF}_{\rm A}\widehat{\mU}_{\rm A}^\sT-\mF_{\rm A}\bigr\|_{\frob}^2\le C_\nu,
 \qquad
 \frac{\overline{\rD}}N\|\rvb_j-\rvb_\ell\|^2\ge c\,\frac{q_N}{N}\|\mP_{j,:}-\mP_{\ell,:}\|^2
 \quad(j\ne\ell).
\end{equation}
\end{lemma}

\begin{proof}[Proof of Lemma~\ref{lem:scaled_rows}]
\textbf{Accuracy.}
Row $u$ of $\mM_{\rm A}$ is $\theta_u\rvm_{\evy_u}^\sT$, of length at least
$P_-q_N(N-1)^{-1}N^{1/2}\ge cq_N/\sqrt N$. Let
$\widehat{\mA}_K\coloneqq\widehat{\mU}_{\rm A}\widehat{\mLambda}_{\rm A}\widehat{\mU}_{\rm A}^\sT$ be the rank-$K$ spectral
truncation of $\mA_{\sI}$. Since $\mM_{\rm A}$ has rank at most $K$, $\|\widehat{\mA}_K-\mA_{\sI}\|_{\op}\le\|\mM_{\rm A}-\mA_{\sI}\|_{\op}$, so $\|\widehat{\mA}_K-\mM_{\rm A}\|_{\op}\le2\|\mA_{\sI}-\mM_{\rm A}\|_{\op}$. This difference has rank at most $2K$, and
\eqref{eqn:trimmed_reconstruction} gives
$\|\widehat{\mA}_K-\mM_{\rm A}\|_{\frob}^2\le8K\|\mA_{\sI}-\mM_{\rm A}\|_{\op}^2\le C_\nu q_N$.
Vectors $\rvx$ and $\rvz\ne\bzero$ satisfy
$\bigl\|\rvx/\|\rvx\|-\rvz/\|\rvz\|\bigr\|\le2\|\rvx-\rvz\|/\|\rvz\|$, also for
$\rvx=\bzero$ if $\rvx/\|\rvx\|$ is read as $\bzero$. Row $u$ of
$\widehat{\mF}_{\rm A}\widehat{\mU}_{\rm A}^\sT$ is row $u$ of $\widehat{\mA}_K$ scaled to
length $(\overline{\rD}/N)^{1/2}$, or $\bzero$. So the left side
of~\eqref{eqn:scaled_rows_accuracy} is at most
\[
 \frac{\overline{\rD}}N\sum_{u=1}^N\frac{4\|(\widehat{\mA}_K-\mM_{\rm A})_{u,:}\|^2}{c^2q_N^2/N}
 \le\frac{Cq_N}{N}\cdot\frac{N}{q_N^2}\cdot C_\nu q_N\le C_\nu .
\]

\textbf{Separation.}
The vectors $\rvm_k$ have positive entries, so the distance between $\rvb_j$ and
$\rvb_\ell$ is at least the sine of the angle between $\rvm_j$ and $\rvm_\ell$. Put
$v_a\coloneqq\sum_{u\in\gV_a}\theta_u^2\in[cN,CN]$. Then
\[
 \|\rvb_j-\rvb_\ell\|^2\ge\inf_{t\in\R}\frac{\|\rvm_j-t\rvm_\ell\|^2}{\|\rvm_j\|^2}
 =\inf_{t\in\R}\frac{\sum_av_a(P_{ja}-tP_{\ell a})^2}{\sum_av_aP_{ja}^2}
 \ge c\inf_{t\in\R}\|\mP_{j,:}-t\mP_{\ell,:}\|^2 .
\]
Fix $t$ and put $r_a\coloneqq P_{ja}-tP_{\ell a}$. Averaging over $a$ with the weights
$\alpha_a\overline\theta_a$ gives $1=t+\sum_a\alpha_a\overline\theta_ar_a$
by~\eqref{eqn:dc_normalization}. So $|1-t|\le\max_a|r_a|$, and
$\max_a|P_{ja}-P_{\ell a}|\le(1+P_{\max})\max_a|r_a|$. Together with
$\overline{\rD}\ge cq_N$ this proves the second bound.
\end{proof}

\begin{proof}[Proof of Proposition~\ref{prop:teacher}]
For bounded $N$, enlarging $C_\nu$ makes $C_\nu N^{-\nu}\ge1$ trivial; assume $N$ is large and work on $\mathcal E_{\rm A}$, on which $\overline{\rD}\in[cq_N,Cq_N]$ and $|\gV_k|\ge\frac34c_0N$ for all $k$ (Lemma~\ref{lem:model_noise_event}). Let $\rvf_u$ be the rows of $\widehat{\mF}_{\rm A}\widehat{\mU}_{\rm A}^\sT$ and $\rvc_k^\star\coloneqq(\overline{\rD}/N)^{1/2}\rvb_k$. In Lemma~\ref{lem:low_rank_clustering_reduction} take $L_0=(\overline{\rD}/N)^{1/2}$ and $r_-=\frac14r_{\rm A}$. By Lemma~\ref{lem:scaled_rows}, $E\le C_\nu$ and
$\delta_{\rm c}^2\ge cq_N/N$, because the rows of $\mP$ are distinct. Moreover $\delta_{\rm c}/L_0\ge c$, $N_{\min}\ge cN$, and $r_{\rm A}^2=\overline{\rD}^{1/2}/N$ lies between $cq_N^{1/2}/N$ and $Cq_N^{1/2}/N$. So for $q_N\ge C_0$, $r_{\rm A}\in\mathcal R$ satisfies $r_{\rm A}\le\delta_{\rm c}/8$, and
\[
 \frac E{\rho^2}\le\frac{C_\nu N}{q_N^{1/2}}\le\frac{\delta_{\rm c}}{64\,L_0}\,N_{\min} .
\]
The cores are functions of $(\rvy,\mTheta,\mA)$ and contain at least $\frac12N_{\min}\ge cN$ vertices each. The set $\gV_{\rm seed}$ is independent of them, so it misses one of them with probability at most $K(1-c)^{\lceil2\log^2N\rceil}\le C_\nu N^{-\nu}$. Otherwise the lemma gives at most $8E/\delta_{\rm c}^2\le C_\nu N/q_N$ errors, that is, $\eta(\widehat{\rvy}^{(0)})\le C_\nu/q_N$.
\end{proof}

\subsection{Proof of Proposition~\ref{prop:ls_start}: the start from the labels}\label{app:ls_proof}

The notation of the rest of this subsection is local. Recall $\rD_v^+=\max\{\rD_v,1\}$, $\mD$, $\mS$, $\mH^{(t)}$, and $\rD^{\rm F}_k$ from \eqref{eqn:ls_weights}--\eqref{eqn:ls_start}, as well as $a_k=\alpha_k\overline\theta_k$, $\mB=\mP\diag(\rva)$, $\gamma_t$, $\mR=\sum_{t=1}^T\gamma_t\mB^{t-1}\mP$, and $g_{\rm LS}=\min_{j\ne k}(R_{jj}-R_{jk})$ from Section~\ref{sec:alg_init}. Note that $\sum_{t=i}^T\gamma_t=\beta^i$ for $1\le i\le T$, so $\sum_t\gamma_t=\beta$ and $\sum_t\gamma_t(t-1)=\sum_{i=2}^T\beta^i\le\beta^2/(1-\beta)$; since $\mB^{t-1}$ is stochastic, $0<R_{jk}\le\beta P_{\max}$ and $g_{\rm LS}\le P_{\max}$. Put $\gV_{{\rm F},k}\coloneqq\gV_{\rm F}\cap\gV_k$ and $\mW\coloneqq\mD^{-1}\mA$. A column of $\mH^{(0)}$ with $\gV_{{\rm F},k}=\emptyset$ is zero; tie-breaking and zero-score defaults follow Appendix~\ref{app:rounds}.

The proof follows the labels over the $T$ steps. After one step the weight that a vertex receives is close to its expected value, which depends only on the community of the vertex (Lemma~\ref{lem:ls_first_degree}). Every later step averages a function of the community over the neighbors, again with a small error (Lemma~\ref{lem:ls_step}). Averaging does not increase a weighted Euclidean norm (Lemma~\ref{lem:ls_form}), so the errors only add up.

Constants $C$ in this proof depend only on the graph model constants, and may change from line to line. Put $p_{vu}\coloneqq\theta_v\theta_uQ_{\evy_v\evy_u}$.
For $\rvf\in\R^N$ put $\|\rvf\|_{\mD}^2\coloneqq\sum_{v=1}^N\rD_v^+f_v^2$.
For $\rvh\in\R^K$ write $\rvh\circ\rvy\in\R^N$ for the vector with the entries $h_{\evy_v}$.

\begin{lemma}[Averaging form and contraction]\label{lem:ls_form}
For every graph, every $\gV_{\rm F}$ and all labels:
\begin{enumerate}[label=\textup{(\roman*)},leftmargin=1.8em,itemsep=2pt,topsep=2pt]
\item with $\rvf_k\coloneqq\mD^{-1/2}\mH^{(0)}_{:,k}$, that is $(\rvf_k)_u=\indi{u\in\gV_{{\rm F},k}}/\rD^{\rm F}_k$ (zero if $\gV_{{\rm F},k}=\emptyset$), and $\rvg_k\coloneqq\sum_{t=1}^T\gamma_t\mW^t\rvf_k$,
\begin{equation}\label{eqn:ls_form}
 \mH^{(T)}_{vk}=(\rD_v^+)^{1/2}\,(\rvg_k)_v\qquad\text{for all }v\notin\gV_{\rm F}\text{ and }k\in[K];
\end{equation}
\item $\|\mW\rvf\|_{\mD}\le\|\rvf\|_{\mD}$ and $\max_v|(\mW\rvf)_v|\le\max_v|f_v|$ for all $\rvf\in\R^N$.
\end{enumerate}
\end{lemma}

\begin{proof}[Proof of Lemma~\ref{lem:ls_form}]
(i) Unrolling \eqref{eqn:ls_start} gives $\mH^{(T)}=\beta^T\mS^T\mH^{(0)}+(1-\beta)\sum_{t=0}^{T-1}\beta^t\mS^t\mH^{(0)}=(1-\beta)\mH^{(0)}+\sum_{t=1}^T\gamma_t\mS^t\mH^{(0)}$. Moreover
$\mS=\mD^{1/2}\mW\mD^{-1/2}$, so $\mS^t\mH^{(0)}_{:,k}=\mD^{1/2}\mW^t\rvf_k$ for $t\ge1$. The term $(1-\beta)\mH^{(0)}$ vanishes in the rows $v\notin\gV_{\rm F}$.

(ii) $(\mW\rvf)_v=(\rD_v^+)^{-1}\sum_uA_{vu}f_u$, and $\sum_uA_{vu}=\rD_v\le \rD_v^+$. So $|(\mW\rvf)_v|\le\max_u|f_u|$, and by the Cauchy--Schwarz inequality
$\rD_v^+(\mW\rvf)_v^2\le (\rD_v^+)^{-1}\rD_v\sum_uA_{vu}f_u^2\le\sum_uA_{vu}f_u^2$. Summing over $v$ gives
$\|\mW\rvf\|_{\mD}^2\le\sum_u\rD_uf_u^2\le\|\rvf\|_{\mD}^2$.
\end{proof}

\begin{lemma}[Sums over vertices of functions of their edges]\label{lem:ls_variance}
Condition on $(\rvy,\mTheta,\gV_{\rm F})$. Let $c_{vu}$, $v\ne u$, be real numbers that are functions of $(\rvy,\mTheta,\gV_{\rm F})$, with $|c_{vu}|\le c_\ast$. Put
$S_v\coloneqq\sum_{u\ne v}A_{vu}c_{vu}$, $\sigma_v^2\coloneqq\sum_{u\ne v}p_{vu}c_{vu}^2$ and
$Z\coloneqq\sum_{v}(S_v-\E S_v)^2$. Then for every $x>0$,
\begin{equation}\label{eqn:ls_variance}
 \P\Bigl(Z\ge\sum_{v=1}^N\sigma_v^2+x\Bigm|\rvy,\mTheta,\gV_{\rm F}\Bigr)
 \le\frac1{x^2}\Bigl\{\sum_{v=1}^N\bigl(2\sigma_v^4+c_\ast^2\sigma_v^2\bigr)+\sum_{v\ne u}c_{vu}^2c_{uv}^2\,p_{vu}\Bigr\}.
\end{equation}
\end{lemma}

\begin{proof}[Proof of Lemma~\ref{lem:ls_variance}]
The edges $A_{vu}$, $v<u$, are independent Bernoulli variables with means $p_{vu}$, because $\gV_{\rm F}$ is independent of
$(\rvy,\mTheta,\mA)$. All moments below are conditional. Put $\xi_{vu}\coloneqq A_{vu}-p_{vu}$.

\emph{Means and variances.} $S_v-\E S_v=\sum_{u\ne v}\xi_{vu}c_{vu}$ is a sum of independent centered terms that are bounded by $c_\ast$ in absolute value. Its
variance $\Var(S_v)=\sum_up_{vu}(1-p_{vu})c_{vu}^2$ is at most $\sigma_v^2$, so $\E Z\le\sum_v\sigma_v^2$. Its fourth moment is at most
$\sum_u\E[\xi_{vu}^4]c_{vu}^4+3\Var(S_v)^2\le c_\ast^2\Var(S_v)+3\Var(S_v)^2$, so $\Var((S_v-\E S_v)^2)\le c_\ast^2\Var(S_v)+2\Var(S_v)^2\le c_\ast^2\sigma_v^2+2\sigma_v^4$.

\emph{Covariances.} Let $v\ne u$. Then $S_v-\E S_v=Y_1+c_{vu}\xi_{vu}$ and $S_u-\E S_u=Y_2+c_{uv}\xi_{vu}$, where $Y_1$ and $Y_2$ are centered
functions of the other edges of $v$ and of $u$. So $Y_1$, $Y_2$ and $\xi_{vu}$ are independent. Expanding the two squares, the covariance of every pair of terms vanishes, because it contains a factor $\E Y_1$ or $\E Y_2$ or compares independent terms, except for $c_{vu}^2\xi_{vu}^2$ and $c_{uv}^2\xi_{vu}^2$. Hence
the covariance of $(S_v-\E S_v)^2$ and $(S_u-\E S_u)^2$ is $c_{vu}^2c_{uv}^2\Var(\xi_{vu}^2)\le c_{vu}^2c_{uv}^2p_{vu}$.

The variance of $Z$ is therefore at most the brace in \eqref{eqn:ls_variance}, and Chebyshev's inequality gives the claim.
\end{proof}

\paragraph*{Standing conditions.}
For a vertex $v$ and $k\in[K]$ put
\[
 \widetilde a^{(v)}_k\coloneqq\frac1{N-1}\sum_{u\ne v}\theta_u\indi{\evy_u=k},\qquad
 V_k\coloneqq\vol_k(\gV_{\rm F}),\qquad
 \varepsilon_{\rm act}\coloneqq4\theta_{\max}\sqrt{\frac{\log N}N},\qquad s_{\rm F}\coloneqq\frac{|\gV_{\rm F}|}N .
\]
In the next three lemmas we assume
\begin{equation}\label{eqn:ls_standing}
 q_N\ge\tfrac2{\theta_{\min}},\qquad |\gV_{\rm F}|q_N\ge N,\qquad N\ge N_{\rm LS}.
\end{equation}
So $s_{\rm F}\in[1/q_N,1]$, and $q_N\ge2$ because $\theta_{\min}\le1\le\theta_{\max}$ by \eqref{eqn:dc_normalization}. Since $q_N\le C\log N$, for large $N_{\rm LS}$ also $KP_{\max}\varepsilon_{\rm act}\le\frac1{10}$ and $q_N\varepsilon_{\rm act}^2\le1$. Let $\mathcal E_{\rm act}$ be the event that for all $v$ and $k$
\begin{equation}\label{eqn:ls_act}
 \bigl|\widetilde a^{(v)}_k-a_k\bigr|\le\varepsilon_{\rm act},\qquad
 \tfrac12c_0\theta_{\min}|\gV_{\rm F}|\le V_k\le\theta_{\max}|\gV_{\rm F}|.
\end{equation}
It depends only on $(\rvy,\mTheta,\gV_{\rm F})$. On it, by $\E[\rD_v\mid\rvy,\mTheta]=\sum_{u\ne v}p_{vu}=\theta_vq_N\sum_kP_{\evy_vk}\widetilde a^{(v)}_k$ and \eqref{eqn:dc_normalization},
\begin{equation}\label{eqn:ls_mean_degree}
 \Bigl|\sum_{u\ne v}p_{vu}-\theta_vq_N\Bigr|\le KP_{\max}\varepsilon_{\rm act}\,\theta_vq_N\le0.1\,\theta_vq_N\qquad\text{for all }v .
\end{equation}
The pairs $(\evy_u,\theta_u)$ are i.i.d.\ and independent of $\gV_{\rm F}$, and $\theta_u\indi{\evy_u=k}\in[0,\theta_{\max}]$ has the mean $a_k\ge c_0\theta_{\min}$. So Lemma~\ref{lem:hoeffding} for the sums over $[N]$, which change by at most $\theta_{\max}$ if $v$ is left out, and over $\gV_{\rm F}$ gives $\P(\mathcal E_{\rm act}^c)\le2KN^{-2}+2Ke^{-c|\gV_{\rm F}|}\le C/N$, because $|\gV_{\rm F}|\ge N/q_N$. We call a vertex \emph{low} if $\rD_v<\theta_{\min}q_N/2$. If $v$ is not low, $\rD_v^+=\rD_v\ge\theta_{\min}q_N/2\ge1$.

\begin{lemma}[Low vertices and the number of edges]\label{lem:ls_degrees}
Under \eqref{eqn:ls_standing}, outside probability $C/N$, there are at most $CN/q_N^3$ low vertices, and $\sum_{v=1}^N\rD_v\le3\theta_{\max}Nq_N$.
\end{lemma}

\begin{proof}[Proof of Lemma~\ref{lem:ls_degrees}]
In Lemma~\ref{lem:fus_count}(ii) take the constant function $g=-\log2$, for which $W_v=2^{-\rD_v}$ and $\lambda_j=\frac12$, and $\gJ=[K]$, $\nu=1$, $\lambda_\ast=\frac12\theta_{\min}$ and $x=\frac12\theta_{\min}q_N\log2$. Since $\frac12(1-\log2)\ge\frac17$, there are at most $2eNe^{-\theta_{\min}q_N/7}+2\log N+2\le CN/q_N^3$ low vertices, because $q_N\le C\log N$. On $\mathcal E_{\rm act}$ the sum of the degrees is twice a sum of independent Bernoulli variables. Its mean
is at most $1.1\,\theta_{\max}Nq_N$ and its variance at most twice its mean, and Chebyshev's inequality gives the second bound outside probability $C/(Nq_N)$.
\end{proof}

\begin{lemma}[One averaging step of a function of the label]\label{lem:ls_step}
Under \eqref{eqn:ls_standing}, outside probability $C/N$, for every $\rvh\in\R^K$,
\begin{equation}\label{eqn:ls_step}
 \bigl\|\mW(\rvh\circ\rvy)-(\mB\rvh)\circ\rvy\bigr\|_{\mD}^2\le C\,N\max_k h_k^2 .
\end{equation}
\end{lemma}

\begin{proof}[Proof of Lemma~\ref{lem:ls_step}]
We work on $\mathcal E_{\rm act}$ and on the event of Lemma~\ref{lem:ls_degrees}. For $k\in[K]$ and a vertex $v$ with $\evy_v=j$ put $S^{(k)}_v\coloneqq\sum_{u\ne v}A_{vu}(\indi{\evy_u=k}-B_{jk})$. The coefficients are at most one in
absolute value.

\emph{Vertices that are not low.} Here $\rD_v^+=\rD_v=\sum_{u}A_{vu}$, so
\[
 \bigl(\mW(\rvh\circ\rvy)\bigr)_v-(\mB\rvh)_j=\frac1{\rD_v}\sum_{u\ne v}A_{vu}\bigl(h_{\evy_u}-(\mB\rvh)_j\bigr)=\frac1{\rD_v}\sum_{k=1}^Kh_kS^{(k)}_v ,
\]
and $\rD_v^+$ times its square is at most $\frac{2K}{\theta_{\min}q_N}\max_kh_k^2\sum_k(S^{(k)}_v)^2$.

\emph{Low vertices.} Both $(\mW(\rvh\circ\rvy))_v$ and $(\mB\rvh)_j$ are at most $\max_k|h_k|$ in absolute value, by Lemma~\ref{lem:ls_form}(ii) and because $\mB$
is stochastic. Since $\rD_v^+\le\theta_{\min}q_N/2$ and there are at most $CN/q_N^3$ low vertices, their contribution is at most $2\theta_{\min}q_N\max_kh_k^2\cdot CN/q_N^3\le CN\max_kh_k^2$.

\emph{The sum of squares.} By $B_{jk}=P_{jk}a_k$, $\sum_{k'}P_{jk'}a_{k'}=1$ and \eqref{eqn:ls_act},
\[
 \E S^{(k)}_v=\theta_vq_N\Bigl\{P_{jk}\widetilde a^{(v)}_k-B_{jk}\sum_{k'}P_{jk'}\widetilde a^{(v)}_{k'}\Bigr\}
 =\theta_vq_N\Bigl\{P_{jk}\bigl(\widetilde a^{(v)}_k-a_k\bigr)-B_{jk}\sum_{k'}P_{jk'}\bigl(\widetilde a^{(v)}_{k'}-a_{k'}\bigr)\Bigr\}
\]
is at most $Cq_N\varepsilon_{\rm act}$ in absolute value, and $\sum_v(\E S^{(k)}_v)^2\le CNq_N$, because $q_N\varepsilon_{\rm act}^2\le1$. In Lemma~\ref{lem:ls_variance} with
$c_\ast=1$ we have $\sigma_v^2\le\sum_up_{vu}\le Cq_N$ by \eqref{eqn:ls_mean_degree}, and the brace in \eqref{eqn:ls_variance} is at most $CNq_N^2$. With $x=Nq_N$ we get, outside probability $C/N$,
$\sum_v(S^{(k)}_v-\E S^{(k)}_v)^2\le CNq_N$ for all $k$. Hence $\sum_v\sum_k(S^{(k)}_v)^2\le CNq_N$, and the vertices that are not low contribute at most $CN\max_kh_k^2$ to the left side of \eqref{eqn:ls_step}.
\end{proof}

\begin{lemma}[The first step]\label{lem:ls_first_degree}
Let $\rvf_k$ be as in Lemma~\ref{lem:ls_form} and $\omega_N\coloneqq1/((N-1)q_N)$. There is a constant $q_{\rm LS}$
such that, if $q_N\ge q_{\rm LS}$ and \eqref{eqn:ls_standing} holds, then outside probability $Cq_N/N$, for all $k\in[K]$,
\begin{equation}\label{eqn:ls_first_degree}
 \bigl\|\mW\rvf_k-\omega_N\,\mP_{:,k}\circ\rvy\bigr\|_{\mD}^2\le C\,\frac{N^2\omega_N^2}{|\gV_{\rm F}|} .
\end{equation}
\end{lemma}

\begin{proof}[Proof of Lemma~\ref{lem:ls_first_degree}]
We work on $\mathcal E_{\rm act}$ and on the event of Lemma~\ref{lem:ls_degrees}. Fix $k$; then $(\mW\rvf_k)_v=\rD_{v,\gV_{{\rm F},k}}/(\rD_v^+\rD^{\rm F}_k)$.

\textbf{Step 1. The volume.}
$\sum_{u\in\gV_{{\rm F},k}}\rD_u=\sum_{v<u}A_{vu}n_{vu}$, where $n_{vu}\in\{0,1,2\}$ is the number of endpoints in $\gV_{{\rm F},k}$. By \eqref{eqn:ls_mean_degree} its mean
differs from $q_NV_k$ by at most $KP_{\max}\varepsilon_{\rm act}q_NV_k$, and its variance is at most
$\sum_{v<u}p_{vu}n_{vu}^2\le2.2\,q_NV_k$. By Chebyshev's inequality and \eqref{eqn:ls_act}, outside probability $2.2/V_k\le C/|\gV_{\rm F}|\le Cq_N/N$, it differs from its mean by at
most $q_N^{1/2}V_k$. Moreover $0\le\sum_{u\in\gV_{{\rm F},k}}(\rD_u^+-\rD_u)\le|\gV_{{\rm F},k}|\le V_k/\theta_{\min}$. So, since $\varepsilon_{\rm act}\le q_N^{-1/2}$,
\[
 \bigl|\rD^{\rm F}_k-q_NV_k\bigr|\le\varepsilon_{\rm vol}\,q_NV_k,\qquad
 \varepsilon_{\rm vol}\coloneqq q_N^{-1/2}+KP_{\max}\varepsilon_{\rm act}+\frac1{\theta_{\min}q_N}\le\frac{C}{\sqrt{q_N}}.
\]
We choose $q_{\rm LS}$ so large that $\varepsilon_{\rm vol}\le\frac12$ for $q_N\ge q_{\rm LS}$. Then $\rD^{\rm F}_k\ge q_NV_k/2>0$.

\textbf{Step 2. A sum of squares.}
For a vertex $v$ with $\evy_v=j$ put $S_v\coloneqq\sum_{u\ne v}A_{vu}c_{vu}$ with $c_{vu}\coloneqq\indi{u\in\gV_{{\rm F},k}}-P_{jk}V_k/(N-1)$. By \eqref{eqn:ls_act}, $|c_{vu}|\le C$ and $c_{vu}^2\le C(\indi{u\in\gV_{{\rm F},k}}+s_{\rm F}^2)$. The mean is
\[
 \E S_v=\frac{\theta_vq_N}{N-1}P_{jk}\Bigl\{V_k-\theta_v\indi{v\in\gV_{{\rm F},k}}-V_k\sum_{k'}P_{jk'}\widetilde a^{(v)}_{k'}\Bigr\},
 \qquad
 |\E S_v|\le Cq_N\Bigl(\frac1N+s_{\rm F}\varepsilon_{\rm act}\Bigr).
\]
Next, $\sigma_v^2=\sum_up_{vu}c_{vu}^2\le Cq_Ns_{\rm F}$, because
$p_{vu}\le Cq_N/N$. For the last sum in \eqref{eqn:ls_variance} we use
$c_{vu}^2c_{uv}^2\le C(\indi{u\in\gV_{\rm F}}+s_{\rm F}^2)(\indi{v\in\gV_{\rm F}}+s_{\rm F}^2)$, which gives at most
$C\frac{q_N}N(|\gV_{\rm F}|+s_{\rm F}^2N)^2\le CNq_Ns_{\rm F}^2$. So the brace in \eqref{eqn:ls_variance} is at most
$CN(q_N^2s_{\rm F}^2+q_Ns_{\rm F})\le CNq_N^2s_{\rm F}^2$, as $q_Ns_{\rm F}\ge1$. With $x=Nq_Ns_{\rm F}$, Lemma~\ref{lem:ls_variance} gives, outside probability $C/N$,
\[
 \sum_{v=1}^NS_v^2\le2\sum_v(S_v-\E S_v)^2+2\sum_v(\E S_v)^2\le CNq_Ns_{\rm F}+CNq_N^2\Bigl(\frac1{N^2}+s_{\rm F}^2\varepsilon_{\rm act}^2\Bigr)\le CNq_Ns_{\rm F} .
\]
The last step uses $q_N\varepsilon_{\rm act}^2\le1$, $s_{\rm F}\le1$ and $q_N/N^2\le1/q_N\le s_{\rm F}$.

\textbf{Step 3. Vertices that are not low.}
Let $\evy_v=j$. Since $\rD_v^+=\rD_v$,
\[
 (\mW\rvf_k)_v-\omega_NP_{jk}=\frac{1}{\rD_v\rD^{\rm F}_k}\Bigl\{\rD_{v,\gV_{{\rm F},k}}-\frac{P_{jk}\rD_v\rD^{\rm F}_k}{(N-1)q_N}\Bigr\}
 =\frac{1}{\rD_v\rD^{\rm F}_k}\Bigl\{S_v+\frac{P_{jk}\rD_v}{N-1}\Bigl(V_k-\frac{\rD^{\rm F}_k}{q_N}\Bigr)\Bigr\}.
\]
By Step~1, $\rD^{\rm F}_k\ge q_NV_k/2$ and $|V_k-\rD^{\rm F}_k/q_N|\le\varepsilon_{\rm vol}V_k$. With $\rD_v\ge\theta_{\min}q_N/2$ and $V_k\ge c|\gV_{\rm F}|$,
\[
 \rD_v^+\bigl((\mW\rvf_k)_v-\omega_NP_{jk}\bigr)^2\le\frac{2S_v^2}{\rD_v(\rD^{\rm F}_k)^2}+\frac{2P_{\max}^2\rD_v\varepsilon_{\rm vol}^2V_k^2}{(N-1)^2(\rD^{\rm F}_k)^2}
 \le\frac{C\,S_v^2}{q_N^3|\gV_{\rm F}|^2}+C\omega_N^2\,\frac{\rD_v}{q_N} .
\]
By Step~2 and Lemma~\ref{lem:ls_degrees} the sum over these vertices is at most $C/(q_N^2|\gV_{\rm F}|)+CN\omega_N^2$. Since $N\omega_N\ge1/q_N$ and $|\gV_{\rm F}|\le N$, both terms are at most $CN^2\omega_N^2/|\gV_{\rm F}|$.

\textbf{Step 4. Low vertices.}
Here $\rD_v^+\le\theta_{\min}q_N/2$ and $\rD_{v,\gV_{{\rm F},k}}\le\rD_v\le \rD_v^+$, so
\begin{align*}
 \rD_v^+\bigl((\mW\rvf_k)_v-\omega_NP_{jk}\bigr)^2
 &\le\frac{2\rD_{v,\gV_{{\rm F},k}}^2}{\rD_v^+(\rD^{\rm F}_k)^2}+2\rD_v^+\omega_N^2P_{\max}^2\\
 &\le Cq_N\Bigl(\frac1{q_N^2|\gV_{\rm F}|^2}+\omega_N^2\Bigr)\le Cq_N\omega_N^2\bigl(s_{\rm F}^{-2}+1\bigr)\le Cq_N^3\omega_N^2 .
\end{align*}
By Lemma~\ref{lem:ls_degrees} the sum over the low vertices is at most $CN\omega_N^2\le CN^2\omega_N^2/|\gV_{\rm F}|$.
\end{proof}

\begin{proof}[Proof of Proposition~\ref{prop:ls_start}]
Let $q_{\rm LS}$ be the constant of Lemma~\ref{lem:ls_first_degree}, enlarged so that $q_{\rm LS}\ge2/\theta_{\min}$. If $q_N<q_{\rm LS}$ or $|\gV_{\rm F}|q_N<N$, then $N/(q_N|\gV_{\rm F}|)\ge1/q_{\rm LS}$, and since $g_{\rm LS}\le P_{\max}$ the right side of \eqref{eqn:ls_errors} is at least $1$ once
$C_{\rm LS}\ge q_{\rm LS}P_{\max}^2$. So we may assume $q_N\ge q_{\rm LS}$ and $|\gV_{\rm F}|q_N\ge N$, that is \eqref{eqn:ls_standing}. We work on $\mathcal E_{\rm act}$ and on the events of Lemmas~\ref{lem:ls_degrees} to~\ref{lem:ls_first_degree}, which hold outside probability $Cq_N/N$.

\textbf{Step 1. Distance to the population value.}
Take $\omega_N$ as in Lemma~\ref{lem:ls_first_degree}. For $k\in[K]$ and $t\ge1$ put
\[
 \rvh^{(t)}_k\coloneqq \omega_N\,(\mB^{t-1}\mP)_{:,k}\in\R^K,\qquad
 \rvh_k\coloneqq\sum_{t=1}^T\gamma_t\rvh^{(t)}_k=\omega_N\mR_{:,k}.
\]
Then $\rvh^{(t+1)}_k=\mB\rvh^{(t)}_k$, and the entries of $\rvh^{(t)}_k$ are at most $\omega_NP_{\max}$. So the sum in
\[
 \mW^t\rvf_k-\rvh^{(t)}_k\circ\rvy=\mW^{t-1}\bigl(\mW\rvf_k-\rvh^{(1)}_k\circ\rvy\bigr)
 +\sum_{i=1}^{t-1}\mW^{t-1-i}\bigl(\mW(\rvh^{(i)}_k\circ\rvy)-(\mB\rvh^{(i)}_k)\circ\rvy\bigr)
\]
telescopes. By Lemma~\ref{lem:ls_form}(ii) the powers of $\mW$ do not increase the norm. With \eqref{eqn:ls_first_degree}, and \eqref{eqn:ls_step} for $\rvh=\rvh^{(i)}_k$, every one of the $t$ terms has norm at most $CN\omega_N/\sqrt{|\gV_{\rm F}|}$, because $\sqrt N\omega_N\le N\omega_N/\sqrt{|\gV_{\rm F}|}$. Since $\sum_t\gamma_tt\le \beta+\beta^2/(1-\beta)\le1/(1-\beta)$,
\begin{equation}\label{eqn:ls_distance}
 \bigl\|\rvg_k-\rvh_k\circ\rvy\bigr\|_{\mD}\le\frac{CN\omega_N}{(1-\beta)\sqrt{|\gV_{\rm F}|}}\,,\qquad
 \sum_{k=1}^K\bigl\|\rvg_k-\rvh_k\circ\rvy\bigr\|_{\mD}^2\le\frac{CN^2\omega_N^2}{(1-\beta)^2|\gV_{\rm F}|} .
\end{equation}

\textbf{Step 2. Counting.}
Let $v\notin\gV_{\rm F}$ with $\evy_v=j$ be not low and $\widehat{\evy}^{(0)}_v\ne j$. Then $\mH^{(T)}_{vk}\ge \mH^{(T)}_{vj}$ for some $k\ne j$: if the row is zero, all entries are equal,
and otherwise the start is a maximizer $k\ne j$. By \eqref{eqn:ls_form}, $(\rvg_k)_v\ge (\rvg_j)_v$. Since
$(\rvh_j)_j-(\rvh_k)_j=\omega_N(R_{jj}-R_{jk})\ge \omega_Ng_{\rm LS}$,
\[
 \bigl((\rvg_k)_v-(\rvh_k)_j\bigr)-\bigl((\rvg_j)_v-(\rvh_j)_j\bigr)\ge \omega_Ng_{\rm LS},
 \qquad\text{so}\qquad
 \sum_{k'=1}^K\bigl((\rvg_{k'})_v-(\rvh_{k'})_j\bigr)^2\ge\tfrac12\omega_N^2g_{\rm LS}^2 .
\]
Multiply by $\rD_v^+\ge\theta_{\min}q_N/2$ and sum over these vertices. By \eqref{eqn:ls_distance} their number is at most
$CN^2/((1-\beta)^2g_{\rm LS}^2q_N|\gV_{\rm F}|)$. The start is correct on $\gV_{\rm F}$, and the number of low vertices is at most $CN/q_N^3\le CN^2/(q_N|\gV_{\rm F}|)$ by Lemma~\ref{lem:ls_degrees}. Dividing by $N$ and using $g_{\rm LS}\le P_{\max}$ gives \eqref{eqn:ls_errors}.
\end{proof}

\paragraph*{Consequence for Theorem~\ref{thm:one}.}
Let the rows of $\mP$ be distinct, and let $\rho_\ast$ and $C_0$ be the constants of Theorem~\ref{thm:one}. If $q_N\ge C_0$ and $q_N|\gV_{\rm F}|/N\ge C_{\rm LS}/((1-\beta)^2g_{\rm LS}^2\rho_\ast)$, then Algorithm~\ref{alg:label_start} makes at most $\rho_\ast N$ errors in the true names outside probability $p_N=C_{\rm LS}q_N/N$, so Theorem~\ref{thm:one} holds for it. If $q_N\to\infty$, $|\gV_{\rm F}|$ may be of order $N/q_N=o(N)$.

\paragraph*{When the condition $g_{\rm LS}>0$ holds.}

\begin{lemma}[Sufficient conditions for $g_{\rm LS}>0$]\label{lem:ls_condition}
Assume Assumptions~\ref{ass:communities} and~\ref{ass:graph_regime}, and put $\gamma(x)\coloneqq\sum_{t=1}^T\gamma_tx^t$.
\begin{enumerate}[label=\textup{(\roman*)},leftmargin=1.8em,itemsep=3pt,topsep=2pt]
\item \emph{Equal off-diagonal entries.} If $P_{jk}=p$ for all $j\ne k$, as always for $K=2$, then $R_{jj}-R_{jk}=\gamma(1-p)/a_j$ for all $j\ne k$. So $g_{\rm LS}>0$ if $p<1$, or equivalently if $P_{jj}>p$ for all $j$.
\item \emph{Most edges stay.} Let $b_{\rm out}\coloneqq\max_j(1-B_{jj})$ be the largest expected share of the edges of a vertex that leave its
community. If $b_{\rm out}<(1-\beta)/(2-\beta)$, then $g_{\rm LS}\ge(2\gamma(1-b_{\rm out})-\beta)/\max_ja_j>0$.
\end{enumerate}
\end{lemma}

\begin{proof}[Proof of Lemma~\ref{lem:ls_condition}]
(i) Since $B_{jk}=pa_k$ for $k\ne j$ and the rows of $\mB$ sum to one, $\mB=(1-p)\id_K+p\ones\rva^\sT$. The matrix $\ones\rva^\sT$ is a projection, so $\mB^t=(1-p)^t\id_K+\{1-(1-p)^t\}\ones\rva^\sT$, and
$\mB^{t-1}\mP=\mB^t\diag(\rva)^{-1}=(1-p)^t\diag(\rva)^{-1}+\{1-(1-p)^t\}\ones\ones^\sT$. Sum over $t$ with the weights $\gamma_t$. Finally $P_{jj}=B_{jj}/a_j=p+(1-p)/a_j$, and $\gamma(1-p)>0$ if $p<1$.

(ii) The matrices $\mB^{t-1}\mP=\mP\diag(\rva)\mP\cdots\diag(\rva)\mP$ are symmetric, and so is $\mR$. We have $(\mB^t)_{jj}\ge B_{jj}^t\ge(1-b_{\rm out})^t$, so $a_jR_{jj}=\sum_t\gamma_t(\mB^t)_{jj}\ge\gamma(1-b_{\rm out})$. For $k\ne j$, because $\mB^t$ is stochastic,
$a_jR_{jk}=a_jR_{kj}=\sum_t\gamma_t(\mB^t)_{kj}\le\sum_t\gamma_t\{1-(\mB^t)_{kk}\}\le \beta-\gamma(1-b_{\rm out})$. So
$R_{jj}-R_{jk}\ge(2\gamma(1-b_{\rm out})-\beta)/a_j$. For $x\in[0,1]$, $\gamma(x)-(1-\beta)\sum_{t\ge1}(\beta x)^t=(\beta x)^T\{1-(1-\beta)/(1-\beta x)\}\ge0$, so
$\gamma(x)\ge(1-\beta)\beta x/(1-\beta x)$, which exceeds $\beta/2$ if and only if $x>1/(2-\beta)$.
\end{proof}

\section{Proof for Section~\ref{sec:alg_refine}: first refinement}\label{app:first}

\subsection{Proof of Proposition~\ref{prop:oa_first}: the first refinement}\label{app:proof_oa_first}

\paragraph*{Graph and feature contrasts.}

For $\evy_v=j$ and $\ell\ne j$, recall $T^{\rm A}_v(j,\ell)=L^{\rm A}_v(\ell)-L^{\rm A}_v(j)$, and define the \emph{ideal graph contrast} using the true partition and parameters,
\begin{equation}\label{eqn:fus_ideal}
 T^{{\rm A}\star}_v(j,\ell)\coloneqq\sum_{u\ne v}A_{vu}\log\frac{P_{j\evy_u}}{P_{\ell\evy_u}} .
\end{equation}
If $v$ is assigned to a community other than $j$ in a round of Algorithm~\ref{alg:first_refinement}, or of Algorithm~\ref{alg:second_refinement} with tilts $\rvs$ satisfying $s_{\ell j}=1-s_{j\ell}$, then for some $\ell\ne j$, respectively,
\begin{equation}\label{eqn:fus_error_condition}
 T^{\rm A}_v(j,\ell)+L^{\rm X}_v(\ell)-L^{\rm X}_v(j)\le0,\qquad
 T^{\rm A}_v(j,\ell)+w\,T^{\rm X}_v(j,\ell; s_{j\ell})\le0 .
\end{equation}
For the second claim, $T^{\rm X}_v(\ell,j; 1-s)=-T^{\rm X}_v(j,\ell; s)$, so $(j,\ell)\mapsto T^{\rm X}_v(j,\ell; s_{j\ell})$ is antisymmetric: if all contrasts of $j$ are positive, no other community beats $j$ and $v$ is assigned to $j$. When the rows of $\mP$ are distinct, put $c_P\coloneqq\frac{\theta_{\min}}9\min_{j\ne\ell}\{1-h_{j\ell}(\tfrac12)\}>0$ (by~\eqref{eqn:graph_divergence_bounds}), $\lambda_P\coloneqq\log(P_{\max}/P_{\min})>0$ (so $|\log(P_{ja}/P_{\ell a})|\le\lambda_P$), and
\begin{equation}\label{eqn:fus_constants}
 \varepsilon_0\coloneqq\frac{c_P}{\lambda_P} .
\end{equation}

\begin{lemma}[Graph contrast of any partition]\label{lem:fus_graph}
With $\rho_{\rm A}\in(0,c_0/16]$ and $C_{\rm A}$ of Lemma~\ref{lem:partition_pathwise}, on $\mathcal E_{\rm A}$, for all large $N$: for every partition $\widehat{\rvy}$ of $[N]$ with $\eta(\widehat{\rvy})\le\rho_{\rm A}$ and error set $\gM=\gM(\widehat{\rvy})$, every group has at least $\tfrac12c_0N$ vertices, and for every vertex $v$ with $\evy_v=j$ and every $\ell\ne j$,
\begin{equation}\label{eqn:fus_graph}
 T^{\rm A}_v(j,\ell)\ge T^{{\rm A}\star}_v(j,\ell)-2\lambda_P\,\rD_{v,\gM}
 -4C_{\rm A}\bigl(\eta(\widehat{\rvy})+q_N^{-1/2}\bigr)\rD_v-\log\frac2{c_0}.
\end{equation}
\end{lemma}

\begin{proof}[Proof of Lemma~\ref{lem:fus_graph}]
Fix $\widehat{\rvy}$ and $v$. The restriction of $\widehat{\rvy}$ to $[N]\setminus\{v\}$ has at most $\eta(\widehat{\rvy})N$ errors, and the graph score of $v$ uses its block estimates $\widehat P_{k\ell}$ and group sizes. By Lemma~\ref{lem:partition_pathwise}, the truncations in the block estimates are inactive, and $|\widehat P_{k\ell}/P_{k\ell}-1|\le C_{\rm A}(\eta(\widehat{\rvy})+q_N^{-1/2})\le\tfrac14$ for $\eta(\widehat{\rvy})\le\rho_{\rm A}$ and $q_N\ge C_0$. Since $|\log(1+x)|\le2|x|$ for $|x|\le\tfrac12$, replacing $\log(\widehat P_{ja}/\widehat P_{\ell a})$ by $\log(P_{ja}/P_{\ell a})$ in
\[
 T^{\rm A}_v(j,\ell)=\log\frac{|\widehat{\gV}_j\setminus\{v\}|}{|\widehat{\gV}_\ell\setminus\{v\}|}
 +\sum_{a=1}^K\widehat{\rD}_{v,a}\log\frac{\widehat P_{ja}}{\widehat P_{\ell a}},
\]
costs at most $4C_{\rm A}(\eta(\widehat{\rvy})+q_N^{-1/2})\rD_v$. On $\mathcal E_{\rm A}$, $|\widehat{\gV}_j\setminus\{v\}|\ge|\gV_j|-\rho_{\rm A}N-1\ge\tfrac12c_0N$ for large $N$, and $|\widehat{\gV}_\ell\setminus\{v\}|\le N$, so the first term is at least $-\log(2/c_0)$. Finally
\[
 \sum_{a=1}^K\widehat{\rD}_{v,a}\log\frac{P_{ja}}{P_{\ell a}}-T^{{\rm A}\star}_v(j,\ell)
 =\sum_{u\in\gM\setminus\{v\}}A_{vu}\Bigl\{\log\frac{P_{j\widehat{\evy}_u}}{P_{\ell\widehat{\evy}_u}}-\log\frac{P_{j\evy_u}}{P_{\ell\evy_u}}\Bigr\},
\]
because the two sums differ only in the neighbors $u$ with $\widehat{\evy}_u\ne\evy_u$. Each brace is at most $2\lambda_P$ in absolute value.
\end{proof}

\begin{lemma}[Feature contrast in the first refinement]\label{lem:fus_features}
On $\mathcal E_{\rm X}$, for all large $N$, every partition $\widehat{\rvy}$ of $[N]$ with $\eta(\widehat{\rvy})\le\rho_{\rm X}$, the constant in \eqref{eqn:eta_zero}, has groups of at least $\tfrac38c_0N$ vertices and an invertible pooled covariance. For every $v$ with $\evy_v=j$ and $\ell\ne j$,
\[
 L^{\rm X}_v(\ell)-L^{\rm X}_v(j)\ge \overline T^{\rm X}_v(j,\ell)-6/c_0,
\]
with $\overline T^{\rm X}_v$ of \eqref{eqn:refine_hat_delta}, which uses the group means with $v$.
\end{lemma}

\begin{proof}[Proof of Lemma~\ref{lem:fus_features}]
The first claims are Lemma~\ref{lem:fit}(i) and Corollary~\ref{cor:fit}(b). Recall that $\overline T^{\rm X}_v(j,\ell)=\overline L^{\rm X}_v(\ell)-\overline L^{\rm X}_v(j)$, where $\overline L^{\rm X}_v(k)$ is the score with $v$ in the group mean. Leaving $v$ out changes only the mean of its own group $k$, of size $\widehat N_k$, and multiplies $\rvx_v-\widehat\rvmu_k$ by $\widehat N_k/(\widehat N_k-1)$. So the score of this group grows by at most $3\overline L^{\rm X}_v(k)/(\widehat N_k-1)$ (since $\widehat N_k\ge3$ for large $N$). This lowers the left side only if $k=j$. By \eqref{eqn:refine_scatter}, $(N-K)\widehat{\mGamma}\succeq(\rvx_v-\widehat\rvmu_k)(\rvx_v-\widehat\rvmu_k)^\sT$, so $2\overline L^{\rm X}_v(k)\le N$, and the change is at most $\tfrac32N/(\widehat N_j-1)\le6/c_0$ for large $N$.
\end{proof}

\paragraph*{One-round contraction.}

With a share $\eta$ of errors, the features and the graph together still give evidence of at least the order $\min\{\log N,1/\eta\}$ for every pair of communities, and $e^{-c/\eta}$ is much smaller than $\eta$.

\begin{lemma}[One round of the first refinement]\label{lem:fus_coarse}
There are constants $\rho_\ast,C_1>0$ and $c_1\in(0,1)$ such that, if $q_N\ge C_0$, then outside probability $CN^{-\nu}$, for all large $N$, every partition $\widehat{\rvy}$ of $[N]$ with $\eta(\widehat{\rvy})\le\rho_\ast$, possibly depending on all the data, has an image $\widehat{\rvy}'$ under one round with
\[
 \eta(\widehat{\rvy}')\le\tfrac14\eta(\widehat{\rvy})+\tfrac14\rho_1,\qquad\text{with $\rho_1$ of \eqref{eqn:oa_levels}.}
\]
\end{lemma}

\begin{proof}[Proof of Lemma~\ref{lem:fus_coarse}]
\textbf{Step 1. The event.}
Let $C_{\rm A},\rho_{\rm A}$ be as in Lemma~\ref{lem:partition_pathwise}, $\rho_{\rm X}$ as in \eqref{eqn:eta_zero}, and $C_\Delta,C_{\rm X}$ as in Lemma~\ref{lem:feature_score}. Put $\varepsilon_{\rm A}\coloneqq\min\{1,c_P/\theta_{\max}\}$, and let
\[
 \rho_\ast\le\min\Bigl\{\rho_{\rm A},\,\rho_{\rm X},\,\frac{\varepsilon_{\rm A}}{8C_{\rm A}},\,e^{-4},\,e^{-4}\Bigl(\frac{\varepsilon_0}{4eP_+}\Bigr)^2\Bigr\}.
\]
Take $C_0$ so large that $4C_{\rm A}q_N^{-1/2}\le\varepsilon_{\rm A}/2$, $\varepsilon_0q_N\ge\max\{32,7(\nu+1)\}$ and $c_Pq_N\ge C_{\rm X}+6/c_0$. Let $\mathcal E_1$ be the intersection of $\mathcal E_{\rm X}$, $\mathcal E_{\rm A}$, the event of Lemma~\ref{lem:fus_neighbours} with $r=\varepsilon_0q_N$ (at most $\sqrt N$ for large $N$) and threshold $\rho_\ast$, and the event that for all $j\ne\ell$ and all integers $x\in[0,N]$
\begin{equation}\label{eqn:fus_coarse_counts}
 \Bigl|\Bigl\{v\in\gV_j:\ T^{{\rm A}\star}_v(j,\ell)-\varepsilon_{\rm A}\rD_v\le4c_Pq_N+\log\tfrac2{c_0}-x\Bigr\}\Bigr|\le CN\exp\bigl\{-6c_Pq_N-\tfrac x2\bigr\}+C\log N .
\end{equation}
Then $\P(\mathcal E_1^c)\le CN^{-\nu}$. The first three events are treated in Appendix~\ref{app:noise_bounds} and in Lemmas~\ref{lem:model_noise_event} and~\ref{lem:fus_neighbours}. For \eqref{eqn:fus_coarse_counts} apply Lemma~\ref{lem:fus_count}(ii) with $\gJ=\{j\}$, $\nu+2$ in place of $\nu$, and $g(a)=-\frac12\{\log(P_{ja}/P_{\ell a})-\varepsilon_{\rm A}\}$. For $\evy_v=j$ this gives
$W_v=\exp\{-\frac12(T^{{\rm A}\star}_v(j,\ell)-\varepsilon_{\rm A}\rD_v)\}$, and $\lambda_j=1-e^{\varepsilon_{\rm A}/2}h_{j\ell}(\tfrac12)$. By $1-h_{j\ell}(\tfrac12)\ge9c_P/\theta_{\min}$, $h_{j\ell}\le1$, $e^{\varepsilon_{\rm A}/2}-1\le\varepsilon_{\rm A}$ and $\theta_{\max}\varepsilon_{\rm A}\le c_P$, $\theta\lambda_j\ge8c_P$ for all $\theta\in[\theta_{\min},\theta_{\max}]$. A vertex counted in \eqref{eqn:fus_coarse_counts} has $W_v\ge\exp\{-2c_Pq_N-\frac12\log\frac2{c_0}+\frac x2\}$, so the lemma with $\lambda_\ast=8c_P$ gives the bound. A union over the pairs and the $N+1$ integers costs at most $CN^{-\nu-1}$.

From now on we work on $\mathcal E_1$. Let $\widehat{\rvy}$ be a partition with $\eta(\widehat{\rvy})\le\rho_\ast$ and error set $\gM$, and put $\eta\coloneqq\max\{\eta(\widehat{\rvy}),1/N\}$, which is at most $\rho_\ast$ for large $N$. By Lemma~\ref{lem:fus_features} the round is defined.

\textbf{Step 2. What an error requires.}
Let $v\in\gV_j$ be assigned to $\ell\ne j$. With $\widehat\Delta_{j\ell}$ of \eqref{eqn:refine_hat_delta}, by \eqref{eqn:fus_error_condition}, Lemma~\ref{lem:fus_features} and Lemma~\ref{lem:feature_score}(i),
\[
 0\ge T^{\rm A}_v(j,\ell)+\tfrac14\widehat\Delta_{j\ell}^2-C_{\rm X}-6/c_0-|\widehat{\vdelta}_{j\ell}^\sT\widehat{\mGamma}^{-1}\bm\zeta_v|.
\]
So $|\widehat{\vdelta}_{j\ell}^\sT\widehat{\mGamma}^{-1}\bm\zeta_v|\ge\tfrac18\widehat\Delta_{j\ell}^2+c_Pq_N$ or $T^{\rm A}_v(j,\ell)<2c_Pq_N-\tfrac18\widehat\Delta_{j\ell}^2$. In the second case, if also $\rD_{v,\gM}<\varepsilon_0q_N$, then \eqref{eqn:fus_graph} and $2\lambda_P\varepsilon_0=2c_P$ give
\begin{equation}\label{eqn:fus_bad_graph_ideal}
 T^{{\rm A}\star}_v(j,\ell)-\varepsilon_{\rm A}\rD_v<4c_Pq_N+\log\tfrac2{c_0}-\tfrac18\widehat\Delta_{j\ell}^2 .
\end{equation}

\textbf{Step 3. The evidence for a pair.}
For small $\rho_\ast$ and large $N$, all pairs satisfy
\begin{equation}\label{eqn:fus_evidence}
 \widehat\Delta_{j\ell}^2+c_Pq_N\ge c\min\{\log N,1/\eta\} .
\end{equation}
Under Assumption~\ref{ass:recovery}(i), $c\log N\le\D_{j\ell}(1)\le C(q_N+\Delta_{j\ell}^2)$, so $q_N\ge c\log N$ or $\Delta_{j\ell}^2\ge c\log N$. The first case is clear. In the second case \eqref{eqn:fus_delta_hat} and $\Delta_{\max}^2\le C\log N$ give $\widehat\Delta_{j\ell}^2\ge c(\log N)/(1+C\eta\log N)-C_\Delta\ge c\min\{\log N,1/\eta\}-C_\Delta$, and $\min\{\log N,1/\eta\}$ is large.

\textbf{Step 4. The count.}
By Lemma~\ref{lem:fus_neighbours}, at most $\frac8{\varepsilon_0q_N}|\gM|$ vertices have $\rD_{v,\gM}\ge\varepsilon_0q_N$. For every pair, Lemma~\ref{lem:feature_score}(iii) with $b=c_Pq_N$ and \eqref{eqn:fus_evidence} bound the number of $v\in\gV_j$ in the first case of Step~2 by
$CNe^{-c\min\{\log N,1/\eta\}}+CN\delta_N^2/\min\{\log N,1/\eta\}$. By \eqref{eqn:fus_coarse_counts} with $x=\min\{\lfloor\frac18\widehat\Delta_{j\ell}^2\rfloor,N\}$ and \eqref{eqn:fus_evidence}, the number of $v\in\gV_j$ with \eqref{eqn:fus_bad_graph_ideal} is at most $CNe^{-c\min\{\log N,1/\eta\}}+C\log N$. Summing over the pairs,
\[
 \eta(\widehat{\rvy}')\le\frac{8\eta}{\varepsilon_0q_N}+C\Bigl(e^{-c\min\{\log N,1/\eta\}}+\frac{\delta_N^2}{\min\{\log N,1/\eta\}}+\frac{\log N}{N}\Bigr).
\]
Here $e^{-c\min\{\log N,1/\eta\}}\le N^{-c}+e^{-c/\eta}\le N^{-c}+C\eta^2$ and $\delta_N^2/\min\{\log N,1/\eta\}\le\delta_N^2/\log N+\delta_N^2\eta$. So
\[
 \eta(\widehat{\rvy}')\le\Bigl(\frac8{\varepsilon_0q_N}+C\rho_\ast+C\delta_N^2\Bigr)\eta+C\Bigl(N^{-c}+\frac{\delta_N^2}{\log N}+\frac{\log N}{N}\Bigr).
\]
For $q_N\ge C_0$, small $\rho_\ast$ and large $N$ the first bracket is at most $\frac14$. Since $\eta\le\eta(\widehat{\rvy})+1/N$, the claim holds for $c_1=\min\{c,\frac12\}$ and a large $C_1$.
\end{proof}

\begin{proof}[Proof of Proposition~\ref{prop:oa_first}]
Take the constants of Lemma~\ref{lem:fus_coarse}, work on its event, and let $\eta^{(t)}$ be the share of errors after $t$ rounds without the stopping rules. Keeping true labels on $\gV_{\rm F}$ fixed only removes errors after each round, so Lemma~\ref{lem:fus_coarse} holds whether $\gV_{\rm F}=\emptyset$ or $\gV_{\rm F}\ne\emptyset$. For large $N$, $\rho_1\le\rho_\ast$, so by induction $\eta^{(t)}\le\rho_\ast$ and $\eta^{(t)}\le4^{-t}+\frac13\rho_1$ for all $t$. Since $4^{-\lceil\log N\rceil}\le N^{-\log4}\le\frac23\rho_1$ for large $N$, there are at most $\rho_1N$ errors after $\lceil\log N\rceil$ rounds. All these partitions have groups of at least two vertices and an invertible pooled covariance (Lemma~\ref{lem:fus_features}). So the rounds stop only at a fixed point or after $\lceil\log N\rceil$ steps, and in both cases $\widehat{\rvy}^{(1)}$ is the partition after $\lceil\log N\rceil$ rounds.
\end{proof}

\section{Proofs for Section~\ref{sec:result_adaptation}: weight selection and second refinement}\label{app:second}

\subsection{Proof of Proposition~\ref{prop:oa_certificate}: the estimated weight and tilts}\label{app:proof_oa_certificate}

Recall $\rho_1$ from \eqref{eqn:oa_levels}, and $\overline G_{j\ell}(s)$ and \eqref{eqn:averaged_divergence_bounds} from Section~\ref{sec:result_adaptation}. The empirical divergences $\widehat G_{j\ell}(s)$ of \eqref{eqn:estimated_graph_divergence} and $\widehat F_{j\ell}(s)$ (Section~\ref{sec:result_adaptation}) are computed from a partition $\widehat{\rvy}^{(1)}$ with at most $\rho_1N$ errors.

\begin{lemma}[Accuracy of $\widehat G_{j\ell}$]\label{lem:estimated_divergence}
On events with the following probabilities, for all large $N$, every partition with at most $\rho_1N$ errors satisfies for all $j\ne\ell$ and $s\in\mathcal G_N$:
\begin{enumerate}[label=\textup{(\roman*)},leftmargin=1.8em,itemsep=2pt,topsep=2pt]
\item $\widehat G_{j\ell}(s)\ge \overline G_{j\ell}(s)-\frac1{16}\tau_N-C\sqrt{\log N}$, outside probability $Ce^{-c\tau_N}$;
\item $\widehat G_{j\ell}(s)\ge\min\{\overline G_{j\ell}(s),\log N\}-C\sqrt{\log N}$, outside probability $CN^{-\nu}$;
\item if $\overline G_{j\ell}(s)\le(1+\frac18P_{\min})\log N$, then $\widehat G_{j\ell}(s)\le \overline G_{j\ell}(s)+C\sqrt{\log N}$, outside probability $CN^{-\nu}$.
\end{enumerate}
\end{lemma}

For much larger $\overline G_{j\ell}(s)$ than in~(iii) the mean of $h_{j\ell}(s)^{\rD_v}$ comes from degrees that typically no vertex has.

\begin{proof}[Proof of Lemma~\ref{lem:estimated_divergence}]
Fix $j\ne\ell$ and $s\in\mathcal G_N$, and write $h=h_{j\ell}(s)$, $G=G_{j\ell}(s)$, $\overline G=\overline G_{j\ell}(s)$ and $U_v\coloneqq e^{-\theta_vq_N(1-h)}$, so $\E U_v=e^{-\overline G}$. There are at most $C\log N$ triples $(j,\ell,s)$, so it suffices to treat one. By Lemma~\ref{lem:partition_pathwise}, on $\mathcal E_{\rm A}$ all partitions considered have
$h_-\le\widehat h_{j\ell}(s)\le h_+$, where $h_-\coloneqq e^{-\varepsilon_h}h$, $h_+\coloneqq\min\{1,e^{\varepsilon_h} h\}$ and $\varepsilon_h\coloneqq C(\rho_1+q_N^{-1/2})$ is at most $\log2$ for $q_N\ge C_0$. Since $q_N\rho_1\le C\rho_1\log N\to0$, $\varepsilon_h q_N\le C\sqrt{q_N}$. So
\begin{equation}\label{eqn:degree_power_bounds}
 -\log\Bigl\{\frac1N\sum_{v=1}^Nh_+^{\rD_v}\Bigr\}\le\widehat G_{j\ell}(s)\le-\log\Bigl\{\frac1N\sum_{v=1}^Nh_-^{\rD_v}\Bigr\},
\end{equation}
where the outer terms do not depend on the partition. Moreover $1-h_+\ge1-h-2\varepsilon_h$ and $1-h\le1-h_-\le1-h+\varepsilon_h$.

\textbf{Parts (i) and (ii).}
Put $S\coloneqq\sum_vh_+^{\rD_v}$ and $b\coloneqq e^{C\sqrt{q_N}-\overline G}$ with a large constant $C$. We show that, for all large $N$ and all integers $1\le t\le2\log N$,
\[
 \E S\le2Nb,\qquad \E S^t\le2t^t(1+Nb)^t .
\]
Let $v_1,\ldots,v_k$ be distinct, $k\le2\log N$. Apply Lemma~\ref{lem:fus_count}(i) with the constant function $g=\log h_+$, which satisfies $\log P_{\min}\le g\le0$. Then $W_v=h_+^{\rD_v}$ and $\lambda_j=1-h_+$ for every $j$, by \eqref{eqn:dc_normalization}. So the mean of $\prod_ih_+^{\rD_{v_i}}$ given the labels and activities of the $v_i$ is at most $2\prod_ie^{-(1-h_+)\theta_{v_i}q_N}\le2\prod_ie^{C\sqrt{q_N}}U_{v_i}$, and $\E\prod_ih_+^{\rD_{v_i}}\le2b^k$. The case $k=1$ is the first claim. For the second, expand $S^t$ into a sum over $(v_1,\ldots,v_t)\in[N]^t$. Since $h_+\le1$, repeated indices can be dropped, and for every partition of $[t]$ into $k$ classes of equal indices the sum is at most $2(Nb)^k\le2(1+Nb)^t$. There are at most $t^t$ partitions of $[t]$.

By Markov's inequality for $S$, $S\le2Nb\,e^{\tau_N/16}$ outside probability $e^{-\tau_N/16}$, which proves~(i). By Markov's inequality for $S^t$ with $t=\lceil\log N\rceil$, $S\le e^{\nu+1}t\,(1+Nb)$ outside probability $2N^{-\nu-1}$. Then $S/N\le C(\log N)(N^{-1}+b)$, which proves~(ii).

\textbf{Part (iii).}
Let $\overline G\le(1+\frac18P_{\min})\log N$. For independent nonnegative variables $X_v$ and $\mu_X\coloneqq\sum_v\E X_v$, $S_2\coloneqq\sum_v\E X_v^2$,
\begin{equation}\label{eqn:lower_tail}
 \P\Bigl(\sum_vX_v\le\tfrac12\mu_X\Bigr)\le\exp\Bigl(-\frac{\mu_X^2}{8S_2}\Bigr),
\end{equation}
because $\E e^{-tX}\le1-t\E X+\frac12t^2\E X^2$ for $t\ge0$ (optimized at $t=\mu_X/(2S_2)$). Let $\gW$ consist of the first $\lceil Ne^{-\sqrt{\log N}}\rceil$ vertices, and write $\rD_v=\rD_{v,\gW}+\rD_{v,[N]\setminus\gW}$. For $v\in\gW$, the mean of $\rD_{v,\gW}$ is at most $|\gW|Q_+\le C(\log N)e^{-\sqrt{\log N}}$, so by Lemma~\ref{lem:chernoff_basic}
$\rD_{v,\gW}\le 4(\nu+2)\sqrt{\log N}$ for all $v\in\gW$ outside probability $CN^{-\nu}$.

Given $(\rvy,\mTheta)$, the variables $X_v\coloneqq h_-^{\rD_{v,[N]\setminus\gW}}$, $v\in\gW$, are independent. Let $p_{vu}=\theta_v\theta_uQ_{\evy_v\evy_u}\le C(\log N)/N$. If $(\rvy,\mTheta)$ satisfies the activity-volume bound in $\mathcal E_{\rm A}$ (Lemma~\ref{lem:model_noise_event}) for $\gS=[N]$, then $\sum_{u\notin\gW}p_{vu}=\theta_vq_N+O(1)$ by \eqref{eqn:dc_normalization}, because $\gW$ contributes at most $|\gW|Q_+$. Hence
\[
 \E[X_v\mid\rvy,\mTheta]\ge ce^{-C\sqrt{q_N}}U_v,\qquad
 \E[X_v^2\mid\rvy,\mTheta]\le Ce^{-(1-h_-^2)\theta_vq_N}\le Ce^{-\frac12P_{\min}G}\,U_v .
\]
The last step uses $1-h_-^2=(1-h_-)(1+h_-)$, $1-h_-\ge1-h$, $h_-\ge\frac12P_{\min}$ and $\theta_v\ge\theta_{\min}$. The $U_v$ are i.i.d.\ with $\E U_v=e^{-\overline G}$ and $\E U_v^2\le e^{-G}\E U_v$. By \eqref{eqn:averaged_divergence_bounds} with a small $\varepsilon$ and $G\le C\log N$, $e^{G-\overline G}\ge cN^{-1/4}$. So \eqref{eqn:lower_tail} for the
$U_v$ gives $\sum_{v\in\gW}U_v\ge\frac12|\gW|e^{-\overline G}$ outside probability $\exp(-c|\gW|N^{-1/4})$. Then \eqref{eqn:lower_tail} for the $X_v$ has, by $G\ge\frac12\overline G-C$,
\[
 \frac{\mu_X^2}{S_2}\ge ce^{-C\sqrt{\log N}}e^{\frac12P_{\min}G}\sum_{v\in\gW}U_v\ge ce^{-C\sqrt{\log N}}N\exp\bigl\{-(1-\tfrac14P_{\min})\overline G\bigr\}\ge N^{P_{\min}/16}
\]
for large $N$, because $(1-\frac14P_{\min})(1+\frac18P_{\min})\le1-\frac18P_{\min}$ and $P_{\min}\le1$. So outside probability $CN^{-\nu}$
\[
 \sum_{v=1}^Nh_-^{\rD_v}\ge h_-^{4(\nu+2)\sqrt{\log N}}\sum_{v\in\gW}X_v\ge\bigl(\tfrac12P_{\min}\bigr)^{4(\nu+2)\sqrt{\log N}}\cdot\tfrac12\mu_X\ge e^{-C\sqrt{\log N}}Ne^{-\overline G},
\]
and the right side of \eqref{eqn:degree_power_bounds} is at most $\overline G+C\sqrt{\log N}$.
\end{proof}

\begin{proof}[Proof of Proposition~\ref{prop:oa_certificate}]
Work on $\mathcal E_{\rm X}$, which holds outside probability $CN^{-\nu}$. By Corollary~\ref{cor:fit}(a), simultaneously for every partition $\widehat{\rvy}^{(1)}$ with $\eta(\widehat{\rvy}^{(1)})\le\rho_1$, its group means and covariances satisfy $\err_\Gamma,\err_\mu\to0$ and $\err_\Gamma\Delta_{\max}^2+\err_\mu\Delta_{\max}+\err_\mu^2\le C(1+\delta_N\log N)$. Since
$\widehat{\mGamma}_{j\ell}(s)^{-1}-\mGamma_{j\ell}(s)^{-1}=\widehat{\mGamma}_{j\ell}(s)^{-1}\bigl(\mGamma_{j\ell}(s)-\widehat{\mGamma}_{j\ell}(s)\bigr)\mGamma_{j\ell}(s)^{-1}$,
\[
 \sup_{s\in[0,1]}\bigl|\widehat F_{j\ell}(s)-F_{j\ell}(s)\bigr|\le C(1+\delta_N\log N)=o(\tau_N).
\]
Because $|G'_{j\ell}|\le C\log N$ (Lemma~\ref{lem:graph_exponents}) and $|F'_{j\ell}|\le C\Delta_{\max}^2\le C\log N$, rounding a maximizer of $G_{j\ell}+wF_{j\ell}$ to $\mathcal G_N$ costs $O(1)$. All errors $C\sqrt{\log N}$ in Lemma~\ref{lem:estimated_divergence} are $o(\tau_N)$.

(i) Intersect $\mathcal E_{\rm X}$ with the events of Lemma~\ref{lem:estimated_divergence}(i) and~(iii). The first claim follows from Lemma~\ref{lem:estimated_divergence}(i) and $\overline G\ge G$. For the second, let $s=\widehat s_{j\ell}(w)$, so $\widehat G_{j\ell}(s)+w\widehat F_{j\ell}(s)\ge\widehat{\D}(w)\ge\log n+\tau_N$. If $\overline G_{j\ell}(s)\le(1+\frac18P_{\min})\log N$, use Lemma~\ref{lem:estimated_divergence}(iii). Otherwise $\overline G_{j\ell}(s)\ge\log n+\tau_N$ for large $N$.

(ii) Intersect $\mathcal E_{\rm X}$ with the events of Lemma~\ref{lem:estimated_divergence}(ii) and~(iii). By Lemma~\ref{lem:estimated_divergence}(ii) at a grid point next to a maximizer of $G_{j\ell}+wF_{j\ell}$, the maximum of $\widehat G_{j\ell}+w\widehat F_{j\ell}$ over $\mathcal G_N$ is at least $\min\{\D(w),\log N\}-o(\tau_N)$. Let $s=\widehat s_{j\ell}(w)$ be the point where it is attained. If $\overline G_{j\ell}(s)\le(1+\frac18P_{\min})\log N$, use Lemma~\ref{lem:estimated_divergence}(iii). Otherwise $\overline G_{j\ell}(s)\ge\log N$.
\end{proof}

\subsection{Proof of Proposition~\ref{prop:oa_second}: the second refinement}\label{app:proof_oa_second}

With $C_1$ and $\rho_1$ of Proposition~\ref{prop:oa_first} put
\[
 \rho_2\coloneqq 3C_1\frac{\delta_N^2}{\log N}+(\log N)^{-4},
 \qquad
 \Delta_+\coloneqq 1+\Delta_{\max},
\]
so $\rho_1\le\frac12\rho_2$ for large $N$, and $\rho_2\log N\to0$.

\paragraph*{Bad vertices.}
Fix a weight $w\in[0,1]$ and a vector $\rvs=(s_{j\ell})_{j\ne\ell}$ of tilts in $\mathcal G_N$ with $s_{\ell j}=1-s_{j\ell}$. Like the ideal graph contrast in \eqref{eqn:fus_ideal}, recall from Section~\ref{sec:result_adaptation} that the \emph{ideal feature contrast} $T^{{\rm X}\star}_v(j,\ell; s)$ is obtained by replacing the estimates in \eqref{eqn:sg_score} with the true parameters $(\rvmu_k,\mGamma_k,\rvv_{j\ell}(s))$.
With $C_{\rm A}$ of Lemma~\ref{lem:partition_pathwise} put $\varepsilon_q\coloneqq8C_{\rm A}q_N^{-1/2}$, which is at most one for $q_N\ge C_0$. The set of \emph{bad} vertices is
\[
 \gB_{w,\rvs}\coloneqq\Bigl\{v\in[N]:\ T^{{\rm A}\star}_v(\evy_v,\ell)-\varepsilon_q\rD_v+w\,T^{{\rm X}\star}_v(\evy_v,\ell; s_{\evy_v\ell})\le \tfrac18\tau_N
 \ \text{for some }\ell\ne\evy_v\Bigr\}.
\]
We first bound the errors of Algorithm~\ref{alg:second_refinement} in terms of $|\gB_{w,\rvs}|$ uniformly over all weights and tilts (Lemmas~\ref{lem:oa_features}--\ref{lem:oa_bad}), then bound $\E|\gB_{w,\rvs}|$ for fixed safe $w$ and $\rvs$ (Lemma~\ref{lem:oa_size}), and finally combine them over the grid $\mathcal G_N$ to prove Proposition~\ref{prop:oa_second}.

\begin{lemma}[Feature contrasts close to the truth]\label{lem:oa_features}
Outside probability $CN^{-\nu}$, for all large $N$, every partition $\widehat{\rvy}$ with $\eta\coloneqq\eta(\widehat{\rvy})\le\rho_2$ has the following property for every vector of tilts. The second refinement is defined at $\widehat{\rvy}$, and there are
vectors $\rvd_{j\ell}\in\R^d$, which depend on $\widehat{\rvy}$ and on the tilts, such that for all $v$ with $\evy_v=j$ and all $\ell\ne j$ the feature contrast of $\widehat{\rvy}$ satisfies
\begin{equation}\label{eqn:oa_contrast}
 T^{\rm X}_v(j,\ell; s)\ge T^{{\rm X}\star}_v(j,\ell; s)-|\rvd_{j\ell}^\sT\bm\zeta_v|-b_N\quad\text{at }s=s_{j\ell},
 \qquad b_N\le C(1+\delta_N\log N)=o(\tau_N).
\end{equation}
For every pair at most $|\gM(\widehat{\rvy})|/(8K^2)$ vertices have $|\rvd_{j\ell}^\sT\bm\zeta_v|\ge\tau_N/32$.
\end{lemma}

\begin{proof}[Proof of Lemma~\ref{lem:oa_features}]
The contrasts do not change if all features are shifted, so we may take $\rvmu_1=\bzero$ and $\|\rvmu_k\|\le\Delta_+$. Let $\widetilde\rvmu_k$, $\widetilde{\mGamma}_k$ and $\widetilde{\rvv}_{k\ell}(s)$ be the means, sample covariances \eqref{eqn:refine_scatter}, and discriminants (Section~\ref{sec:divergences}) of the true partition of $\gS=[N]$, and mark those of $\gS=[N]\setminus\{v\}$ by a minus. We work on $\mathcal E_{\rm X}$. By \eqref{eqn:refine_fixed_sets}, all these means and covariances differ from $\rvmu_k$ and $\mGamma_k$ by at most $C\delta_N$ in norm, so the discriminants differ from $\rvv_{k\ell}(s)$ by at most $C\delta_N\Delta_+$. By \eqref{eqn:refine_all_sets} for the set $\{v\}$, $\|\bm\zeta_v\|\le C\sqrt N\,\delta_N$.

\textbf{Step 1. The fit to the true partition.} Outside probability $CN^{-\nu}$, for all $v\in[N]$, $k\ne\ell$ and $s\in\mathcal G_N$,
\begin{equation}\label{eqn:oa_all_projections}
 \bigl|\bm\zeta_v^\sT\rvv_{k\ell}(s)\bigr|\le C\log N,\qquad
 \bigl|\bm\zeta_v^\sT\bigl(\widetilde{\rvv}_{k\ell}(s)-\rvv_{k\ell}(s)\bigr)\bigr|\le C\delta_N\log N .
\end{equation}
Fix $v$, $k\ne\ell$, and $s\in\mathcal G_N$, and write $\rvv=\rvv_{k\ell}(s)$, $\widetilde{\rvv}=\widetilde{\rvv}_{k\ell}(s)$, and $\widetilde{\rvv}^-$ for the leave-$v$-out discriminant. Given $\evy_v$ and the other vertices, if \eqref{eqn:refine_fixed_sets} holds for $\gS=[N]\setminus\{v\}$, $\bm\zeta_v^\sT\rvv$ and $\bm\zeta_v^\sT(\widetilde{\rvv}^--\rvv)$ are sub-Gaussian with variance proxies at most $C\Delta_+^2$ and $C\delta_N^2\Delta_+^2$. This proves \eqref{eqn:oa_all_projections} with $\widetilde{\rvv}^-$ in place of $\widetilde{\rvv}$. If $\evy_v\notin\{k,\ell\}$, the two fits agree. Otherwise let $\evy_v=k$, by symmetry, and put $\rvr\coloneqq\rvx_v-\widetilde\rvmu_k^-$. Then $\|\rvr\|\le C\sqrt N\,\delta_N$, $|\rvr^\sT\widetilde{\rvv}^-|\le C\log N$ and
\[
 \widetilde\rvmu_k=\widetilde\rvmu_k^-+\frac{\rvr}{|\gV_k|},\qquad
 \widetilde{\mGamma}_k=\widetilde{\mGamma}_k^--\frac{\widetilde{\mGamma}_k^-}{|\gV_k|-1}+\frac{\rvr\rvr^\sT}{|\gV_k|}.
\]
Subtracting the linear systems for $\widetilde{\rvv}$ and $\widetilde{\rvv}^-$ gives
\[
 \bigl((1-s)\widetilde{\mGamma}_k+s\widetilde{\mGamma}_\ell\bigr)(\widetilde{\rvv}-\widetilde{\rvv}^-)=\frac{\rvr}{|\gV_k|}-(1-s)\Bigl\{\frac{\rvr\,(\rvr^\sT\widetilde{\rvv}^-)}{|\gV_k|}-\frac{\widetilde{\mGamma}_k^-\widetilde{\rvv}^-}{|\gV_k|-1}\Bigr\},
\]
so $\|\widetilde{\rvv}-\widetilde{\rvv}^-\|\le C\,\delta_N(\log N)/\sqrt N$
and $|\bm\zeta_v^\sT(\widetilde{\rvv}-\widetilde{\rvv}^-)|\le C\delta_N^2\log N$.

\textbf{Step 2. Means and covariances of $\widehat{\rvy}$.} Let $\widehat\rvmu_k,\widehat{\mGamma}_k$ be the fits of $\widehat{\rvy}$ over its full groups, $\gM=\gM(\widehat{\rvy})$, $\widehat N_k=|\widehat{\gV}_k|$, so $|\widehat N_k-|\gV_k||\le\eta N$ and $|\gV_k|,\widehat N_k\ge cN$. Put
$\varepsilon_\mu\coloneqq\max_k\|\widehat\rvmu_k-\widetilde\rvmu_k\|$ and $\mE_{\Gamma,k}\coloneqq\widehat{\mGamma}_k-\widetilde{\mGamma}_k$, which are zero if $\gM=\emptyset$. Let $\eta\ge1/N$. The sums of $\rvx_v$ over $\widehat{\gV}_k$ and $\gV_k$ differ by sums over two subsets $\gW$ of $\gM$. Writing $\mX_{\gW}$ and $\mZ_{\gW}$ for the submatrices with rows in $\gW$ (Appendix~\ref{app:fit}), by Lemma~\ref{lem:refine_count}(i) and $\log(e/\eta)\le2\log N$, such a set has
\[
 \|\mX_{\gW}\|_{\op}\le\sqrt{|\gM|}\,\Delta_++C\|\mZ_{\gW}\|_{\op}\le C\sqrt N\bigl(\sqrt{\eta\log N}+\delta_N\bigr),
 \qquad\Bigl\|\sum_{v\in\gW}\rvx_v\Bigr\|\le\sqrt{\eta N}\,\|\mX_{\gW}\|_{\op},
\]
so
\begin{equation}\label{eqn:oa_means}
 \varepsilon_\mu\le C\sqrt\eta\,\bigl(\sqrt{\eta\log N}+\delta_N\bigr).
\end{equation}
Let $\widetilde{\rvv}=\widetilde{\rvv}_{j\ell}(s)$ for some pair and tilt. By \eqref{eqn:oa_all_projections}, $|\rvx_v^\sT\widetilde{\rvv}|\le C\log N$ for all $v$. The sums $\sum\rvx_v\rvx_v^\sT$ over $\widehat{\gV}_k$ and $\gV_k$ differ by sums over two sets $\gW\subseteq\gM$, for which
\[
 \Bigl\|\sum_{v\in\gW}\rvx_v\rvx_v^\sT\widetilde{\rvv}\Bigr\|\le\|\mX_{\gW}\|_{\op}\Bigl(\sum_{v\in\gW}(\rvx_v^\sT\widetilde{\rvv})^2\Bigr)^{1/2}
 \le C\sqrt N\bigl(\sqrt{\eta\log N}+\delta_N\bigr)\cdot\sqrt{\eta N}\,\log N .
\]
The terms $\widehat N_k\widehat\rvmu_k\widehat\rvmu_k^\sT-|\gV_k|\widetilde\rvmu_k\widetilde\rvmu_k^\sT$ and $(\widehat N_k-|\gV_k|)\widetilde{\mGamma}_k$, applied to $\widetilde{\rvv}$, have norm at most $CN(\eta\Delta_+^3+\Delta_+^2\varepsilon_\mu)$. Together, by \eqref{eqn:oa_means},
\begin{equation}\label{eqn:oa_scatter_change}
 \|\mE_{\Gamma,k}\widetilde{\rvv}\|\le C\sqrt\eta\,\bigl((\log N)^{3/2}\sqrt\eta+\delta_N\log N\bigr).
\end{equation}

\textbf{Step 3. Contrasts.} By Corollary~\ref{cor:fit}(a) and $\rho_2\log N\to0$, all $\widehat{\mGamma}_k$ have eigenvalues between two positive constants, so the round is defined. With $\widehat{\rvv}=\widehat{\rvv}_{j\ell}(s)$ and $\rvd_{j\ell}\coloneqq\widetilde{\rvv}-\widehat{\rvv}$,
\[
 \bigl((1-s)\widehat{\mGamma}_j+s\widehat{\mGamma}_\ell\bigr)\rvd_{j\ell}=(\widetilde\rvmu_j-\widetilde\rvmu_\ell)-(\widehat\rvmu_j-\widehat\rvmu_\ell)+\bigl((1-s)\mE_{\Gamma,j}+s\mE_{\Gamma,\ell}\bigr)\widetilde{\rvv}.
\]
So $\|\rvd_{j\ell}\|\le C(\varepsilon_\mu+\max_k\|\mE_{\Gamma,k}\widetilde{\rvv}\|)$, and by \eqref{eqn:oa_means} and \eqref{eqn:oa_scatter_change}
\[
 \|\rvd_{j\ell}\|^2\le C\eta\bigl((\log N)^3\eta+(\log N)^2\delta_N^2\bigr).
\]
Let $\evy_v=j$, and write $\widehat\rvm$ and $\rvm$ for the midpoints of $\widehat\rvmu_j,\widehat\rvmu_\ell$ and of $\rvmu_j,\rvmu_\ell$, and $\rvv=\rvv_{j\ell}(s)$. The linear terms of $T^{\rm X}_v$ and $T^{{\rm X}\star}_v$ differ by
\[
 \widehat{\rvv}^\sT(\rvx_v-\widehat\rvm)-\rvv^\sT(\rvx_v-\rvm)
 =-\rvd_{j\ell}^\sT\bm\zeta_v+(\widetilde{\rvv}-\rvv)^\sT\bm\zeta_v+(\widehat{\rvv}-\rvv)^\sT(\rvmu_j-\rvm)+\widehat{\rvv}^\sT(\rvm-\widehat\rvm).
\]
The second term is bounded by \eqref{eqn:oa_all_projections}. Since $\|\widehat{\rvv}-\rvv\|\le\|\rvd_{j\ell}\|+C\delta_N\Delta_+$ and $\|\widehat\rvm-\rvm\|\le \varepsilon_\mu+C\delta_N$, the last two are at most $C\Delta_+(\|\rvd_{j\ell}\|+\varepsilon_\mu+\delta_N\Delta_+)$. For the quadratic terms, replace $\widehat{\rvv}$ by $\widetilde{\rvv}$, then $\widehat{\mGamma}_k$ by $\widetilde{\mGamma}_k$, and then $\widetilde{\mGamma}_k$ and $\widetilde{\rvv}$ by $\mGamma_k$ and $\rvv$. Since all these matrices are bounded and all these vectors have length at most $C\Delta_+$, the three steps cost at most $C\Delta_+\|\rvd_{j\ell}\|$, $C\Delta_+\max_k\|\mE_{\Gamma,k}\widetilde{\rvv}\|$ and $C\delta_N\Delta_+^2$. Except for $\rvd_{j\ell}^\sT\bm\zeta_v$, all this is at most
\begin{align*}
 C\Delta_+\bigl(\varepsilon_\mu+\max_k\|\mE_{\Gamma,k}\widetilde{\rvv}\|\bigr)+C\delta_N\log N
 &\le C\bigl((\log N)^2\eta+(\log N)^{3/2}\sqrt\eta\,\delta_N+\delta_N\log N\bigr)\\
 &\le C(1+\delta_N\log N)
\end{align*}
for $\eta\le\rho_2$, and $\delta_N\log N\le C\delta_N^{1/2}\tau_N$. In the algorithm, $v$ is left out of the mean of its group. This changes that mean by $(\rvx_v-\widehat\rvmu_k)/(\widehat N_k-1)$, and hence changes both $\widehat\rvm$ and $\widehat{\rvv}_{j\ell}(s)$ by vectors of norm at most $C\delta_N/\sqrt N$, while $\|\rvx_v-\widehat\rvm\|\le C\sqrt N\,\delta_N$. So both the linear and quadratic terms of the contrast change by at most a constant. This proves \eqref{eqn:oa_contrast}.

\textbf{Step 4. Counting.} By \eqref{eqn:refine_all_sets}, $\sum_v(\rvd^\sT\bm\zeta_v)^2\le CN\|\rvd\|^2$ for every $\rvd\in\R^d$. So the number of $v$ with $|\rvd_{j\ell}^\sT\bm\zeta_v|\ge\tau_N/32$ is at most
$CN\|\rvd_{j\ell}\|^2/\tau_N^2$. Since $\tau_N^2\ge c\bigl((\log N)^{3/2}+\delta_N(\log N)^2\bigr)$ and $(\log N)^3\rho_2\le C(\log N)^2\delta_N^2+1$, this is at most
\[
 C\eta N\,\frac{(\log N)^2\delta_N^2+1}{(\log N)^{3/2}+\delta_N(\log N)^2}\le C\bigl(\delta_N+(\log N)^{-3/2}\bigr)\,|\gM|\le\frac{|\gM|}{8K^2}
\]
for large $N$.
\end{proof}

\begin{lemma}[A round close to the truth]\label{lem:oa_round}
Outside probability $CN^{-\nu}$, for all large $N$, all $w\in[0,1]$, all tilts $\rvs$ and every partition $\widehat{\rvy}$ with $\eta(\widehat{\rvy})\le\rho_2$, the image $\widehat{\rvy}'$ under one round of the second refinement with $w$ and $\rvs$ satisfies
\[
 |\gM(\widehat{\rvy}')|\le|\gB_{w,\rvs}|+\tfrac14|\gM(\widehat{\rvy})| .
\]
\end{lemma}

\begin{proof}[Proof of Lemma~\ref{lem:oa_round}]
Work on $\mathcal E_{\rm A}$ and on the events of Lemma~\ref{lem:oa_features} and of Lemma~\ref{lem:fus_neighbours} with $r=\tau_N/(64\lambda_P)$ and $\eta=\rho_2$, which is allowed for large $N$ because $c(\log N)^{3/4}\le\tau_N\le C\log N$, $q_N\le C\log N$ and $\rho_2\log N\to0$. Let $v\notin\gB_{w,\rvs}$ with $\evy_v=j$ be assigned to another community, let $\ell$ be as in \eqref{eqn:fus_error_condition}, put $s\coloneqq s_{j\ell}$, and put $\gM=\gM(\widehat{\rvy})$. Since $\rho_2\le q_N^{-1/2}$ for large $N$, Lemma~\ref{lem:fus_graph} and \eqref{eqn:oa_contrast} give
\begin{align*}
 0&\ge T^{\rm A}_v(j,\ell)+w\,T^{\rm X}_v(j,\ell; s)\\
 &\ge T^{{\rm A}\star}_v(j,\ell)-\varepsilon_q\rD_v+w\,T^{{\rm X}\star}_v(j,\ell; s)-2\lambda_P\rD_{v,\gM}-|\rvd_{j\ell}^\sT\bm\zeta_v|-b_N-\log\tfrac2{c_0}\\
 &>\tfrac18\tau_N-2\lambda_P\rD_{v,\gM}-|\rvd_{j\ell}^\sT\bm\zeta_v|-b_N-\log\tfrac2{c_0} .
\end{align*}
So $2\lambda_P\rD_{v,\gM}\ge\tau_N/32$ or
$|\rvd_{j\ell}^\sT\bm\zeta_v|\ge\tau_N/32$ for large $N$. In the first case $\rD_{v,\gM}\ge r$, which holds for at most $\frac8r|\gM|\le\frac18|\gM|$ vertices. The second case holds for at most $\frac18|\gM|$ vertices, by Lemma~\ref{lem:oa_features} and a sum over the pairs.
\end{proof}

\begin{lemma}[Errors and bad vertices]\label{lem:oa_bad}
Outside probability $CN^{-\nu}$, for all large $N$, all $w\in[0,1]$ and all tilts $\rvs$, the second refinement from any partition with at most $\frac12\rho_2N$ errors gives a partition $\widehat{\rvy}^{(2)}(w,\rvs)$ with
\[
 |\gM(\widehat{\rvy}^{(2)}(w,\rvs))|\le3(\log N)^4\,|\gB_{w,\rvs}| .
\]
In particular, $\widehat{\rvy}^{(2)}(w,\rvs)=\rvy$ if there is no bad vertex.
\end{lemma}

\begin{proof}[Proof of Lemma~\ref{lem:oa_bad}]
Work on the event of Lemma~\ref{lem:oa_round}; keeping true labels on $\gV_{\rm F}$ fixed only removes errors after each round, so Lemma~\ref{lem:oa_round} applies whether $\gV_{\rm F}=\emptyset$ or $\gV_{\rm F}\ne\emptyset$. If $|\gB_{w,\rvs}|>\frac38\rho_2N$, then $N\le3(\log N)^4|\gB_{w,\rvs}|$, because $\rho_2\ge(\log N)^{-4}$, and there is nothing to prove. Otherwise every partition in the sequence has at most $\frac38\rho_2N+\frac18\rho_2N=\frac12\rho_2N$ errors. So the rounds stop only at a fixed point or after $\lceil\log N\rceil$ steps, and the last partition has at most
\[
 4^{-\lceil\log N\rceil}N+\tfrac43|\gB_{w,\rvs}|\le N^{1-\log4}+\tfrac43|\gB_{w,\rvs}|\le\tfrac13+\tfrac43|\gB_{w,\rvs}|
\]
errors for large $N$. This is an integer. It is zero if $\gB_{w,\rvs}=\emptyset$, and at most $2|\gB_{w,\rvs}|$ otherwise.
\end{proof}

\begin{lemma}[Number of bad vertices]\label{lem:oa_size}
For all large $N$, all fixed $w\in[0,\psi^{-2}]$ and $\rvs$, and uniformly over $H\in\mathcal H_\psi$,
\begin{equation}\label{eqn:oa_size}
 \E|\gB_{w,\rvs}|\le N\exp\Bigl\{-\min_{j<\ell}\bigl[\overline G_{j\ell}(s_{j\ell})+w\,F_{j\ell}(s_{j\ell})\bigr]+\tfrac14\tau_N\Bigr\}.
\end{equation}
\end{lemma}

\begin{proof}[Proof of Lemma~\ref{lem:oa_size}]
Fix $v$ and $\ell\ne j$, condition on $\evy_v=j$, and let $s$ be the tilt of the pair $(j,\ell)$. Given $\theta_v$, the feature and the edges of $v$ are independent, and Markov's inequality with the factor $1-s$ applies to their sum.

\textbf{The feature.} Put $\rvv\coloneqq\rvv_{j\ell}(s)$, $\sigma_k^2\coloneqq\rvv^\sT\mGamma_k\rvv$ and $a\coloneqq\rvv^\sT\vdelta_{j\ell}$, so $a=(1-s)\sigma_j^2+s\sigma_\ell^2$ and $F_{j\ell}(s)=\frac12s(1-s)a$. The mean of $T^{{\rm X}\star}_v(j,\ell; s)$ is
$\frac12a+\frac12s(1-s)(\sigma_j^2-\sigma_\ell^2)$, and its variance proxy is at most $\psi^2\sigma_j^2$. Since $\psi^2w\le1$,
\[
 \begin{aligned}
 \log\E e^{-(1-s)wT^{{\rm X}\star}_v(j,\ell; s)}
 &\le-\tfrac12(1-s)w\bigl\{a+s(1-s)(\sigma_j^2-\sigma_\ell^2)-(1-s)\sigma_j^2\bigr\}\\
 &=-\tfrac12s(1-s)w\,a=-wF_{j\ell}(s).
 \end{aligned}
\]
The first equality uses $a-(1-s)\sigma_j^2=s\sigma_\ell^2$.

\textbf{The edges.} Lemma~\ref{lem:fus_count}(i) with $k=1$ and $g(k')=-(1-s)\{\log(P_{jk'}/P_{\ell k'})-\varepsilon_q\}$, for which $\lambda_j=1-e^{(1-s)\varepsilon_q}h_{j\ell}(s)$, and $e^{\varepsilon_q}-1\le2\varepsilon_q$ give
\[
 \E\bigl[e^{-(1-s)(T^{{\rm A}\star}_v(j,\ell)-\varepsilon_q\rD_v)}\bigm|\theta_v\bigr]
 \le2e^{-\theta_vq_N(1-h_{j\ell}(s))+C\sqrt{q_N}} .
\]
Here $\theta_v$ has the law $\Pi_j$, and $\int f\,\de\Pi_j\le c_0^{-1}\E f(\theta)$ for $f\ge0$ with $\theta\sim\sum_{k=1}^K\alpha_k\Pi_k$. So the contrast of $v$ and $\ell$ is at most $\frac18\tau_N$ with probability at most
\[
 C\exp\bigl\{\tfrac18\tau_N-\overline G_{j\ell}(s)-wF_{j\ell}(s)+C\sqrt{q_N}\bigr\}.
\]
Both $\overline G$ and $F$ are symmetric under $(j,\ell,s)\mapsto(\ell,j,1-s)$. Since
$\sqrt{q_N}=o(\tau_N)$, the sum over $\ell$ is at most the exponential in \eqref{eqn:oa_size} for large $N$. Sum over $v\in[N]$.
\end{proof}

\begin{proof}[Proof of Proposition~\ref{prop:oa_second}]
Let $\mathcal E_{\rm bad}$ be the event of Lemma~\ref{lem:oa_bad}, so $\P_H(\mathcal E_{\rm bad}^c)\le CN^{-\nu}$ uniformly over $H\in\mathcal H_\psi$. Since $\rho_1\le\frac12\rho_2$ for large $N$, whenever $\eta(\widehat{\rvy}^{(1)})\le\rho_1$ and $\mathcal E_{\rm bad}$ holds we have $\eta(\widehat{\rvy}^{(1)})\le\frac12\rho_2$, so Lemma~\ref{lem:oa_bad} applies to $\widehat{\rvy}^{(2)}(w)=\widehat{\rvy}^{(2)}(w,\widehat{\rvs}(w))$ for every $w\in\mathcal G_N$.

For any deterministic $w\in\mathcal G_N\cap[0,\psi^{-2}]$ and $a\in\R$, let $\mathcal T_w(a)$ be the set of all tilt vectors $\rvs=(s_{j\ell})_{j\ne\ell}$ in $\mathcal G_N$ with $s_{\ell j}=1-s_{j\ell}$ such that $\overline{\D}(w,\rvs)\ge a$. This set is deterministic and has at most $(\log N+2)^{K^2}$ elements, so Lemma~\ref{lem:oa_size} gives
\begin{equation}\label{eqn:oa_union}
 \E_H\sum_{\rvs\in\mathcal T_w(a)}|\gB_{w,\rvs}|
 \le(\log N+2)^{K^2}N\,e^{-a+\frac14\tau_N}.
\end{equation}

\textbf{Part (i).} On $\mathcal E_{\rm th}(W)\cap\mathcal E_{\rm bad}$, we have $W\in\mathcal G_N\cap[0,\psi^{-2}]$ and $\widehat{\rvs}(W)\in\mathcal T_{W}(\log n+\frac34\tau_N)$. If also $\eta(\widehat{\rvy}^{(2)}(W))>0$, then $\gB_{W,\widehat{\rvs}(W)}\ne\emptyset$ by Lemma~\ref{lem:oa_bad}. Summing \eqref{eqn:oa_union} over the at most $\log N+2$ weights $w\in\mathcal G_N\cap[0,\psi^{-2}]$ and using Markov's inequality, $n\ge cN$, and $\tau_N\ge c_\tau(\log N)^{3/4}$, for all large $N$ we obtain
\begin{align*}
 \P_H\Bigl(\mathcal E_{\rm th}(W)\cap\mathcal E_{\rm bad}\ \text{and}\ \eta\bigl(\widehat{\rvy}^{(2)}(W)\bigr)>0\Bigr)
 &\le(\log N+2)^{K^2+1}\,N\,e^{-\log n-\frac34\tau_N+\frac14\tau_N}\\
 &\le C(\log N+2)^{K^2+1}e^{-\tau_N/2}
 \le e^{-\tau_N/3}.
\end{align*}
Adding $\P_H(\mathcal E_{\rm bad}^c)\le CN^{-\nu}$ proves~(i).

\textbf{Part (ii).} On $\mathcal E_{w,a}\cap\mathcal E_{\rm bad}$, we have $\widehat{\rvs}(w)\in\mathcal T_w(a)$, so Lemma~\ref{lem:oa_bad} gives
\[
 \eta\bigl(\widehat{\rvy}^{(2)}(w)\bigr)\,\indi{\mathcal E_{w,a}\cap\mathcal E_{\rm bad}}
 \le\frac{3(\log N)^4}{N}\,|\gB_{w,\widehat{\rvs}(w)}|
 \le\frac{3(\log N)^4}{N}\sum_{\rvs\in\mathcal T_w(a)}|\gB_{w,\rvs}|.
\]
Taking expectations via \eqref{eqn:oa_union}, noting $3(\log N)^4(\log N+2)^{K^2}\le e^{\frac14\tau_N}$ for all large $N$, and adding $\E_H[\eta(\widehat{\rvy}^{(2)}(w))\,\indi{\mathcal E_{w,a}\cap\mathcal E_{\rm bad}^c}]\le\P_H(\mathcal E_{\rm bad}^c)\le CN^{-\nu}$ proves~(ii).
\end{proof}

\csbmappendixpart{Part III. Technical lemmas}

\section{Technical lemmas for the graph}\label{app:tools}

Recall $\mM_{\rm A}$ from Appendix~\ref{app:conventions}, let $\mE_{\rm A}\coloneqq\mA-\E[\mA\mid\rvy,\mTheta]$, and let $\rD_u$ be the degree of $u$, so $P_-q_N\le\E[\rD_u\mid\rvy,\mTheta]\le P_+q_N$ for every $u$. The features do not enter this appendix, so none of its constants depends on $\psi$.

\subsection{Concentration of the graph}

Lemmas~\ref{lem:cut_norm}, \ref{lem:trimmed_concentration}, and~\ref{lem:few_trimmed} are stated conditionally on $(\rvy,\mTheta)$ under Assumptions~\ref{ass:communities} and~\ref{ass:graph_regime}.

\begin{lemma}[Cut bound]\label{lem:cut_norm}
If $P_+q_N\ge1$, then
\[
 \P\Bigl(\max_{\rva,\rvb\in\{0,1\}^N}\bigl|\rva^\sT\mE_{\rm A}\rvb\bigr|
 >6N\sqrt{P_+q_N}\;\Big|\;\rvy,\mTheta\Bigr)\le 2e^{-N}.
\]
\end{lemma}

\begin{proof}[Proof of Lemma~\ref{lem:cut_norm}]
Fix $\rva,\rvb\in\{0,1\}^N$. Since $\mE_{\rm A}$ has zero diagonal,
\[
 \rva^\sT\mE_{\rm A}\rvb=\sum_{u<v}(\mE_{\rm A})_{uv}(a_ub_v+a_vb_u)
\]
is a sum of independent centered terms bounded by $2$ in absolute value, with total variance at most $4\sum_{u<v}(\mM_{\rm A})_{uv}\le 2N P_+q_N$. Setting $x=6N\sqrt{P_+q_N}$ and using $P_+q_N\ge1$, Bernstein's inequality \citep[Theorem~2.8.4]{Vershynin2018HighDP} gives
\[
 \P\bigl(|\rva^\sT\mE_{\rm A}\rvb|\ge x\mid\rvy,\mTheta\bigr)
 \le 2\exp\Bigl\{-\frac{18N^2 P_+q_N}{2N P_+q_N+4N\sqrt{P_+q_N}}\Bigr\}
 \le 2e^{-3N}.
\]
A union bound over the $4^N$ pairs $(\rva,\rvb)$ completes the proof.
\end{proof}

After the removal of the vertices of high degree the noise of the graph has norm of order $\sqrt{q_N}$ \citep{Feige2005SpectralTA}. The following version holds for all sets of removed vertices at once, so the set may depend on the graph. \citet{Wang2026RegularizedSparse} gives sharper constants.

\begin{lemma}[Concentration after trimming, {\cite[Theorem~2.1]{Le2017ConcentrationAR}}]\label{lem:trimmed_concentration}
There is a universal constant $C$ such that the following holds for $x\ge1$. Outside
conditional probability $N^{-x}$, for every $\sI\subseteq[N]$ with
$|[N]\setminus\sI|\le5N/(P_+q_N)$ and every $\rD_0\ge0$ such that
$\sum_{v\in\sI}A_{uv}\le\rD_0$ for all $u\in\sI$, the trimmed matrix $\mA_{\sI}$ with entries $A_{uv}\indi{u,v\in\sI}$ satisfies
\begin{equation}\label{eqn:trimmed_concentration}
 \bigl\|\mA_{\sI}-\E[\mA\mid\rvy,\mTheta]\bigr\|_{\op}
 \le Cx^{3/2}\bigl(\sqrt{P_+q_N}+\sqrt{\rD_0}\bigr).
\end{equation}
\end{lemma}

The theorem in \citet{Le2017ConcentrationAR} allows up to $10N/a$ removed vertices, where $a=N\max_{u,v}\E[A_{uv}\mid\rvy,\mTheta]$. Since $a\le2P_+q_N$, this covers the lemma.

\begin{lemma}[Few high-degree vertices]\label{lem:few_trimmed}
Let $\rD_{\rm hi}\ge 2e^3 P_+q_N$. For every fixed $\nu>0$, outside conditional probability $N^{-\nu-1}$,
\[
 \bigl|\{u\in[N]:\rD_u>\rD_{\rm hi}\}\bigr|\le eNe^{-\rD_{\rm hi}/2}+\frac{2(\nu+1)\log N}{\rD_{\rm hi}}.
\]
\end{lemma}

\begin{proof}[Proof of Lemma~\ref{lem:few_trimmed}]
Let $m_0$ be the smallest integer with $m_0\ge eNe^{-\rD_{\rm hi}/2}$ and $m_0\ge 2(\nu+1)\log N/\rD_{\rm hi}$; if $m_0>N$ there is nothing to prove. If the claim fails, some $\gW\subseteq[N]$ of size $m_0$ has $\rD_u>\rD_{\rm hi}$ for every $u\in\gW$. Let $X_{\gW}$ be the number of edges with at least one endpoint in $\gW$. Then $m_0\rD_{\rm hi}<\sum_{u\in\gW}\rD_u\le 2X_{\gW}$, and $X_{\gW}$ is a sum of independent Bernoulli variables with mean at most $m_0 P_+q_N$. By Lemma~\ref{lem:chernoff_basic} (since $e^{-\mu}(e\mu/x)^x$ increases in $\mu<x$),
\[
 \P\bigl(X_{\gW}\ge m_0\rD_{\rm hi}/2\mid\rvy,\mTheta\bigr)
 \le\Bigl(\frac{2e P_+q_N}{\rD_{\rm hi}}\Bigr)^{m_0\rD_{\rm hi}/2}\le e^{-m_0\rD_{\rm hi}}.
\]
A union bound over the $\binom{N}{m_0}\le(eN/m_0)^{m_0}$ sets yields at most $\exp\{m_0[\log(eN/m_0)-\rD_{\rm hi}]\}\le e^{-m_0\rD_{\rm hi}/2}\le N^{-\nu-1}$, since $\log(eN/m_0)\le \rD_{\rm hi}/2$.
\end{proof}

\begin{lemma}[Graph concentration event $\mathcal E_{\rm A}$]\label{lem:model_noise_event}
Assume Assumptions~\ref{ass:communities} and~\ref{ass:graph_regime} with $q_N\ge C_0$, and fix $\nu>0$. Recall $\mathscr S_N$ from Appendix~\ref{app:conventions}. There exist a constant $C_\nu>0$, depending only on the graph model constants and $\nu$, and an event $\mathcal E_{\rm A}$ measurable with respect to $(\rvy,\mTheta,\mA)$ such that $\P(\mathcal E_{\rm A}^c)\le C_\nu N^{-\nu}$ and, for all large $N$, the following hold simultaneously on $\mathcal E_{\rm A}$:
\begin{enumerate}[label=\textup{(\roman*)},leftmargin=1.8em,itemsep=2pt,topsep=2pt]
\item \emph{Graph noise and trimming.} $\max_{\rva,\rvb\in\{0,1\}^N}|\rva^\sT\mE_{\rm A}\rvb|\le 6N\sqrt{P_+q_N}$, $\overline{\rD}\in[P_-q_N/4,\,2P_+q_N]$, and the trimmed adjacency matrix $\mA_{\sI}$ of Algorithm~\ref{alg:start} obeys
\begin{equation}\label{eqn:trimmed_reconstruction}
 \|\mA_{\sI}-\mM_{\rm A}\|_{\op}\le C_\nu\sqrt{q_N} .
\end{equation}
\item \emph{Community sizes.} $\max_{k\in[K]}\bigl||\gV_k|-N\alpha_k\bigr|\le C_\nu\sqrt{N\log N}$; in particular, $|\gV_k|\in[\tfrac34 N\alpha_k,\tfrac54 N\alpha_k]$ for every $k\in[K]$.
\item \emph{Activity volumes.} $\max_{\gS\in\mathscr S_N}\max_{a\in[K]}\bigl|\vol_a(\gS)-|\gS|\alpha_a\overline\theta_a\bigr|\le C_\nu\sqrt{N\log N}$.
\end{enumerate}
\end{lemma}

\begin{proof}[Proof of Lemma~\ref{lem:model_noise_event}]
\textbf{Step 1. Definition of $\mathcal E_{\rm A}$ and graph noise.}
Set $\rD_{\rm hi}\coloneqq\lceil 16e^3(\nu+2)P_+q_N\rceil$ and $\gV_{\rm hi}\coloneqq\{u\in[N]:\rD_u>\rD_{\rm hi}\}$. Define $\mathcal E_{\rm A}$ as the intersection of five events:
(1)~the cut-norm bound $\max_{\rva,\rvb\in\{0,1\}^N}|\rva^\sT\mE_{\rm A}\rvb|\le 6N\sqrt{P_+q_N}$;
(2)~the trimmed concentration bound \eqref{eqn:trimmed_concentration} with $x=\nu+1$;
(3)~the high-degree count bound $|\gV_{\rm hi}|\le eNe^{-\rD_{\rm hi}/2}+2(\nu+1)(\log N)/\rD_{\rm hi}$;
(4)~the community-size bound in~(ii); and
(5)~the activity-volume bound in~(iii).
Each of these events depends only on $(\rvy,\mTheta,\mA)$. Conditionally on $(\rvy,\mTheta)$, events~(1)--(3) fail with probabilities at most $2e^{-N}$, $N^{-\nu-1}$, and $N^{-\nu-1}$ by Lemmas~\ref{lem:cut_norm}, \ref{lem:trimmed_concentration}, and~\ref{lem:few_trimmed} (the last applies since $\rD_{\rm hi}\ge 2e^3P_+q_N$). Averaging over $(\rvy,\mTheta)$ gives the same bounds.

\textbf{Step 2. Community sizes and activity volumes.}
Applying Lemma~\ref{lem:hoeffding} to $|\gV_k|$ at deviation $\sqrt{\tfrac12(\nu+2)N\log N}$ and taking a union over $k\in[K]$ bounds the community sizes outside probability $2KN^{-\nu-2}$. For $\gS=[N]$, $\vol_a([N])$ is a sum of $N$ i.i.d.\ variables $\theta_v\indi{\evy_v=a}\in[0,\theta_{\max}]$ of mean $\alpha_a\overline\theta_a$, so Lemma~\ref{lem:hoeffding} at deviation $\theta_{\max}\sqrt{\tfrac12(\nu+2)N\log N}$ and a union over $a\in[K]$ bound $|\vol_a([N])-N\alpha_a\overline\theta_a|$ outside probability $2KN^{-\nu-2}$. Removing one vertex changes $\vol_a(\gS)-|\gS|\alpha_a\overline\theta_a$ by at most $\theta_{\max}\le\sqrt{N\log N}$, so event~(5) holds for all $\gS\in\mathscr S_N$ with $C_\nu$ enlarged by $1$. Combining Steps~1 and~2 gives $\P(\mathcal E_{\rm A}^c)\le C_\nu N^{-\nu}$, and~(ii)--(iii) hold on $\mathcal E_{\rm A}$ by definition (with $|\gV_k|\in[\tfrac34 N\alpha_k,\tfrac54 N\alpha_k]$ for all large $N$ since $\alpha_k\ge c_0$).

\textbf{Step 3. The average degree.}
We have $\E[\overline{\rD}\mid\rvy,\mTheta]\in[P_-q_N,P_+q_N]$. Event~(1) with $\rva=\rvb=\ones$ gives
\[
 \bigl|\overline{\rD}-\E[\overline{\rD}\mid\rvy,\mTheta]\bigr|\le6\sqrt{P_+q_N}\le\tfrac12\E[\overline{\rD}\mid\rvy,\mTheta]
\]
once $C_0$ is large, so $\overline{\rD}\in[P_-q_N/4,\,2P_+q_N]$.

\textbf{Step 4a. High-degree vertices are removed.}
The number of removed vertices is $|[N]\setminus\sI|=\lfloor Ne^{-\overline{\rD}}\rfloor$. We show that $|\gV_{\rm hi}|\le |[N]\setminus\sI|$.
\begin{itemize}[leftmargin=1.6em,itemsep=1pt,topsep=2pt]
\item if $2P_+q_N\le\frac12\log N$, then $Ne^{-\overline{\rD}}\ge Ne^{-2P_+q_N}\ge\sqrt N$; since $\rD_{\rm hi}/2\ge 2P_+q_N+\log(6e)$ for $q_N\ge C_0$, event~(3) gives $|\gV_{\rm hi}|\le \frac16 Ne^{-2P_+q_N}+\log N\le |[N]\setminus\sI|$ for large $N$;
\item if $2P_+q_N>\frac12\log N$, then $\rD_{\rm hi}\ge 4e^3(\nu+2)\log N$, so $eNe^{-\rD_{\rm hi}/2}<\frac12$ and $2(\nu+1)\log N/\rD_{\rm hi}<\frac12$ for large $N$, forcing $|\gV_{\rm hi}|=0$.
\end{itemize}
Since at most $|[N]\setminus\sI|$ vertices have degree above $\rD_{\rm hi}$ and trimming removes the $|[N]\setminus\sI|$ vertices of highest degree, all vertices of $\gV_{\rm hi}$ are removed.

\textbf{Step 4b. Trimmed matrix.}
By Step~3, $|[N]\setminus\sI|\le Ne^{-P_-q_N/4}\le5N/(P_+q_N)$ once $C_0$ is large, and by Step~4a every kept vertex has at most $\rD_{\rm hi}$ neighbors. Event~(2) with $\rD_0=\rD_{\rm hi}$ therefore yields $\|\mA_{\sI}-\E[\mA\mid\rvy,\mTheta]\|_{\op}\le C_\nu\sqrt{q_N}$. Since $\E[\mA\mid\rvy,\mTheta]-\mM_{\rm A}$ is diagonal with norm at most $P_+q_N/(N-1)$, this establishes \eqref{eqn:trimmed_reconstruction} and completes part~(i).
\end{proof}

\subsection{Block estimates}

The block estimates \eqref{eqn:raw_block_estimates} and empirical affinities $\widehat h_{j\ell}(s)$ (Section~\ref{sec:result_adaptation}) are accurate for all partitions of $\gS\in\mathscr S_N$ with few errors at once, so the partition may depend on the graph.

\begin{lemma}[Accuracy of the block estimates]
\label{lem:partition_pathwise}
Assume Assumptions~\ref{ass:communities} and~\ref{ass:graph_regime} with $q_N\ge C_0$. There are constants $\rho_{\rm A}\in(0,c_0/16]$ and $C_{\rm A}$, which depend only on the graph model constants, such that $C_{\rm A}(\rho_{\rm A}+C_0^{-1/2})\le\frac14$ and, on $\mathcal E_{\rm A}$, for all large $N$, the following holds for every $\gS\in\mathscr S_N$, every $\eta\le\rho_{\rm A}$ and every partition $(\widehat{\gV}_k)_{k=1}^K$ of $\gS$ with at most $\eta N$ errors. All groups have at least $\frac14c_0N$ vertices, the truncations of $\widehat P_{jk}$ and $\widehat h_{j\ell}$ (Appendix~\ref{app:rounds}) are inactive, and
\begin{equation}\label{eqn:raw_block_accuracy}
 \max_{j,k\in[K]}\left|\frac{\widehat P_{jk}}{P_{jk}}-1\right|
 +\max_{j,\ell\in[K]}\sup_{0\le s\le1}\left|\frac{\widehat h_{j\ell}(s)}{h_{j\ell}(s)}-1\right|
 \le C_{\rm A}(\eta+q_N^{-1/2}) .
\end{equation}
\end{lemma}

\begin{proof}[Proof of Lemma~\ref{lem:partition_pathwise}]
On $\mathcal E_{\rm A}$, $|\gS\cap\gV_k|\ge\frac34c_0N-1$, so $|\widehat{\gV}_k|\ge\frac34c_0N-1-\eta N\ge\frac14c_0N$ for large $N$. Write $\widehat{E}_{jk}=\ones_{\widehat{\gV}_j}^\sT\mA\ones_{\widehat{\gV}_k}$ (where $\ones_{\gW}\in\{0,1\}^N$ is the indicator vector of $\gW$) and compare $\mA$ with $\mM_{\rm A}$. The noise $\ones_{\widehat{\gV}_j}^\sT\mE_{\rm A}\ones_{\widehat{\gV}_k}$ is at most $6N\sqrt{P_+q_N}\le CN\sqrt{q_N}$, and the diagonal of $\mM_{\rm A}$ contributes at most $NQ_+\le Cq_N$. Replacing the groups by the true ones changes at most $2\eta N^2$ entries of $\mM_{\rm A}$ in the sum, at a cost of at most $C\eta Nq_N$. For the true groups,
\[
 \sum_{u\in\gS\cap\gV_j}\sum_{v\in\gS\cap\gV_k}\theta_u\theta_vQ_{jk}
 =\vol_j(\gS)\vol_k(\gS)Q_{jk}
 =\frac{|\gS|^2q_N}{N-1}\,\alpha_j\overline\theta_j\,\alpha_k\overline\theta_k\,P_{jk}\Bigl\{1+O\Bigl(\sqrt{\tfrac{\log N}N}\Bigr)\Bigr\}.
\]
Since $|\gS|^2q_N/(N-1)\ge cNq_N$ and $\sqrt{(\log N)/N}\le q_N^{-1/2}$ for large $N$, all errors are relative errors of order $\eta+q_N^{-1/2}$, and
\[
 \widehat{E}_{jk}=\frac{|\gS|^2q_N}{N-1}\,\alpha_j\overline\theta_j\,\alpha_k\overline\theta_k\,P_{jk}\{1+O(\eta+q_N^{-1/2})\}.
\]
Summing over $k$ and then over $j$ and using \eqref{eqn:dc_normalization}, $\widehat{E}_j$ and $\widehat{E}_{\rm tot}$ have the same form with $\alpha_j\overline\theta_j$ and $1$ in place of $\alpha_j\overline\theta_j\alpha_k\overline\theta_kP_{jk}$. For $\rho_{\rm A}$ small and $C_0$ large all these counts are positive, so
\[
 \frac{\widehat{E}_{\rm tot}\,\widehat{E}_{jk}}{\widehat{E}_j\widehat{E}_k}=P_{jk}\{1+O(\eta+q_N^{-1/2})\},
 \qquad
 \frac{\widehat{E}_k}{\widehat{E}_{\rm tot}}=\alpha_k\overline\theta_k\{1+O(\eta+q_N^{-1/2})\}.
\]
The lower truncation is therefore inactive. Then $\sum_k(\widehat{E}_k/\widehat{E}_{\rm tot})\widehat P_{jk}=\sum_k\widehat{E}_{jk}/\widehat{E}_j=1$ for every $j$, and the weighted inequality between arithmetic and geometric means bounds the sum in the definition of $\widehat h_{j\ell}(s)$ by one, so the upper truncation is inactive as well. Inserting the two estimates into this sum gives~\eqref{eqn:raw_block_accuracy}, and shrinking $\rho_{\rm A}$ and enlarging $C_0$ gives $C_{\rm A}(\rho_{\rm A}+C_0^{-1/2})\le\frac14$.
\end{proof}

\subsection{Counting neighbors and low scores}\label{app:counting}

The first lemma shows that few vertices have many neighbors in a small set, such as the error set of a partition. The second bounds the number of vertices with a low graph score. Recall from Appendix~\ref{app:conventions} that $\rD_{v,\gM}$ is the number of neighbors of $v$ in the set $\gM$.

\begin{lemma}[Neighbors in a small set]\label{lem:fus_neighbours}
Let $\nu>0$, $\max\{32,7(\nu+1)\}\le r\le\sqrt N$ and $\eta\le e^{-4}\min\{1,(r/(4eP_+q_N))^2\}$. Outside probability $N^{-\nu}$, every $\gM\subseteq[N]$ with $|\gM|\le\eta N$ satisfies
\[
 \bigl|\{v\in[N]:\rD_{v,\gM}\ge r\}\bigr|\le\frac8r\,|\gM| .
\]
\end{lemma}

\begin{proof}[Proof of Lemma~\ref{lem:fus_neighbours}]
Suppose that the claim fails for a set $\gM$ of size $k$. A vertex with $r$ neighbors in $\gM$ exists only if $k\ge r$. So $k\ge r$, and there is a set $\gW$ of $b\coloneqq\lceil8k/r\rceil\ge8$ vertices with $\rD_{v,\gM}\ge r$ for all $v\in\gW$. The sum $\sum_{v\in\gW}\rD_{v,\gM}\ge rb$ counts every edge at most twice. So at least $k'\coloneqq\lceil rb/2\rceil$ of the at most $bk$ pairs $\{v,u\}$ with $v\in\gW$ and $u\in\gM$ are edges. Given $(\rvy,\mTheta)$, the edges are independent with probabilities at most $Q_+\le2P_+q_N/N$. For fixed $\gM$ and $\gW$ the probability of this is therefore at most
\[
 \binom{bk}{k'}Q_+^{\,k'}\le\Bigl(\frac{ebkQ_+}{k'}\Bigr)^{k'}\le\Bigl(\frac{4eP_+q_N}r\cdot\frac kN\Bigr)^{k'}\le\Bigl(\frac kN\Bigr)^{rb/4},
\]
because $4eP_+q_N/r\le\eta^{-1/2}\le(N/k)^{1/2}$. There are at most $(eN/k)^k(eN/b)^b$ pairs $(\gM,\gW)$ of these sizes. Since $\log(N/k)\ge4$, $k\le rb/8$ and $N/b\le rN/(8k)$, the logarithm of the expected number of pairs with this property is at most
\[
 rb\Bigl\{\frac{1+\log(N/k)}8+\frac{1+\log(r/8)+\log(N/k)}r-\frac{\log(N/k)}4\Bigr\}\le-\frac{rb\log(N/k)}{25}\le-\frac{8k\log(N/k)}{25} .
\]
The first inequality uses $r\ge32$ and $\log(N/k)\ge4$. On $[r,e^{-4}N]$ the function $k\mapsto k\log(N/k)$ increases, so $k\log(N/k)\ge r\log(N/r)\ge\frac12r\log N$. A union over $k\le N$ gives the probability $N^{1-4r/25}\le N^{-\nu}$.
\end{proof}

The next lemma is about sums $\sum_uA_{vu}g(\evy_u)$, such as the graph scores and the degrees. For several vertices these sums share edges. The lemma treats up to $(\log N)^2$ vertices at once, by averaging over the labels and activities of all others.

\begin{lemma}[Edges of several vertices]\label{lem:fus_count}
Let $g:[K]\to\R$ be a function, which may depend on $N$ but not on the data, with $|g|\le c_g$ for a constant $c_g$. Put
\[
 W_v\coloneqq\exp\Bigl\{\sum_{u\ne v}A_{vu}\,g(\evy_u)\Bigr\},\qquad
 \lambda_j\coloneqq\sum_{a=1}^K\alpha_a\overline\theta_aP_{ja}\bigl(1-e^{g(a)}\bigr) .
\]
For all $N$ larger than a constant that depends only on $c_g$, $\nu$ and the graph model constants:
\begin{enumerate}[label=\textup{(\roman*)},leftmargin=1.8em,itemsep=2pt,topsep=2pt]
\item for all $k\le(\log N)^2$ and all distinct $v_1,\ldots,v_k\in[N]$,
\[
 \E\Bigl[\prod_{i=1}^kW_{v_i}\Bigm|(\evy_{v_i},\theta_{v_i})_{i\le k}\Bigr]\le2\prod_{i=1}^k\exp\bigl\{-\theta_{v_i}q_N\lambda_{\evy_{v_i}}\bigr\} ;
\]
\item let $\nu>0$, $\gJ\subseteq[K]$ and $x\in\R$, and let $\lambda_\ast\le\theta\lambda_j$ for all $j\in\gJ$ and $\theta\in[\theta_{\min},\theta_{\max}]$. Outside probability $2N^{-\nu}$,
\[
 \bigl|\{v\in[N]:\ \evy_v\in\gJ,\ W_v\ge e^{-x}\}\bigr|\le2eN\,e^{x-\lambda_\ast q_N}+2\nu\log N+2 .
\]
\end{enumerate}
\end{lemma}

\begin{proof}[Proof of Lemma~\ref{lem:fus_count}]
\textbf{Part (i).}
Condition on $(\evy_{v_i},\theta_{v_i})_{i\le k}$, and write $p_{vu}=\theta_v\theta_uQ_{\evy_v\evy_u}\le Q_+$. An edge between two of the vertices $v_i$ multiplies the product by at most $e^{2c_g}$. So these edges contribute at most the factor $\exp\{\frac12k^2Q_+e^{2c_g}\}$ to the mean. For another vertex $u$, given $(\evy_u,\theta_u)$, the edges to $v_1,\ldots,v_k$ contribute the factor $\prod_i(1+x_i)$ with $x_i\coloneqq p_{v_iu}(e^{g(\evy_u)}-1)$ and $|x_i|\le Q_+e^{c_g}$. For large $N$, $\sum_i|x_i|\le1$, and then $\prod_i(1+x_i)\le1+\sum_ix_i+(\sum_ix_i)^2$, since $1+x_i\le e^{x_i}$ and $e^y\le1+y+y^2$ for $|y|\le1$. The pairs $(\evy_u,\theta_u)$ are i.i.d., and
\[
 \E\bigl[p_{v_iu}(e^{g(\evy_u)}-1)\bigm|\evy_{v_i},\theta_{v_i}\bigr]=-\frac{\theta_{v_i}q_N}{N-1}\,\lambda_{\evy_{v_i}} .
\]
So each of the $N-k$ vertices $u$ contributes at most the factor
$\exp\{-\frac{q_N}{N-1}\sum_i\theta_{v_i}\lambda_{\evy_{v_i}}+k^2Q_+^2e^{2c_g}\}$. Replacing $N-k$ by $N-1$ in the first term costs at most $Ck^2q_N/N$ in the exponent. For $k\le(\log N)^2$ all errors in the exponent tend to zero.

\textbf{Part (ii).}
Let $Z$ be the number of vertices on the left, $p\coloneqq e^{x-\lambda_\ast q_N}$, $k\coloneqq\lceil\nu\log N\rceil$ and $z\coloneqq\lceil\max\{2k,2eNp\}\rceil$. Since $\indi{W_v\ge e^{-x}}\le e^xW_v$, (i) shows that $k$ given vertices are all counted with probability at most $2p^k$. So $\E\binom Zk\le2\binom Nkp^k$, and
\[
 \P(Z\ge z)\le\frac{2\binom Nkp^k}{\binom zk}\le2\Bigl(\frac{Np}{z-k+1}\Bigr)^k\le2\Bigl(\frac{2Np}z\Bigr)^k\le2e^{-k}\le2N^{-\nu} .
\]
Moreover $z-1\le2k+2eNp\le2\nu\log N+2+2eNp$.
\end{proof}

\section{Technical lemmas for the features}\label{app:fit}

We work in the whitened coordinates of Appendix~\ref{app:conventions}, in which $\bm\zeta_v=\mGamma_{\evy_v}^{1/2}\rvz_v$ is the deviation of $\rvx_v$ from its center. Let $\mZ$ be the $N\times d$ matrix with the rows $\rvz_v^\sT$. Given $\rvy$, the rows are independent and isotropic, with variance proxy $\psi^2$ in every direction. The matrix $\mZ_{\gW}$ has the rows with index in $\gW$, and $\mX_{\gW}$ those of $\mX$.

\subsection{Uniform bounds on the noise}\label{app:noise_bounds}

\begin{lemma}[Sums and scatter of noise rows]\label{lem:noise_rows}
There is a universal constant $C$ such that, for every $u\ge1$ and every nonempty set $\gS$ of vertices that is fixed or a function of $\rvy$, outside probability $4e^{-u}$,
\begin{align}
 \Bigl\|\sum_{v\in\gS}\rvz_v\Bigr\|
 &\le C\psi\sqrt{|\gS|(d+u)},\label{eqn:noise_partial_sum}\\
 \Bigl\|\sum_{v\in\gS}(\rvz_v\rvz_v^\sT-\id_d)\Bigr\|_{\op}
 &\le C\psi^2\bigl\{\sqrt{|\gS|(d+u)}+d+u\bigr\}.\label{eqn:noise_scatter}
\end{align}
\end{lemma}

\begin{proof}[Proof of Lemma~\ref{lem:noise_rows}]
For a unit vector $\rvv\in\R^d$, $\rvv^\sT\sum_{v\in\gS}\rvz_v$ is sub-Gaussian with proxy $\psi^2|\gS|$. Taking a $1/2$-net of the unit sphere (size at most $5^d$) and a union bound yields \eqref{eqn:noise_partial_sum}.

The bound \eqref{eqn:noise_scatter} is that of \citet[Theorem~4.6.1 and its proof]{Vershynin2018HighDP} for the matrix with the rows $\rvz_v^\sT$, $v\in\gS$, which are independent, centered and isotropic with $\psi_2$-norm at most $C\psi$: outside probability $2e^{-u}$,
\[
 \Bigl\|\frac1{|\gS|}\sum_{v\in\gS}\rvz_v\rvz_v^\sT-\id_d\Bigr\|_{\op}\le C\psi^2\Bigl(\sqrt{\frac{d+u}{|\gS|}}+\frac{d+u}{|\gS|}\Bigr).
\]
\end{proof}

The next lemma holds for all vertex sets at once, so it applies to the error set of a partition that depends on the data.

\begin{lemma}[Noise on every vertex set and in every direction]\label{lem:refine_count}
Fix $\nu>0$ and $\psi\ge1$. There exists a constant $C_\nu^{\circ}\ge1$ depending only on $\nu$ such that, with $C_{\rm Z}\coloneqq C_\nu^{\circ}\psi^2$, outside probability $N^{-\nu-1}$ every nonempty $\gW\subseteq[N]$ satisfies
\begin{equation}\label{eqn:refine_all_sets}
 \|\mZ_{\gW}\|_{\op}^2\le C_{\rm Z}\Bigl\{|\gW|\log\frac{eN}{|\gW|}+d+\log N\Bigr\} .
\end{equation}
On this event:
\begin{enumerate}[label=\textup{(\roman*)},leftmargin=1.8em,itemsep=2pt,topsep=2pt]
\item for every $\eta\in[1/N,1]$ and every $\gW\subseteq[N]$ with $|\gW|\le\eta N$,
\begin{gather*}
 \|\mZ_{\gW}\|_{\op}^2+\Bigl\|\sum_{v\in\gW}(\rvz_v\rvz_v^\sT-\id_d)\Bigr\|_{\op}
 \le 3C_{\rm Z} N\bigl\{\eta\log(e/\eta)+\delta_N^2\bigr\},\\
 \Bigl\|\sum_{v\in\gW}\rvz_v\Bigr\|\le \sqrt{C_{\rm Z}}\,N\bigl\{\eta\sqrt{\log(e/\eta)}+\sqrt\eta\,\delta_N\bigr\};
\end{gather*}
\item for every nonzero $\rvu\in\R^d$ and every $x>0$, both possibly depending on the data,
\begin{equation}\label{eqn:refine_direction_count}
 \bigl|\bigl\{v\in[N]:|\rvu^\sT\rvz_v|\ge x\|\rvu\|\bigr\}\bigr|
 \le\max\Bigl\{eN\exp\Bigl(-\frac{x^2}{2C_{\rm Z}}\Bigr),\ \frac{2C_{\rm Z}(d+\log N)}{x^2}\Bigr\}.
\end{equation}
\end{enumerate}
\end{lemma}

\begin{proof}[Proof of Lemma~\ref{lem:refine_count}]
\textbf{Proof of \eqref{eqn:refine_all_sets}.}
Let $|\gW|=k_0$ and $u=k_0\log(eN/k_0)+(\nu+4)\log N$. By \eqref{eqn:noise_scatter}, outside probability $4e^{-u}$,
\[
 \|\mZ_{\gW}\|_{\op}^2\le k_0+C\psi^2\bigl\{\sqrt{k_0(d+u)}+d+u\bigr\}
 \le C_\nu^\circ\psi^2\Bigl\{k_0\log\frac{eN}{k_0}+d+\log N\Bigr\}.
\]
There are at most $(eN/k_0)^{k_0}$ sets of size $k_0$ and $N$ sizes, so the union costs at most $4N^{-\nu-3}\le N^{-\nu-1}$.

\textbf{Part (i).}
Since $y\mapsto y\log(eN/y)$ is increasing on $(0,N]$, we have $|\gW|\log(eN/|\gW|)\le\eta N\log(e/\eta)$ and $d+\log N=N\delta_N^2$, so \eqref{eqn:refine_all_sets} yields
\begin{align*}
 \|\mZ_{\gW}\|_{\op}^2 &\le C_{\rm Z} N\bigl\{\eta\log(e/\eta)+\delta_N^2\bigr\},\\
 \Bigl\|\sum_{v\in\gW}(\rvz_v\rvz_v^\sT-\id_d)\Bigr\|_{\op} &\le \|\mZ_{\gW}\|_{\op}^2+|\gW|\le 2C_{\rm Z} N\bigl\{\eta\log(e/\eta)+\delta_N^2\bigr\},\\
 \Bigl\|\sum_{v\in\gW}\rvz_v\Bigr\| &\le \sqrt{|\gW|}\,\|\mZ_{\gW}\|_{\op}
 \le \sqrt{C_{\rm Z}}\,N\bigl\{\eta\sqrt{\log(e/\eta)}+\sqrt\eta\,\delta_N\bigr\}.
\end{align*}

\textbf{Part (ii).}
Let $\gW\coloneqq\{v\in[N]:|\rvu^\sT\rvz_v|\ge x\|\rvu\|\}$ and assume $\gW\ne\emptyset$. Then \eqref{eqn:refine_all_sets} gives
\[
 |\gW|\,x^2\|\rvu\|^2\le\sum_{v\in\gW}(\rvu^\sT\rvz_v)^2=\|\mZ_{\gW}\rvu\|^2
 \le\|\rvu\|^2\,C_{\rm Z}\Bigl\{|\gW|\log\frac{eN}{|\gW|}+d+\log N\Bigr\}.
\]
If $|\gW|\log(eN/|\gW|)\ge d+\log N$, then $x^2\le 2C_{\rm Z}\log(eN/|\gW|)$, i.e.\ $|\gW|\le eN\exp(-x^2/(2C_{\rm Z}))$; otherwise $|\gW|x^2\le 2C_{\rm Z}(d+\log N)$.
\end{proof}

\paragraph*{The feature event.}
Recall that $\mathscr S_N$ consists of $[N]$ and the sets $[N]\setminus\{v\}$. Let $\mathcal E_{\rm X}$ be the event that \eqref{eqn:refine_all_sets} holds for all $\gW$, that \eqref{eqn:noise_partial_sum} and~\eqref{eqn:noise_scatter} hold with $u=(\nu+3)\log N$ on $\gS\cap\gV_k$ for all $\gS\in\mathscr S_N$ and $k\in[K]$, and that $\min_{k\in[K]}|\gV_k|\ge\frac34c_0N$. It does not involve the graph. By Lemmas~\ref{lem:hoeffding}, \ref{lem:noise_rows} and~\ref{lem:refine_count} and a union over the at most $(N+1)K$ sets $\gS\cap\gV_k$, $\P(\mathcal E_{\rm X}^c)\le C_\nu N^{-\nu}$. On $\mathcal E_{\rm X}$ there is a constant $C_\nu^\circ$ such that, for large $N$,
\begin{equation}\label{eqn:refine_fixed_sets}
 \Bigl\|\sum_{v\in\gS\cap\gV_k}\rvz_v\Bigr\|\le C_\nu^\circ\psi N\delta_N,
 \qquad
 \Bigl\|\sum_{v\in\gS\cap\gV_k}(\rvz_v\rvz_v^\sT-\id_d)\Bigr\|_{\op}\le C_\nu^\circ\psi^2 N\delta_N,
 \qquad
 |\gS\cap\gV_k|\ge\tfrac12c_0N .
\end{equation}

\subsection{Estimated centers and covariances}

For a partition of $[N]$ with groups $\widehat{\gV}_k$ of size $\widehat N_k$, recall its \emph{cells}
$\widehat{\gV}_{k,k'}=\{v\in\widehat{\gV}_k:\evy_v=k'\}$ of sizes $\widehat N_{k,k'}$, and let $\overline\rvx_{k,k'}$ and $\overline{\bm\zeta}_{k,k'}$ be the means of $\rvx_v$ and $\bm\zeta_v$ over a nonempty cell, so $\overline\rvx_{k,k'}=\rvmu_{k'}+\overline{\bm\zeta}_{k,k'}$. Let $\widehat\rvmu_k$, $\widehat{\mGamma}_k$ and $\widehat{\mGamma}$ be the group means, the sample covariances and the pooled covariance \eqref{eqn:refine_scatter}. Writing $\rvx_v-\widehat\rvmu_k=(\bm\zeta_v-\overline{\bm\zeta}_{k,k'})+(\overline\rvx_{k,k'}-\widehat\rvmu_k)$ on each cell, the cross terms vanish and
\begin{equation}\label{eqn:refine_anova}
\begin{gathered}
 \widehat{\mGamma}_k=\widehat{\mGamma}_k^{\rm w}+\widehat{\mGamma}_k^{\rm b},\qquad
 (\widehat N_k-1)\widehat{\mGamma}_k^{\rm w}\coloneqq\sum_{k'=1}^K\sum_{v\in\widehat{\gV}_{k,k'}}
 (\bm\zeta_v-\overline{\bm\zeta}_{k,k'})(\bm\zeta_v-\overline{\bm\zeta}_{k,k'})^\sT,\\
 (\widehat N_k-1)\widehat{\mGamma}_k^{\rm b}\coloneqq\sum_{k'=1}^K\widehat N_{k,k'}
 (\overline\rvx_{k,k'}-\widehat\rvmu_k)(\overline\rvx_{k,k'}-\widehat\rvmu_k)^\sT .
\end{gathered}
\end{equation}
Then $\widehat{\mGamma}=\widehat{\mGamma}^{\rm w}+\widehat{\mGamma}^{\rm b}$, where $\widehat{\mGamma}^{\rm w}$ and $\widehat{\mGamma}^{\rm b}$ are the means of $\widehat{\mGamma}_k^{\rm w}$ and $\widehat{\mGamma}_k^{\rm b}$ with the weights $(\widehat N_k-1)/(N-K)$.

The next lemma controls the fits of all partitions with few errors at once. By part~(v), errors move the center of a group only a little in the metric of the fitted covariance, however far apart the centers are.

\begin{lemma}[Fit of a partition with few errors]\label{lem:fit}
Assume Assumptions~\ref{ass:communities}, \ref{ass:cov_ratios}, and~\ref{ass:sublinear_dim}. There are constants $C>0$, which depends only on $K$, $c_0$ and $\kappa_\Gamma$, and $C_\nu^\circ>0$, which depends also on $\nu$, such that on $\mathcal E_{\rm X}$, for all $N\ge N_\ast(\nu,\psi)$, every $\eta\in[1/N,c_0/8]$ and every partition of $[N]$ with at most $\eta N$ errors satisfy, for all $k$:
\begin{enumerate}[label=\textup{(\roman*)},leftmargin=1.8em,itemsep=2pt,topsep=2pt]
\item $\widehat N_{k,k}\ge\tfrac38c_0N$, $\|\overline{\bm\zeta}_{k,k}\|\le C_\nu^\circ\psi\{\delta_N+\eta\sqrt{\log(e/\eta)}\}$, and $\widehat N_{k,k'}\|\overline{\bm\zeta}_{k,k'}\|^2\le C_\nu^\circ\psi^2N\{\delta_N^2+\eta\log(e/\eta)\}$ for every nonempty cell with $k'\ne k$;
\item $\|\widehat\rvmu_k-\rvmu_k\|\le C\Delta_{\max}\eta+C_\nu^\circ\psi\{\delta_N+\eta\sqrt{\log(e/\eta)}\}$;
\item $\|\widehat{\mGamma}_k^{\rm w}-\mGamma_k\|_{\op}$ and $\|\widehat{\mGamma}^{\rm w}-N^{-1}\sum_{k'}|\gV_{k'}|\mGamma_{k'}\|_{\op}$ are at most $C_\nu^\circ\psi^2\{\delta_N+\eta\log(e/\eta)\}$;
\item $\widehat{\mGamma}_k^{\rm b}$ and $\widehat{\mGamma}^{\rm b}$ are positive semidefinite, with norm at most $C\Delta_{\max}^2\eta+C_\nu^\circ\psi^2\{\delta_N^2+\eta\log(e/\eta)\}$;
\item if $\widehat{\mGamma}$ is invertible, then
\begin{equation}\label{eqn:refine_key}
 (\overline\rvx_{k,k}-\widehat\rvmu_k)^\sT\widehat{\mGamma}^{-1}(\overline\rvx_{k,k}-\widehat\rvmu_k)
 \le\frac{(N-K)\,(\widehat N_k-\widehat N_{k,k})}{\widehat N_k\widehat N_{k,k}}
 \le C\eta .
\end{equation}
\end{enumerate}
\end{lemma}

\begin{proof}[Proof of Lemma~\ref{lem:fit}]
\textbf{Part (i).}
The cells with $k'\ne k$ and the sets $\gV_k\setminus\widehat{\gV}_{k,k}$ have at most $\eta N$ vertices each, so Lemma~\ref{lem:refine_count}(i) applies to them, and \eqref{eqn:refine_fixed_sets} gives $\widehat N_{k,k}\ge\frac12c_0N-\eta N$. The bound for $k'\ne k$ follows from $\widehat N_{k,k'}\|\overline{\bm\zeta}_{k,k'}\|^2\le\kappa_\Gamma\|\mZ_{\widehat{\gV}_{k,k'}}\|_{\op}^2$. For $k'=k$, subtract the sum of $\rvz_v$ over $\gV_k\setminus\widehat{\gV}_{k,k}$ from that over $\gV_k$ in \eqref{eqn:refine_fixed_sets}, and use $\sqrt\eta\,\delta_N\le\delta_N$.

\textbf{Part (ii).}
Expand over the cells,
\[
 \widehat\rvmu_k-\rvmu_k=\sum_{k'\ne k}\frac{\widehat N_{k,k'}}{\widehat N_k}(\rvmu_{k'}-\rvmu_k)
 +\frac1{\widehat N_k}\sum_{k'=1}^K\widehat N_{k,k'}\overline{\bm\zeta}_{k,k'} .
\]
The first sum is at most $C\eta\Delta_{\max}$. The second term is bounded by~(i) and by Lemma~\ref{lem:refine_count}(i) for the sums over the cells with $k'\ne k$.

\textbf{Part (iii).}
In \eqref{eqn:refine_anova} the cell $k'=k$ contributes
\[
 \mGamma_k^{1/2}\Bigl\{\sum_{v\in\widehat{\gV}_{k,k}}\rvz_v\rvz_v^\sT-\frac1{\widehat N_{k,k}}\Bigl(\sum_{v\in\widehat{\gV}_{k,k}}\rvz_v\Bigr)\Bigl(\sum_{v\in\widehat{\gV}_{k,k}}\rvz_v\Bigr)^\sT\Bigr\}\mGamma_k^{1/2} .
\]
By \eqref{eqn:refine_fixed_sets}, Lemma~\ref{lem:refine_count}(i) on $\gV_k\setminus\widehat{\gV}_{k,k}$, and~(i), the brace differs from $\widehat N_{k,k}\id_d$ by at most $C_\nu^\circ\psi^2N\{\delta_N+\eta\log(e/\eta)\}$. A cell with $k'\ne k$ contributes a positive semidefinite matrix of norm at most $\kappa_\Gamma\|\mZ_{\widehat{\gV}_{k,k'}}\|_{\op}^2$. Since $|\widehat N_k-1-\widehat N_{k,k}|\le\eta N+1$, this gives the first bound. The second follows by averaging, because $|\widehat N_k-|\gV_k||\le\eta N$.

\textbf{Part (iv).}
The mean $\widehat\rvmu_k$ minimizes $\rvc\mapsto\sum_{k'}\widehat N_{k,k'}(\overline\rvx_{k,k'}-\rvc)(\overline\rvx_{k,k'}-\rvc)^\sT$ in the Loewner order. With $\rvc=\overline\rvx_{k,k}$,
\begin{gather*}
 (\widehat N_k-1)\widehat{\mGamma}_k^{\rm b}\preceq\sum_{k'\ne k}\widehat N_{k,k'}(\overline\rvx_{k,k'}-\overline\rvx_{k,k})(\overline\rvx_{k,k'}-\overline\rvx_{k,k})^\sT,\\
 \|\overline\rvx_{k,k'}-\overline\rvx_{k,k}\|^2\le3\Delta_{kk'}^2+3\|\overline{\bm\zeta}_{k,k'}\|^2+3\|\overline{\bm\zeta}_{k,k}\|^2 .
\end{gather*}
Sum over $k'\ne k$ with~(i) and $\sum_{k'\ne k}\widehat N_{k,k'}\le\eta N$. The bound for $\widehat{\mGamma}^{\rm b}$ follows by averaging.

\textbf{Part (v).}
Let $\widehat N_k>\widehat N_{k,k}$, since otherwise $\overline\rvx_{k,k}=\widehat\rvmu_k$. For a unit vector $\rvu$ put $b_{k'}\coloneqq\rvu^\sT(\overline\rvx_{k,k'}-\widehat\rvmu_k)$. Since $\sum_{k'}\widehat N_{k,k'}b_{k'}=0$, Cauchy--Schwarz gives
$\widehat N_{k,k}^2b_k^2=(\sum_{k'\ne k}\widehat N_{k,k'}b_{k'})^2\le(\widehat N_k-\widehat N_{k,k})\sum_{k'\ne k}\widehat N_{k,k'}b_{k'}^2$. Adding $(\widehat N_k-\widehat N_{k,k})\widehat N_{k,k}b_k^2$ to both sides, for all $\rvu$,
\[
 \frac{\widehat N_k\widehat N_{k,k}}{\widehat N_k-\widehat N_{k,k}}
 (\overline\rvx_{k,k}-\widehat\rvmu_k)(\overline\rvx_{k,k}-\widehat\rvmu_k)^\sT
 \preceq(\widehat N_k-1)\widehat{\mGamma}_k^{\rm b}
 \preceq(N-K)\,\widehat{\mGamma}.
\]
Because $\mM\succeq a\rvw\rvw^\sT$ with $a>0$ and $\mM\succ0$ implies $\rvw^\sT\mM^{-1}\rvw\le1/a$, this is \eqref{eqn:refine_key}.
\end{proof}

Part~(a) of the next corollary is for partitions with very few errors, as after the first refinement. Part~(b) is for the start, whose share of errors may be a constant, at most
\begin{equation}\label{eqn:eta_zero}
 \rho_{\rm X}\coloneqq\frac{c_\rho}{\psi^2\log(e\psi)},
\end{equation}
where the constant $c_\rho>0$ depends only on $\nu$ and the model constants and is so small that $\rho_{\rm X}\le c_0/8$ and that Corollary~\ref{cor:fit}(b) holds.

\begin{corollary}[Accurate and rough fits]\label{cor:fit}
In the setting of Lemma~\ref{lem:fit}:
\begin{enumerate}[label=\textup{(\alph*)},leftmargin=1.8em,itemsep=2pt,topsep=2pt]
\item $\|\widehat{\mGamma}_k-\mGamma_k\|_{\op}\le\err_\Gamma$ and $\|\widehat\rvmu_k-\rvmu_k\|\le\err_\mu$ with
\[
 \err_\Gamma=C_\nu\bigl\{\delta_N+\eta(\Delta_{\max}^2+\log(e/\eta))\bigr\},\qquad
 \err_\mu=C_\nu\bigl\{\delta_N+\eta(\Delta_{\max}+\sqrt{\log(e/\eta)})\bigr\}.
\]
Suppose that $\Delta_{\max}^2\le C\log N$ and $\eta\le C_\nu(N^{-c_\nu}+\delta_N^2/\log N)$ with constants $c_\nu,C_\nu>0$. Then $\err_\Gamma,\err_\mu\to0$ and $\err_\Gamma\Delta_{\max}^2+\err_\mu\Delta_{\max}+\err_\mu^2\le C_\nu(1+\delta_N\log N)$.
\item There is $C_\nu^\circ>0$ such that, with $C$ as in Lemma~\ref{lem:fit}, for $\eta\le\rho_{\rm X}$ and $N\ge N_\ast(\nu,\psi)$, $(2\kappa_\Gamma)^{-1}\id_d\preceq\widehat{\mGamma}^{\rm w}\preceq2\kappa_\Gamma\id_d$, so $\widehat{\mGamma}^{-1}\preceq2\kappa_\Gamma\id_d$, and
\[
 \|\widehat{\mGamma}\|_{\op}\le C_\nu^\circ(1+\Delta_{\max}^2\eta),\qquad
 \|\overline{\bm\zeta}_{k,k}\|\le C_\nu^\circ,\qquad
 \|\widehat\rvmu_k-\rvmu_k\|\le C\Delta_{\max}\eta+C_\nu^\circ .
\]
\end{enumerate}
\end{corollary}

\begin{proof}[Proof of Corollary~\ref{cor:fit}]
The first claim of~(a) is Lemma~\ref{lem:fit}(ii)--(iv). In the second claim $\eta\log^2N\le C_\nu(N^{-c_\nu}\log^2N+\delta_N^2\log N)\le C_\nu(1+\delta_N\log N)$, and $\log(e/\eta)\le\log(eN)$. So $\eta(\Delta_{\max}^2+\log(e/\eta))\Delta_{\max}^2$ and $\eta(\Delta_{\max}+\sqrt{\log(e/\eta)})\Delta_{\max}$ are at most $C_\nu(1+\delta_N\log N)$, and so are $\delta_N\Delta_{\max}^2$ and $\delta_N\Delta_{\max}\le1+\delta_N^2\Delta_{\max}^2$. Moreover $\eta\log N\to0$.

For~(b), $\psi^2\eta\log(e/\eta)$ is at most any given constant for $\eta\le\rho_{\rm X}$ if $c_\rho$ is small, and $\psi^2\delta_N$ is for $N\ge N_\ast(\nu,\psi)$. The mean of the $\mGamma_{k'}$ in Lemma~\ref{lem:fit}(iii) lies between $\kappa_\Gamma^{-1}\id_d$ and $\kappa_\Gamma\id_d$. This gives the two-sided bound on $\widehat{\mGamma}^{\rm w}$, and the other bounds follow from Lemma~\ref{lem:fit}(i), (ii), (iv).
\end{proof}

\subsection{Feature contrasts}

For a partition with invertible pooled covariance, recall $\widehat{\vdelta}_{j\ell}=\widehat\rvmu_j-\widehat\rvmu_\ell$ and put
\begin{equation}\label{eqn:refine_hat_delta}
 \widehat\Delta_{j\ell}^2\coloneqq\widehat{\vdelta}_{j\ell}^\sT\widehat{\mGamma}^{-1}\widehat{\vdelta}_{j\ell},
 \qquad
 \overline T^{\rm X}_v(j,\ell)\coloneqq\widehat{\vdelta}_{j\ell}^\sT\widehat{\mGamma}^{-1}\Bigl(\rvx_v-\frac{\widehat\rvmu_j+\widehat\rvmu_\ell}2\Bigr).
\end{equation}
With $\overline L^{\rm X}_v(k)\coloneqq\frac12(\rvx_v-\widehat\rvmu_k)^\sT\widehat{\mGamma}^{-1}(\rvx_v-\widehat\rvmu_k)$, the feature score with $v$ left in the group means, $\overline T^{\rm X}_v(j,\ell)=\overline L^{\rm X}_v(\ell)-\overline L^{\rm X}_v(j)$. The next lemma bounds it from below up to the noise of $v$, and counts the vertices with large noise.

\begin{lemma}[Feature contrast of a partition with few errors]\label{lem:feature_score}
In the setting of Lemma~\ref{lem:fit}, there are constants $C_{\rm X},C_\Delta>0$ and $c_\Delta\in(0,1]$, which depend neither on $\psi$ nor on $c_\rho$, such that on $\mathcal E_{\rm X}$, for all $N\ge N_\ast(\nu,\psi)$, every partition of $[N]$ with at most $\rho_{\rm X}N$ errors satisfies, for all $j\ne\ell$:
\begin{enumerate}[label=\textup{(\roman*)},leftmargin=1.8em,itemsep=2pt,topsep=2pt]
\item $\overline T^{\rm X}_v(j,\ell)\ge\tfrac14\widehat\Delta_{j\ell}^2-C_{\rm X}-|\widehat{\vdelta}_{j\ell}^\sT\widehat{\mGamma}^{-1}\mGamma_j^{1/2}\rvz_v|$ for every $v\in\gV_j$;
\item if the partition makes at most $\eta N$ errors and $1/N\le\eta\le\rho_{\rm X}$, then
\begin{equation}\label{eqn:fus_delta_hat}
 \widehat\Delta_{j\ell}^2\ge\frac{c_\Delta\Delta_{j\ell}^2}{1+\Delta_{\max}^2\eta}-C_\Delta ;
\end{equation}
\item for every $b>0$, with $C_{\rm Z}=C_\nu^\circ\psi^2$ the constant of Lemma~\ref{lem:refine_count}, the number of $v\in\gV_j$ with $|\widehat{\vdelta}_{j\ell}^\sT\widehat{\mGamma}^{-1}\mGamma_j^{1/2}\rvz_v|\ge\tfrac18\widehat\Delta_{j\ell}^2+b$ is at most
\begin{equation}\label{eqn:noise_count}
 eN\exp\Bigl\{-\frac{\widehat\Delta_{j\ell}^2+b}{512\kappa_\Gamma^2C_{\rm Z}}\Bigr\}+\frac{512\kappa_\Gamma^2C_{\rm Z}(d+\log N)}{\widehat\Delta_{j\ell}^2+b} .
\end{equation}
\end{enumerate}
\end{lemma}

\begin{proof}[Proof of Lemma~\ref{lem:feature_score}]
\textbf{Part (i).}
Since $\rvx_v=\rvmu_j+\bm\zeta_v$ and $\overline\rvx_{j,j}=\rvmu_j+\overline{\bm\zeta}_{j,j}$,
\[
 \overline T^{\rm X}_v(j,\ell)=\tfrac12\widehat\Delta_{j\ell}^2
 +\widehat{\vdelta}_{j\ell}^\sT\widehat{\mGamma}^{-1}(\overline\rvx_{j,j}-\widehat\rvmu_j)
 -\widehat{\vdelta}_{j\ell}^\sT\widehat{\mGamma}^{-1}\overline{\bm\zeta}_{j,j}
 +\widehat{\vdelta}_{j\ell}^\sT\widehat{\mGamma}^{-1}\mGamma_j^{1/2}\rvz_v .
\]
By Cauchy--Schwarz in the metric of $\widehat{\mGamma}^{-1}$, \eqref{eqn:refine_key} and Corollary~\ref{cor:fit}(b), the second and third terms are at most $C\widehat\Delta_{j\ell}$ in absolute value, and $C\widehat\Delta_{j\ell}\le\tfrac14\widehat\Delta_{j\ell}^2+C^2$. Put $C_{\rm X}\coloneqq C^2$.

\textbf{Part (ii).}
By Corollary~\ref{cor:fit}(b), $\|\widehat{\vdelta}_{j\ell}-\vdelta_{j\ell}\|\le C(1+\Delta_{\max}\eta)$, so $\|\widehat{\vdelta}_{j\ell}\|^2\ge\tfrac12\Delta_{j\ell}^2-C(1+\Delta_{\max}^2\eta)$. Divide by $\|\widehat{\mGamma}\|_{\op}\le C(1+\Delta_{\max}^2\eta)$.

\textbf{Part (iii).}
Put $\rvu\coloneqq\mGamma_j^{1/2}\widehat{\mGamma}^{-1}\widehat{\vdelta}_{j\ell}$, so $\|\rvu\|^2\le\kappa_\Gamma\widehat{\vdelta}_{j\ell}^\sT\widehat{\mGamma}^{-2}\widehat{\vdelta}_{j\ell}\le2\kappa_\Gamma^2\widehat\Delta_{j\ell}^2$. If $\rvu=\bzero$, no vertex is counted. Otherwise the vertices counted satisfy $|\rvu^\sT\rvz_v|\ge x\|\rvu\|$ with $x\coloneqq(\tfrac18\widehat\Delta_{j\ell}^2+b)/(\sqrt2\kappa_\Gamma\widehat\Delta_{j\ell})$, and $x^2\ge(\widehat\Delta_{j\ell}^2+b)/(256\kappa_\Gamma^2)$ because $(\tfrac18y+b)^2\ge\max\{\tfrac1{64}y^2,\tfrac12yb\}$ for $y\ge0$. Apply \eqref{eqn:refine_direction_count}.
\end{proof}


\csbmappendixpart{Part IV. Numerical experiments}

\section{Details for the experiments}\label{app:numerics}

\subsection{Data generation}\label{app:syn_data}

Table~\ref{tab:settings} lists the settings of every figure and table with synthetic data.

\begin{table}[htbp]
\centering
\caption{Settings of the experiments. An empty cell denotes the base design: $N=4000$, $d=15$, equiprobable activities $\frac12$ and $\frac32$, $q_N=1.5\log(N)$, and $m=0$ revealed labels. A range $a$--$b$ gives the endpoints of a grid. The signal is $\Delta^2$ or
$R=\D(\psi^{-2})/\log(n)$. At $\psi=1$ the features are Gaussian except under $H_3^{(\iota)}$.}
\label{tab:settings}
\scriptsize
\setlength{\tabcolsep}{1pt}
\begin{tabular}{@{}lccccccccc@{}}
\toprule
Figure or table & $N$ & $d$ & $\psi$ & activities & $q_N$ & signal & law & labels & data sets \\
\midrule
\ref{fig:sublinear_information}(a) &  &  & 1 & -- & -- & $\Delta^2$: 25--200 & $H_3^{(\iota)}$, Gaussian &  & 200 \\
\ref{fig:sublinear_information}(b) &  &  & 1 &  & 0--16 & $\Delta^2$: 100 & $H_3^{(\iota)}$ &  & 200 \\
\ref{fig:sublinear_information}(c) &  & 8--512 & 1 & -- & -- & $\Delta^2$: 49.8 & $H_3^{(\iota)}$ & 4--2000 & 200 \\
\ref{fig:sublinear_algorithm}(a) &  &  & 2 & two values, ratio 1--8 &  & $R$: 0.8 & $\mathsf S_\psi$ &  & 500 \\
\ref{fig:sublinear_algorithm}(b), \ref{fig:sublinear_refinement}(c) &  &  & 1.5, 2, 3.5 &  &  & $R$: 0.4--1.4 & $\mathsf S_\psi$ &  & 500 \\
\ref{fig:sublinear_algorithm}(c) & 16000 &  & 1--4 & 0.4, 0.8, 1.2, 1.6 & 10 & $R$: 0.25 & $\mathsf S_\psi$ & 2000 & 200 \\
\ref{fig:sublinear_threshold}(a,b) &  &  & 1, 1.5, 2 & $\theta_{\min}$: 1, $1/2$, $1/4$ &  & $R$: 0.4--1.4 & $\mathsf W_\psi$ &  & 500 \\
\ref{fig:sublinear_threshold}(c) & 16000 &  & 2 & 0.4, 0.8, 1.2, 1.6 & 10 & $R$: 0.15--1 & $\mathsf S_\psi$ & 2000 & 200 \\
\ref{fig:sublinear_refinement}(a) & 4000--64000 &  & 1--8 &  & 3--12 & $R$: 1.6 & $\mathsf S_\psi$ &  & 100, 200 \\
\ref{fig:sublinear_refinement}(b) &  &  & 3.5 &  & 8, $1.5\log N$ & $R$: 1.1 & $\mathsf S_\psi$ &  & 500 \\
Table~\ref{tab:models} &  &  & 2 & see the table &  & $R$: 0.8, 1 & $\mathsf S_\psi$ &  & 500 \\
\ref{fig:sublinear_starts}(a) & 16000 &  & 2 & 0.4, 0.8, 1.2, 1.6 & 10 & $R$: 0.25 & $\mathsf S_\psi$ & 50--2000 & 200 \\
\ref{fig:sublinear_starts}(b,c) & 16000 &  & 2 & as (a); ratio 4 & 4--20 & $R$: 0.25 & $\mathsf S_\psi$ & 2000 & 100 \\
Table~\ref{tab:first} &  &  & 2 &  & 3--12, base & $R$: 0.8, 1, 1.6 & $\mathsf S_\psi$ &  & 200 \\
\ref{fig:sublinear_methods} &  &  & 2 &  &  & $R$: 0.4--1.4 & $\mathsf S_\psi$ &  & 200 \\
\midrule
\ref{app:syn_sensitivity}, margin &  &  & 1.5, 2, 3.5 &  &  & $R$: 0.4--1.4 & $\mathsf S_\psi$, $\mathsf W_\psi$ &  & 500 \\
\ref{app:syn_sensitivity}, sample size & 1000--16000 &  & 1.5 &  &  & $R$: 0.4--1.4 & $\mathsf W_\psi$ &  & 500 \\
\ref{app:syn_more}, dimension &  & 15, 60, 200 & 2 &  &  & $R$: 0.8, 1.1 & $\mathsf S_\psi$ &  & 100 \\
\ref{app:syn_more}, law $\mathsf W_\psi$ &  &  & 2 &  &  & $R$: 0.4--1.4 & $\mathsf W_\psi$ &  & 200, 500 \\
\bottomrule
\end{tabular}

\end{table}

\paragraph{Graphs.}
All synthetic graphs follow Definition~\ref{def:sbm_graph}. In all figures and tables of Table~\ref{tab:settings} the ratio $P_{kk}/P_{j\ell}$ is $7$ before $\mP$ is
rescaled to satisfy \eqref{eqn:dc_normalization}. The rescaling changes this ratio only if the mean activities or the community sizes differ. In Figures~\ref{fig:sublinear_algorithm}(a)
and~\ref{fig:sublinear_starts}(c), and for the different mean activities in Table~\ref{tab:models}, the activities take two values, and the lower one has
probability $0.8$, $0.5$ and $0.2$ in the three communities. The mean activities then differ, and
Assumption~\ref{ass:activity_overlap} still holds.

\paragraph{Feature laws.}
The features are $\rvx_i=\rvmu_{\evy_i}+\rvz_i$ with centers at equal pairwise distances $\Delta$. By affine invariance, we take the common covariance to be $\id_d$. For each $R$, we solve $\D(\psi^{-2})=R\log(n)$ for $\Delta^2$ numerically. Two laws have variance
proxy $\psi^2>1$. Let $\rvg$ be standard Gaussian.
\begin{enumerate}[label=(\arabic*),leftmargin=1.8em,itemsep=1pt,topsep=2pt]
\item \emph{Two noise levels, $\mathsf S_\psi$.} The noise is $\psi\rvg$ with probability $0.9/(\psi^2-0.1)$ and
$\sqrt{0.1}\,\rvg$ otherwise. Its covariance is the identity, and it lies in $\mathcal H_\psi$ because both variances are at
most $\psi^2$. For a vertex with large noise, $\psi^{-2}$ is the correct weight of the Gaussian feature score.
\item \emph{Atoms at the midpoints, $\mathsf W_\psi$.} Let $\rvu_{j\ell}$ be half the vector from center $j$ to center $\ell$, divided by
$\sqrt{0.99}$. In community $j$ the variable $\rvz'$ equals $\rvu_{j\ell}$ and $-\rvu_{j\ell}$ with probability $\rho/2$ each, for both $\ell\ne j$.
Otherwise it is Gaussian with mean zero and the covariance that makes $\E\rvz'\rvz'^\sT=\id_d$. The noise is $\sqrt{0.99}\,\rvz'+0.1\,\rvg$. A
vertex at the midpoint between two centers has the same feature law in both communities, as for the law
of Lemma~\ref{lem:sg_overlap}. We take $\rho$ as $0.98$ times the largest value up to $0.2$ for which $\rvz'$ satisfies \eqref{eq:sub-Gaussian}. For every setting
in use we verified \eqref{eq:sub-Gaussian} by a computation that evaluates both sides on a grid and bounds their difference between the grid points.
\end{enumerate}

\subsection{Methods and settings}\label{app:syn_methods}

A rate of exact recovery is the share of data sets without a misclassified vertex, with
$95\%$ Wilson intervals. For mean mismatches \eqref{eqn:unlabeled_mismatch} the intervals are from the
bootstrap. Within an experiment all methods see the same data sets. Different experiments use different ones, so their rates for the same setting can differ slightly.

\paragraph{Our method.}
The weights $\psi^{-2}$ and $1$ in the figures replace $\widehat w$, and everything else is the same. The scores of the block model use its log-likelihood, with edge counts divided by numbers of pairs of vertices, and $\widehat G_{j\ell}$ is replaced by the Chernoff--Hellinger divergence of that model. For $N=4000$, $16000$ and $64000$ the grid $\mathcal G_N$ has $10$, $11$ and $13$ weights. Figures~\ref{fig:pipeline-schematic} and~\ref{fig:stage1}--\ref{fig:stage3} show the graph run on single data sets that were chosen for illustration, with $c_\tau=1$. The last three show the same data set. In Figure~\ref{fig:pipeline-schematic} the markers are spread for visibility.

\paragraph{Best possible test and ideal rule.}
The best possible test is applied to the same data sets as our method. The ideal rule has the same knowledge, except for the feature law.
It adds the graph score and $w$ times the Gaussian feature score, with the best $w$ of the grid $\mathcal G_N$. Its mismatch is computed from $5\cdot10^7$ synthetic vertices.

\paragraph{Clustering by the features and the use of labels.}
Projection pursuit looks for the direction whose excess kurtosis is largest in absolute value and clusters along it. On the hidden-coordinate model it finds the communities (mismatch below $50\%$) in $\slnum{e1-found-min}\%$ to $\slnum{e1-found-max}\%$ of the
data sets, about as often as a random choice among the $d$ coordinates ($\slnum{e1-chance}\%$). The selector in Figure~\ref{fig:sublinear_information}(c) clusters every coordinate by one-dimensional $K$-means and keeps the partition that agrees with the most labels. It works only for this family. The numbers of labels are from a grid with steps of a factor $\sqrt2$ for the rule of Proposition~\ref{prop:labels_suffice}, and from all numbers between $4$ and $24$ for the selector.

\paragraph{Other methods.}
We use CASC with the regularized Laplacian, where the graph and the features get equal norm. IR-LS is designed for the symmetric SBM with spherical Gaussian features. It starts from the spectral start and makes $20$ rounds. Lloyd's algorithm fits a common covariance.
\emph{Scaled} features have variance one in every coordinate. \emph{Whitened} features are centered and multiplied by the inverse square root of their sample covariance over all vertices.

\subsection{Sensitivity}\label{app:syn_sensitivity}

\begin{figure}[htbp]
\centering
\includegraphics[width=\textwidth]{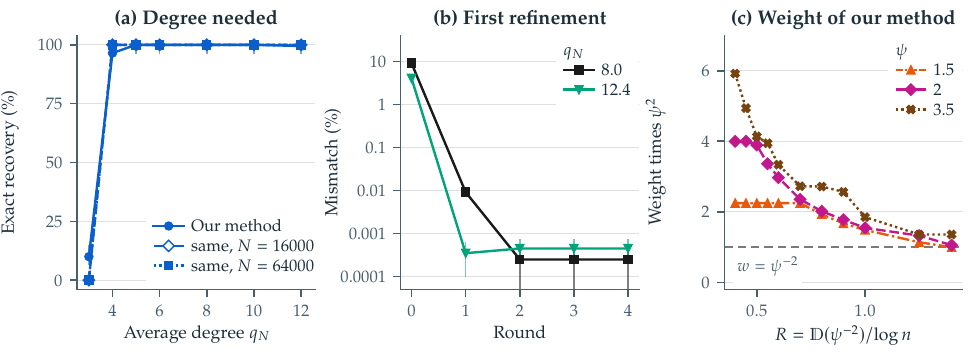}
\caption{Steps of our method without labels, under $\mathsf S_\psi$.
\textbf{(a)}~Exact recovery against the average degree at $R=1.6$ and $\psi=2$.
\textbf{(b)}~Mean mismatch after each round of the first refinement for two average degrees, at $\psi=3.5$ and $R=1.1$.
\textbf{(c)}~Mean weight, times $\psi^2$.}
\label{fig:sublinear_refinement}
\end{figure}

\paragraph{Average degree.}
At $R=1.6$ our method recovers all communities in at least $\slnum{e4-from4-min}\%$ of the data sets from $q_N=4$ on, for $N$ up to $64000$ and $\psi$ up to $8$ (Figure~\ref{fig:sublinear_refinement}(a) shows $\psi=2$). The start from the graph still misclassifies about $\slnum{e4-q4-start-min}\%$ of the vertices at $q_N=4$. At $q_N=3$ it misclassifies $\slnum{e4-q3-start-min}\%$ to $\slnum{e4-q3-start-max}\%$, and our method usually fails.

\paragraph{Weight selection without labels.}
The selected weight stays at $1$ as long as no weight crosses the threshold $\log(n)+\tau_N$ in \eqref{eqn:critical_weight_def}, and then decreases with $R$ toward $\psi^{-2}$ (Figure~\ref{fig:sublinear_refinement}(c)). At $\psi=3.5$, the smallest positive grid weight ($\frac19$) exceeds $\psi^{-2}$. At these sample sizes, $(\log(N))^{3/4}+\delta_N^{1/2}\log(N)$ is comparable to $\log(N)$, so we set $c_\tau=0.35$ based on earlier simulations. Exact-recovery rates decline as $c_\tau$ increases; setting $c_\tau=0$ would raise them by up to
$\slnum{margin-loss-max}$ percentage points.

\begin{figure}[htbp]
\centering
\includegraphics[width=\textwidth]{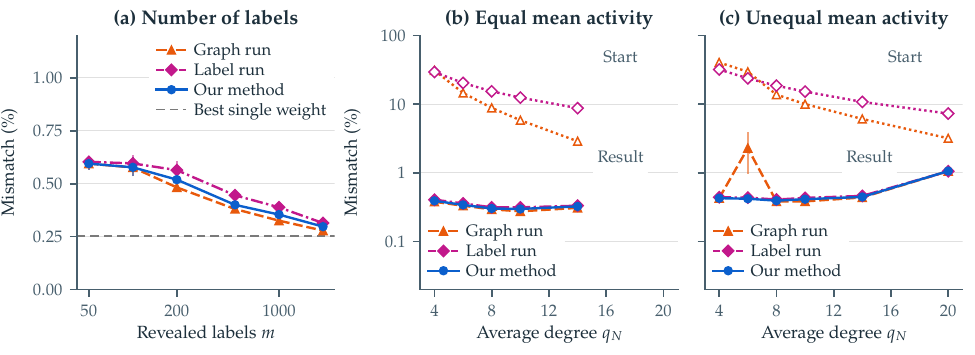}
\caption{The two runs of our method at $R=0.25$ and $\psi=2$, $N=16000$.
\textbf{(a)}~Against the number $m$ of revealed labels, at $q_N=10$. The dashed line is the best single weight in the graph run.
\textbf{(b)},~\textbf{(c)}~Starts (open symbols) and results (filled symbols) with $2000$ labels, for communities with equal and with different mean activities.}
\label{fig:sublinear_starts}
\end{figure}

\paragraph{Labels and starts.}
With $50$, $500$ and $2000$ revealed labels our method has $\slnum{e8c-50}\%$, $\slnum{e8c-500}\%$ and $\slnum{e8c-2000}\%$ mismatch in the setting of Figure~\ref{fig:sublinear_starts}(a), and the best single weight in the graph run has $\slnum{e8c-best}\%$. For every $m$ the mismatch is taken over the same $13000$ vertices.
Figure~\ref{fig:sublinear_starts}(b),(c) compares the two runs for different degrees. The starts differ widely in accuracy, but the results are close, with one exception. At $q_N=6$ with different mean activities the graph run ends with more than $5\%$ mismatch in $\slnum{un-q6-fail}$ of $100$ data sets. This never happens in the label run, and our method returns it in all these cases. In all three panels the mean mismatch of our method is at most $\slnum{e8d-loss}$ percentage points above that of the better run. At $q_N=20$ the graph alone has $R>0.25$ in (b), so there is no point.

\paragraph{Sample size and the design.}
For $R\ge0.9$ our method is at most $\slnum{e7n-1000-gap}$ percentage points below the best possible test at $N=1000$, and at most $\slnum{e7n-16000-gap}$ points at $N=16000$ (under $\mathsf W_\psi$ at $\psi=1.5$). For smaller $R$ the gap at $N=1000$ is up to $\slnum{e7n-1000-gap-all}$ points.
Table~\ref{tab:models} changes one part of the base design at a time. At $R=1$ our method recovers all communities in
$\slnum{e11c-R1-min}\%$ to $\slnum{e11c-R1-max}\%$ of the data sets.

\begin{table}[htbp]
\centering
\caption{Exact recovery (\%) of our method (ours), of the weight $\psi^{-2}$, and of the best possible test (best) when one part of the base design
changes ($\mathsf S_\psi$, $\psi=2$). The heavy-tailed activities have a density proportional to $\theta^{-2.5}$ on a bounded interval. The best possible test was not computed for different covariances.}
\label{tab:models}
\footnotesize
\setlength{\tabcolsep}{4pt}
\begin{tabular}{@{}l@{\hspace{10pt}}ccc@{\hspace{14pt}}ccc@{}}
\toprule
 & \multicolumn{3}{c}{$R=0.8$} & \multicolumn{3}{c}{$R=1$} \\
Change of the base design & ours & $\psi^{-2}$ & best & ours & $\psi^{-2}$ & best \\
\midrule
none & 78.4 & 86.8 & 89.6 & 96.0 & 96.8 & 97.8 \\
activities uniform on $[1/2,3/2]$ & 89.4 & 94.4 & 94.8 & 98.2 & 98.6 & 99.0 \\
heavy-tailed activities, $\theta_{\max}/\theta_{\min}=12$ & 82.6 & 90.4 & 92.0 & 97.2 & 98.2 & 99.0 \\
different mean activities, ratio 4 & 80.6 & 88.4 & 90.0 & 95.2 & 96.6 & 97.6 \\
different covariances, eigenvalues $1/2,1,2$ & 90.4 & 94.4 & -- & 98.6 & 99.2 & -- \\
community sizes $0.5,0.3,0.2$ & 82.6 & 89.2 & 91.2 & 97.4 & 98.2 & 98.8 \\
\bottomrule
\end{tabular}

\end{table}

\subsection{Additional comparisons}\label{app:syn_more}

\begin{table}[htbp]
\centering
\caption{Exact recovery (\%) with pooled covariances in the first refinement (our method) and with separate covariances from the first round on, under $\mathsf S_\psi$ at $\psi=2$. ``Different'' covariances are those of Figure~\ref{fig:sublinear_methods}(c). In the last four rows $R=1.6$.}
\label{tab:first}
\footnotesize
\setlength{\tabcolsep}{5pt}
\begin{tabular}{@{}l@{\hspace{10pt}}cc@{\hspace{14pt}}cc@{}}
\toprule
 & \multicolumn{2}{c}{common covariance} & \multicolumn{2}{c}{different covariances} \\
Setting & pooled first & separate & pooled first & separate \\
\midrule
good start, $R=0.8$ & 78.5 & 76.0 & 91.0 & 90.0 \\
good start, $R=1$ & 96.5 & 96.5 & 98.5 & 98.5 \\
$q_N=4$, equal sizes & 96.5 & 95.5 & 96.0 & 96.0 \\
$q_N=3$, equal sizes & 10.0 & 4.5 & 9.0 & 4.0 \\
$q_N=4$, sizes $0.5,0.3,0.2$ & 88.5 & 79.5 & 87.0 & 75.5 \\
$q_N=3$, sizes $0.5,0.3,0.2$ & 11.5 & 5.5 & 6.5 & 4.5 \\
\bottomrule
\end{tabular}

\end{table}

\paragraph{Pooled or separate covariances.}
Table~\ref{tab:first} compares our method with a version that has one covariance for each community from the first round on. Its first refinement uses the rounds of the second one, with the weight $1$ and the tilt $\frac12$. The two are about the same if the start is good, or if the communities have equal sizes and $q_N\ge4$. If the start is worse, pooled covariances are better: at $q_N=3$ for equal sizes, and at $q_N=4$ clearly for the sizes $0.5$, $0.3$ and $0.2$. From $q_N=5$ on the two differ by at most $\slnum{fr-five-gap}$ points at $R=1.6$. With a good start and different covariances, separate ones leave fewer errors after the first refinement, $\slnum{fr-R-d-0.8-S-first}\%$ against $\slnum{fr-R-d-0.8-P-first}\%$ at $R=0.8$, but the second refinement removes this difference.
A pooled covariance in the second refinement is much worse if the covariances differ strongly (Figure~\ref{fig:sublinear_methods}(c)). If the covariance is common, it is about as good under $\mathsf S_\psi$, and better under $\mathsf W_\psi$ at $\psi=2$, by up to $\slnum{e7-pooled-gain}$ points. Our theorems do not cover it.

\paragraph{Degree correction.}
If the activities take two values with ratio $8$ and the same distribution in every community, our scores and those of the block model have almost the same rates, $\slnum{e5-eq8-alg-known}\%$ and $\slnum{e5-eq8-block-known}\%$ with the weight $\psi^{-2}$. The scaling \eqref{eqn:scaled_rows} of the rows improves the start: at a factor $8$ in Figure~\ref{fig:sublinear_algorithm}(a) its mismatch is $\slnum{e5-8-scaled-start}\%$ with it and $\slnum{e5-8-plain-start}\%$ without it. After the refinement the rates of exact recovery differ by at most $\slnum{e5-rows-max}$ points.

\paragraph{Other methods with a common covariance.}
At $\mGamma=\id_d$ and $R=0.8$ (across $100$ datasets per $d$), CASC leads our method by $\slnum{e11-gap-d15}$ percentage points at $d=15$ and $\slnum{e11-gap-d200}$ points at $d=200$. At $d=200$ and $R=1.1$, our method has the lowest exact-recovery rate of the four methods,
$\slnum{e11-d200-R1.1-alg}\%$, against $\slnum{e11-d200-R1.1-casc}\%$ for CASC, $\slnum{e11-d200-R1.1-irls}\%$ for IR-LS, and $\slnum{e11-d200-R1.1-lloyd_features}\%$ for Lloyd's algorithm. The oracle weight $\psi^{-2}$ yields the same rates as $\widehat w$ there, confirming that the gap reflects $d\times d$ covariance estimation rather than weight selection.
Under $\mathsf W_\psi$ at $\psi=2$ and $d=15$, CASC and our method differ by at most $\slnum{om-W-gap}$ points except at $R=0.8$, where CASC leads by $\slnum{om-W-gap-0.8}$ points; coordinate-scaled IR-LS outperforms our method for $R\in[0.5,0.9]$ (for example, $\slnum{om-W-R0.8-scaled-irls}\%$ against $\slnum{om-W-R0.8-alg}\%$ at $R=0.8$).
With the anisotropic common covariance of Figure~\ref{fig:sublinear_methods}(b) (eigenvalues spaced geometrically from $\frac1{10}$ to $10$ with a random orientation), coordinate scaling is insufficient for CASC and IR-LS, which recover all communities in at most $1\%$ of datasets at every $R$. Global whitening helps both there, but can hurt under $\mGamma=\id_d$: under $\mathsf W_\psi$ at $R=1.25$, whitening lowers IR-LS from $\slnum{om-W-R1.25-irls}\%$ to $\slnum{om-W-R1.25-whitened-irls}\%$. At small $R$, where all rates are low, whitened IR-LS can exceed our method (for example, $\slnum{om-C-R0.55-whitened-irls}\%$ against $\slnum{om-C-R0.55-alg}\%$ at $R=0.55$).

\paragraph{Other methods with one covariance for each community.}
The three covariances have the same eigenvalues and independent random orientations, new in every data set, so Assumption~\ref{ass:cov_ratios} holds with $\kappa_\Gamma=100$. The centers have equal distances in the metric of the average covariance. On the raw features CASC, IR-LS and Lloyd's algorithm recover all communities at $R=1$ in $\slnum{oc-R1-raw-casc}\%$, $\slnum{oc-R1-raw-irls}\%$ and $\slnum{oc-R1-raw-lloyd_features}\%$ of the data sets, against $\slnum{oc-R1-alg}\%$ for our method. The best possible test also uses the differences between the covariances to classify. It recovers all communities in $\slnum{oc-R0.4-best}\%$ of the data sets already at $R=0.4$, where our method always fails. The exponent $\D(\psi^{-2})$ does not count this information, and our scores \eqref{eqn:sg_score}, which are linear in the features, do not use it.

\end{document}